\documentclass[11pt]{article}
\usepackage[margin=2cm]{geometry}

\usepackage[ruled,vlined]{algorithm2e}

\usepackage{graphicx}
\usepackage{amsmath}
\usepackage{amssymb}
\usepackage{amsthm}
\usepackage{mathtools}
\usepackage{float}
\usepackage{enumitem}

\newtheorem{lemma}{Lemma}

\newtheorem{theorem}{Theorem}
\newtheorem{corollary}{Corollary}
\newtheorem*{theorem*}{Theorem}
\theoremstyle{remark}
\newtheorem{remark}{Remark}
\theoremstyle{plain}

\usepackage[numbers,sort&compress]{natbib}
\usepackage{hyperref}

\usepackage{xcolor}

\newenvironment{assumptions}
{\par\medskip\noindent\textbf{Assumptions.}}
{\par\medskip}

\newenvironment{subassumptions}
{\begin{enumerate}[
		label=(\textbf{A\arabic*}),
		ref=A\arabic*,
		leftmargin=*
		]}
	{\end{enumerate}}

\newenvironment{properties}
{\par}
{\par\medskip}

\newenvironment{subproperties}
{\begin{enumerate}[
		label= (\textbf{P\arabic*}),
		ref=P\arabic*,
		leftmargin=*
		]}
	{\end{enumerate}}

\newcommand{\tk}{\ensuremath{t_k}}
\newcommand{\tkp}{\ensuremath{t_{k+1}}}

\newcommand{\qk}{\ensuremath{q_k}}
\newcommand{\qkp}{\ensuremath{q_{k+1}}}

\newcommand{\sk}{\ensuremath{\sigma_k}}
\newcommand{\pr}{\ensuremath{\phi_{\rho}}}

\newcommand{\xk}{\ensuremath{x_k}}
\newcommand{\xkm}{\ensuremath{x_{k-1}}}

\newcommand{\xkp}{\ensuremath{x_{k+1}}}

\newcommand{\N}{\mathbb{N}}
\newcommand{\R}{\mathbb{R}}

\newcommand{\algname}{SCAA}

\usepackage{caption}

\newcommand{\panel}[1]{\includegraphics[height=0.165\textheight]{#1}}
\newcommand{\rpanel}[1]{\includegraphics[height=\panelh]{#1}}
\newlength{\panelh}
\newcommand{\rowlabel}[1]{\rotatebox{90}{\parbox{\panelh}{\centering\footnotesize #1}}\hspace{0.3em}}

\usepackage{booktabs}
\usepackage{tabularx}

\usepackage{authblk}

\title{Single-loop Adaptive Algorithm for Convex and Strongly Convex Optimization with Anytime Guarantees}
\author[1,2]{Elisabetta Benedetti}
\author[3]{Camille Castera}
\author[3]{Jean-François Aujol}
\author[1]{Simone Rebegoldi}
\author[1]{Luca Zanni}
\affil[1]{Department of Physics, Informatics and Mathematics, University of Modena and Reggio Emilia, Via Campi 213/B, Modena 41125, Italy}
\affil[2]{Department of Mathematics and Computer Science, University of Ferrara, Via Machiavelli 30,
	Ferrara 44121, Italy}
\affil[3]{Univ. Bordeaux, CNRS, Bordeaux INP, IMB, UMR 5251, F-33400 Talence, France}
\date{}

\begin{document}
	\maketitle
	
	\begin{abstract}
		We propose an optimization algorithm for minimizing convex $L$-smooth functions, called SCAA. It is an adaptive version of Nesterov's method with close-to-optimal rates of convergence: sub-linear $\log(k)^2/k^2$ for convex functions and linear with exponent proportional to $\sqrt{\mu/L}$ for $\mu$-strongly convex ones. SCAA works without a priori knowledge of whether the function is strongly convex, nor of its strong convexity parameter, which it estimates adaptively. It uses function values and the optimal value, but requires a single gradient evaluation per iteration.
		The rates hold at every iteration for the last iterate (anytime), with constants uniform over the class of functions.
		To the best of our knowledge, this is the first method with such guarantees that relies on straightforward updates: it adapts Nesterov's algorithm without backtracking, inner loops or restarts.
		We present numerical experiments showing that the method is competitive in both the convex and strongly convex settings, without knowing a priori which case it falls into.
	\end{abstract}
	
	\section{Introduction\label{sec:intro}}
	We study unconstrained optimization problems
	\[
	\min_{x \in \mathbb{R}^{n}} f(x),
	\]
	where $f$ is an $L$-smooth (continuously differentiable with $L$-Lipschitz gradient $\nabla f$), convex and lower-bounded function. We assume there exists \emph{at least} one minimizer $x^\star$ with optimal value $f^\star=f(x^\star)$. 
	\citet{nesterov1983method} has proposed an algorithm that is optimal (up to a constant) for this class of functions~\cite{nemirovski1983problem}: function values $f(x_k)$ converge at a sub-linear rate $O(1/k^2)$, $k\in \mathbb{N}$.
	If the function is additionally $\mu$-strongly convex (meaning $f - \mu/2 \|\cdot\|^2$ is convex, $\mu>0$), then the method can be modified to reach a linear rate with exponent of order $\sqrt{\mu/L}$. Following~\cite{Chambolle2016AnIT}, we consider the algorithm in a form that unifies the two settings: for $x_0\in\R^n, x_{-1}=x_0$, $\tau \in (0, 1/L]$ and $k\in\N$ it reads: 
	\begin{equation}\label{eq::NAG}
		\left\{
		\begin{aligned}
			t_{k+1} &= \frac{1 - qt_k^2 + \sqrt{(1 - qt_k^2)^2 + 4t_k^2}}2, \\
			\beta_k &= \frac{t_k - 1}{t_{k+1}}\,\frac{1 - t_{k+1}q}{1 - q},\\
			y_k & = x_k + \beta_k(x_k - x_{k-1}),\\
			x_{k+1} &= y_k - \tau\nabla f(y_k),
		\end{aligned}
		\right.
	\end{equation}
	with $t_0=0$ and $q=\tau\mu$. When $q=0$ the sequences $t_k$ and $\beta_k$ are exactly the ones originally proposed in~\cite{nesterov1983method}. The rate of convergence can also be written in a unified form~\cite{Chambolle2016AnIT}:
	\begin{equation}\label{eq::OptimalRate}
		f(x_k) - f^\star \le \min\Big\{\frac4{(k+1)^2} , (1 + \sqrt q)(1 - \sqrt q)^k \Big\}\frac{\|x_0 - x^\star\|^2}{2\tau} .
	\end{equation}
	For $\tau= 1/L$ (i.e., $q=\mu/L$), the method is jointly optimal for both settings, \emph{provided that $\mu$ is known exactly}, meaning in particular that we know whether $f$ is strongly convex or not, which is not usually the case.
	
	In practice $\mu$, which is a global constant, is often estimated locally along the iterates of the algorithm. Approximation of $\mu$ may impact severely the convergence: underestimating or overestimating it can degrade the linear rate in the strongly convex case~\cite{odonoghue2015adaptive}, and overestimating it prevents the $O(1/k^2)$ rate when $\mu=0$. An important question in convex optimization is therefore ``is there a method that converges with rates close to \eqref{eq::OptimalRate} without knowledge of $\mu$?'' (where $\mu=0$ in the convex, non-strongly convex case). 
	
	Previous attempts at answering this question~\cite{nesterov2013gradient, lin2015adaptive, odonoghue2015adaptive, fercoq2019adaptive}
	rely on restarts, often with an estimate of $\mu$ decreased when a test on the progress fails, or on doubling tricks. A notable mention is~\cite{lan2026optimal} that devises a method which reaches a pre-determined precision $\varepsilon$ with optimal complexity. There remain however two caveats: the approach relies on solving inner loops (e.g., solving proximal point sub-problems), and more importantly, some hyper-parameters of the algorithm are chosen specifically for this $\varepsilon$, meaning the precision (or the total number of iterations) has to be fixed in advance. Existing single-loop methods such as NAG-free~\cite{cavalcanti2025adaptive} reach a near-optimal rate only locally and in the strongly convex case, or assume additional knowledge of the problem (such as $\mathrm{A^2GD}$~\cite{xu2026adaptive}). A very recent concurrent restart-free method~\cite{kuruzov2026universal} covers both settings, but in the convex case the guarantee is only on the ``best'' point found so far, not on the last iterate (see Section~\ref{sec:rw}).
	
	\paragraph{Contributions}
	We propose a method that sets the strong-convexity estimate $\mu_k$ in an adaptive manner. The method, called Single-loop Convexity-Adaptive Acceleration (\algname{}), is simple: its core is essentially \eqref{eq::NAG} where the unknown $q=\tau\mu$ is replaced by a current estimate $q_k=\tau \mu_k$. 
	The key idea is that $\mu_k$ is adapted following two rules: one that is similar to NAG-free~\cite{cavalcanti2025adaptive} and a ``sufficient decrease'' test (that requires evaluating $f(x_k)$) that aims to detect whether $\mu_k$ is too large. This is inspired by existing ideas like Free-FISTA~\cite{freeFISTA}, NASCAR~\cite{lan2026optimal}, or Lyapunov damping~\cite{LYDIA_2026}, but different. To the best of our knowledge this is the first work that successfully combines the two types of rules to give a single run method (no restart) with last-iterate guarantees in both the convex and strongly convex settings.
	
	The method does not require any knowledge on $\mu$, is single-loop, does not use restart strategies, and has anytime, last-iterate, guarantees (it does not assume a fixed number of iterations or target accuracy). This is stated in the following theorem.
	\begin{theorem*}
		Let $f$ be convex and $L$-smooth ($L$ known) with a minimizer $x^\star$. For \algname{} (Algorithm~\ref{algDEF}) with parameters $\tau = 1/L$, $a = 5$ and $\gamma = 2$, the iterates $(x_k)_{k\in\N}$ of \algname{} satisfy, for every $k \ge 2$:
		\begin{enumerate}[label=(\roman*)]
			\item\label{rate1} $\displaystyle f(x_k) - f^\star \le \alpha^2\,\frac{\log(k)^2}{k^2}\,\frac{L\|x_0 - x^\star\|^2}{2}$, where $\alpha = (5\sqrt2 + 1)\big(3 + \frac8{\log 2}\big) \le 117.4$.
			\item\label{rate2} If moreover $f$ is $\mu$-strongly convex, then also, with $\bar\kappa = \max\big(\frac L\mu, 5\big)$,
			\[
			f(x_k) - f^\star \le 254\,\exp\Big(-0.085\,\frac{k - 1}{\sqrt{\bar\kappa}}\Big)\,L\|x_0 - x^\star\|^2 .
			\]
		\end{enumerate}
	\end{theorem*}
	The algorithm is the same in both cases and does not need to know which of \ref{rate1} or \ref{rate2} holds (under \ref{rate2} both bounds hold). 
	The results for general parameters $\tau$, $a$ and $\gamma$ are provided later (Theorems~\ref{thm:2} and~\ref{thm:3}).
	In the convex case the rate is close to the optimal $1/k^2$ rate, and for $\mu$-strongly convex functions the linear rate has an exponent close to the optimal $\sqrt{q}$ one. 
	The values $\gamma=2$ and $a=5$ are the default parameters of our algorithm. We stress that they \emph{are absolute}: they work for any number of iterations $k\geq 2$, and do not depend on $\mu$, $L$ nor $f$. 
	Those rates of convergence are uniform, meaning the constants are the same for all functions $f$ that have the same $L$ (and $\mu$ in the strongly convex setting).
	
	There are two limitations of the method: first, it requires knowledge of the optimal value $f^\star$, which is often reasonable (in many machine learning problems $f^\star=0$), and commonly used in other adaptive strategies like the Polyak step size~\cite{polyak1969minimization, hazan2019revisiting}. Second, in the strongly convex case, for very well-conditioned problems ($L/\mu < 5$) the rate holds true but is capped by that of $L/\mu = 5$ (see Corollary~\ref{cor:1}). 
	This has little consequence on the rate since for $1 \le \kappa \le 5$, $\sqrt\kappa$ is not much smaller than $\kappa$ (the ``accelerated rate'' featuring $\sqrt{L/\mu}$ gives a real benefit for large ratios $L/\mu$).
	
	\paragraph{Organization}
	In the rest of the paper we explain the method, further discuss related approaches and then state and prove more general versions of the aforementioned result. 
	Finally, we present numerical experiments evidencing the performance of \algname{} and illustrating the uniform rates.
	
	\section{The algorithm}\label{sec::algorithm}
	
	We consider one or both of the assumptions below.
	
	\begin{assumptions}
		\begin{subassumptions}
			\item \label{as1} $f$ is convex and $L$-smooth, there exists a minimizer $x^\star$ (unknown) and $f^\star$ is known.
			
			\item \label{as2} $f$ is $\mu$-strongly convex, with $\mu> 0$ (unknown), and we denote $\kappa = L/\mu$, $q=\tau\mu$ ($=\mu/L$ when $\tau = 1/L$).
			
		\end{subassumptions}
	\end{assumptions}
	We will always assume (\ref{as1}), but we consider (\ref{as2}) only in the strongly convex setting. 
	
	We now present and explain our method, \algname{}, defined in Algorithm~\ref{algDEF}. 
	As previously said it is based on \eqref{eq::NAG} with $q=\tau\mu$ replaced by some adaptive $q_k=\tau\mu_k$. The real novelty is in the way that this strong-convexity constant $\mu_k$ is adaptively set as we now explain.
	
	\begin{algorithm}[ht]
		\caption{\algname{}}\label{algDEF}
		\DontPrintSemicolon
		\SetCommentSty{textit}
		\SetKwIF{If}{ElseIf}{Else}{if}{}{else if}{else}{end if}
		\SetKwBlock{NestUpdate}{Nesterov's updates with variable $\mu_k$}{}
		\SetKwBlock{CurvTest}{Curvature test}{}
		\SetKwBlock{SpeedTest}{Speed test}{}
		\SetKwBlock{ForCont}{}{}
		\let\HlneEnd\Hlne
		\SetKwBlock{UpdateMu}{Update of $\mu_{k+1}$ and $k_c$}{}
		\textbf{Parameters:} $\gamma>1$ (default $\gamma=2$), $a>0$ (default $a=5$), $\tau \in (0, 1/L]$ (default $\tau = 1/L$) \\
		
		\textbf{Data:} $L > 0$, $x_{0} \in \mathbb{R}^n$ such that $\nabla f(x_0) \neq 0$ \\
		
		\noindent\begin{minipage}[t]{0.48\linewidth}
			$t_1 \gets 1$ \\
			$y_{0} \gets x_{0}$ \\
			$x_{1} \gets x_{0} - \tau \nabla f(x_{0})$ \\
			$k_c \gets 1$ \\
			$\mu_1 \gets \dfrac{\langle x_1-x_0, \nabla f(x_1)-\nabla f(x_0) \rangle}{\| x_1-x_0\|^2 }$ \\
			\If{$\mu_1 = L$}{$\mu_1 \gets L/\gamma$}
			\For{$k = 1, 2, \dots$}{
				\NestUpdate{
					$q_k \gets \tau\mu_k$ \\
					$t_{k+1} \gets \dfrac{1 - q_k t_k^2 + \sqrt{(1 - q_k t_k^2)^2 + 4t_k^2}}{2}$ \\
					$\beta_k \gets \dfrac{t_k - 1}{t_{k+1}} \ \dfrac{1 - t_{k+1} q_k}{1 - q_k}$ \\
					$y_{k} \gets x_{k} + \beta_k(x_{k} - x_{k-1})$ \\
					$x_{k+1} \gets y_{k} - \tau \nabla f(y_{k})$ \\
				}
				\CurvTest{
					\tcp{test if strong-convexity is over-estimated}
					\tcp{inverse Barzilai--Borwein step}
					$r_k \gets \dfrac{\langle y_k-y_{k-1}, \nabla f(y_k)-\nabla f(y_{k-1}) \rangle}{\| y_k-y_{k-1}\|^2 }$ \\
					\quad ($r_k \gets +\infty $ if $y_k=y_{k-1}$) \\
					\If{$r_k<\mu_k$}{$\mu_{k+1}^{\mathrm{curv}} \gets \min \{ \mu_k/\gamma, r_k\}$}
					\Else{$\mu_{k+1}^{\mathrm{curv}} \gets \mu_k$}
				}
				\global\let\Hlne\relax
			}
		\end{minipage}%
		\hfill%
		\begin{minipage}[t]{0.48\linewidth}
			\global\let\Hlne\HlneEnd
			\ForCont{
				\SpeedTest{
					\tcp{test if decay is as expected for a $\mu_k$-strongly convex function}
					\tcp{Lyapunov sequence}
					$E_k \gets f(x_k)-f^\star+\dfrac{1}{2 \tau} \| x_k-x_{k-1} \|^2 $ \\
					\tcp{waiting time between 2 speed tests (adaptive)}
					$W_k \gets \bigg\lceil \dfrac{a}{\sqrt{q_k}} \bigg\rceil$ \\ ($W_k = +\infty$, i.e., no speed test, if $q_k = 0$) \\
					\If{$ k-2W_k\geq k_c$ and $E_k> \dfrac{1}{2}E_{k-W_k}$}{$\mu_{k+1}^{\mathrm{speed}} \gets \dfrac{\mu_k}{\gamma}$}
					\Else{$\mu_{k+1}^{\mathrm{speed}} \gets \mu_k$}
				}
				\UpdateMu{
					$\mu_{k+1} \gets \min \{ \mu_{k+1}^{\mathrm{curv}}, \mu_{k+1}^{\mathrm{speed}} \}$ \\
					\If{$ \mu_{k+1} < \mu_k$}{$k_c \gets k+1$ \tcp*[f]{store the iteration where $\mu$ last changed}}
				}
			}
		\end{minipage}
	\end{algorithm}
	
	\begin{remark}[Initialization of $\mu_1$]
		The ratio defining $\mu_1$ in Algorithm~\ref{algDEF} lies in $[0, L]$ by convexity and $L$-smoothness. Since $L$ is known, the algorithm replaces $\mu_1 = L$ by $L/\gamma$, so $\mu_1 < L$ always holds.
		We assume $\nabla f(x_0) \neq 0$, since otherwise $x_0$ is already a minimizer (and then $x_1 = x_0$, so the ratio defining $\mu_1$ would not be defined).
	\end{remark}
	
	\subsection*{How $\mu_k$ should behave}
	The role of $\mu_k$ is different in the two settings we consider. In the convex setting, the analysis of Nesterov's method \eqref{eq::NAG} with $q=0$ relies on the fact that $t_k$ grows like $k/2$, which gives a rate proportional to $1/t_k^2$. However, for \algname{} $t_k$ is defined using $q_k$, not $q$, and when $q_k>0$ we will show that $t_k\leq 1/\sqrt{q_k}$ (see Lemma~\ref{lemma1}). So, for $t_k$ to grow like $k$, $q_k$ (and hence $\mu_k$) must decrease at least like $1/k^2$ (see Theorem~\ref{thm:1}). Yet a growing $t_k$ is only a sufficient condition for fast convergence: if the method already converges fast enough, there is no need to decrease $\mu_k$. We therefore decrease $\mu_k$ only when the observed convergence is too slow.
	In the strongly convex setting, on the contrary, $\mu_k$ should not vanish. With $\mu$ known, the linear rate of NAG is $(1 - \sqrt q)^k$ (see \eqref{eq::OptimalRate}), and we will show that the rate of \algname{} has the same form with $q$ replaced by a lower bound on $q_k$. So $\mu_k$ should remain larger than a constant times $\mu$.
	The two tests in the algorithm are there to meet these two requirements at the same time.
	
	\paragraph{Curvature test.} When (\ref{as2}) holds true, it can be shown that the ratio $r_k$ defined in the algorithm always lies in $[\mu, L]$ (by strong convexity and $L$-smoothness).
	If the test finds $r_k < \mu_k$, then the function is not $\mu_k$-strongly convex so $\mu_k$ overestimates $\mu$. We thus decrease it to $\mu_{k+1}^{\mathrm{curv}} = \min\{\mu_k/\gamma, r_k\}$, so at least by a factor $\gamma$. 
	This is the curvature test, inspired by NAG-free~\cite{cavalcanti2025adaptive}, with the same update as their current version, but where we use a Barzilai--Borwein~\cite{barzilai1988two} estimate instead of their ratio $\|\nabla f(y_k) - \nabla f(y_{k-1})\|/\|y_k - y_{k-1}\|$. 
	As in NAG-free, under (\ref{as2}) this test can only decrease $\mu_k$ a finite number of times: it is never triggered once $\mu_k \le \mu$, and it never sets $\mu_k$ below $\mu/\gamma$ (if $r_k < \mu_k$, then $\mu \le r_k < \mu_k$, so $\min\{\mu_k/\gamma, r_k\} \ge \mu/\gamma$). 
	In the convex case, $r_k$ can be $0$ (e.g., if $f$ is affine between $y_{k-1}$ and $y_k$), then $\mu_{k+1} = 0$ and the next updates are those of FISTA, so by Theorem~\ref{thm:1} the $O(1/k^2)$ rate holds from then on.
	
	\paragraph{Speed test.} 
	For convex, non-strongly convex functions, the curvature test is not sufficient.
	Indeed $r_k$ tests curvature only in one direction at a time, and one could build a convex function in which $r_k$ would never detect the directions of vanishing curvature, hence never decreasing $\mu_k$ sufficiently.
	However, at iteration $k$, if $f$ is $\mu_k$-strongly convex, the Lyapunov analysis of \eqref{eq::NAG} in~\cite{Chambolle2016AnIT} guarantees that the sequence $\mathcal{L}_k/t_k^2$ decreases at least like $1 - \sqrt{q_k}$ at each iteration (see Lemma~\ref{lem:7}), where
	\begin{equation}\label{eq:Lk}
		\mathcal{L}_k = t_k^2\big(f(x_k) - f^\star\big) + \frac1{2\tau}\big\|x^\star - x_k - (t_k - 1)(x_k - x_{k-1})\big\|^2.
	\end{equation}
	This gives the idea of the speed test: we check if a sufficient decrease holds, and if it does not, then $f$ is not $\mu_k$-strongly convex, so $\mu_k$ overestimates $\mu$ and we decrease it. 
	This is similar to Free-FISTA~\cite{freeFISTA}, which estimates $\mu$ from the observed decrease of $f$ between restarts, or to Lyapunov damping~\cite{LYDIA_2026}, which couples the decay of a Lyapunov function with the estimate of $\mu$, but with different strategies.
	
	The idea is right, but $\mathcal{L}_k$ cannot be implemented in practice since $x^\star$ is unknown. 
	Our speed test uses instead $E_k = f(x_k) - f^\star + \frac1{2\tau}\|x_k - x_{k-1}\|^2$ (as justified in Section~\ref{sec:intro}, $f^\star$ is often known), which is non-increasing (see Lemma~\ref{lem:4}).
	Yet even under (\ref{as2}), $E_k$ may not decrease linearly at each iteration, unlike $\mathcal{L}_k/t_k^2$.
	Therefore, a significant part of the proofs below amounts to showing that if we wait for a large enough number of iterations (that we call a window $W_k$) then $E_k$ must have decreased linearly by a fixed factor on that window, if $f$ is $\mu_k$-strongly convex (see the proof of Theorem~\ref{thm:3}). 
	So we test whether $E_k$ has been at least halved over the last window, and if not, then $\mu_k$ overestimates $\mu$ (made precise in Theorem~\ref{thm:3}) so we set $\mu_{k+1}^{\mathrm{speed}} = \mu_k/\gamma$.
	The new estimate is then the smallest of the two tests, $\mu_{k+1} = \min\{\mu_{k+1}^{\mathrm{curv}}, \mu_{k+1}^{\mathrm{speed}}\}$.
	
	\paragraph{Choice of the window.} 
	The main difficulty is the choice of the window $W_k$, i.e., how long should we wait before testing the decrease of $E_k$.
	It must be short enough so that, when the convergence is too slow, $\mu_k$ (which the speed test decreases at most once every two windows) decreases fast enough for $t_k$ to grow.
	It must also be long enough to give $E_k$ enough time to decrease on $\mu_k$-strongly convex functions. 
	We set $W_k$ depending on $\mu_k$ itself, enlarging the window as $\mu_k$ decreases. We will prove that the choice $ W_k = \lceil a/\sqrt{q_k} \rceil = \lceil a/\sqrt{\tau\mu_k}\,\rceil $ (by default $a=5$) is exactly the right one.
	After each change of $\mu_k$, the speed test first waits for one window, so that $t_k$ gets close to $1/\sqrt{q_k}$ (see Lemma~\ref{lem:8}) and $E_k$ becomes comparable to $\mathcal{L}_k/t_k^2$ (see Lemma~\ref{lem:9}), and only then checks the decrease of $E_k$ over a second window, hence the condition $k - 2W_k \ge k_c$ in Algorithm~\ref{algDEF}.

	\subsection*{Properties for $ \mu_k$}
	
	We gather here some properties of $\mu_k$ used in the proofs. 
	It is quite easy to check that under (\ref{as1}) the following holds for $\mu_k$.
	\begin{properties}
		\begin{subproperties}
			\item \label{prop1} $\mu_k$ is non-increasing by construction and $\mu_k<L\leq 1/\tau$ (where $\mu_1 < L$ by construction), so $q_k = \tau\mu_k\in [0,1)$.
			\item \label{prop2} Every change of $\mu_k$ divides it by at least $\gamma$ (or more). So either $\mu_k=\mu_{k-1}$ or $\mu_k\leq \mu_{k-1}/\gamma$.
			\item \label{prop3} The curvature estimate $r_k$ is non-negative and $r_k \geq \mu$ under (\ref{as2}).
		\end{subproperties}
	\end{properties}
	
	\section{Related work}\label{sec:rw}
	The original accelerated gradient method proposed by Nesterov achieves the optimal sub-linear rate $\mathcal{O}(1/k^2)$ for convex functions~\cite{nesterov1983method}. It has recently been shown that this method (or a close variant of it) also enjoys a linear rate in the strongly convex case for step sizes smaller than $1/L$~\cite{li, bao2024accelerated} but with a rate of the form $1 - c\mu/L$ with $c \in (0,1)$, which can be a very slow rate (close to $1$) for ill-conditioned problems (we refer to it as the slow linear rate in what follows).
	When the strong-convexity parameter $\mu$ \emph{is known}, Nesterov's method can be modified to reach a faster $1-\sqrt{\mu/L}$ rate (the fast linear rate) for strongly convex functions~\cite[Section~2.2]{nesterov2018}. It requires both $\mu$ and the Lipschitz constant $L$. A unified form of FISTA and of Nesterov's method, optimal for $\mu$ and $L$ known, is given in~\cite[Section~4.7]{Chambolle2016AnIT}. 
	In subsequent works~\cite{calatroni2019backtracking,Rebegoldi-et-al-2022}, the same FISTA variant is coupled with a backtracking procedure for estimating $L$ while still requiring the value of $\mu$ to retain an optimal convergence rate. If $\mu$ is known (with possibly $\mu=0$), there thus exists an optimal method.
	
	\medskip
	The interesting and practical case is that of an unknown $\mu$. Classical strategies are based on restart schemes, for example \citet{nesterov2013gradient} proposed a ``guess-and-check'' scheme on $\mu$ for composite optimization. Later restart schemes have been proposed that decrease the estimate of $\mu$ when a test on the progress fails~\cite{lin2015adaptive, fercoq2019adaptive, sujanani2024efficient}, or that adapt the restart times to the observed values of $f$ or of its gradient~\cite{odonoghue2015adaptive, freeFISTA}. Other recent methods run several restarted instances in parallel~\cite{wu2026parameter}. 
	The limitation is that restarting discards the momentum, and the guarantees of these methods are typically stated at restart points or for a target accuracy fixed in advance. \citet{lan2026optimal} test an estimate of $\mu$ across accelerated stages and decay $\mu$ if the test fails. Their precision $\varepsilon$ is on the gradient norm, and they suggest removing it by repeatedly halving the target, which amounts to a restart scheme. 
	Our argument that $\mu_k$ never goes below $\mu/\gamma$ (Step 1 in the proof of Theorem~\ref{thm:3}) relies on similar ideas.
	
	\medskip
	This topic is very active and other recent works proposed other near-optimal methods with unknown $\mu$ and without restart. \citet{wang_adaptive_2026} proposed AdaAGM, an accelerated algorithm that does not require $\mu$ and adapts only the step size by locally estimating $L$ from two consecutive iterates. It achieves the optimal $\mathcal{O}(1/k^2)$ rate for convex functions, and the slow linear rate. In \citet{cavalcanti2025adaptive}, the proposed algorithm (NAG-free) estimates $\mu$ from differences of gradients and iterates. Its global guarantee is a slow rate but they show acceleration locally near $x^\star$, under a locally Hölder continuous Hessian and further assumptions (a known $L_0 > L$, conditions on the spectrum of the Hessian and on $x_0$). Nothing is proven in the convex case $\mu = 0$. As previously mentioned, the curvature rule in \algname{} is directly inspired by that in NAG-free.
	
	\medskip
	\algname{} assumes knowledge of $f^\star$ which is common in the literature for adaptive methods, starting with the Polyak step size~\cite{polyak1969minimization, hazan2019revisiting, loizou2021stochastic}, but also for accelerated (momentum) methods~\citep{barre2020complexity}. The latter achieves a rate of order $1 - (\mu/L)^{3/4}$ in the strongly convex case, and no $O(1/k^2)$ rate for $\mu = 0$. \citet{LYDIA_2026} also uses $f^\star$ to get a closed-loop near-optimal rate in the convex case but the method does not converge linearly for strongly convex functions.
	$\mathrm{A^2GD}$~\cite{xu2026adaptive} handles both settings, but requires knowledge of a bound on the distance from all the iterates to $x^\star$ (and, for the strongly convex rate, a lower bound on $\mu$) and rejects (and retries) some steps. 
	Its follow-up AAMD~\cite{xu2026mirror} uses a test that resembles our speed test but without a guarantee for an unknown $\mu > 0$. 
	The bundle-level methods of \citet{jiang2026optimal} are near-optimal in both settings without knowing $L$, $\mu$ nor $f^\star$, at the cost of solving a quadratic subproblem at each iteration. Their bounds hold for the current center of the bundle method (a past iterate, hence also for the best iterate so far), not for the last iterate. 
	Finally, an update of $\mu_k$ as the minimum of the previous estimate and a local curvature estimate (computed from function values), similar to our curvature test, also appears in~\cite{jensen2012implementation}, where the guarantees (in the strongly convex case only) rely on restarts and a stopping criterion tied to a target accuracy.
	
	\medskip
	Concurrently\footnote{The preprint~\cite{kuruzov2026universal} was put on arXiv a few weeks prior to ours.} to our work, \citet{kuruzov2026universal} proposed a restart-free accelerated method that covers both the convex and strongly convex settings without knowing $\mu$, $L$ nor $f^\star$. This is a significant contribution, which differs from \algname{}. First, in the convex case their guarantee is on the best iterate up to iteration $k$ while ours is for the last iterate $x_k$, which is stronger. Second, the method is quite complex and less straightforward than ours which only adds two simple tests to Nesterov's method. Finally, their constants in the rates are uniform but not explicit, and in the strongly convex case their accelerated rate only applies after a transient phase of order $\sqrt{L/\mu}\log(L/\mu)^2$ iterations, while the delay of \algname{} is of order $\sqrt{L/\mu}$, with a multiplicative constant that does not depend on $\mu$ and $L$ (Theorem~\ref{thm:3}).
	
	\section{A bound for any non-increasing $\mu_k$}
	
	We will show that $f(\xk) - f^\star\leq C/\tk^2$, so that it ``only'' remains to control $\tk$. 
	We recall that $\mathcal{L}_k$ is defined in \eqref{eq:Lk}.
	
	\begin{theorem}\label{thm:1}
		Assume (\ref{as1}) and let $(x_k)_{k\in\N}$ be generated by the updates of Algorithm~\ref{algDEF} with any non-increasing sequence $(\mu_k)_{k\in\N}$ such that $q_k = \tau\mu_k \in [0,1)$. 
		Let $R = \|x_0 - x^\star\|$, denote $G_k = \max\big(\mathcal{L}_k, \frac1{2\tau}\|x_k - x^\star\|^2\big)$. 
		Then $G_k$ is non-increasing and $G_1 \le \frac{R^2}{2\tau}$, so for all $k \ge 1$
		\[
		f(x_k) - f^\star \le \frac{R^2}{2\tau t_k^2} \qquad\text{and}\qquad \|x_k - x^\star\| \le R.
		\]
	\end{theorem}
	
	This result, Theorem~\ref{thm:1}, applies more broadly than for Algorithm~\ref{algDEF}: it would hold for any update rule on $\mu_k$ that makes $\mu_k$ non-increasing (which is the case in particular for Algorithm~\ref{algDEF}, see (\ref{prop1})). For $\mu_k = 0$, the bound on $f(x_k) - f^\star$ is the classical bound of FISTA~\cite{beck2009fast}, and a bound of the same form was shown by \citet{wang2025convergence} for a monotone variant of FISTA. Theorem~\ref{thm:1} also bounds $\|x_k - x^\star\|$ and extends the bound to any non-increasing $\mu_k$.
	So the rate only depends on how fast $\tk$ grows (which will depend on the speed and curvature tests). 
	The proof relies on properties of $(\tk)_{k\in\N}$ (Lemma~\ref{lemma1}), which are also used in the next sections, and on a one-step inequality on $\mathcal{L}_k$ (Lemmas~\ref{lemma2} and~\ref{lemma3}). The proofs of Lemmas~\ref{lemma1} and~\ref{lemma2} only use elementary arguments, but they are long and technical, so we postpone them to Appendix~\ref{app:proofs}.
	
	\subsection{Properties of \texorpdfstring{$(t_k)_{k\in\N}$}{(t_k)}}
	We now state useful facts on the sequence $t_k$. The results bound the growth of $(t_k)_{k\in\N}$ and are mostly technical but extensively used in the proofs afterwards.
	\begin{lemma}\label{lemma1}
		Let $(\qk)_{k\in\N}$ be non-increasing with values in $[0,1)$ (which holds in Algorithm~\ref{algDEF} by (\ref{prop1})), and let $t_1 = 1$ and $\tkp$ be defined as in Algorithm~\ref{algDEF}. Then
		\begin{enumerate}[label=\roman*)]
			\item\label{lemma1_1} $\tkp^2-\tkp = \tk^2 (1-\qk \tkp)$
			\item\label{lemma1_2} $1\leq \tk \leq \tkp \leq 1/\sqrt{\qk}$, so the momentum $\beta_k \in [0,1)$, $\frac{1-\tkp \qk}{1-\qk} \in [0,1]$ and ${1-\tkp \qk}\leq \frac{1-\tkp \qk}{1-\qk} $ 
			\item\label{lemma1_3} $\tkp -\tk \geq \frac{1}{2} (1-\qk \tk^2)$ and $\tkp \leq \tk+1$
			\item\label{lemma1_4} $\tk \leq t_k^0$, where $t_1^0 = 1$ and $t_{k+1}^0 = \frac12\big(1 + \sqrt{1 + 4(t_k^0)^2}\big)$ is the sequence of FISTA (i.e., \eqref{eq::NAG} with $q = 0$)
		\end{enumerate}
	\end{lemma}
	
	Item i) is the relation for which $\tkp$ is chosen, by design, for the Lyapunov analysis. ii) says that $\tk$ is non-decreasing and bounded by $1/\sqrt{\qk}$. iii) says that $\tk$ never grows faster than $k$, and at least like $k/2$ when $\qk\tk^2$ is small. iv) says that $\tk$ is never larger than in FISTA.
	
	\subsection{A one-step inequality on $\mathcal{L}_k$}
	The proofs of this section and of the next one rely on the following classical inequality.
	From (4.37) in~\cite{Chambolle2016AnIT} (written there for $f + g$, here with $g = 0$), if $\tau\leq 1/L$, we have (Descent Lemma + convexity)
	\begin{equation}\label{CP_ineq}
		f(\hat x) + \dfrac{\|x-\hat x\|^2}{2 \tau} \leq f(x) + (1-\tau \mu') \dfrac{\|x-\bar x\|^2}{2 \tau} \qquad \forall x
	\end{equation}
	where $\hat x = \bar x - \tau \nabla f(\bar x)$ for an $L$-smooth function $f$ such that $f - \frac{\mu'}2\|\cdot\|^2$ is convex ($\mu' \geq 0$).
	
	For the general convex case we have
	\begin{equation}\label{CP_ineq_c}
		f(\hat x) + \dfrac{\|x-\hat x\|^2}{2 \tau} \leq f(x) + \dfrac{1}{2 \tau} \|x-\bar x\|^2 \qquad \forall x
	\end{equation}
	where $\hat x = \bar x - \tau \nabla f(\bar x)$.
	
	\begin{lemma}\label{lemma2}
		Assume (\ref{as1}) and $\tau \le 1/L$, and let $(x_k)_{k\in\N}$ be generated by the updates of Algorithm~\ref{algDEF}. If $(\qk)_{k\in\N}$ is non-increasing, and $\qk \in [0,1)$ (both by (\ref{prop1})), then denoting $\sk = (1-\tkp \qk)/(1-\qk) \in [0,1]$ the factor in $\beta_k$, for every $\mu' \ge 0$ such that $f - \frac{\mu'}2\|\cdot\|^2$ is convex and $q' = \tau\mu' \le q_k$,
		\[
		\mathcal{L}_{k+1} \le (1 - q')\sk\mathcal{L}_k + \frac{(\tkp - 1)(\qk - q')}{1 - \qk}\frac1{2\tau}\|x_k - x^\star\|^2 .
		\]
		In particular, with $\mu' = 0$ (as $1 - \sk = \frac{(\tkp - 1)\qk}{1 - \qk}$), we get:
		\[
		\mathcal{L}_{k+1} \leq \sk \mathcal{L}_k + (1-\sk) \dfrac{1}{2\tau} \| \xk -x^\star \|^2 \, .
		\]
	\end{lemma}
	
	\begin{remark}
		The lemma does not require strong convexity: $\mu' = 0$ is allowed, since $f$ is convex by (\ref{as1}). It covers the (non-strongly) convex case and under (\ref{as2}), the lemma works for every $\mu' \in [0, \mu]$ with $\tau\mu' \le q_k$.
		For FISTA $\mu_k=q_k=0$ so $\sigma_k=1$ and we just have $\mathcal{L}_{k+1} \leq \mathcal{L}_k$.
	\end{remark}
	
	The following lemma aims to control the last term $\| \xk-x^\star \|^2$.
	
	\begin{lemma}\label{lemma3}
		Assume (\ref{as1}) and let $(x_k)_{k\in\N}$ be generated by the updates of Algorithm~\ref{algDEF} with any non-increasing sequence $(\mu_k)_{k\in\N}$ such that $q_k = \tau\mu_k \in [0,1)$. Then, for all $k \geq 1$,
		\begin{equation}\label{eq:lemma3}
			\frac{1}{\sqrt{2\tau}} \|\xk-x^\star \| \leq \Big( 1-\frac{1}{\tk} \Big) \frac{1}{\sqrt{2\tau}} \| \xkm -x^\star \| + \frac{1}{\tk} \sqrt{\mathcal{L}_k} .
		\end{equation}
	\end{lemma}
	
	\begin{proof}
		$\xk-x^\star = \underbrace{\xk - x^\star + (\tk-1)(\xk-\xkm)}_{-v_k} - (\tk-1)(\xk-\xkm)$.
		Denoting $x^\star - \xk - (\tk-1)(\xk-\xkm) = v_k$ (which appears in $\mathcal{L}_k$) we get 
		\begin{align*}
			\xk - x^\star &= -v_k - (\tk-1) \xk + (\tk-1) \xkm \\
			& = -v_k - (\tk-1) x_k + (\tk-1) (\xkm-x^\star) + (\tk -1) x^\star \\
			& = -v_k - (\tk-1) (x_k-x^\star) + (\tk-1) (\xkm-x^\star) ,
		\end{align*}
		so $\tk (\xk-x^\star) = -v_k + (\tk -1) (\xkm -x^\star)$, that is, $\xk-x^\star = -\frac{1}{\tk}v_k + \big( 1-\frac{1}{\tk} \big) (\xkm -x^\star)$.
		Since $\tk \ge 1$ (Lemma~\ref{lemma1}-\ref{lemma1_2}), $1 - 1/\tk \ge 0$, and by the triangle inequality, $\| x_k - x^\star \| \leq \frac{1}{\tk} \|v_k\| +\big(1-\frac{1}{\tk} \big) \|\xkm -x^\star \|$.
		Finally $\mathcal{L}_k = \tk^2 (f(\xk)-f^\star) + \frac{1}{2\tau } \|v_k\|^2 \geq \frac{1}{2\tau } \|v_k\|^2$, so $\|v_k\| \leq \sqrt{2 \tau \mathcal{L}_k}$.
		Hence
		\begin{align*}
			\frac{1}{\sqrt{2\tau}} \|\xk-x^\star \| &\leq \frac{1}{\sqrt{2\tau}} \Big( \frac{1}{\tk} \|v_k\| + \Big(1- \frac{1}{\tk} \Big) \| \xkm-x^\star \| \Big) \leq \frac{1}{\tk} \sqrt{\mathcal{L}_k} + \frac{1}{\sqrt{2\tau}} \Big( 1-\frac{1}{\tk} \Big) \| \xkm -x^\star \| .
		\end{align*}
	\end{proof}
	
	\subsection{Proof of Theorem~\ref{thm:1}}
	We can finally prove Theorem~\ref{thm:1}.
	\begin{proof}[Proof of Theorem~\ref{thm:1}]
		By Lemma~\ref{lemma2}
		\[
		\mathcal{L}_{k+1} \le \sk\mathcal{L}_k + (1 - \sk) \frac{\|x_k - x^\star\|^2}{2\tau} \le \sk G_k + (1 - \sk)G_k = G_k .
		\]
		Then by Lemma~\ref{lemma3},
		\[
		\begin{aligned}
			\sqrt{\frac{\|x_{k+1} - x^\star\|^2}{2\tau}} &\le \Big(1 - \frac1{t_{k+1}}\Big)\sqrt{\frac{\|x_k - x^\star\|^2}{2\tau}} + \frac1{t_{k+1}}\sqrt{\mathcal{L}_{k+1}} \quad\text{(by \eqref{eq:lemma3} at $k+1$)} \\
			&\le \Big(1 - \frac1{t_{k+1}}\Big)\sqrt{\frac{\|x_k - x^\star\|^2}{2\tau}} + \frac1{t_{k+1}}\sqrt{G_k} \le \sqrt{G_k},
		\end{aligned}
		\]
		as $\frac{\|x_k - x^\star\|^2}{2\tau} \le G_k$. So $G_{k+1} \le G_k \le G_1 \le \frac{R^2}{2\tau}$: with $t_1 = 1$, $\mathcal{L}_1 = f(x_1) - f^\star + \frac1{2\tau}\|x_1 - x^\star\|^2 \le \frac1{2\tau}\|x_0 - x^\star\|^2$
		by (\ref{CP_ineq_c}) with $\hat{x} = \bar{x}-\tau \nabla f(\bar{x})$, $\bar x = x_0$ and $x = x^\star$, which also gives $\frac1{2\tau}\|x_1 - x^\star\|^2 \le \frac{R^2}{2\tau}$. So
		\[
		G_k \le \frac{R^2}{2\tau} \;\Rightarrow\; \mathcal{L}_k \le \frac{R^2}{2\tau} \;\Rightarrow\; t_k^2\big(f(x_k) - f^\star\big) \le \frac{R^2}{2\tau} . \qedhere
		\]
		
	\end{proof}
	
	\section{Convergence of \algname{} in the convex case}
	
	We showed that for any non-increasing $(\mu_k)_{k\in\N}$, $f(x_k) - f^\star \le \frac{R^2}{2\tau t_k^2}$ with $R = \|x_0 - x^\star\|$ (Theorem~\ref{thm:1}). 
	It now remains to show that $t_k$ grows fast enough with our two tests.
	We focus first on the convex (non-strongly convex) case, where the result is the following.
	
	\begin{theorem}\label{thm:2}
		Assume (\ref{as1}), $\gamma > 1$, $a \ge \frac1{\sqrt2}$, and let $\alpha = (\sqrt2\,a + 1)\big(3 + \frac2{\log2} + \frac6{\log\gamma}\big)$. Let $(x_k)_{k\in\N}$ be generated by Algorithm~\ref{algDEF}. Then for all $K \ge 2$,
		\[
		f(x_K) - f^\star \le \frac{\alpha^2\|x_0 - x^\star\|^2}{2\tau}\,\frac{\log(K)^2}{K^2} .
		\]
	\end{theorem}
	
	\begin{remark}
		The constant $\frac{\|x_0 - x^\star\|^2}{2\tau}$ is standard for convex rates. The constant $\alpha$ grows when $\gamma$ gets close to $1$, and for $\gamma = 2$ and $a = 5$, $\alpha \approx 117$. The factor $\log(K)^2$ is the ``price'' of adaptivity in the proof.
	\end{remark}
	
	The idea behind the result is: we show that either $\mu_k$ decreases fast so $t_k$ grows fast enough, or $\mu_k$ stays large, which means that the speed tests pass, so the value of $E_k$ is divided at least by $2$ every $W_k$ iterations.
	Note that the latter guarantees a linear decay over $W_k$ iterations but since $W_k$ increases as $\mu_k$ decreases this still results in a sub-linear $1/k^2$ rate per iteration. 
	The logarithmic factor comes from the first case: $t_k$ may only grow like $k/(\alpha\log(k))$, for which Theorem~\ref{thm:1} gives $\frac{\alpha^2\log(k)^2}{k^2}$.
	We now show this result in three steps: first $E_k$ never increases (Lemma~\ref{lem:4}), then $E_k$ is divided by two regularly when $\mu_k$ stays constant (Lemma~\ref{lem:5}), and chaining this over all the changes of $\mu_k$ bounds both $q_k$ and $E_k$ (Lemma~\ref{lem:6}).
	
	\subsection{Decrease of $E_k$}
	We first show that $E_k$, on which the speed test is based, never increases.
	
	\begin{lemma}\label{lem:4}
		Assume (\ref{as1}) and let $(x_k)_{k\in\N}$ be generated by the updates of Algorithm~\ref{algDEF} with any non-increasing sequence $(\mu_k)_{k\in\N}$ such that $q_k = \tau\mu_k \in [0,1)$. Then $E_{k+1} \le E_k$ for all $k \ge 1$.
	\end{lemma}
	\begin{proof}
		Applying \eqref{CP_ineq_c} with $\bar x = y_k$ (so that $\hat x = x_{k+1}$) and $x = x_k$ gives
		\[
		\underbrace{f(x_{k+1}) - f^\star + \frac1{2\tau}\|x_{k+1} - x_k\|^2}_{= E_{k+1}} \le f(x_k) - f^\star + \frac1{2\tau}\|{y_k - x_k}\|^2 .
		\]
		Moreover $\|y_k - x_k\| = \|\beta_k(x_k - x_{k-1})\| = |\beta_k|\,\|x_k - x_{k-1}\|$, and $0 \le \beta_k < 1$ because $\mu_k$ is non-increasing (Lemma~\ref{lemma1}-\ref{lemma1_2}), so the right-hand side is at most $E_k$.
	\end{proof}
	
	Lemma~\ref{lem:4} holds for any non-increasing sequence $(\mu_k)_{k\in\N}$. From now on we focus on the specific speed test of Algorithm~\ref{algDEF}. While $\mu_k$ stays constant, every speed test passes, so $E_k$ is halved over each window.
	
	\begin{lemma}\label{lem:5}
		Assume (\ref{as1}) and let $(x_k)_{k\in\N}$ be generated by Algorithm~\ref{algDEF}. Let $k \ge 1$ with $q_k > 0$, and let $k_c \le k$ be the first iteration at which $\mu$ takes its current value $\mu_k$ ($k_c = 1$ if $\mu$ never changed), so that $\mu_i = \mu_k$ and $W_i = W_k$ for all $k_c \le i \le k$. Then
		\[
		E_k \le \Big(\frac12\Big)^{(k - k_c)/W_k - 2}E_{k_c} .
		\]
	\end{lemma}
	This lemma says that $\mu_k$ staying constant during $k - k_c$ iterations implies that $E_k$ was halved at least $(k - k_c)/W_k - 2$ times. When $k - k_c \le 2W_k$, the bound is weaker than Lemma~\ref{lem:4}, but still true. It becomes informative when $k-k_c > 2 W_k$.
	
	\begin{proof}[Proof of Lemma~\ref{lem:5}]
		Let \(W=W_k\). Since $\mu_j$ (hence $q_j$) remains constant over the considered interval, the window length is also constant.
		By Lemma~\ref{lem:4}, the energy sequence $(E_j)_{j\in\N}$ is non-increasing.
		
		If \(k-k_c\le 2W\), then
		\[
		E_k\le E_{k_c}
		\le 2^{-((k-k_c)/W-2)}E_{k_c},
		\]
		(the exponent is $\le 0$ and $E_{k_c} \ge 0$) which proves the result.
		
		Suppose now that \(k-k_c>2W\), and define
		\[
		m=\left\lfloor\frac{k-k_c-1}{W}\right\rfloor\ \ (\ge 2, \text{ since } k - k_c - 1 \ge 2W).
		\]
		Since $\mu_j$ has not changed, every eligible speed test at an iteration \(\ell\le k-1\) has succeeded (the test at $\ell$ can only change the next value $\mu_{\ell+1}$, it is evaluated only when $\ell - 2W \ge k_c$ and compares $E_\ell$ with $E_{\ell - W}$). In particular, for \(j=2,\ldots,m\) (so that $\ell = k_c + jW \in [k_c + 2W, k - 1]$),
		\[
		E_{k_c+jW}\le\frac12 E_{k_c+(j-1)W}.
		\]
		Iterating and using the monotonicity of \(E_j\), we obtain
		\[
		E_k
		\le E_{k_c+mW}
		\le 2^{-(m-1)}E_{k_c+W}
		\le 2^{-(m-1)}E_{k_c}.
		\]
		Finally,
		\[
		m-1
		=\left\lfloor\frac{k-k_c-1}{W}\right\rfloor-1
		\ge\frac{k-k_c}{W}-2,
		\]
		since $\lfloor n/W\rfloor \ge (n - W + 1)/W$ for integers $n \ge 0$ and $W \ge 1$ (here $n = k - k_c - 1$),
		and therefore
		\[
		E_k\le 2^{-((k-k_c)/W_k-2)} E_{k_c}.
		\]
		This completes the proof.
		
	\end{proof}
	
	Lemma~\ref{lem:5} holds on each interval where $\mu_k$ is constant. We now ``chain'' the result over the changes of $(\mu_i)_{i\leq k}$ that occurred up to iteration $k\in\N$.
	
	\begin{lemma}\label{lem:6}
		Assume (\ref{as1}) and let $(x_k)_{k\in\N}$ be generated by Algorithm~\ref{algDEF}. Let $k \ge 1$ with $q_k > 0$, and denote by $F_k$ the number of times that $\mu_k$ has changed before iteration $k$ (at iterations $1, \dots, k - 1$). Then
		\[
		\gamma^{F_k} \le \frac{q_1}{q_k} \qquad\text{and}\qquad E_k \le \Big(\frac12\Big)^{(k - 1)/W_k - 3F_k - 2}E_1 .
		\]
		Moreover, denoting $\theta = 1/(1 - \gamma^{-1/2})$, for every $W' \ge W_k$,
		\begin{equation}\label{eq:lem6_sharp}
			E_k \le \Big(\frac12\Big)^{(k - 3 - 3F_k)/W' - 2\theta}E_1 .
		\end{equation}
	\end{lemma}
	The first two bounds of Lemma~\ref{lem:6} correspond to the two cases described at the beginning of this section: if $\mu_k$ changed often, $q_k$ is small, which lets $t_k$ grow (by Lemma~\ref{lemma1}-\ref{lemma1_3}). Otherwise $E_k$ was halved many times (so it is small). The proof of Lemma~\ref{lem:6} is long and technical, so it is deferred to Appendix~\ref{app:proofs}. The third bound \eqref{eq:lem6_sharp} is a sharper version of the second one, which we only use in the strongly convex case (Theorem~\ref{thm:3}).
	
	\subsection{Proof of Theorem~\ref{thm:2}}
	We can now prove the rate of convergence for convex functions.
	\begin{proof}[Proof of Theorem~\ref{thm:2}]
		The proof uses the dichotomy between Theorem~\ref{thm:1} and Lemma~\ref{lem:6}. Let $K \ge 2$. We distinguish two cases depending on how $t_K$ grew.
		
		\emph{Case 1: $t_K \ge K/(\alpha\log(K))$.} Then by Theorem~\ref{thm:1} we directly have
		\[
		f(x_K) - f^\star \le \frac{\|x_0 - x^\star\|^2}{2\tau t_K^2} \le \frac{\alpha^2\|x_0 - x^\star\|^2}{2\tau}\,\frac{\log(K)^2}{K^2} .
		\]
		
		\emph{Case 2: $t_K < K/(\alpha\log(K))$.} Then $t_K$ remained small, so $\mu_k$ cannot have decreased often, and we use Lemma~\ref{lem:6}.
		Since $t_K\geq 1$, we must have $K > \alpha\log(K)$.
		
		By Lemma~\ref{lemma1}-\ref{lemma1_3}, $t_{j+1} \ge t_j + \frac12 - \frac{q_jt_j^2}2$. So every
		time $q_jt_j^2 \le \frac12$, $t_{j+1} \ge t_j + \frac14$, and this cannot happen for all $j$, otherwise
		\[
		t_K \ge 1 + \frac{K - 1}4 \ge \frac K4 > \frac K{\alpha\log(K)},
		\]
		which is a contradiction. The last inequality holds because $\alpha\log(K) > 4$, since $\log(K) \ge \log(2)$ and $\alpha \ge 2(3 + 2/\log(2)) > 11$ (as $a \ge 1/\sqrt2$). So there exists at least one $j$ where $q_jt_j^2 > \frac12$, and we call $\bar k$ the last time this happens before $K$.
		
		By definition of $\bar k$, $q_jt_j^2 \le \frac12$ for all $j$ between $\bar k + 1$ and $K - 1$, so $t_j$ grows by at least $\frac14$ at each of these iterations. Hence
		\[
		t_K \ge 1 + \frac{K - 1 - \bar k}4 \qquad\Big(\text{and } t_K < \frac K{\alpha\log(K)}\Big),
		\qquad\text{in particular}\qquad \bar k - 1 > K\Big(1 - \frac4{\alpha\log(K)}\Big) .
		\]
		At $\bar k$, we have $q_{\bar k}t_{\bar k}^2 > \frac12$, that is $q_{\bar k} > 1/(2t_{\bar k}^2)$, and since $t_{\bar k} \le t_K$ (Lemma~\ref{lemma1}-\ref{lemma1_2}),
		\[
		q_{\bar k} \ge \frac1{2t_K^2} > \frac{\alpha^2\log(K)^2}{2K^2} .
		\]
		This means that for all $j \le \bar k$, since $q_j \ge q_{\bar k}$, $q_j > \alpha^2\log(K)^2/(2K^2)$, so $\mu_j$ is lower bounded up to iteration $\bar k$. In particular $q_{\bar k} > 0$, so Lemma~\ref{lem:6} applies at $\bar k$, even if $\mu_k$ reaches $0$ after $\bar k$.
		
		We now apply Lemma~\ref{lem:6}, denoting by $F_{\bar k}$ the number of changes of $\mu_k$ at iterations $1, \dots, \bar k - 1$:
		\[
		q_{\bar k} \le \frac{q_1}{\gamma^{F_{\bar k}}} \Longleftrightarrow \gamma^{F_{\bar k}} \le \frac{q_1}{q_{\bar k}} \le \frac{2q_1K^2}{\alpha^2\log(K)^2},
		\qquad\text{so}\qquad
		F_{\bar k}\log(\gamma) \le \log\Big(\frac{2q_1K^2}{\alpha^2\log(K)^2}\Big) .
		\]
		Moreover, $2q_1K^2/(\alpha^2\log(K)^2) \le K^2$ (since $q_1 < 1$ and $\alpha\log(K) \ge \alpha\log(2) > 8 > \sqrt2$), hence
		\[
		F_{\bar k} \le \frac{2\log(K)}{\log(\gamma)}.
		\]
		To apply the bound on $E_{\bar k}$ of Lemma~\ref{lem:6}, we also bound the window $W_{\bar k}$:
		\[
		W_{\bar k} = \Big\lceil\frac a{\sqrt{q_{\bar k}}}\Big\rceil \le \Big\lceil\frac{a\sqrt2\,K}{\alpha\log(K)}\Big\rceil \le \frac{a\sqrt2\,K}{\alpha\log(K)} + 1 .
		\]
		Lemma~\ref{lem:6} then gives
		\[
		E_{\bar k} \le \Big(\frac12\Big)^{(\bar k - 1)/W_{\bar k} - 3F_{\bar k} - 2}E_1 .
		\]
		Now we use these bounds:
		\[
		\begin{aligned}
			\frac{\bar k - 1}{W_{\bar k}} &\ge \frac{K\big(1 - \frac4{\alpha\log(K)}\big)}{\frac{a\sqrt2\,K}{\alpha\log(K)} + 1} = \frac{\alpha\log(K) - 4}{a\sqrt2 + {\underbrace{\tfrac{\alpha\log(K)}K}_{\le 1}}} > \frac{\alpha\log(K) - 4}{a\sqrt2 + 1} \\
			&= \Big(3 + \frac2{\log2} + \frac6{\log\gamma}\Big)\log(K) - \frac4{a\sqrt2 + 1} \quad\text{(by definition of $\alpha$)}.
		\end{aligned}
		\]
		We proved $3F_{\bar k} + 2 \le 6\log(K)/\log(\gamma) + 2$. So
		\begin{align*}
			\frac{\bar k - 1}{W_{\bar k}} - 3F_{\bar k} - 2 &\ge \Big(3 + \frac2{\log(2)}\Big)\log(K) - \frac4{a\sqrt2 + 1} - 2 \\
			&= {\underbrace{\frac{2\log(K)}{\log(2)}}_{\mathclap{= 2\log_2(K)}}} + 3\log(K) - {\underbrace{\frac4{a\sqrt2 + 1}}_{\mathclap{\le 2\text{ because }a \ge 1/\sqrt2}}} - 2 \\
			&\ge 2\log_2(K) + {\underbrace{3\log(K) - 4}_{\ge 0}}.
		\end{align*}
		In fact $3\log(K) - 4\geq 0$ if $K\geq e^{4/3}$, meaning $K\geq 4$, and since we are in the case $K>\alpha \log(K)$ with $\alpha>11$ and $K\geq 2$, we necessarily have $K>40$, so $3\log(K) - 4 > 0$.
		So
		\[
		E_{\bar k} \le \Big(\frac12\Big)^{2\log_2(K)}E_1 = \Big(\frac12\Big)^{\log_2(K^2)}E_1 = \frac1{K^2}E_1 .
		\]
		It remains to bound $E_1$:
		\begin{align*}
			E_1 &= {\underbrace{f(x_1) - f^\star}_{\mathclap{\le\frac{\|x_0 - x^\star\|^2}{2\tau}\text{ (Thm~\ref{thm:1})}}}} + \frac1{2\tau}\|x_1 - x_0\|^2, \\
			\frac1{2\tau}\|x_1 - x_0\|^2 &= \frac1{2\tau}\|{-\tau}\nabla f(x_0)\|^2 = \frac\tau2\|\nabla f(x_0)\|^2 \le \frac{\tau L^2}2\|x_0 - x^\star\|^2 \le \frac1{2\tau}\|x_0 - x^\star\|^2 .
		\end{align*}
		So $E_{\bar k} \le \|x_0 - x^\star\|^2/(\tau K^2)$, and $f(x_K) - f^\star \le E_K \le E_{\bar k}$ by Lemma~\ref{lem:4}, as $\bar k \le K$. This proves the claim, since $\frac1{\tau K^2} = \frac2{2\tau K^2} \le \frac{\alpha^2\log(K)^2}{2\tau K^2}$ ($\alpha\log(K) \ge 11\log(2) > \sqrt2$).
	\end{proof}
	
	\section{Convergence rates for strongly convex functions}\label{sec:sc}
	
	In this section we assume (\ref{as1}) and (\ref{as2}), that is, $f$ is $\mu$-strongly convex, with $\mu$ unknown. We show that \algname{} then converges linearly, at a rate in $e^{-c\sqrt q\,k}$ close to the optimal one.
	A key idea in that case is that under (\ref{as2}), the speed test succeeds as soon as $\mu_k \le \mu$, so $\mu_k$ will never go below $\mu/\gamma$, so strong convexity can only be underestimated at most by a factor $1/\gamma$.
	
	\begin{theorem}\label{thm:3}
		Assume (\ref{as1}), (\ref{as2}), $\gamma > 1$, $a \ge 5$ and $\tau \le 1/L$, with $\kappa = L/\mu \ge 4\tau L/(1 - e^{-a/2})^2$.
		Let $(x_k)_{k\in\N}$ be generated by Algorithm~\ref{algDEF}. Then $\mu_k \ge \mu/\gamma$ for all $k$, and for all $K \ge 1$
		
		\[
		f(x_K) - f^\star \le E_K \le \frac{\|x_0 - x^\star\|^2}\tau\Big(\frac12\Big)^{(K - 1)/\bar W - D}, \qquad \bar W = \Big\lceil\frac{a\sqrt\gamma}{\sqrt q}\Big\rceil ,
		\]
		where $D = 2\theta + 5/(a\sqrt\gamma) + 6/(e\,a\sqrt\gamma\log(\gamma))$ with $\theta = 1/(1 - \gamma^{-1/2})$ ($D \le 7.99$ for $\gamma = 2$ and $a = 5$). Therefore we have in particular
		\[
		f(x_K) - f^\star \le 2^D\,\frac{\|x_0 - x^\star\|^2}\tau\,\exp\Big(-\frac{\log(2)}{a\sqrt\gamma + 1}\sqrt q\,(K - 1)\Big) .
		\]
	\end{theorem}
	
	The rate is linear, with exponent $c\sqrt q$ per iteration where $c = \log(2)/(a\sqrt\gamma + 1)$, to be compared with the optimal $\sqrt q$. 
	For $a = 5$ and $\gamma = 2$, $c \ge 0.085$, so for $\tau = 1/L$ the rate is $\exp(-0.085\,k/\sqrt\kappa)$ up to constants: it depends on $\sqrt\kappa$, as for accelerated methods, and not on $\kappa$ as for gradient descent. 
	The factor $2^D$ is a delay, caused by the changes of $\mu_k$ while it is larger than $\mu$. It does not depend on $\kappa$: for $\gamma = 2$ and $a = 5$, $2^D \le 254$.
	The condition $a \ge 5$ comes from the proof (Step~1). For $\tau = 1/L$ and $a = 5$, the condition on $\kappa$ holds as soon as $\kappa \ge 5$, which means only very well-conditioned problems are excluded from the result. The corollary below removes this condition (with a capped rate).
	
	\begin{corollary}\label{cor:1}
		Assume (\ref{as1}), (\ref{as2}), $\gamma > 1$, $a \ge 5$ and $\tau \le 1/L$, with no condition on $\kappa$. Then the conclusions of Theorem~\ref{thm:3} hold with $q$ replaced by $\tilde q = \min\big(q, (1 - e^{-a/2})^2/4\big)$ (and $\mu$ by $\tilde q/\tau$).
	\end{corollary}
	\begin{proof}
		Let $\tilde\mu = \tilde q/\tau \le \mu$. Then $f$ is $\tilde\mu$-strongly convex and $L/\tilde\mu = \tau L/\tilde q \ge 4\tau L/(1 - e^{-a/2})^2$, so Theorem~\ref{thm:3} applies with $\tilde\mu$ in place of $\mu$.
	\end{proof}
	
	This is why the theorem of the Introduction is stated with $\bar\kappa = \max(\kappa, 5)$. For $\tau = 1/L$ and $a = 5$, Theorem~\ref{thm:3} applies as soon as $\kappa \ge 5$. When $\kappa < 5$, Corollary~\ref{cor:1} applies with $\tilde q = \min\big(1/\kappa, (1 - e^{-5/2})^2/4\big) \ge 1/5 = 1/\bar\kappa$, and the bound of Theorem~\ref{thm:3} only becomes larger when $q$ is replaced by a smaller value ($D$ does not depend on $q$), so it holds with $q = 1/\bar\kappa$.
	
	The proof of Theorem~\ref{thm:3} relies on three lemmas: $\mathcal{L}_k/t_k^2$ contracts when $\mu_k \le \mu$ (Lemma~\ref{lem:7}), similarly to the convex case $t_k$ gets close to $1/\sqrt{q_k}$ while $\mu_k$ is constant (Lemma~\ref{lem:8}), and, since the speed test uses $E_k$ and not $\mathcal{L}_k$, we show $E_k$ and $\mathcal{L}_k/t_k^2$ are comparable once $t_k$ is large enough (Lemma~\ref{lem:9}).
	
	\subsection{Preliminary lemmas}
	
	\begin{lemma}[for the strongly convex case]\label{lem:7}
		Assume (\ref{as1}) and (\ref{as2}), and let $(x_k)_{k\in\N}$ be generated by the updates of Algorithm~\ref{algDEF} with any non-increasing sequence $(\mu_k)_{k\in\N}$ such that $q_k = \tau\mu_k \in [0,1)$. If $\mu_k \le \mu$, then
		\[
		\mathcal{L}_{k+1} \le (1 - q_kt_{k+1})\mathcal{L}_k \qquad\text{and}\qquad \frac{\mathcal{L}_{k+1}}{t_{k+1}^2} \le \Big(1 - \frac1{t_{k+1}}\Big)\frac{\mathcal{L}_k}{t_k^2} \le (1 - \sqrt{q_k})\frac{\mathcal{L}_k}{t_k^2} .
		\]
	\end{lemma}
	This is the same contraction as when $\mu$ is known, with $q_k$ in place of $q$.
	
	\begin{proof}[Proof of Lemma~\ref{lem:7}]
		Since $f$ is $\mu$-strongly convex and $\mu_k \le \mu$, $f - \frac{\mu_k}2\|\cdot\|^2$ is convex (see the remark after Lemma~\ref{lemma2}). 
		So we can apply Lemma~\ref{lemma2} with $\mu' = \mu_k$ ($q' = q_k$), and since $(1 - q_k)\sk = 1 - q_k t_{k+1}$ and the
		coefficient of $\|x_k - x^\star\|^2$ vanishes,
		\[
		\mathcal{L}_{k+1} \le (1 - q_kt_{k+1})\mathcal{L}_k .
		\]
		For the second inequality: from Lemma~\ref{lemma1}-\ref{lemma1_1},
		$(1 - q_kt_{k+1})t_k^2/t_{k+1}^2 = (t_{k+1} - 1)/t_{k+1} = 1 - 1/t_{k+1}$, and $1/t_{k+1} \ge \sqrt{q_k}$ by Lemma~\ref{lemma1}-\ref{lemma1_2}.
		
	\end{proof}
	
	\begin{lemma}[on constant $\mu_k$, $t_k$ increases enough]\label{lem:8}
		Assume (\ref{as1}) and let $(x_k)_{k\in\N}$ be generated by Algorithm~\ref{algDEF}. Let $k \ge 1$ with $q_k > 0$, and let $k_c \le k$ be the first iteration at which $\mu$ takes its current value $\mu_k$ ($k_c = 1$ if $\mu$ never changed), so that $\mu_j = \mu_k$ for all $k_c \le j \le k$. Then
		\[
		\sqrt{q_k}\,t_k \ge 1 - e^{-\sqrt{q_k}(k - k_c)/2} .
		\]
		In particular, if $k - k_c \ge W_k$ ($= \lceil a/\sqrt{q_k}\,\rceil$), then $t_k \ge \big(1 - e^{-a/2}\big)/\sqrt{q_k}$.
	\end{lemma}
	So, while $\mu_k$ is constant, $t_k$ gets close to its upper bound $1/\sqrt{q_k}$ (Lemma~\ref{lemma1}-\ref{lemma1_2}), and the window $W_k$ is chosen for that.
	
	\begin{proof}[Proof of Lemma~\ref{lem:8}]
		For all $k_c \le j \le k$, $q_j = q_{k_c} = q_k$. By Lemma~\ref{lemma1}-\ref{lemma1_2}, $t_j \le 1/\sqrt{q_{j-1}} \le 1/\sqrt{q_k}$ (for $j = 1$, $t_1 = 1 \le 1/\sqrt{q_1}$ since $q_1 < 1$).
		
		Let $j \in \{k_c, \dots, k - 1\}$. Then, by Lemma~\ref{lemma1}-\ref{lemma1_3},
		\[
		t_{j+1} - t_j \ge \frac12(1 - q_jt_j^2) = \frac12(1 - q_kt_j^2) .
		\]
		Then
		\[
		1 - q_kt_j^2 = (1 - \sqrt{q_k}\,t_j)\underbrace{(1 + \sqrt{q_k}\,t_j)}_{\ge 1} \ge \underbrace{1 - \sqrt{q_k}\,t_j}_{\mathclap{\ge 0\text{ (Lemma~\ref{lemma1}-\ref{lemma1_2})}}} .
		\]
		So $t_{j+1} - t_j \ge \frac12(1 - \sqrt{q_k}\,t_j)$.
		
		We now bound the distance from $t_{j+1}$ to $1/\sqrt{q_k}$:
		\[
		\begin{aligned}
			\frac1{\sqrt{q_k}} - t_{j+1} &= \frac1{\sqrt{q_k}} - t_j - (t_{j+1} - t_j) \le \frac1{\sqrt{q_k}} - t_j - \frac12(1 - \sqrt{q_k}\,t_j) \\
			&= \frac1{\sqrt{q_k}} - t_j - \frac{\sqrt{q_k}}2\Big(\frac1{\sqrt{q_k}} - t_j\Big) = \Big(\frac1{\sqrt{q_k}} - t_j\Big)\Big(1 - \frac{\sqrt{q_k}}2\Big) .
		\end{aligned}
		\]
		Applying this for $j = k_c, \dots, k - 1$ gives
		\[
		\frac1{\sqrt{q_k}} - t_k \le \Big(\frac1{\sqrt{q_k}} - t_{k_c}\Big)\Big(1 - \frac{\sqrt{q_k}}2\Big)^{k - k_c} \le \frac1{\sqrt{q_k}}\Big(1 - \frac{\sqrt{q_k}}2\Big)^{k - k_c} = \frac1{\sqrt{q_k}}\,e^{(k - k_c)\log(1 - \frac{\sqrt{q_k}}2)} .
		\]
		Since $\log(1 - x) \le -x$, the right-hand side is at most $e^{-\sqrt{q_k}(k - k_c)/2}/\sqrt{q_k}$, that is, $\sqrt{q_k}\,t_k \ge 1 - e^{-\sqrt{q_k}(k - k_c)/2}$. Finally, if $k - k_c \ge W_k \ge a/\sqrt{q_k}$, then $\sqrt{q_k}(k - k_c)/2 \ge a/2$, so $t_k \ge \big(1 - e^{-a/2}\big)/\sqrt{q_k}$.
	\end{proof}
	
	The analysis uses $\mathcal{L}_k$, which contracts at every iteration when $\mu_k \le \mu$ (Lemma~\ref{lem:7}), but the speed test uses $E_k$, because $\mathcal{L}_k$ depends on $x^\star$ and cannot be computed. The next lemma shows that the two are comparable once $t_k$ is large enough, which is where Lemma~\ref{lem:8} is used.
	
	\begin{lemma}\label{lem:9}
		Assume (\ref{as1}) and (\ref{as2}), and let $k \ge 1$. If $t_k \ge 2$ and $t_k \ge s/\sqrt q$ for some $s \in (0, 1]$, then, defining $C_E = 1 + 8(1 + 1/s^2)$ and $C_L = 1 + 2/s^2$,
		\[
		\frac1{C_E}E_k \le \frac{\mathcal{L}_k}{t_k^2} \le C_LE_k .
		\]
	\end{lemma}
	\begin{remark}
		Lemma~\ref{lem:9} requires $t_k \ge s/\sqrt q$, and not $s/\sqrt{q_k}$. By Lemma~\ref{lem:8}, this holds at the end of a long enough plateau where $q_k \le q$. While $q_k > q$, the method may converge slowly. This part is handled with Lemma~\ref{lem:6}, as in Theorem~\ref{thm:2} (Step~2 of the proof of Theorem~\ref{thm:3}).
	\end{remark}
	
	\begin{proof}[Proof of Lemma~\ref{lem:9}]
		Let $k \in \N$, and recall that
		\[
		\frac{\mathcal{L}_k}{t_k^2} = f(x_k) - f^\star + \frac1{2\tau t_k^2}\big\|x^\star - x_k - (t_k - 1)(x_k - x_{k-1})\big\|^2, \qquad E_k = f(x_k) - f^\star + \frac1{2\tau}\|x_k - x_{k-1}\|^2 .
		\]
		Then, by strong convexity, $\frac\mu2\|x_k - x^\star\|^2 \le f(x_k) - f^\star$ $\Rightarrow$ ($q = \tau\mu$) $\|x_k - x^\star\|^2 \le (2\tau/q)(f(x_k) - f^\star)$, and
		$t_k \ge s/\sqrt q$ $\Rightarrow$ $1/\sqrt q \le t_k/s$.
		
		\emph{Bound for $C_L$.} By Young's inequality,
		\[
		\begin{aligned}
			\big\|x^\star - x_k - (t_k - 1)(x_k - x_{k-1})\big\|^2 &\le 2\|x_k - x^\star\|^2 + 2(t_k - 1)^2\|x_k - x_{k-1}\|^2 \\
			&\le \frac{4\tau}q\big(f(x_k) - f^\star\big) + 2(t_k - 1)^2\|x_k - x_{k-1}\|^2 .
		\end{aligned}
		\]
		Plugging into $\mathcal{L}_k/t_k^2$:
		\[
		\frac{\mathcal{L}_k}{t_k^2} \le \Big(1 + \frac{4\tau}{2\tau qt_k^2}\Big)\big(f(x_k) - f^\star\big) + \frac{2(t_k - 1)^2}{2\tau t_k^2}\|x_k - x_{k-1}\|^2 .
		\]
		Finally, by assumption $1/q \le t_k^2/s^2$, so $4\tau/(2\tau qt_k^2) \le 2/s^2$, and $(t_k - 1)^2/t_k^2 \le 1$, so $2(t_k - 1)^2/(2\tau t_k^2) \le 2/(2\tau)$. Since $s \le 1$, $1 + 2/s^2 \ge 3 > 2$, so both coefficients are at most $C_L = 1 + 2/s^2$. This gives the $C_L$ bound.
		
		\emph{Bound for $C_E$.} Look at the vector in $E_k$, compared to that in $\mathcal{L}_k$:
		\[
		(t_k - 1)(x_k - x_{k-1}) = (t_k - 1)(x_k - x_{k-1}) + (x^\star - x_k) - (x^\star - x_k) .
		\]
		So, by Young's inequality,
		\[
		(t_k - 1)^2\|x_k - x_{k-1}\|^2 \le 2\|x_k - x^\star\|^2 + 2\big\|x^\star - x_k - (t_k - 1)(x_k - x_{k-1})\big\|^2 .
		\]
		Since $\frac1{2\tau}\|x^\star - x_k - (t_k - 1)(x_k - x_{k-1})\|^2 \le \mathcal{L}_k$, we have $\|x^\star - x_k - (t_k - 1)(x_k - x_{k-1})\|^2 \le 2\tau\mathcal{L}_k = 2\tau t_k^2\,\mathcal{L}_k/t_k^2$. For the
		first term,
		\[
		\|x_k - x^\star\|^2 \le \frac{2\tau}q\big(f(x_k) - f^\star\big) \le \frac{2\tau}q\,\frac{\mathcal{L}_k}{t_k^2} \le \frac{2\tau t_k^2}{s^2}\,\frac{\mathcal{L}_k}{t_k^2} .
		\]
		Back to $E_k$:
		\[
		\begin{aligned}
			E_k &= f(x_k) - f^\star + \frac1{2\tau(t_k - 1)^2}(t_k - 1)^2\|x_k - x_{k-1}\|^2 \le \frac{\mathcal{L}_k}{t_k^2} + \frac1{2\tau(t_k - 1)^2}\times2\times2\tau t_k^2\Big(1 + \frac1{s^2}\Big)\frac{\mathcal{L}_k}{t_k^2} \\
			&= \Big(1 + \Big(\frac{t_k}{t_k - 1}\Big)^2\,2\Big(1 + \frac1{s^2}\Big)\Big)\frac{\mathcal{L}_k}{t_k^2} .
		\end{aligned}
		\]
		Finally $\big(t_k/(t_k - 1)\big)^2 = \big(1 + 1/(t_k - 1)\big)^2 \le 2^2 = 4$ (as $t_k \ge 2$). So $E_k \le \big(1 + 8(1 + 1/s^2)\big)\mathcal{L}_k/t_k^2$.
	\end{proof}
	
	\subsection{Proof of Theorem~\ref{thm:3}}
	
	\begin{proof}[Proof of Theorem~\ref{thm:3}]
		\emph{Step 1: $\mu_k \ge \mu/\gamma$ for all $k$.} Let $k \in \N$, let $k_c \le k$ be the first iteration at which $\mu$ takes the value $\mu_k$, and define $s = 1 - e^{-a/2}$.
		
		If $k < k_c + 2W_k$, the speed test is not evaluated and $\mu_{k+1}^{\mathrm{speed}} = \mu_k$. Otherwise $k \ge k_c + 2W_k$, so for all $j$ between $k - W_k$ and $k$, $\mu_j = \mu_k$, $q_j = q_k$, $W_j = W_k$, and $k - k_c \ge W_k$ and
		$k - W_k - k_c \ge W_k$. Assume $q_k > 0$ (this holds under the induction hypothesis $\mu_k \ge \mu/\gamma$ below) and apply Lemma~\ref{lem:8} at $k$ to deduce $t_k \ge s/\sqrt{q_k}$, and at $k - W_k$: $t_{k-W_k} \ge s/\sqrt{q_k}$.
		
		Assume $\mu_k \le \mu$ ($q_k \le q$), otherwise this step has nothing to prove. Then
		\[
		t_k \ge \frac s{\sqrt{q_k}} \ge \frac s{\sqrt q}, \qquad t_{k-W_k} \ge \frac s{\sqrt{q_k}} \ge \frac s{\sqrt q} .
		\]
		To apply Lemma~\ref{lem:9} we also need $t_k$ and $t_{k-W_k} \ge 2$. This is why we assumed $\kappa \ge 4\tau L/s^2$ in the theorem:
		\[
		\frac L\mu \ge \frac{4\tau L}{s^2} \Longleftrightarrow \frac1{\tau\mu} \ge \frac4{s^2} \Longleftrightarrow \frac{s^2}q \ge 4 \Longleftrightarrow \frac s{\sqrt q} \ge 2 .
		\]
		Therefore $t_k \ge s/\sqrt q \ge 2$ and $t_{k-W_k} \ge s/\sqrt q \ge 2$. We can apply Lemma~\ref{lem:9} both at $k$ and $k - W_k$, in particular
		\[
		E_k \le C_E\frac{\mathcal{L}_k}{t_k^2} \qquad\text{and}\qquad \frac{\mathcal{L}_{k-W_k}}{t_{k-W_k}^2} \le C_LE_{k-W_k} .
		\]
		Moreover $\mu_k \le \mu$, so by Lemma~\ref{lem:7} $\mathcal{L}_k/t_k^2$ decreases geometrically between $k - W_k$ and $k$:
		\[
		\frac{\mathcal{L}_k}{t_k^2} \le (1 - \sqrt{q_k})^{W_k}\,\frac{\mathcal{L}_{k-W_k}}{t_{k-W_k}^2} \le (1 - \sqrt{q_k})^{a/\sqrt{q_k}}\,\frac{\mathcal{L}_{k-W_k}}{t_{k-W_k}^2} \le e^{-a\sqrt{q_k}/\sqrt{q_k}}\,\frac{\mathcal{L}_{k-W_k}}{t_{k-W_k}^2} = e^{-a}\,\frac{\mathcal{L}_{k-W_k}}{t_{k-W_k}^2}
		\]
		since $q_j = q_k$ between $k - W_k$ and $k$, $W_k \ge a/\sqrt{q_k}$ by definition, and $1 - x \le e^{-x}$. So
		\[
		E_k \le C_E\frac{\mathcal{L}_k}{t_k^2} \le C_Ee^{-a}\frac{\mathcal{L}_{k-W_k}}{t_{k-W_k}^2} \le C_Ee^{-a}C_LE_{k-W_k} .
		\]
		The value $a = 5$ is chosen so that $s = 1 - e^{-5/2}$, $C_E \le 18.6$, $C_L \le 3.38$, so $C_EC_Le^{-a} \le 0.43 < \frac12$. Moreover $C_EC_Le^{-a}$ decreases with $a$ (since $s$ increases, $C_E$ and $C_L$ decrease), so for all $a \ge 5$,
		$E_k \le \frac12E_{k-W_k}$.
		
		Hence, when $\mu_k \le \mu$, the speed test passes at $k$.
		
		We now show $\mu_k \ge \mu/\gamma$ by induction. At iteration 1, $\mu_1$ is the ratio $r_1$, because $y_0 = x_0$ and $y_1 = x_1$, and $r_1 \ge \mu$ by (\ref{prop3}), so $\mu_1 \ge \mu$ (or $\mu_1 = L/\gamma \ge \mu/\gamma$ if it was set to $L/\gamma$ in the algorithm). Now let $k \ge 1$ with $\mu_k \ge \mu/\gamma$, so that $q_k > 0$ and the argument above applies at $k$.
		If $\mu_k \le \mu$, then $r_k \ge \mu \ge \mu_k$ by (\ref{prop3}), so the curvature test does not change $\mu$, and the speed test is either not evaluated or passes (shown above), so $\mu_{k+1} = \mu_k \ge \mu/\gamma$.
		If $\mu_k > \mu$, then $\mu_{k+1} \ge \min\{\mu_k/\gamma, r_k\} \ge \mu/\gamma$, since $r_k \ge \mu$ by (\ref{prop3}). So
		\[
		\frac\mu\gamma \le \mu_k \quad \text{for all } k .
		\]
		
		\emph{Step 2: rate.} As in the proof of Theorem~\ref{thm:2}, we now apply Lemma~\ref{lem:6}. Let $F_K$ be the number of times $q_k$ changed before $K$,
		$K \in \N$. By Lemma~\ref{lem:6},
		\[
		\gamma^{F_K} \le \frac{q_1}{q_K} \le \frac\gamma q \qquad\text{(using $q_1 < 1$ and $q_K \ge \frac{q}{\gamma}
			$)}.
		\]
		So $F_K\log(\gamma) \le \log(\gamma/q) \Longleftrightarrow F_K \le \log(\gamma/q)/\log(\gamma)$ so $F_K$ is not ``too large''.
		
		Moreover $W_K \le \bar W$ where $\bar W = \lceil a\sqrt\gamma/\sqrt q\,\rceil$.
		Indeed $W_K = \lceil a/\sqrt{q_K}\,\rceil \le \lceil a\sqrt\gamma/\sqrt q\,\rceil$ (since $\mu_K \ge \mu/\gamma$ by Step~1).
		
		So \eqref{eq:lem6_sharp} in Lemma~\ref{lem:6} applies with $W' = \bar W$:
		\[
		E_K \le \Big(\frac12\Big)^{(K - 3 - 3F_K)/\bar W - 2\theta}E_1 = \Big(\frac12\Big)^{(K - 1)/\bar W - (2 + 3F_K)/\bar W - 2\theta}E_1 .
		\]
		By the bound on $F_K$, $2 + 3F_K \le 5 + 3\log(1/q)/\log(\gamma)$, and $\bar W \ge a\sqrt\gamma/\sqrt q$, so
		\[
		\frac{2 + 3F_K}{\bar W} \le \frac{5\sqrt q}{a\sqrt\gamma} + \frac{3\sqrt q\log(1/q)}{a\sqrt\gamma\log(\gamma)} \le \frac5{a\sqrt\gamma} + \frac6{e\,a\sqrt\gamma\log(\gamma)},
		\]
		using $\sqrt q \le 1$ and $\sqrt q\log(1/q) \le 2/e$ for $q \in (0, 1]$ (the maximum is at $q = e^{-2}$). Hence $E_K \le (\frac12)^{(K - 1)/\bar W - D}E_1$.
		Then $E_1 \le \|x_0 - x^\star\|^2/\tau$ as in Theorem~\ref{thm:2}, which gives the first rate.
		
		To write it in the exponential form:
		$\bar W \le a\sqrt\gamma/\sqrt q + 1 \le (a\sqrt\gamma + 1)/\sqrt q$ (because $q \le 1$), so
		\[
		\Big(\frac12\Big)^{(K - 1)/\bar W} = e^{-\log(2)(K - 1)/\bar W} \le \exp\Big(-\frac{\log(2)(K - 1)\sqrt q}{a\sqrt\gamma + 1}\Big),
		\]
		and $(\frac12)^{-D} = 2^D$.
	\end{proof}
	
	\section{Numerical experiments}\label{sec:numerics}
	We now test \algname{} on strongly-convex and convex functions and compare it against the restart algorithms Free-FISTA \cite{freeFISTA} and NASCAR-Init \cite{lan2026optimal}, as well as the following single-loop algorithms: NAG-SC \cite{nesterov2018}, i.e., the classical NAG method that assumes $\mu$ is known (for strongly convex functions), NAG-C (for convex functions) \cite{nesterov1983method} with the choice $\beta_k = (k-1)/(k+2)$ for the momentum parameter, NAG-CP (the variant of NAG proposed by Chambolle--Pock  \cite{Chambolle2016AnIT}), AdaAGM \cite{wang_adaptive_2026}, NAG-free \cite{cavalcanti2025adaptive}, and LYDIA \cite{LYDIA_2026}.
	For all algorithms, we assume $L$ is known, and as claimed in Section~\ref{sec::algorithm} no other parameters of \algname{} need tuning so we use the default values.

	\begin{table}[t]
		\centering
		\renewcommand{\arraystretch}{1.3}
		\begin{tabularx}{\textwidth}{l c X}
			\toprule
			\textbf{Algorithm} & \textbf{Step size} & \textbf{Extra parameters} \\
			\midrule
			NAG-C & $\tau = 1/L$ & Chambolle--Dossal momentum parameter $\beta_k = \frac{k-1}{k+2}$ \\
			NAG-SC & $\tau = 1/L$ & momentum parameter $\beta_k = \frac{\sqrt{L}-\sqrt{\mu}}{\sqrt{L}+\sqrt{\mu}}$ \\
			NAG-CP & $\tau = 1/L$ & $t_0 = 0$ \\
			NAG-free & Adaptive & $L_0 = L$, $\gamma = 2$, $\gamma_L = 1.5$, tolerance for the relaxed Descent Lemma $\mathrm{tol} = 10^{-6}$ (we use the relaxed condition instead of the Descent Lemma, as explained in Section~5 of \cite{cavalcanti2025adaptive}) \\
			\algname{} & $\tau = 1/L$ & $\gamma=2$, $a=5$ \\
			LYDIA & $\tau = 1/L$ & initialized with $x_{-1}=x_0$ \\
			AdaAGM & Adaptive & $\tau_0 = 1/L$, 
			$m = 0.5$, $t_0 = 2.5$, $\beta = 1.0$,  $\omega = \eta = 0.1$, $\gamma = \frac{2}{1 + \beta} \frac{2(t_0 - 1) + m}{2t_0 + m}$ (so that condition~(18) in~\cite{wang_adaptive_2026} holds) \\
			Free-FISTA & Adaptive & $L_0 = L$, $L_{\min} = 10^{-15}$, $\rho = 0.8$, $\delta = 0.95$ \\
			NASCAR-Init & Adaptive & $\varepsilon = 10^{-6} \cdot \| \nabla f(x_0) \|$, $M_0=L$ (corresponding to $L_0=L$, set to have a fair comparison with the other methods) \\
			\bottomrule
		\end{tabularx}
		\caption{Implementation details and parameter settings for the compared algorithms.}
		\label{tab:implementation_details}
	\end{table}

	The methods we compare against have different parameters, whose values are all specified in  Table~\ref{tab:implementation_details}. We set $\gamma=2$ for NAG-free to ensure a fair comparison with the default value used in \algname{}. This specific configuration is denoted as NAG-free-2 in the figures. 
	Similarly, NAG-CP is used with the exact value of $\mu$ for each convexity regime, and is denoted as NAG-CP-$\mu$ in the strongly convex and NAG-CP-$0$ in the merely convex one.
	The hyperparameters of AdaAGM are selected to achieve the best theoretical convergence rates for both convex and strongly convex functions without prior knowledge of the convexity regime, even though the theoretical guarantee on strongly convex functions is limited to a slow linear rate, unlike the fast linear rate of our algorithm. 
	Moreover, the values of $t_0\geq1$ and  $\omega, \eta \in (0,1)$ of AdaAGM were determined through a light tuning over a few trial values.

	We evaluate the performance of these algorithms on both strongly convex and merely convex problems with three types of objective functions: quadratic, logistic regression, and log-sum-exp.

	\subsection{Problems Description}
	We now describe the three types of problems considered.
	\subsubsection{Quadratic functions}
	
	We consider quadratic functions $f:\R^n\rightarrow \R$ defined for all $x\in\R^n$ by 
	\[
	f(x)=\frac{1}{2}\| Mx-y \|^2,
	\]
	where $M\in \R^{m\times n}$ and $y \in \mathbb{R}^m$. 
	In our tests we set $m=2000$ and $n = 1000$. The matrix $M$ is chosen as $M = Q \Sigma V^\top$, where $Q \in \mathbb{R}^{m \times m}$ and $V \in \mathbb{R}^{n \times n}$ are random orthogonal matrices, $\Sigma=\left[\begin{array}{cc}
		\Sigma_r& 0  \\
		0 & 0
	\end{array}\right] \in \mathbb{R}^{m \times n}$, $\Sigma_r = \operatorname{diag}(\sigma_1,\ldots,\sigma_r)$, where $r\leq n$ denotes the rank of $M$, and the singular values $\sigma_i=\sqrt{\lambda_i}$ are such that the Hessian $M^\top M$ has eigenvalues $\lambda_i$ following a prescribed distribution. 
	Both $y\in \mathbb{R}^m$ and the starting point $x_0 \in \mathbb{R}^n$  are sampled uniformly from the unit hypersphere. Then, the solution $x^\star  \in \mathbb{R}^n$ is computed as the minimal-norm solution of the problem, and the optimal value is $f^\star = f(x^\star)$. Note that $f^\star$ is always non-negative by design (since $f$ is a square), and the problem is over-determined, i.e., $m\geq n$, so it need not be zero.

	For strongly convex experiments, the spectrum of the Hessian $M^\top M$ is $\{\lambda_1, \lambda_2, \dots, \lambda_n\}$, which by convention we order so that $L = \lambda_1 \ge \lambda_2 \ge \dots \ge \lambda_n = \mu > 0$.
	In all experiments, the extreme eigenvalues are fixed to $\lambda_1 = L=10^6$ and $\lambda_n = \mu=1$, yielding a condition number  of $\kappa(M^\top M) = \frac{L}{\mu} = 10^6$, while the intermediate eigenvalues  $\lambda_i, \ 2\leq i\leq n-1$, are generated according to one of the  deterministic or   random distributions described in Appendix \ref{app:numerical_results_eigs} (and always sorted in non-increasing order).

	For convex quadratic functions, the spectrum of $M^\top M$ has zero eigenvalues. We first generate and sort the eigenvalues as in the strongly convex setting, and then pin the smallest positive eigenvalue to $1$ (so $\lambda_{n-100} = 1$) while setting the last $100$ eigenvalues to 0 (namely $\lambda_{i} =  0$ for $i \in \{n-99, \dots, n\}$).

	\subsubsection{Logistic regression}
	We also test \algname{} for minimizing logistic regression with $\ell_2$ regularization for binary classification tasks. Given a dataset of the form $\{(a_i, b_i)\}_{i=1}^N$, with samples $a_i \in \mathbb
	{R}^{n}$ and labels $b_i \in \{-1,1\}$, we address the minimization of
	\[
	f(x) = \frac{1}{N} \sum_{i=1}^N \log(1 + \exp(-b_i a_i^\top x)) + \frac{\mu}{2} \|x\|^2\,,
	\]
	where $x \in \mathbb{R}^n$, and $\mu \geq 0$ is the regularization parameter.
	Denoting by $A \in \mathbb{R}^{N \times n}$ the  data matrix, where each row $a_i^\top \in \mathbb{R}^n$ represents a feature vector, the $L$-smoothness parameter is $L = L_{\log} + \mu$ , where $L_{\log} = \frac{1}{4} \lambda_{\max} \left( \frac{1}{N} A^\top A \right)$ and $\lambda_{\max}(\cdot)$ denotes the largest eigenvalue of a matrix.
	
	In our tests, we choose either $\mu = \frac{L_{\log}}{10\, N}$ for the strongly-convex regime or $\mu=0$ for the merely convex one.
	Here $f^\star$ is not available in closed form, so it is approximated numerically by running the BFGS algorithm implemented in the SciPy library, starting from $x_0 = 0 \in \mathbb{R}^n$.
	We test \algname{} and the other accelerated schemes on logistic regression problems derived from LIBSVM\footnote{\url{https://www.csie.ntu.edu.tw/~cjlin/libsvm/}} datasets a9a and w8a.

	\subsubsection{Log-Sum-Exp}
	
	Finally, following the experiments in  \cite{Mishchenko_Regularized_Newton_Method}, we consider a log-sum-exp (LSE) objective function, optionally with $\ell_2$ regularization, given by
	
	\[f(x) = \rho \log \left( \sum_{i=1}^N \exp \left( \frac{a_i^\top x - b_i}{\rho} \right) \right) + \frac{\mu}{2} \|x\|^2, \]
	where $x , a_1, \dots, a_N \in \mathbb{R}^n$,  and $\rho, \mu, b_1, \dots, b_N$ are scalars, with $\mu\geq 0$.
	
	The LSE function is a smooth approximation of the maximum function: $\max_i \{a_i^\top x - b_i\}$. As $\rho \to 0$, the approximation becomes exact, but the problem becomes increasingly ill-conditioned.
	In this case we use $L =  \frac{1}{\rho}  
	\lambda_{\max}(A^\top A) + \mu$, where $A=[a_1, \dots, a_N]^\top$, as done in \cite{kim2018}. 
	The problem is again $\mu$-strongly convex only due to the explicit $\ell_2$ regularization, so we simply set $\mu=0$ when we consider convex LSE problems, and $\mu=10^{-4}$ for strongly convex ones.
	
	We set  $N=500$, $n=200$. The matrix $A \in \mathbb{R}^{N \times n}$ is obtained by first sampling the entries of $\tilde A \in \mathbb{R}^{N \times n}$ from a uniform distribution on $[-1, 1]$ and then centering the rows so that $\sum_{i=1}^N a_i = 0$.
	The elements of $b$ are sampled from a normal distribution with mean $-1$, that is $b_i \sim \mathcal{N}(-1, 1)$.
	The initialization $x_0 \in \mathbb{R}^n$ follows a zero-mean normal distribution with a standard deviation of $0.5$, i.e., $x_{0,j} \sim \mathcal{N}(0, 0.5^2)$. 
	The exact minimum $f^\star$ is not known a priori for synthetic data, so it is approximated using BFGS as for the logistic regression case, starting from $x_0$.
	We performed the experiments considering three choices of $\rho$, specifically $\rho \in \{  0.5, 0.25, 0.05 \}$.

	\subsection{Results}
	For each class of test problems, we present figures that compare the behavior of \algname{} with that of the other single-loop methods and another to compare it with restart algorithms.
	In the former case, we present the evolution of the normalized Lyapunov function, i.e. $E_k/E_0$, whose convergence to zero and rates imply in particular those of $f(x_k)-f^\star$.
	
	For restart methods, we show the evolution of the gradient norm $\| \nabla f(x_k) \|$ (optimality gaps are provided in Appendix~\ref{app:numerical_results}).
	We run the algorithms until the slowest method satisfies the stopping criterion ($\|\nabla f(x_k)\| \leq 10^{-6} \cdot \| \nabla f(x_0) \|$) or a maximum of $10000$ iterations is reached.
	Since both Free-FISTA and NASCAR-Init have inner loops and backtrackings, while \algname{} does not, the comparison is made on the number of gradient evaluations.
	
	\subsubsection{Performance on strongly convex problems}

\begin{figure}[t]
		\centering
		\includegraphics[width=1\linewidth]{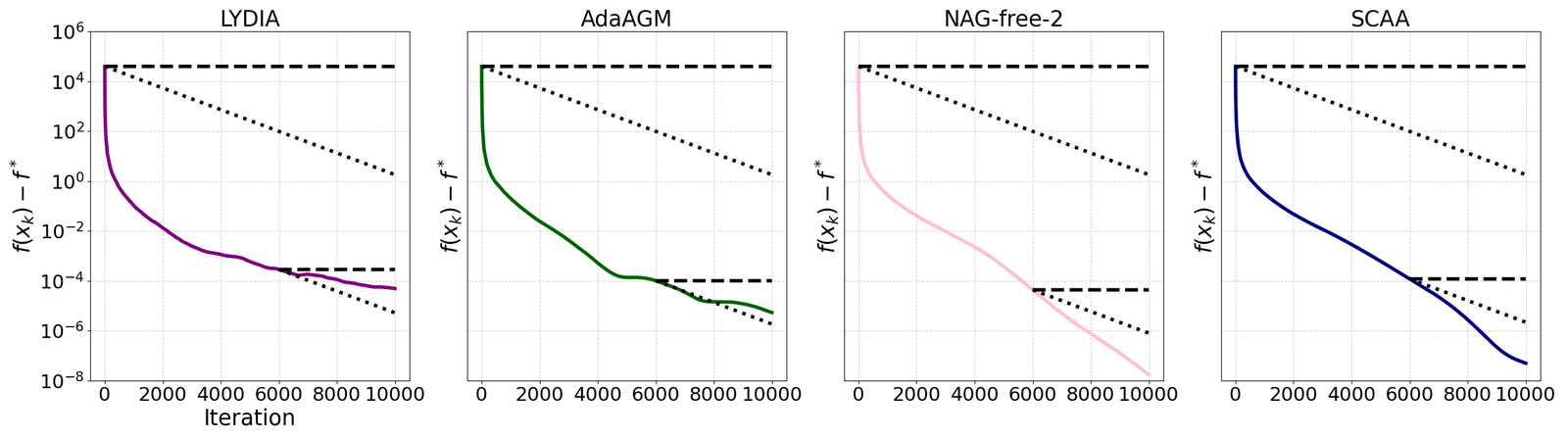}
		\caption{Asymptotic convergence rates of single-loop methods on a strongly convex quadratic function. Eigenvalue distribution: log-spaced.}
		\label{fig:rates}
	\end{figure}

\begin{figure}[p]
		\centering
		\rowlabel{Quadratic\\ uniform eigenvalues}\panel{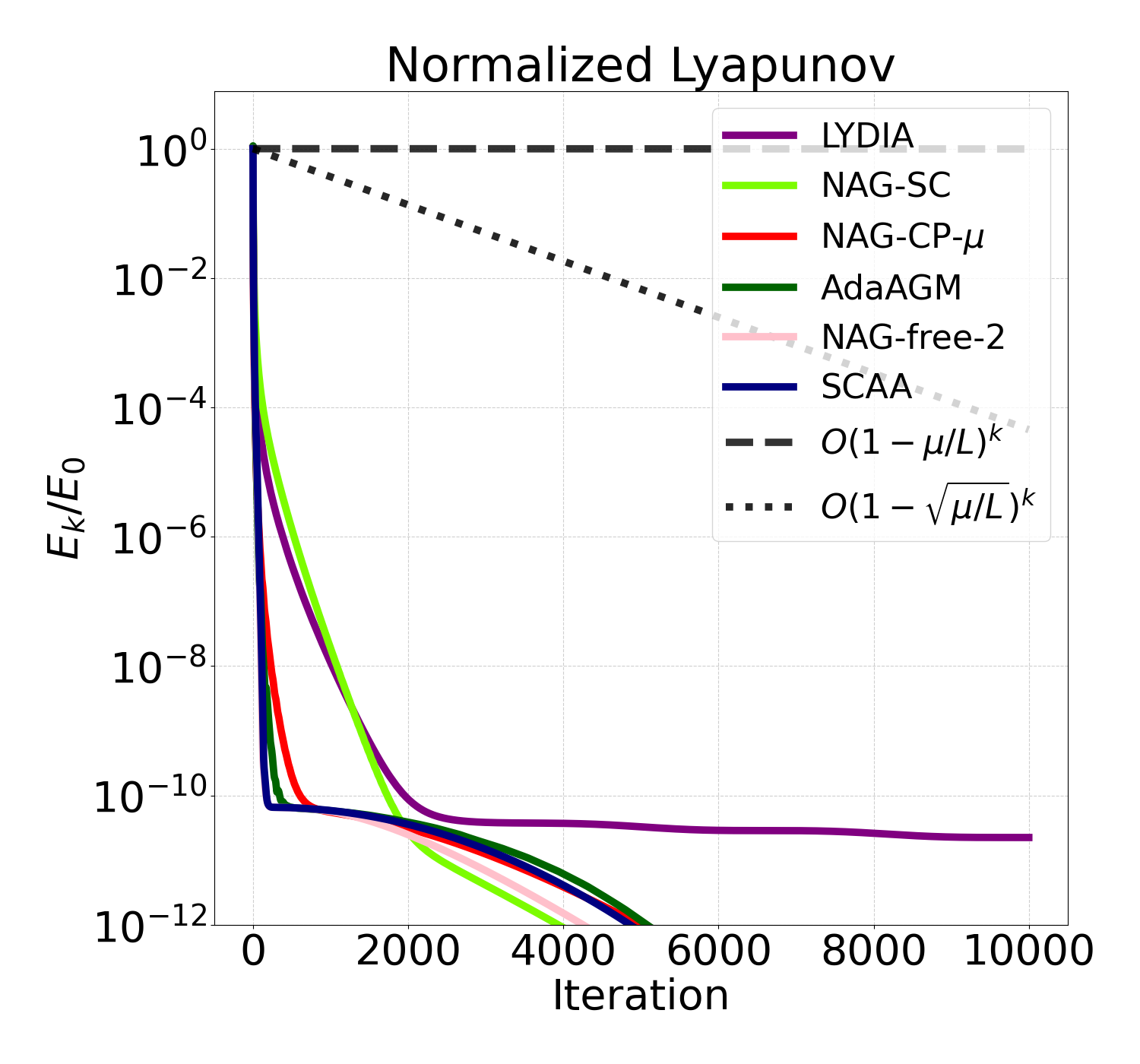}\hspace{0.4em}\panel{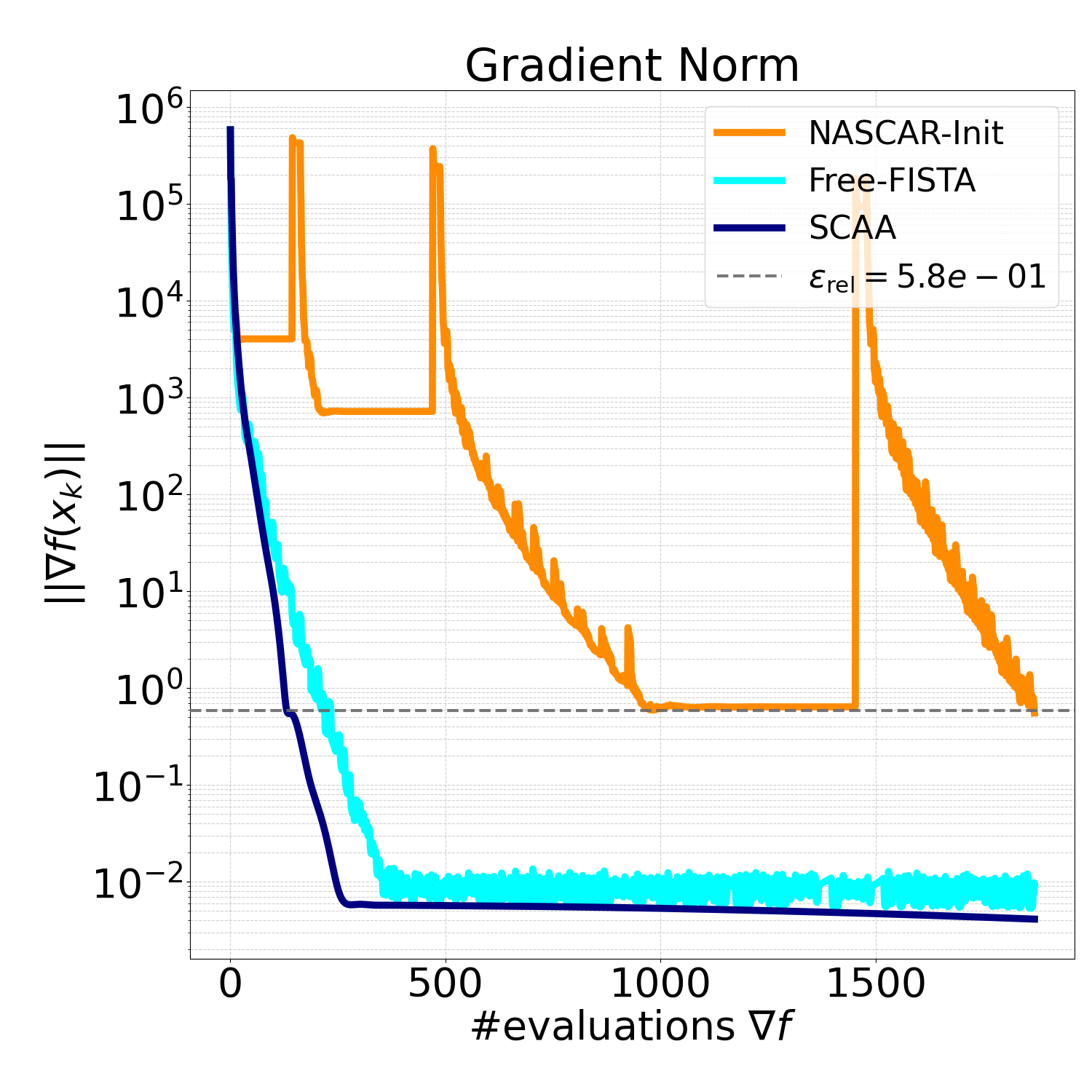}\hspace{0.4em}\panel{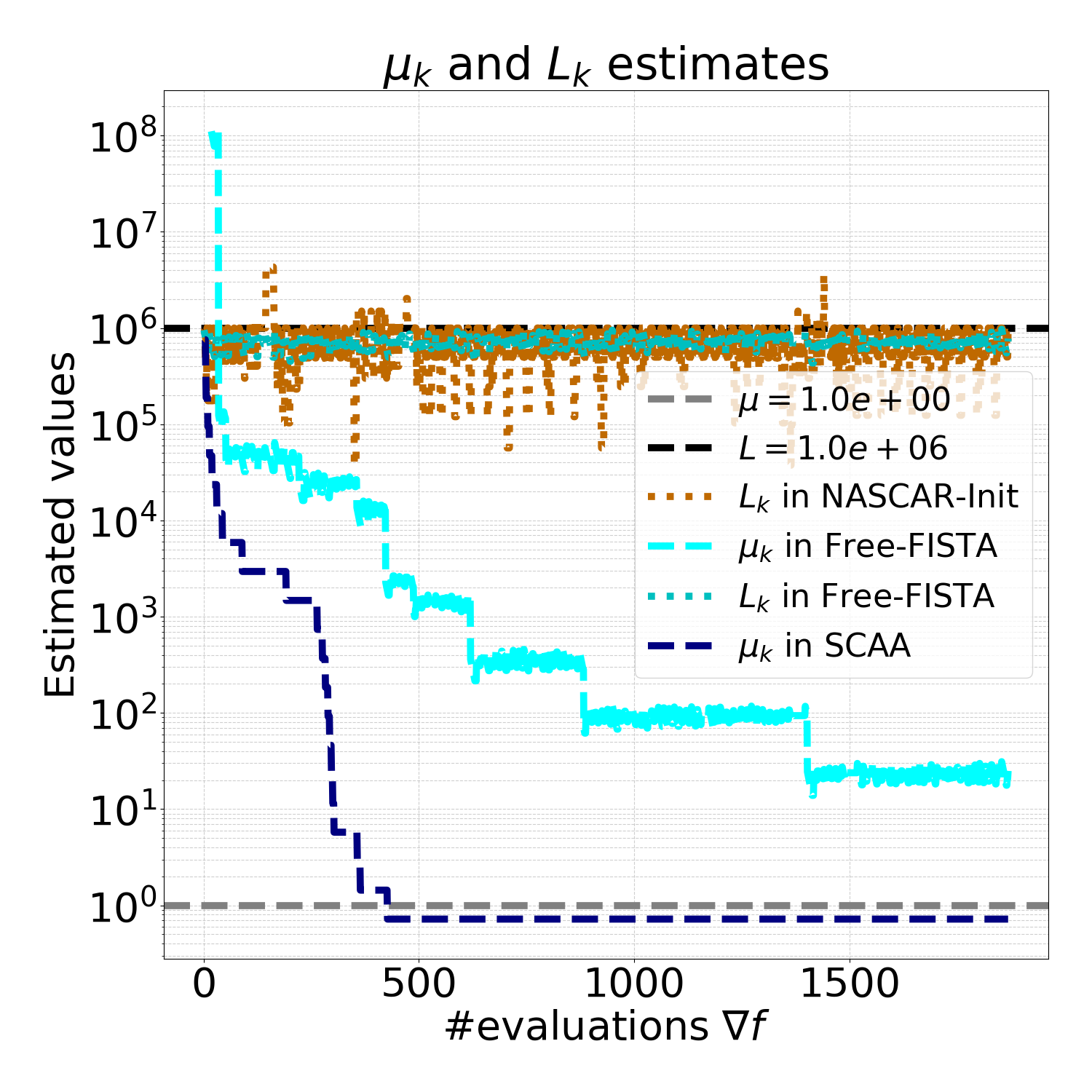}\\[0.4ex]
		\rowlabel{Quadratic\\ log-spaced eigenvalues}\panel{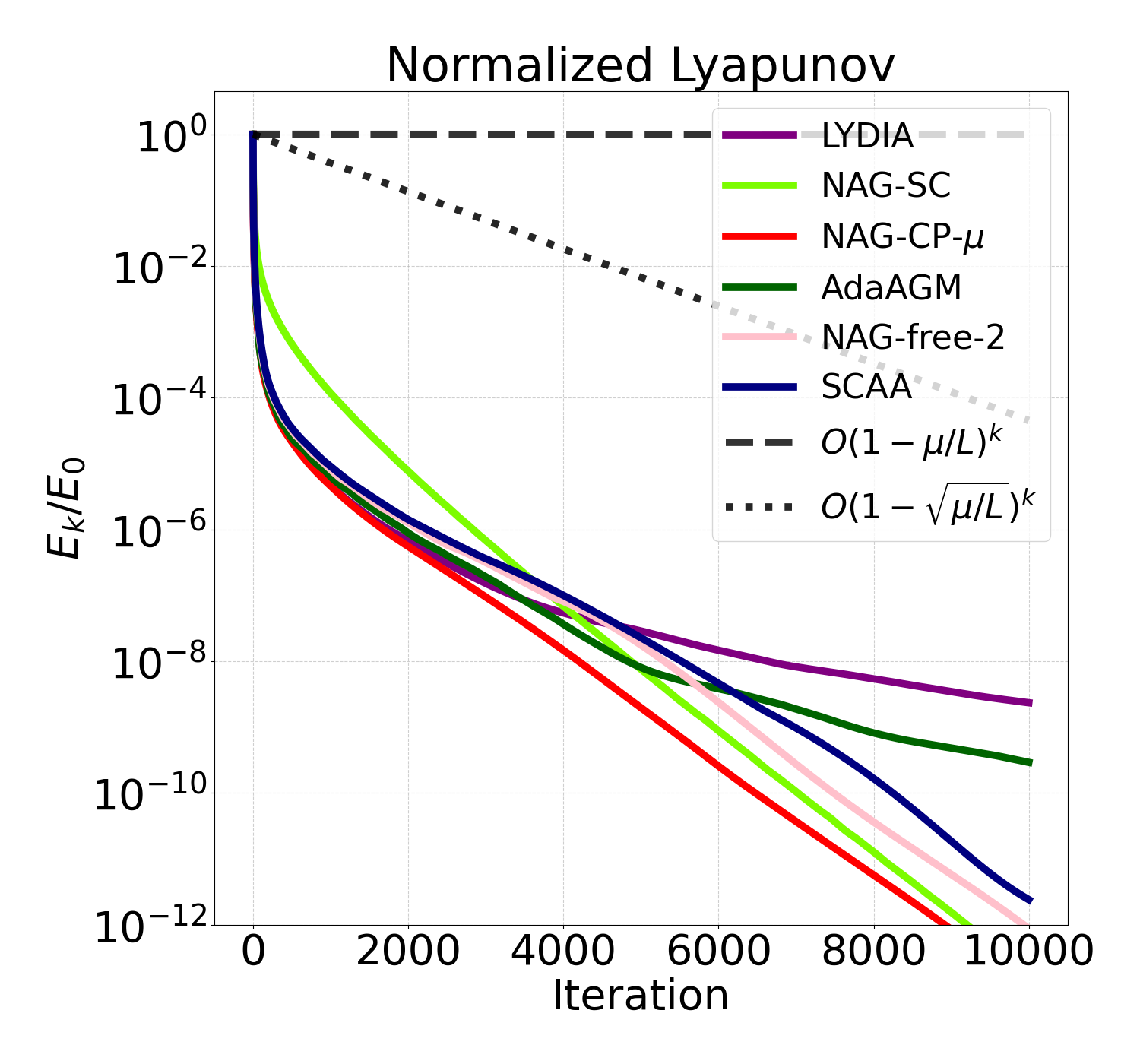}\hspace{0.4em}\panel{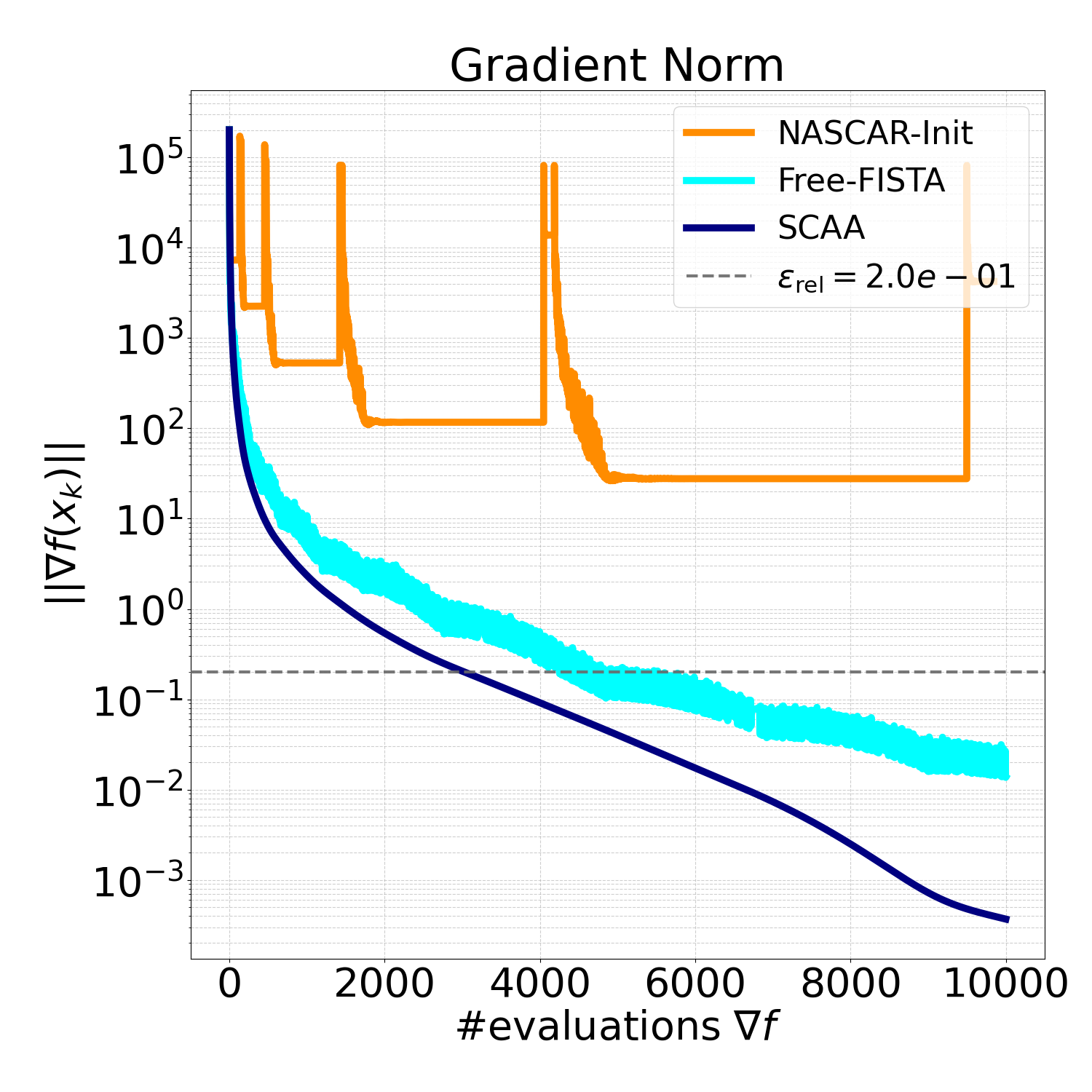}\hspace{0.4em}\panel{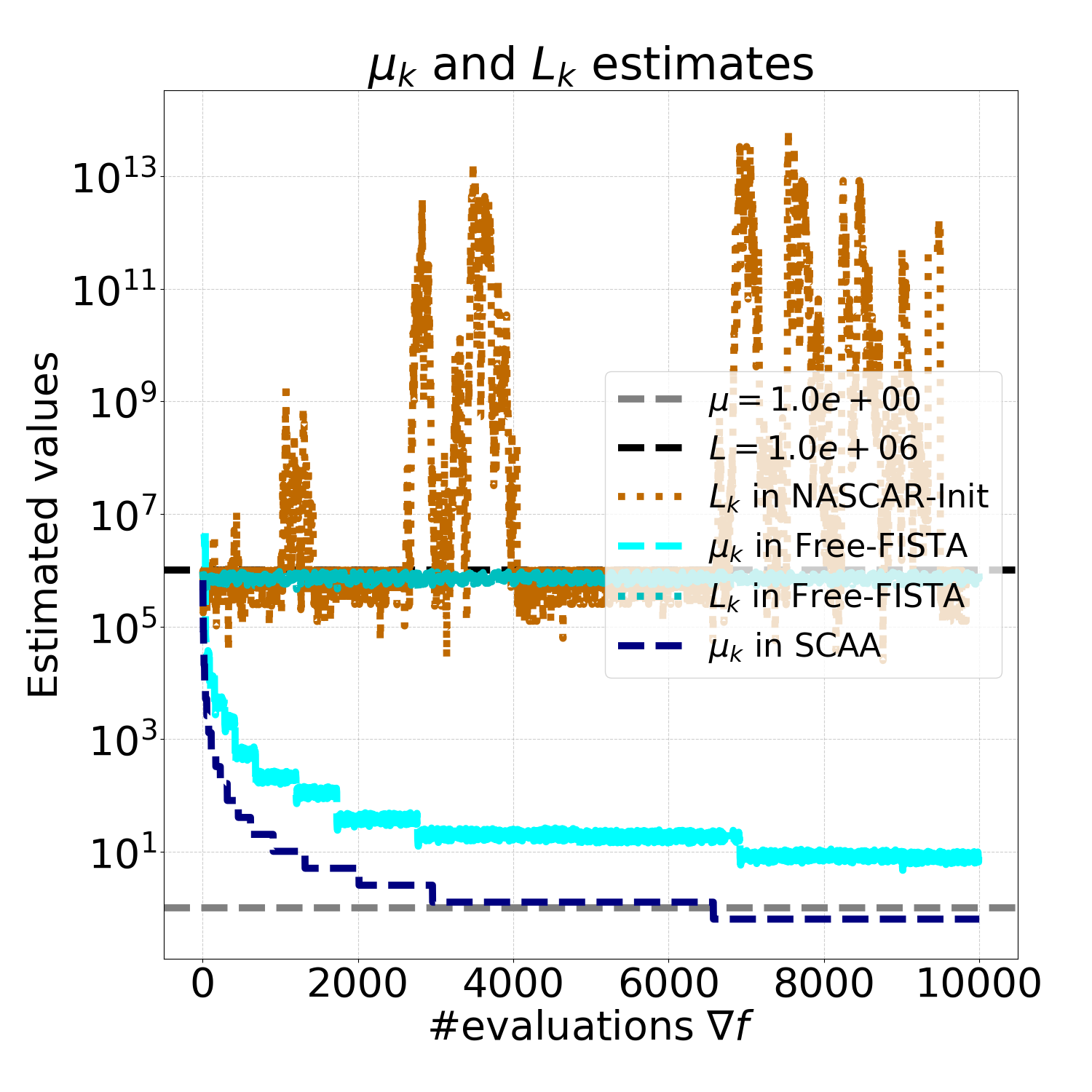}\\[0.4ex]
		\rowlabel{Logistic regression\\ a9a}\panel{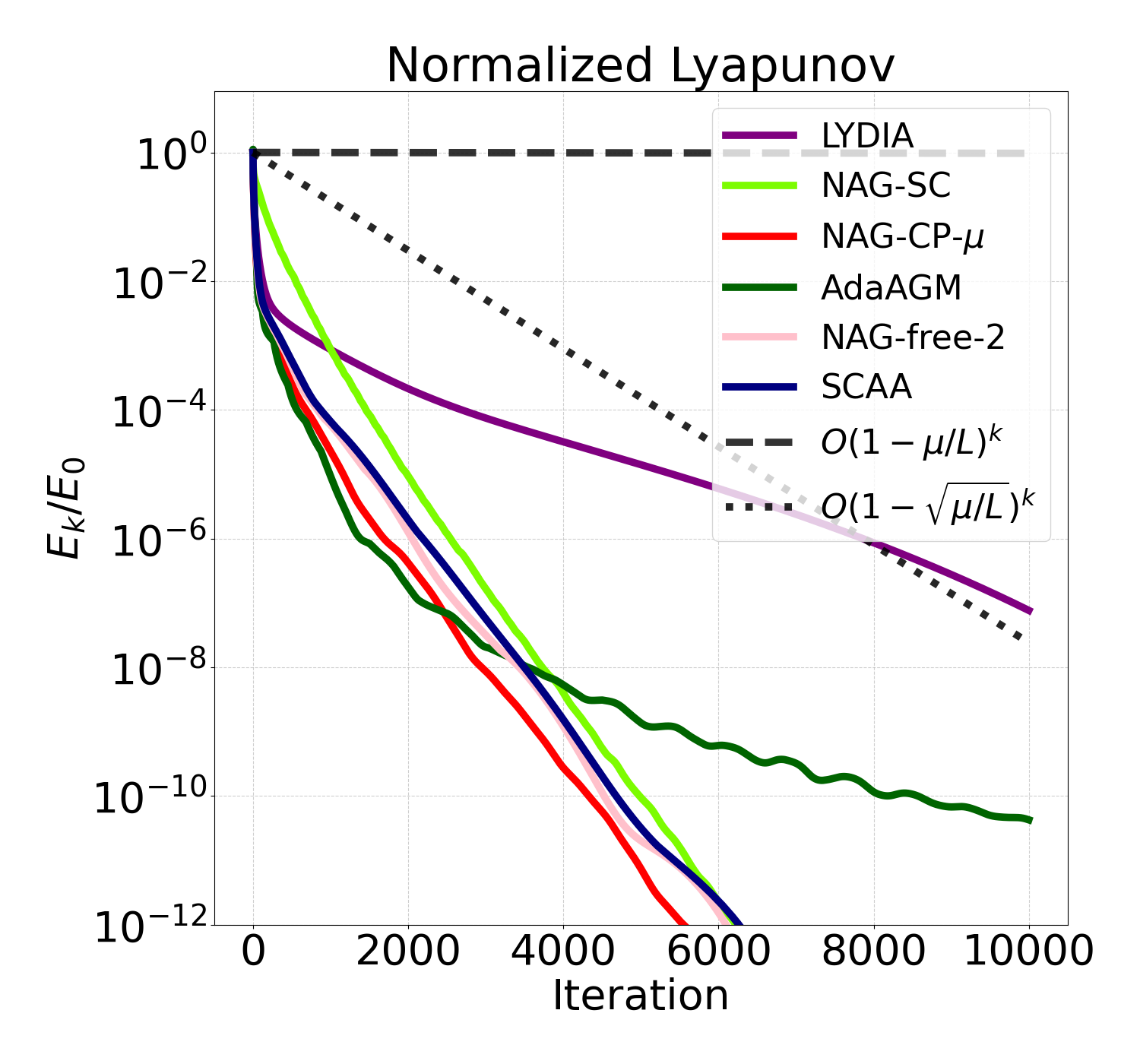}\hspace{0.4em}\panel{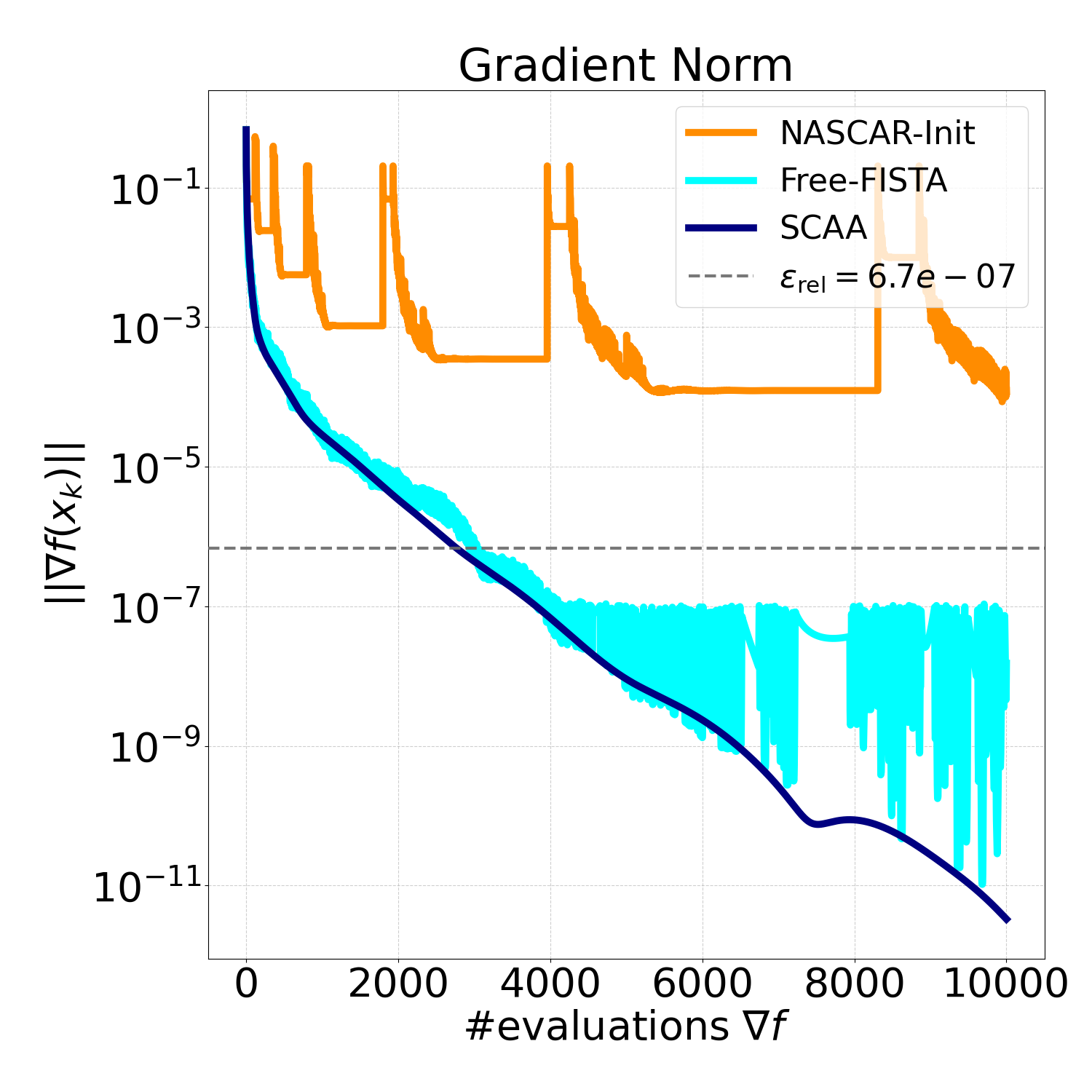}\hspace{0.4em}\panel{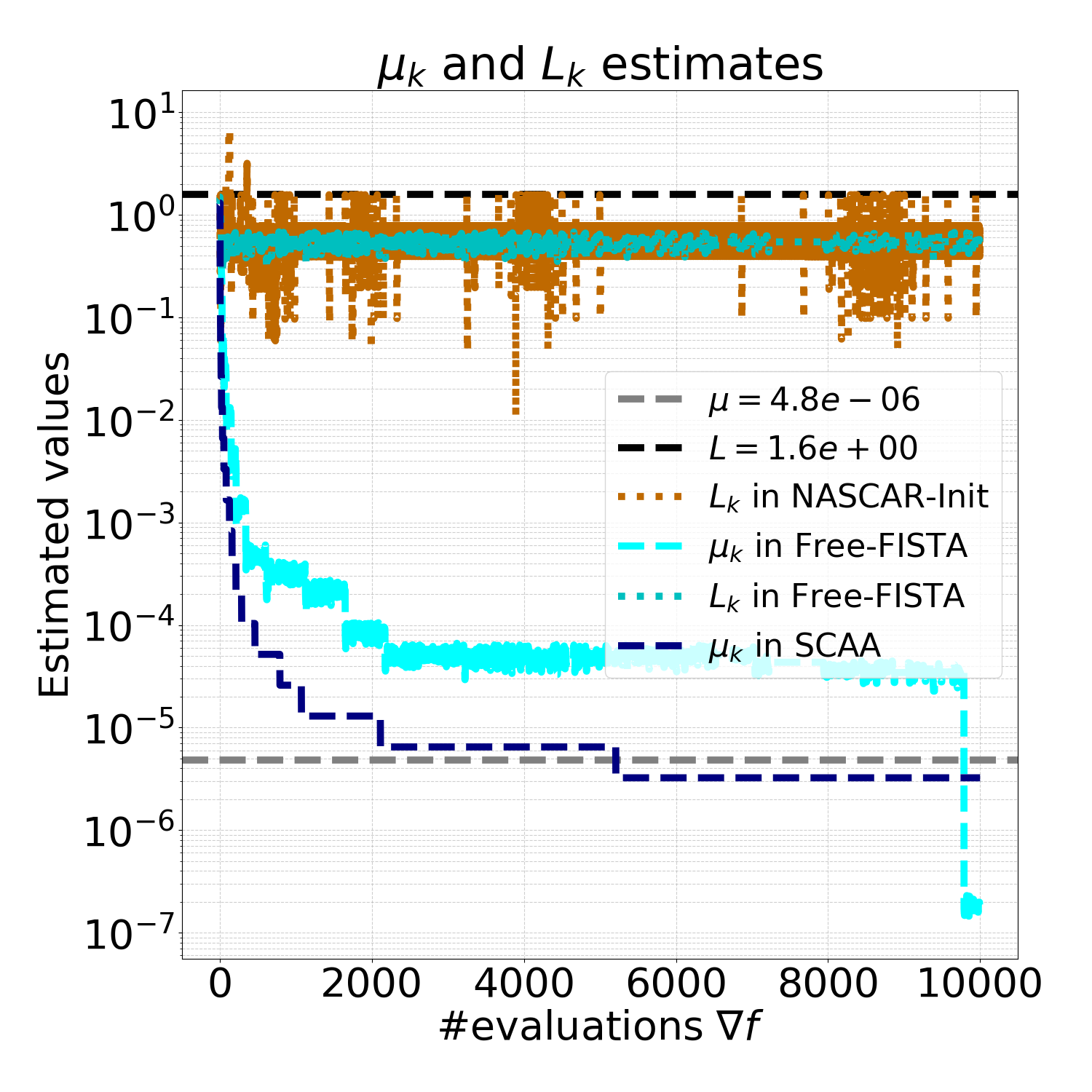}\\[0.4ex]
		\rowlabel{Logistic regression\\ w8a}\panel{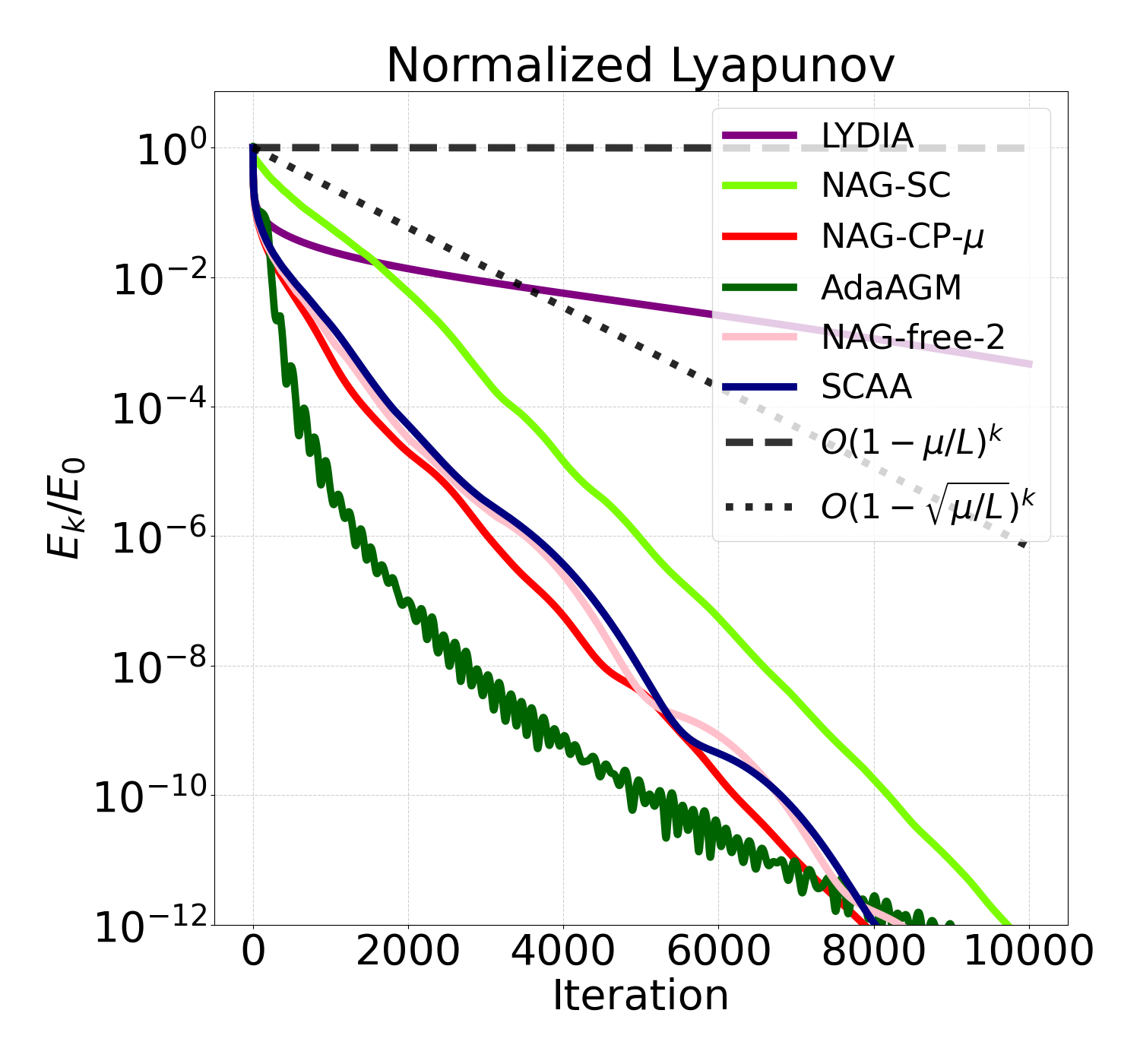}\hspace{0.4em}\panel{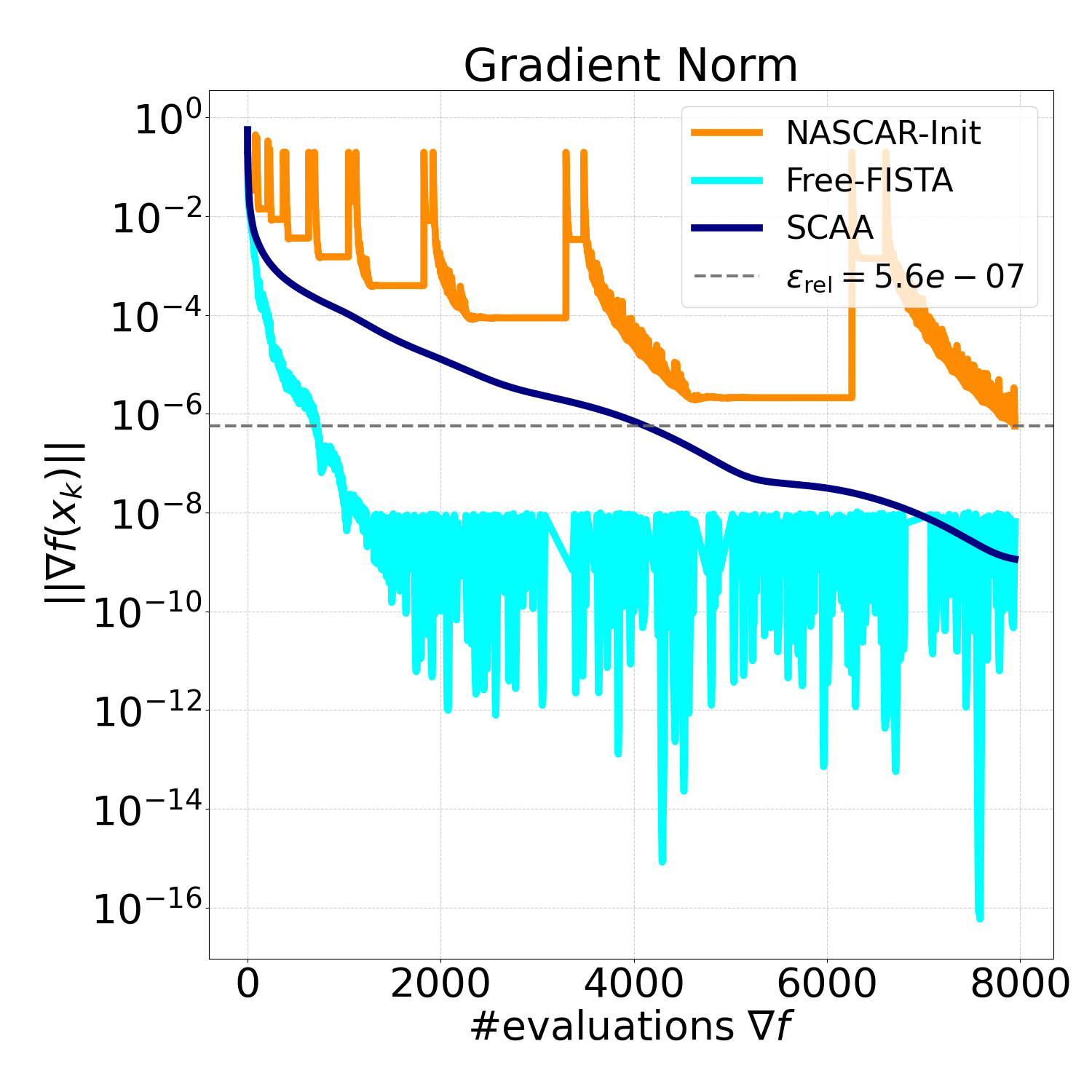}\hspace{0.4em}\panel{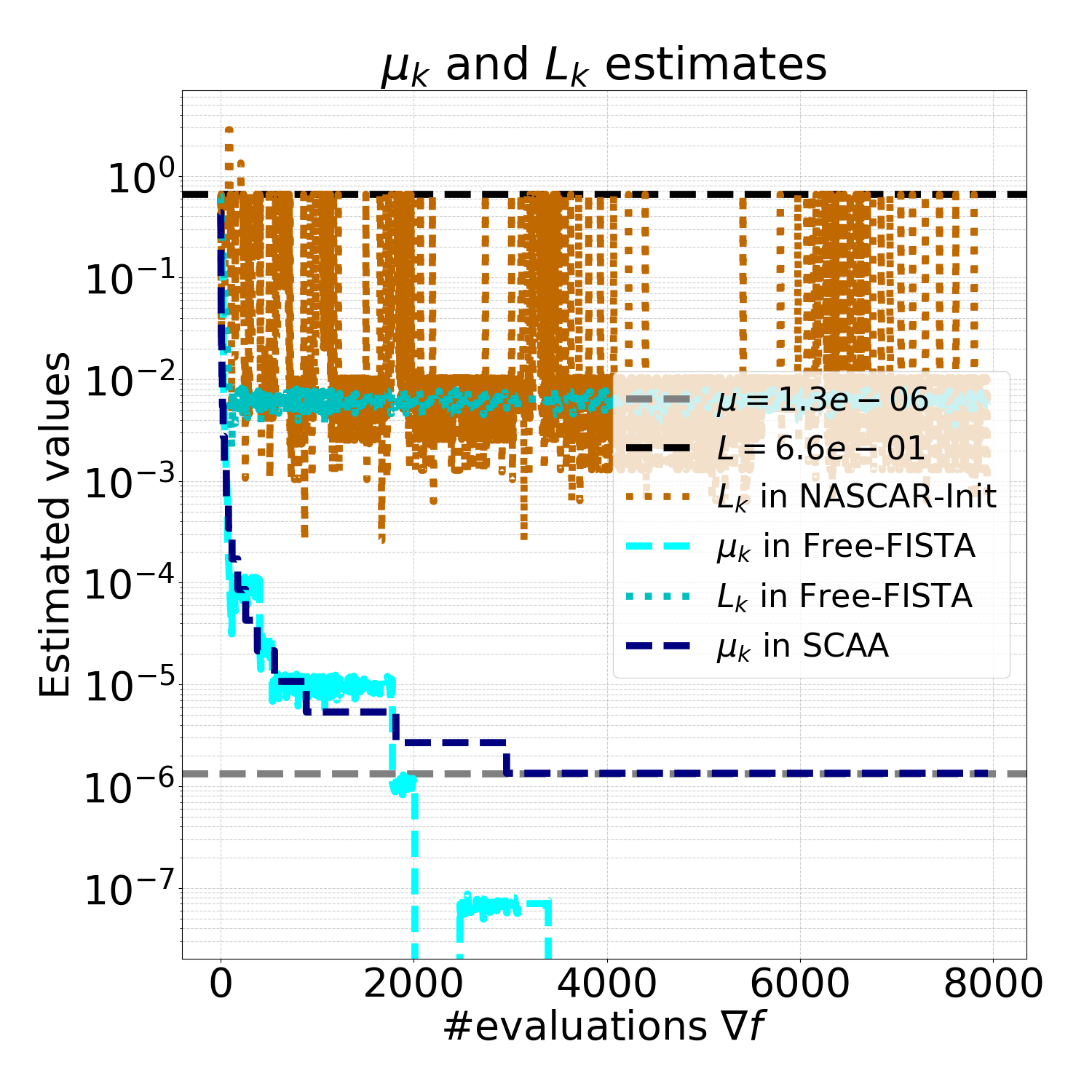}\\[0.4ex]
		\rowlabel{Log-sum-exp\\ $\rho = 0.25$}\panel{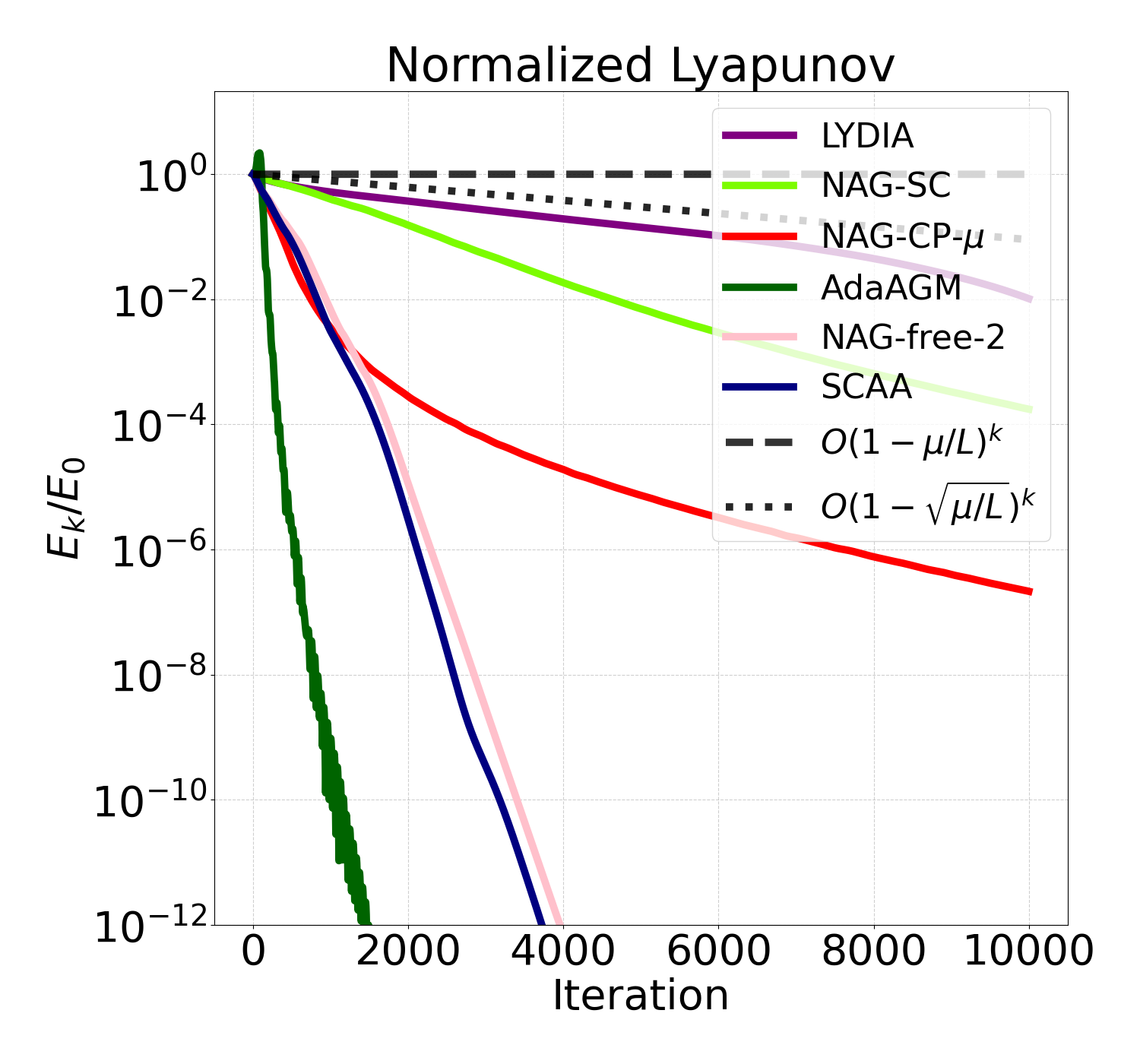}\hspace{0.4em}\panel{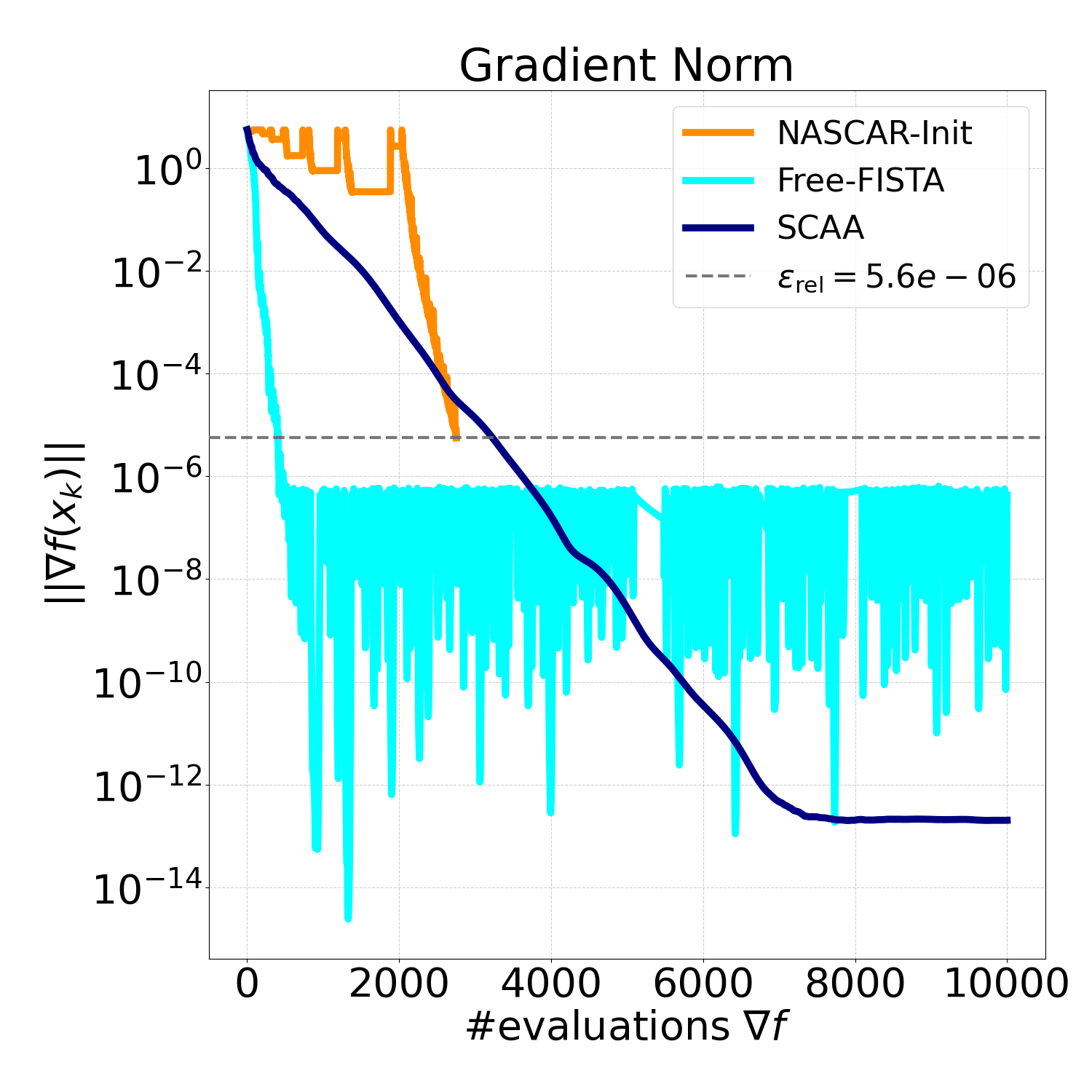}\hspace{0.4em}\panel{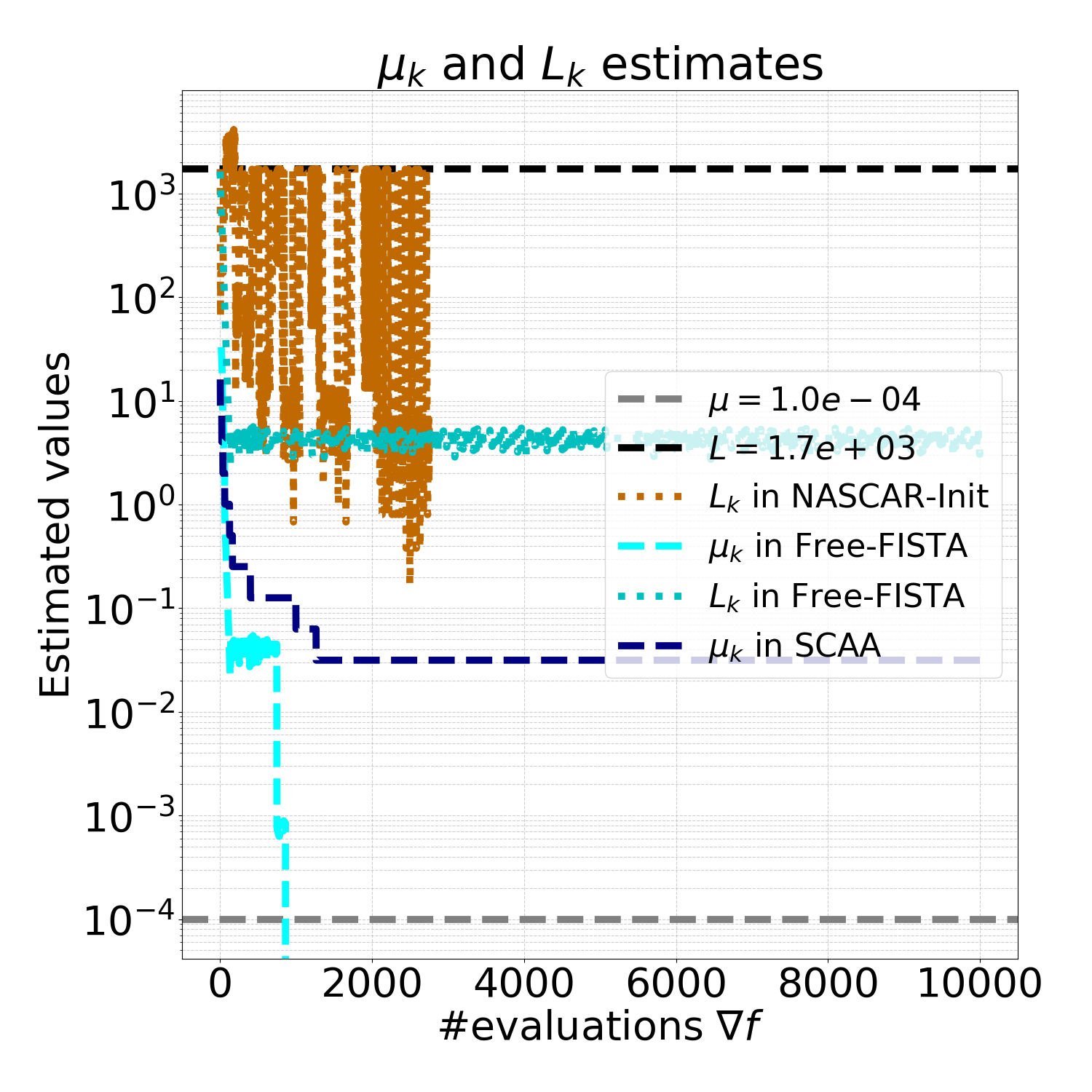}
		\caption{Strongly convex problems. Rows, from top to bottom: quadratic with uniform eigenvalues and with log-spaced eigenvalues ($L=10^6$, $\mu=1$), regularized logistic regression on a9a ($L= 1.5719$, $\mu= 4.8276 \cdot 10^{-6}$) and on w8a ($L= 6.6120 \cdot 10 ^{-1}$, $\mu = 1.3291 \cdot 10^{-6}$), regularized log-sum-exp with $\rho=0.25$ ($L=1.7254\cdot 10^{3}$, $\mu= 1.0 \cdot 10^{-4}$). Left: normalized Lyapunov function of the single-loop methods versus iterations. Center: gradient norm of \algname{} and of the restart methods versus the number of gradient evaluations. Right: estimates of $\mu$ and $L$ (for methods that estimate also $L$, \algname{} does not) along the iterations.}
		\label{fig:SC_all}
	\end{figure}

	Figure~\ref{fig:SC_all} gathers the results on two quadratic problems, regularized logistic regression and regularized LSE with  $\rho=0.25$: comparison with the single-loop (left) and restart methods (center), and the estimates along the iterations of $\mu$ and $L$ provided by SCAA and the restart methods (right).
	The results for the other eigenvalue distributions and values of $\rho$ are reported in Appendix~\ref{app:numerical_results_plots}, where similar behaviors are observed.
	On all problems, \algname{} converges at a fast linear rate without any knowledge of $\mu$, as predicted by Theorem~\ref{thm:3}. These problems are not worst cases, so methods that are only guaranteed a slow linear rate can also converge fast on them. Moreover, a slow linear rate can look like a fast one over the first iterations, and the difference becomes clear only in later stages. Figure~\ref{fig:rates} compares each method with the two reference rates $(1-\mu/L)^k$ and $(1-\sqrt{\mu/L})^k$, and shows that the asymptotic rate of AdaAGM and LYDIA is the slow one, unlike that of \algname{}. Note also that on log-sum-exp the estimate $\mu_k$ of \algname{} converges to a larger value than the true $\mu = 10^{-4}$ (right column of Figure~\ref{fig:SC_all}). This does not contradict the theoretical results, it means that \algname{} adapts to the local curvature, which can be larger than the global constant $\mu$, and benefits from this.
	
	Since \algname{} has no a priori knowledge of $\mu$, unlike NAG-SC and NAG-CP, we cannot expect it to always outperform the baselines. Yet it is among the fastest single-loop methods on almost all problems.
	On quadratic problems and on regularized logistic regression, \algname{} performs similarly to non-adaptive methods and analogously to NAG-free, and on quadratic problems this holds across the seven eigenvalue distributions (see the median performance in Figure~\ref{fig:Median_SC} in Appendix~\ref{app:numerical_results_plots}).
	Recall however that NAG-free, although adaptive, guarantees fast convergence only locally.
	On regularized log-sum-exp, among single-loop methods AdaAGM is the best-performing algorithm, though its guarantee in the strongly convex case is only a slow linear rate. \algname{} behaves similarly to NAG-free and outperforms NAG-CP.
	LYDIA appears to be the least efficient.
	
	Finally, compared with the restart methods, \algname{} is again very competitive.
	On quadratic problems, \algname{} outperforms restart algorithms and seems to reach a good estimate of the strong convexity parameter faster.
	On regularized logistic regression, \algname{} outperforms NASCAR-Init, and both are comparable on log-sum-exp.
	While Free-FISTA performs similarly to \algname{} on a9a, it is faster on w8a and LSE, probably due to the use of an underestimated Lipschitz constant along the iterations (see right column of Figure \ref{fig:SC_all}).
	
	\subsubsection{Results on convex problems}
	
	For convex functions NAG-C replaces NAG-SC. Both NAG-free and Free-FISTA are still included even though they do not feature theoretical convergence guarantees in this setting.
	
\begin{figure}[p]
		\centering
		\rowlabel{Quadratic\\ uniform eigenvalues}\panel{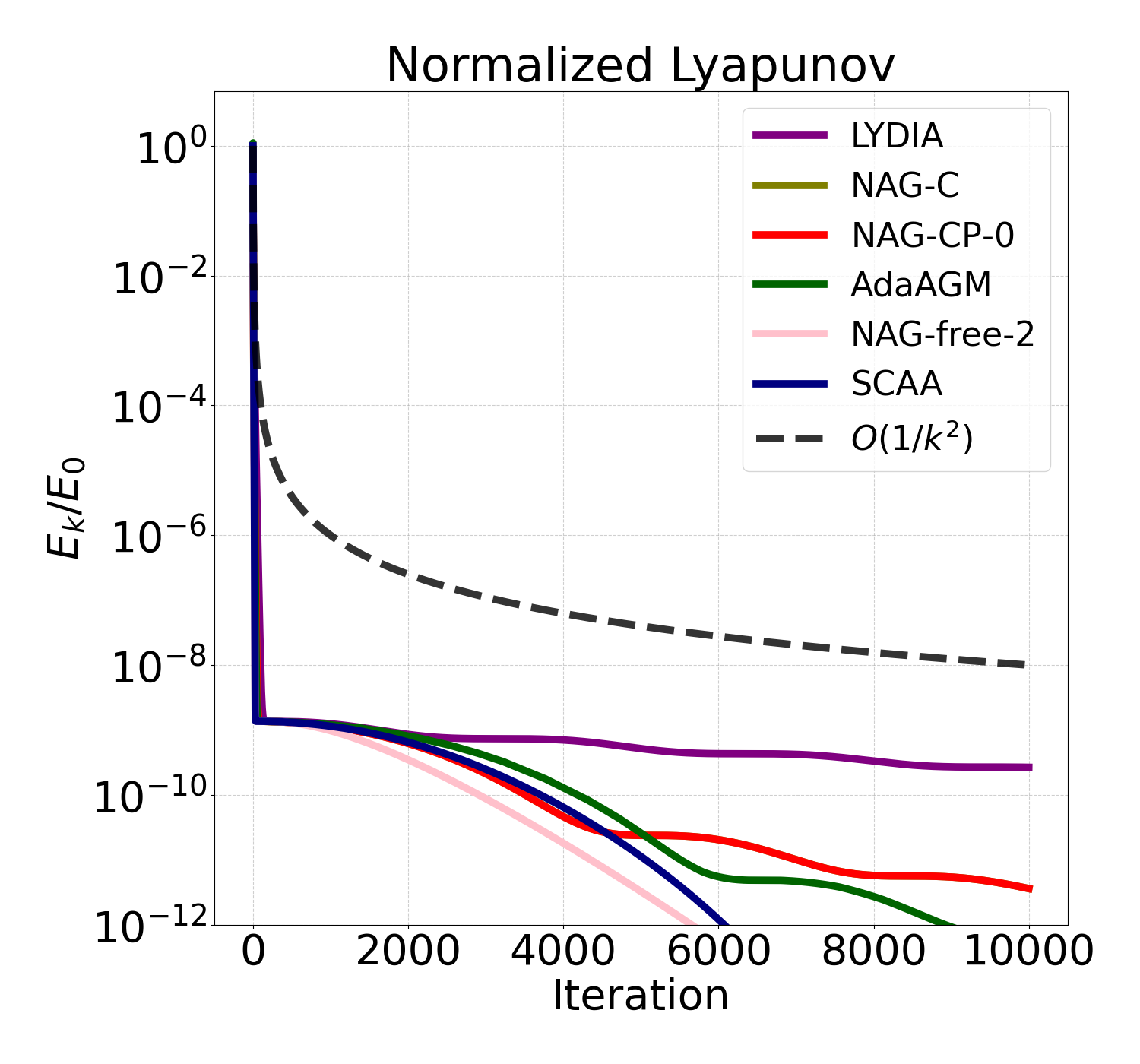}\hspace{0.4em}\panel{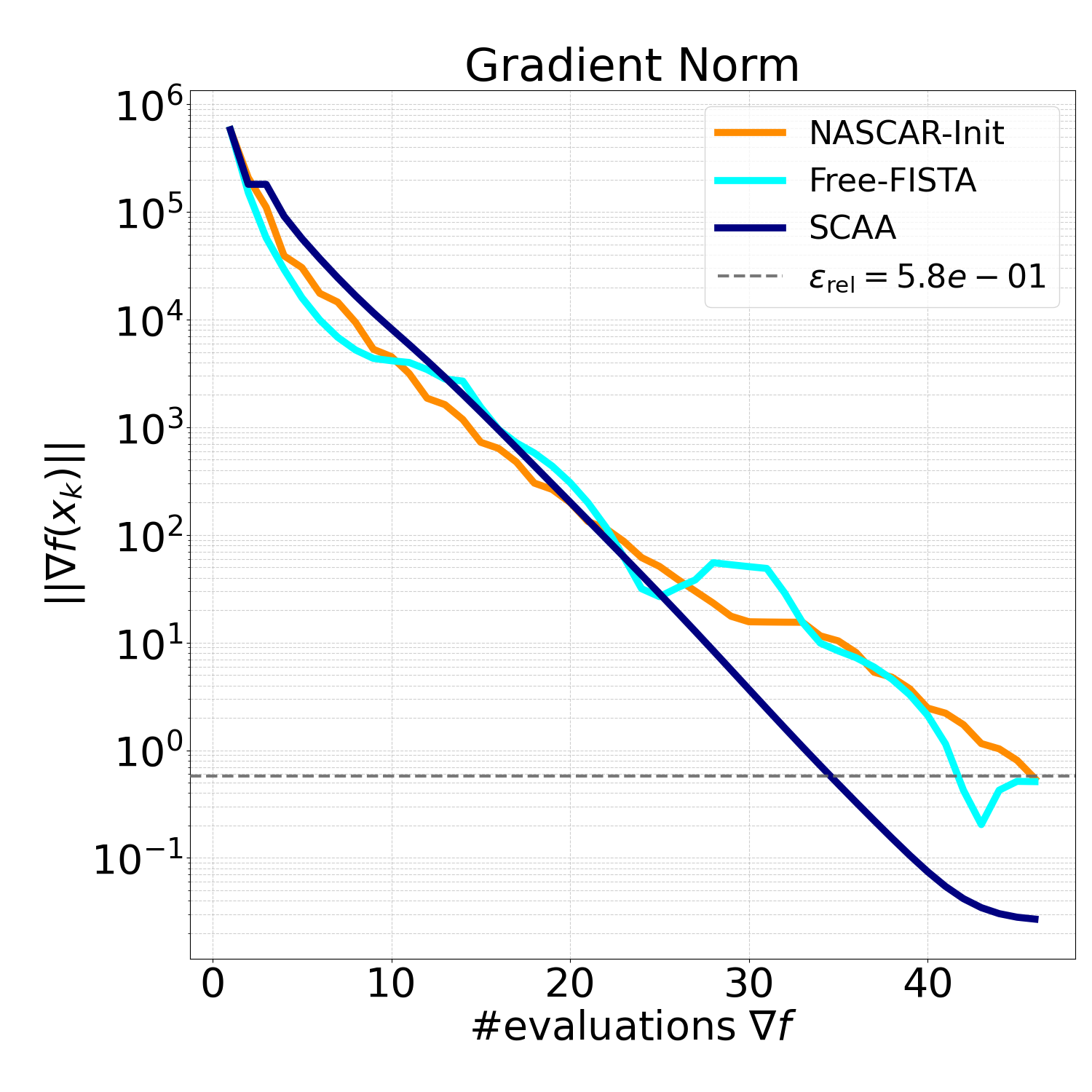}\hspace{0.4em}\panel{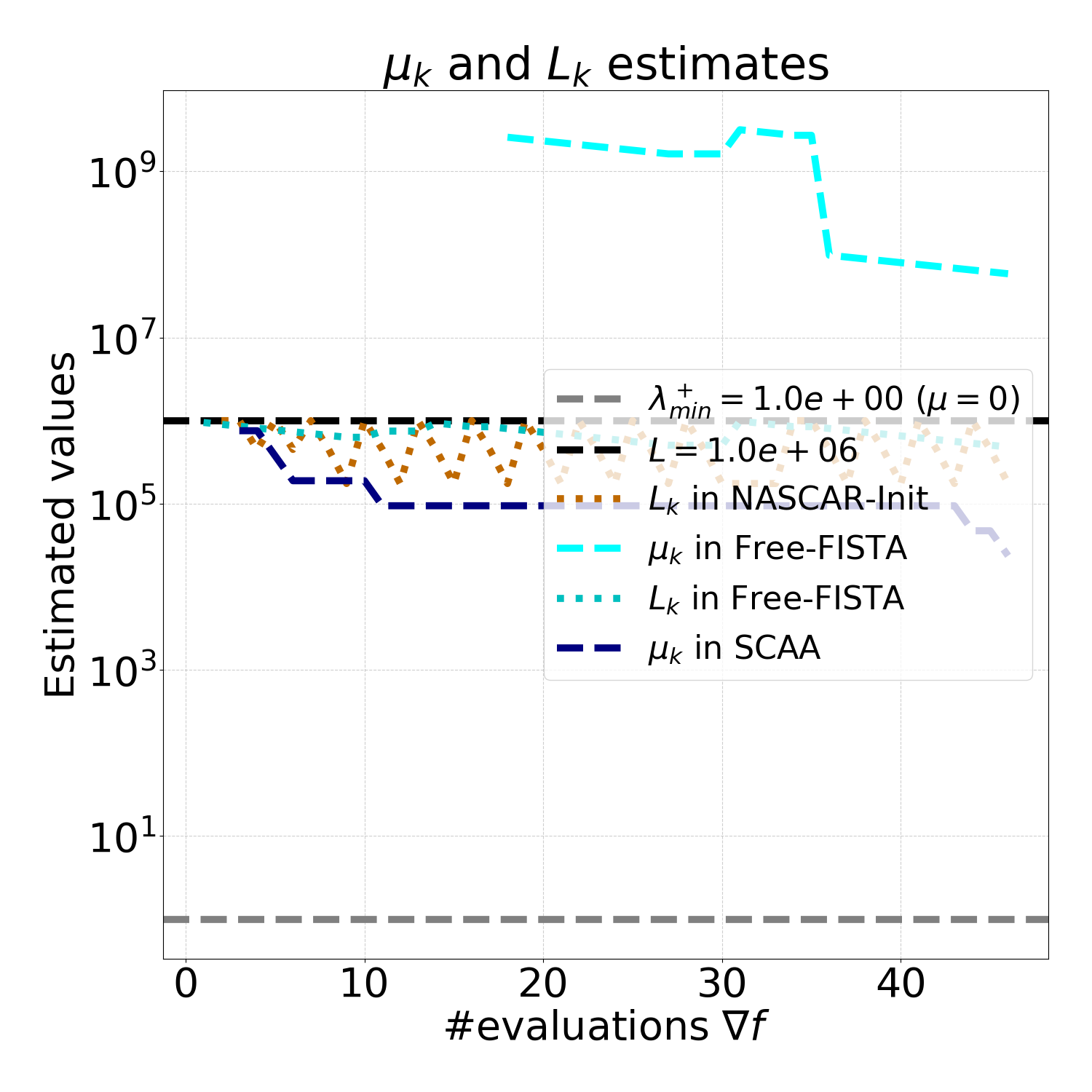}\\[1ex]
		\rowlabel{Quadratic\\ log-spaced eigenvalues}\panel{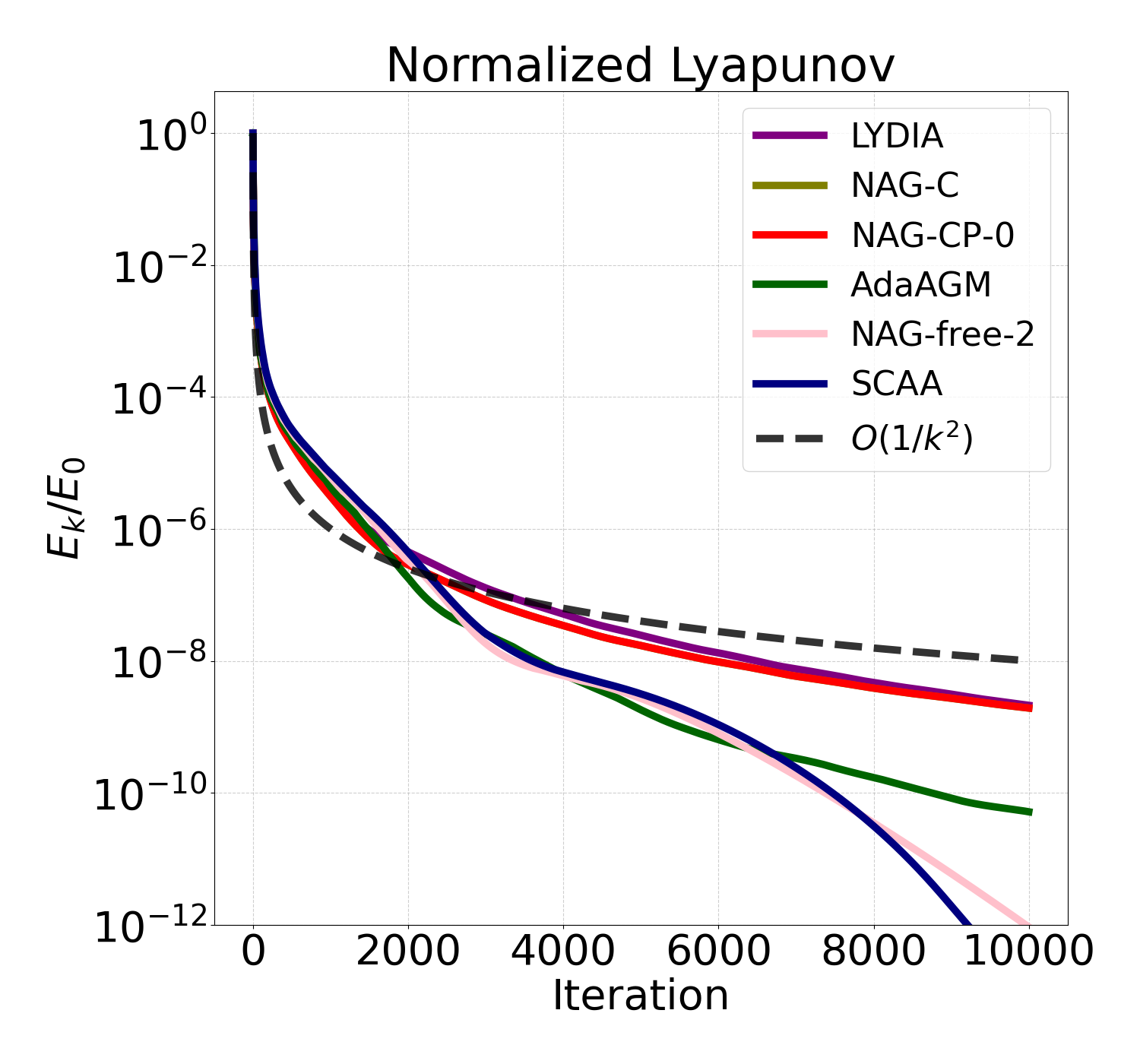}\hspace{0.4em}\panel{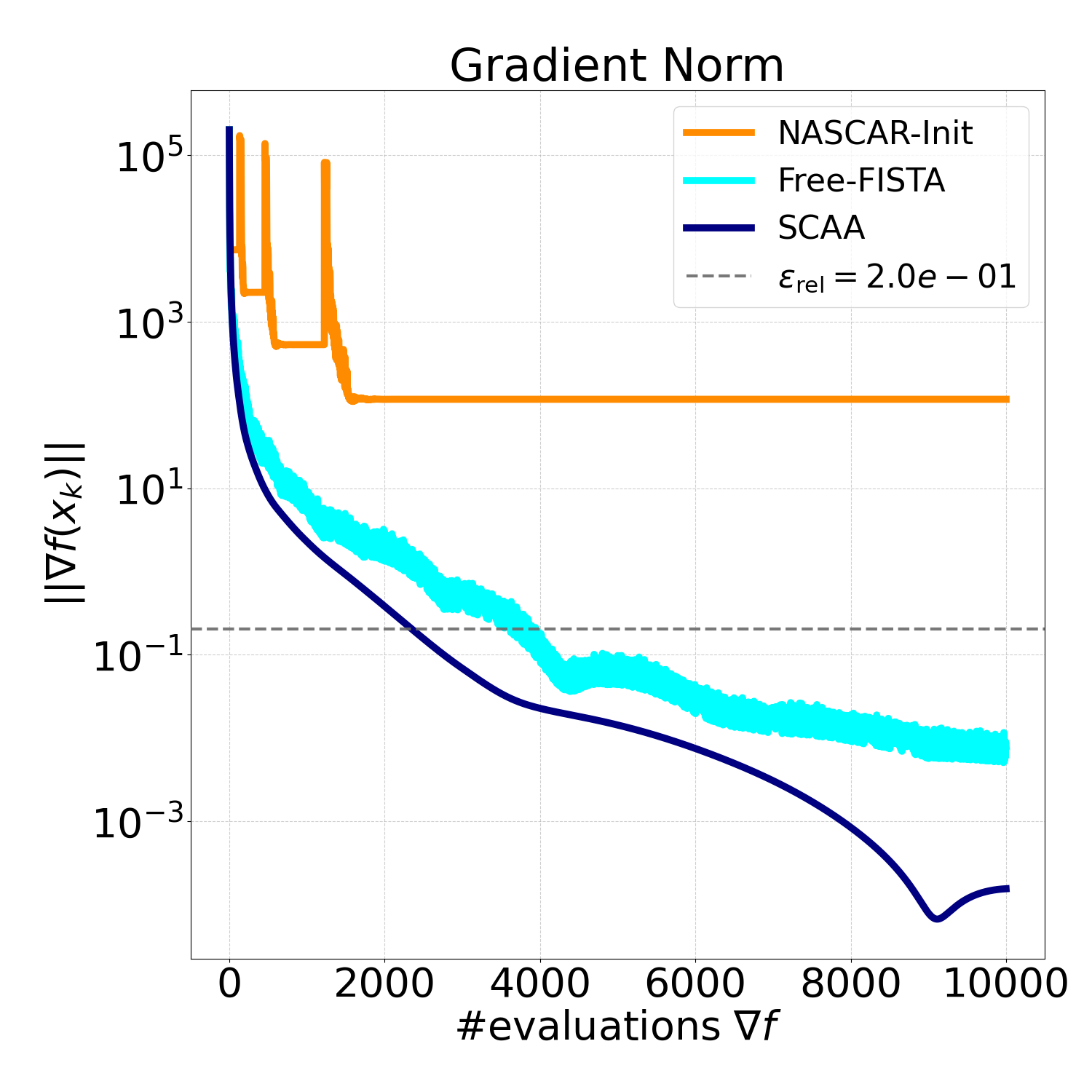}\hspace{0.4em}\panel{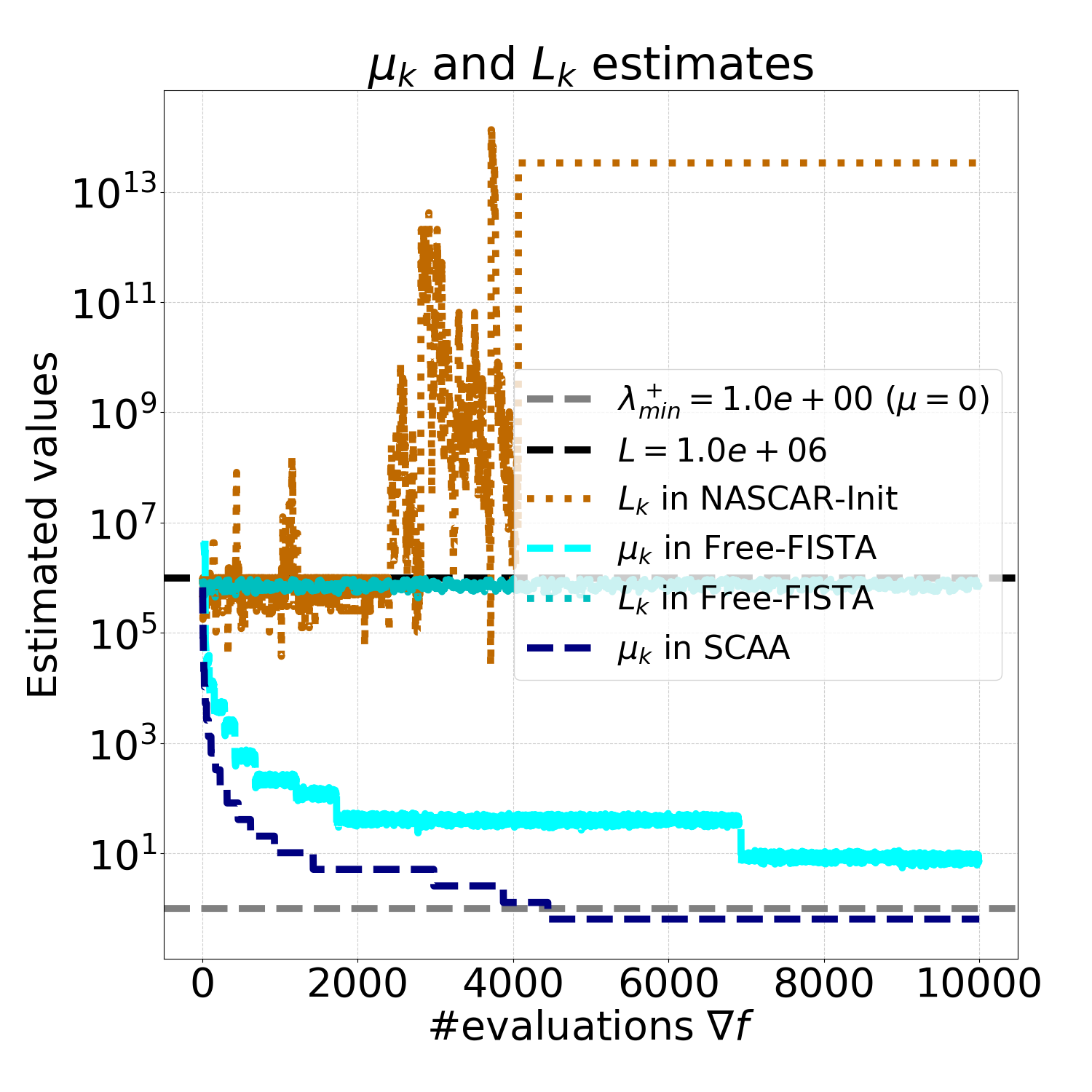}\\[1ex]
		\rowlabel{Logistic regression\\ a9a}\panel{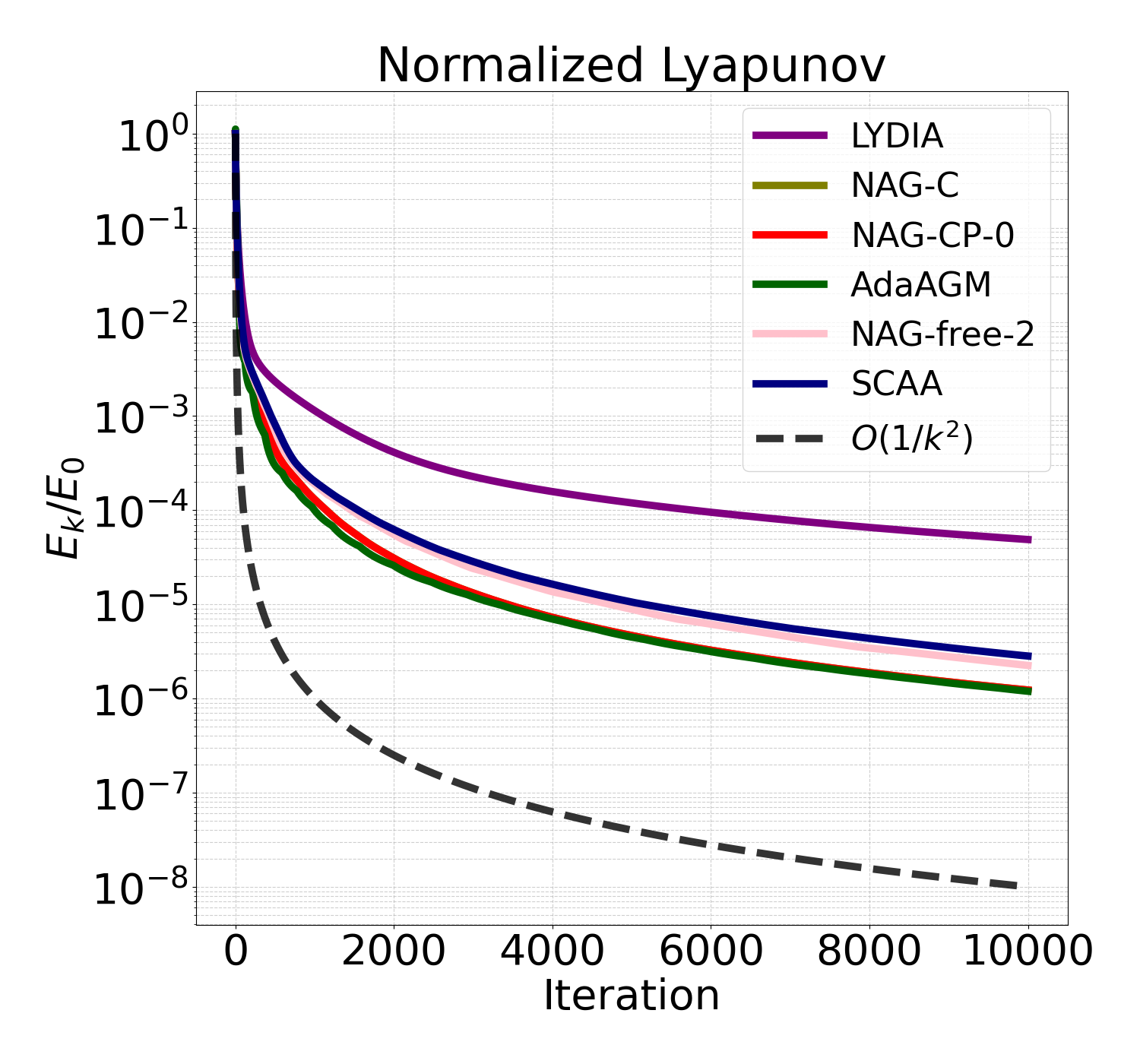}\hspace{0.4em}\panel{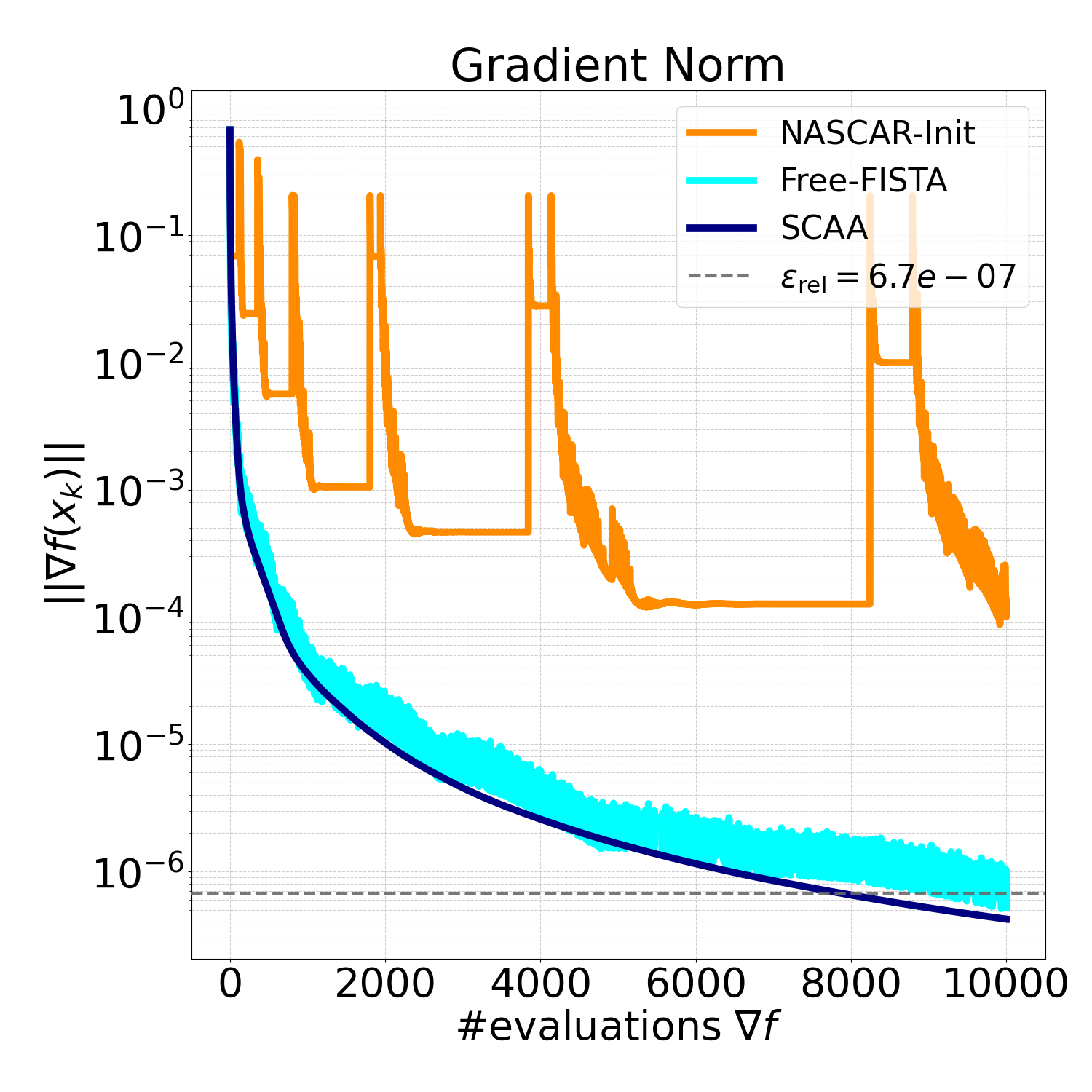}\hspace{0.4em}\panel{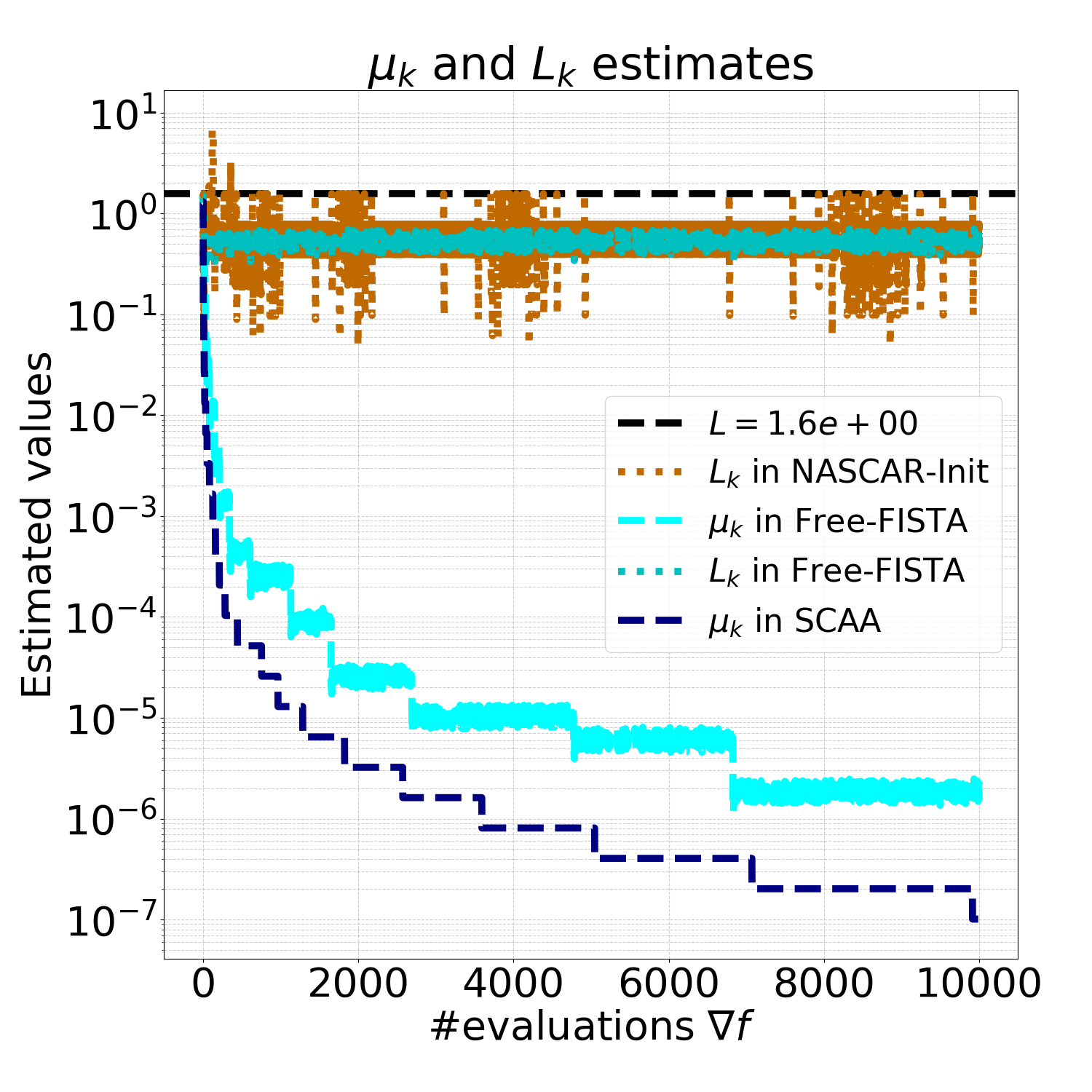}\\[1ex]
		\rowlabel{Logistic regression\\ w8a}\panel{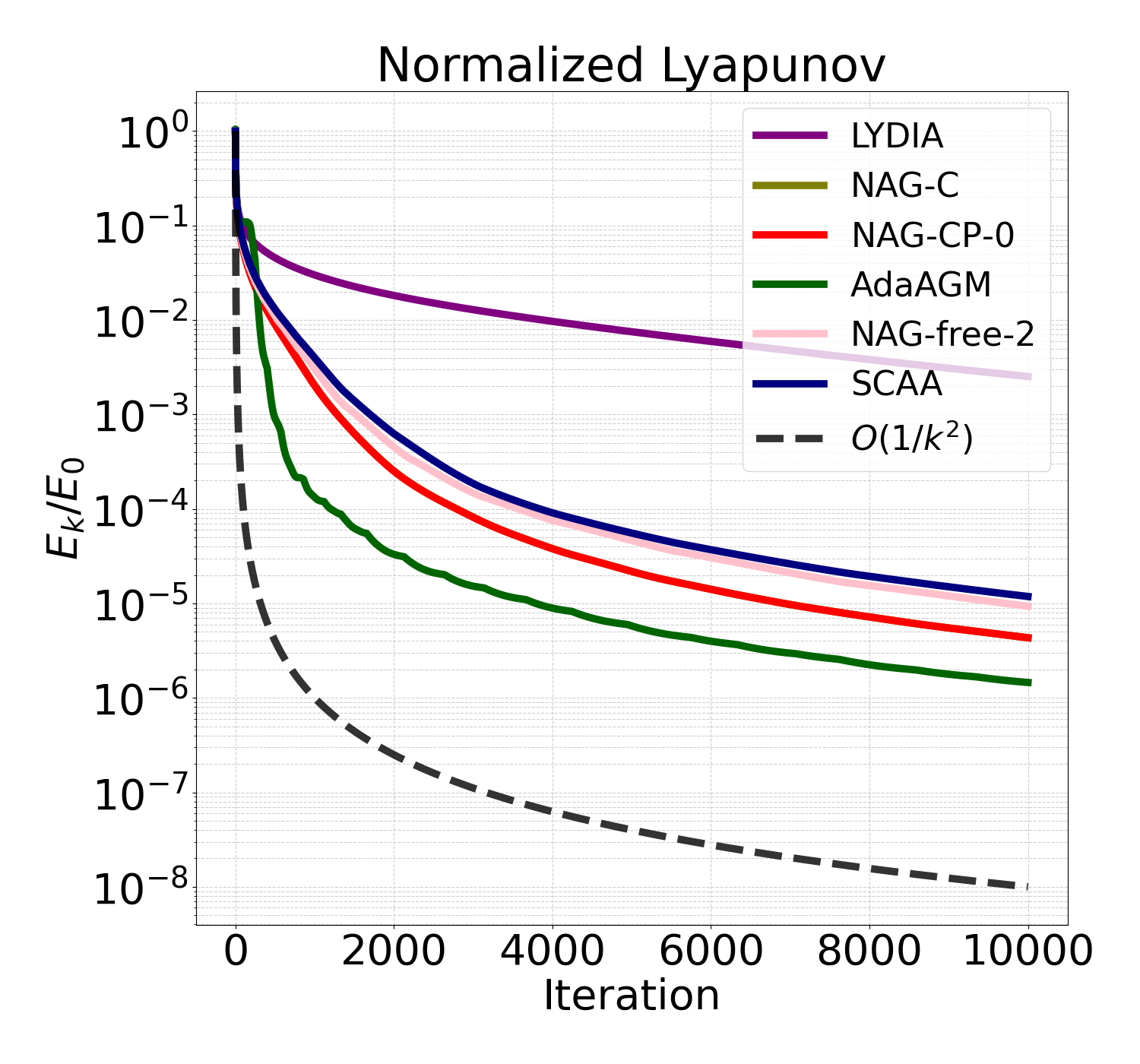}\hspace{0.4em}\panel{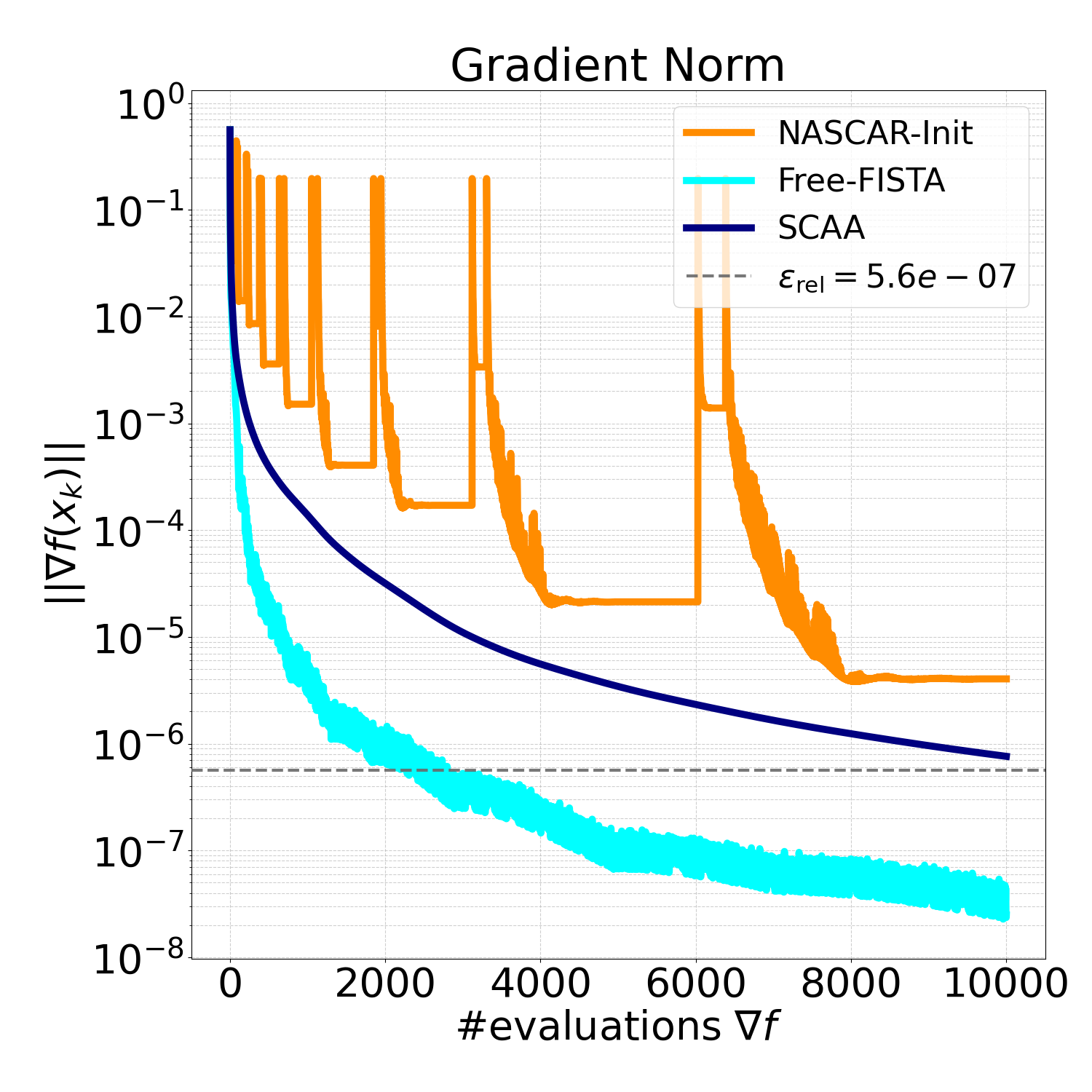}\hspace{0.4em}\panel{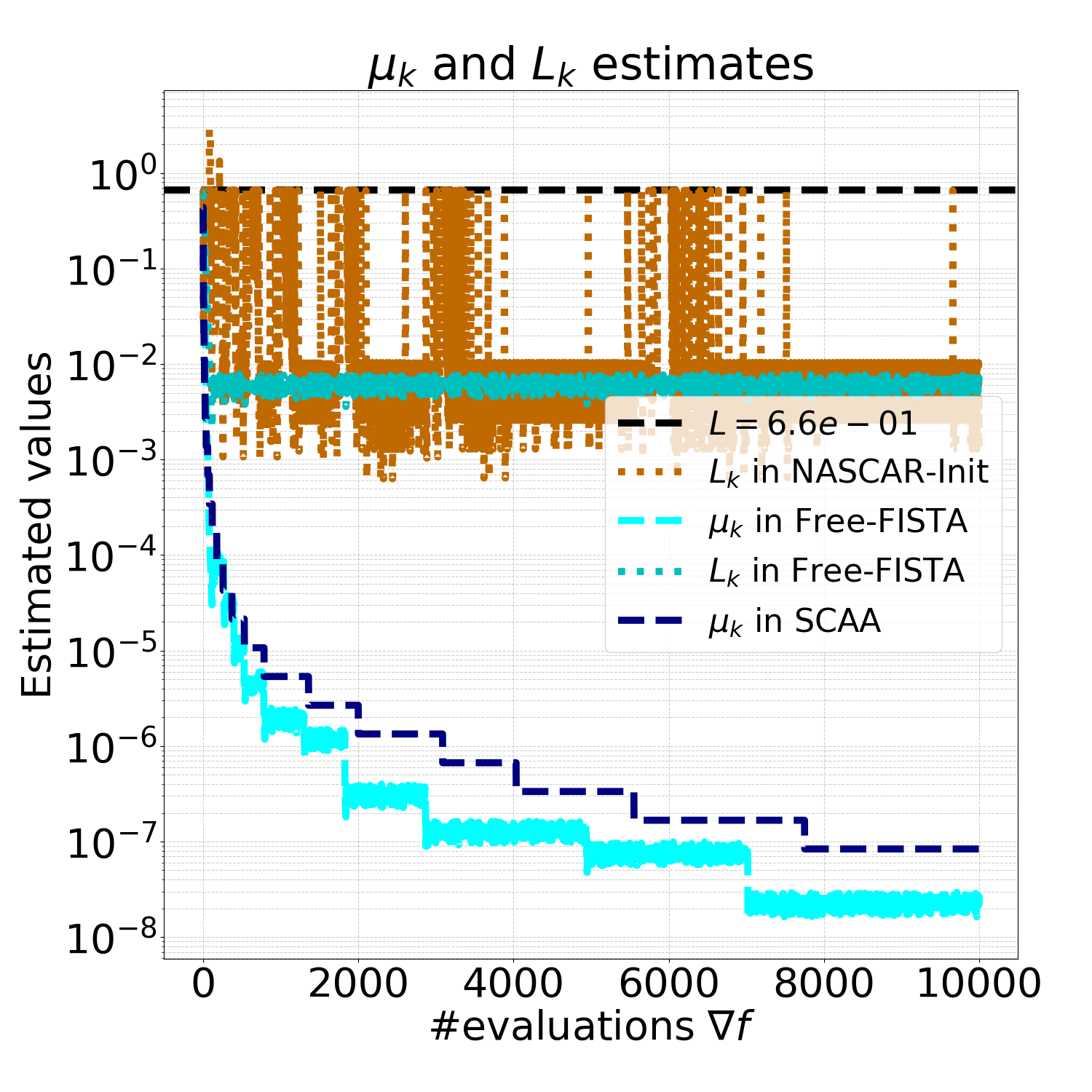}\\[1ex]
		\rowlabel{Log-sum-exp\\ $\rho = 0.25$}\panel{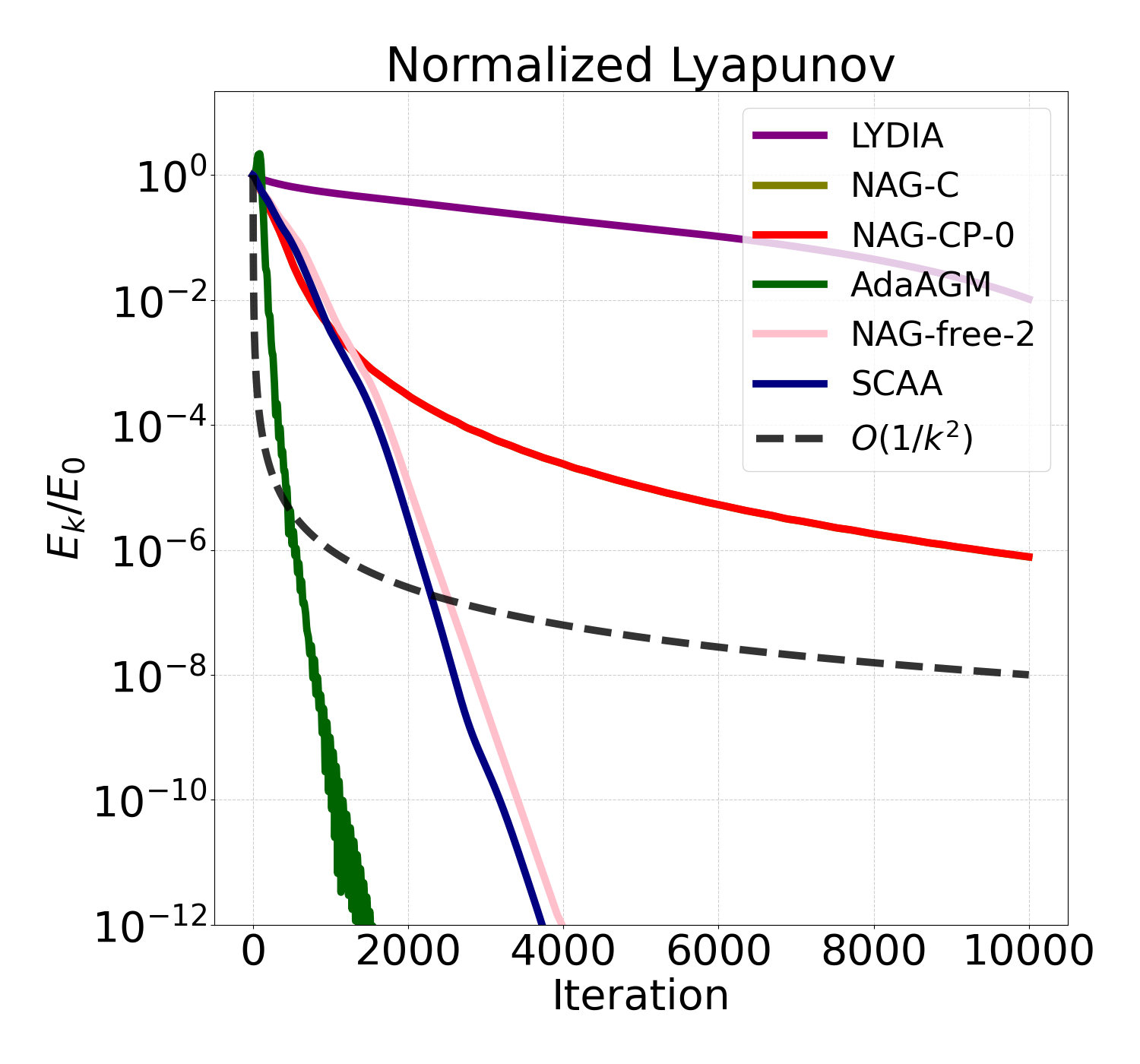}\hspace{0.4em}\panel{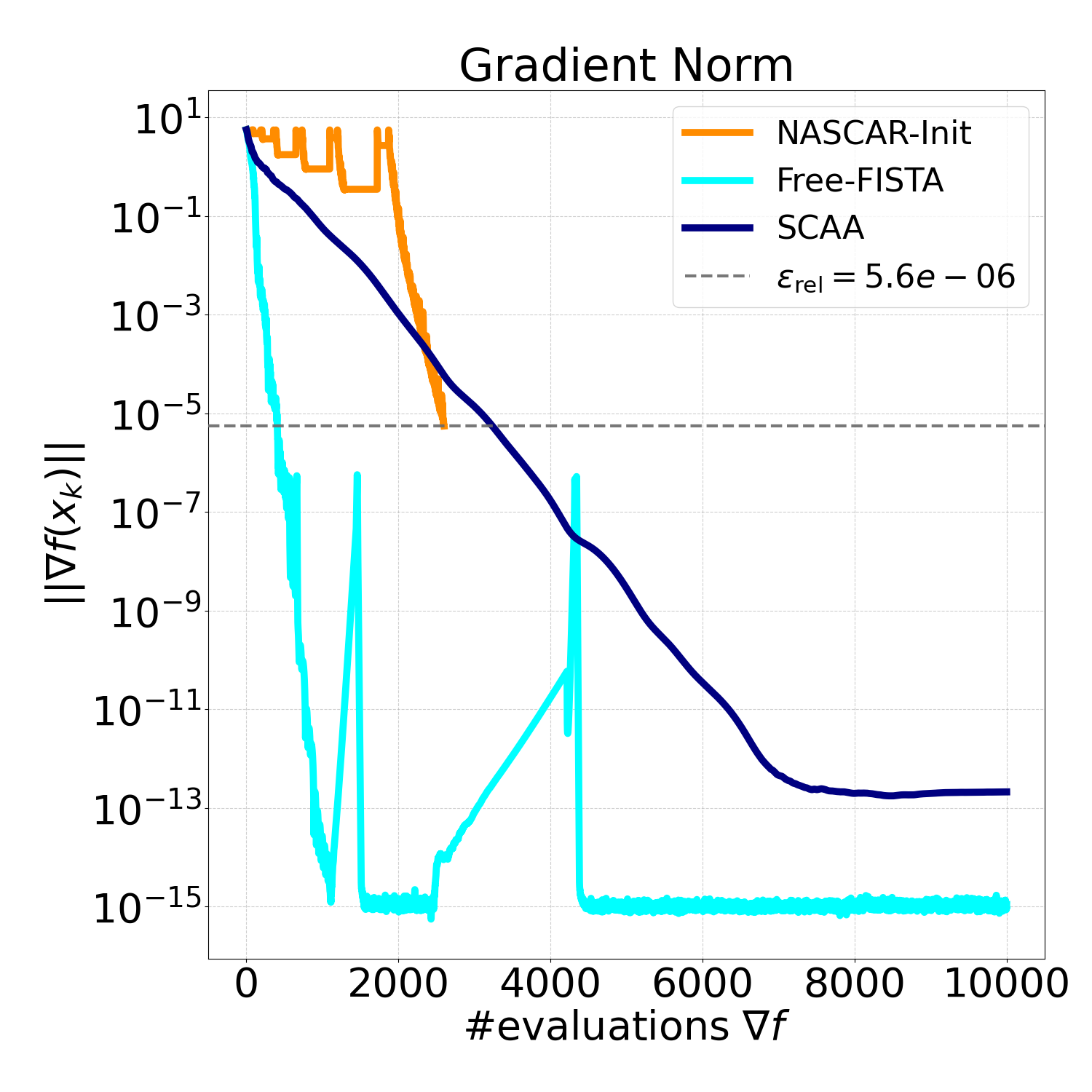}\hspace{0.4em}\panel{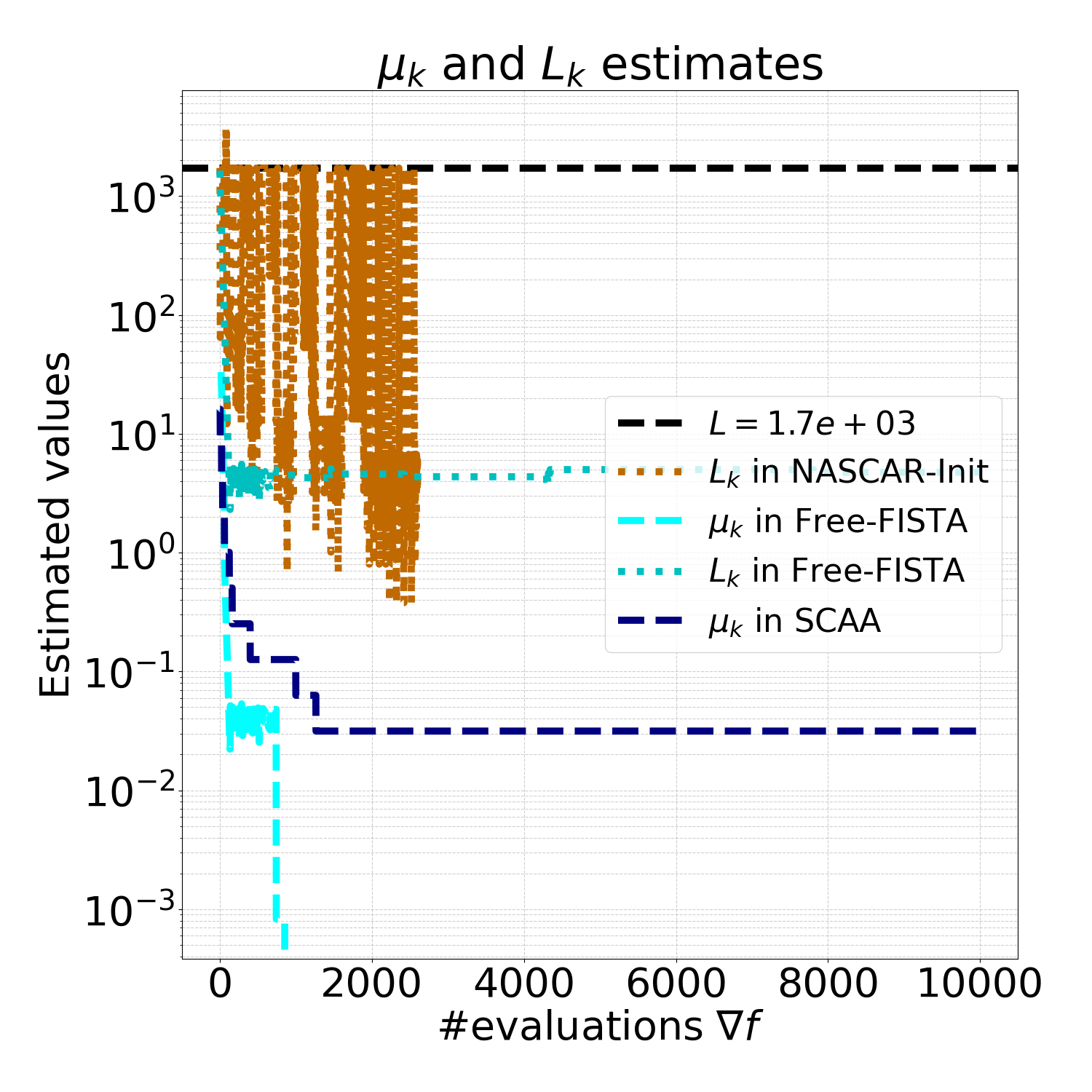}
		\caption{Convex problems ($\mu=0$). Rows, from top to bottom: quadratic with uniform eigenvalues and with log-spaced eigenvalues ($L=10^6$), logistic regression on a9a ($L=1.5719$) and on w8a ($L=6.6120 \cdot 10^{-1}$), log-sum-exp with $\rho=0.25$ ($L=1.7254\cdot 10^{3}$). Left: single-loop methods. Center: comparison with restart methods. Right: estimates of parameters along the iterations.}
		\label{fig:C_all}
	\end{figure}

	Figure~\ref{fig:C_all} gathers the results on the same problems as Figure~\ref{fig:SC_all}, but without regularization on logistic regression and LSE, and for rank-deficient quadratic functions.
	On all problems, \algname{} converges at least as fast as the reference rate $\mathcal{O}(1/k^2)$ (dashed line), without knowing that $\mu = 0$, in agreement with Theorem~\ref{thm:2}. On LSE the convergence looks even linear as in the strongly convex case and the estimate $\mu_k$ of \algname{} converges to a positive value (right column of Figure~\ref{fig:C_all}), so \algname{} benefits from the local curvature of the problem.
	
	Again, since \algname{} does not know that $\mu = 0$, unlike NAG-C and NAG-CP, we cannot expect it to always outperform them. Yet it is again among the fastest single-loop methods on almost all problems.
	On convex logistic regression problems AdaAGM achieves the best performance on both datasets, while \algname{} exhibits similar behavior to that of NAG-free and NAG-CP.
	On log-sum-exp, results similar to those obtained in the regularized case are observed.
	On quadratic problems, the same behavior is observed across the seven eigenvalue distributions (see Figure~\ref{fig:Median_C} in Appendix~\ref{app:numerical_results_plots}).
	
	Finally, compared with the restart methods, \algname{} is again competitive. On quadratic problems and on a9a, it performs like Free-FISTA. \algname{} still performs better than NASCAR-Init, except on LSE where both are comparable, while it shows slower convergence than Free-FISTA on w8a and on LSE. In conclusion, the theoretical convergence rates proved for \algname{} 
	are clearly observable on numerical examples both for convex and strongly-convex functions.
	
	\subsubsection{Evidencing worst cases}
	So far we considered quadratic, logistic and LSE problems because they are very commonly used, notably in inverse problems and machine learning, so it is interesting to know how \algname{} behaves on them. 
	However, these problems are not ``pathological enough'' to evidence that some methods fail to achieve the fast rates, either in the convex or in the strongly convex setting. 
	We now consider functions designed specifically to that end. They were found with the help of the PEPit library~\cite{pepit2024} which numerically computes worst cases of algorithms. PEPit, however, does not directly give closed-form counterexamples, but the worst cases it returned for NAG-free helped us infer the shape of such pathological functions: the gradient does not change during the first step, so the estimate of $\mu$ in NAG-free directly drops to zero, and since this estimate can only decrease, the momentum parameter of NAG-free remains equal to $1$ afterwards.
	
	More specifically, we consider the Huber regression problem
	\[
	f(x) = \sum_{i=1}^n h_\delta(a_i^\top x - b_i)\,, \quad\text{where} \quad h_\delta(r) = \begin{cases} \frac{r^2}{2} & \text{if } |r| \le \delta\,,\\ \delta |r| - \frac{\delta^2}{2} & \text{otherwise}\,,\end{cases}
	\]
	with $n = 200$ and $A = [a_1, \dots, a_n]^\top = U \operatorname{diag}(1, \frac12, \dots, \frac1n) V^\top$, where $U$ and $V$ are random orthogonal matrices. 
	We set $b = A\bar x$ with $\bar x \sim \mathcal N(0, I_n)$, $\delta = \frac12 \min_i |b_i|$ and $x_0 = 0$. Hence $f$ is convex and $L$-smooth with $L = 1$, its minimum is $f^\star = 0$, attained at $x^\star = \bar x$, and all the residuals $a_i^\top x_0 - b_i = -b_i$ lie in the linear part of $h_\delta$, so the first gradient step does not change the gradient. In the strongly convex case we add $\frac{\mu}{2}\|x - \bar x\|^2$ to $f$ with $\mu = 10^{-4}$, which keeps $f^\star = 0$ and $x^\star = \bar x$. 
	
\begin{figure}[t]
		\centering
		\includegraphics[width=0.4\textwidth]{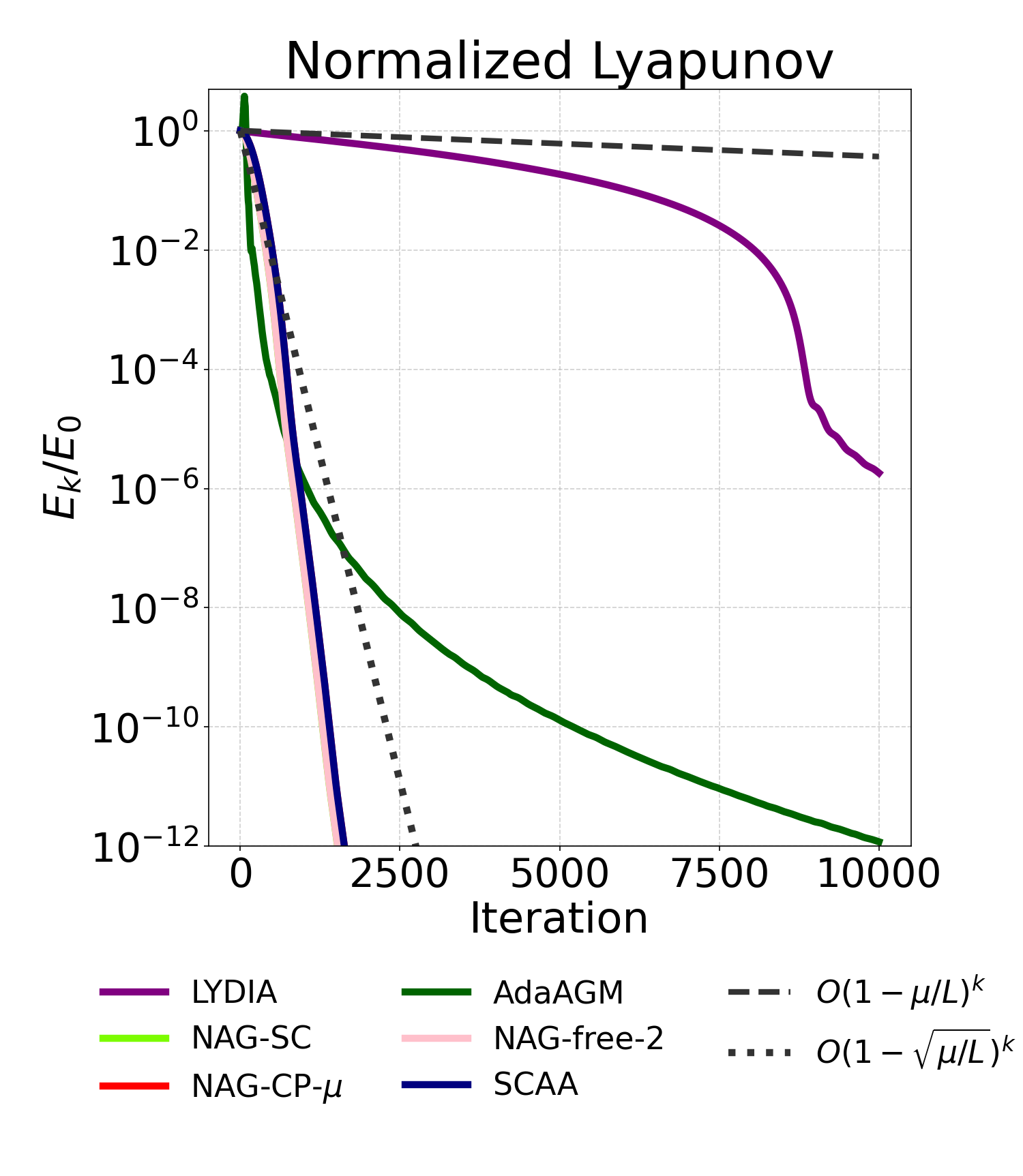}\hspace{2em}
		\includegraphics[width=0.4\textwidth]{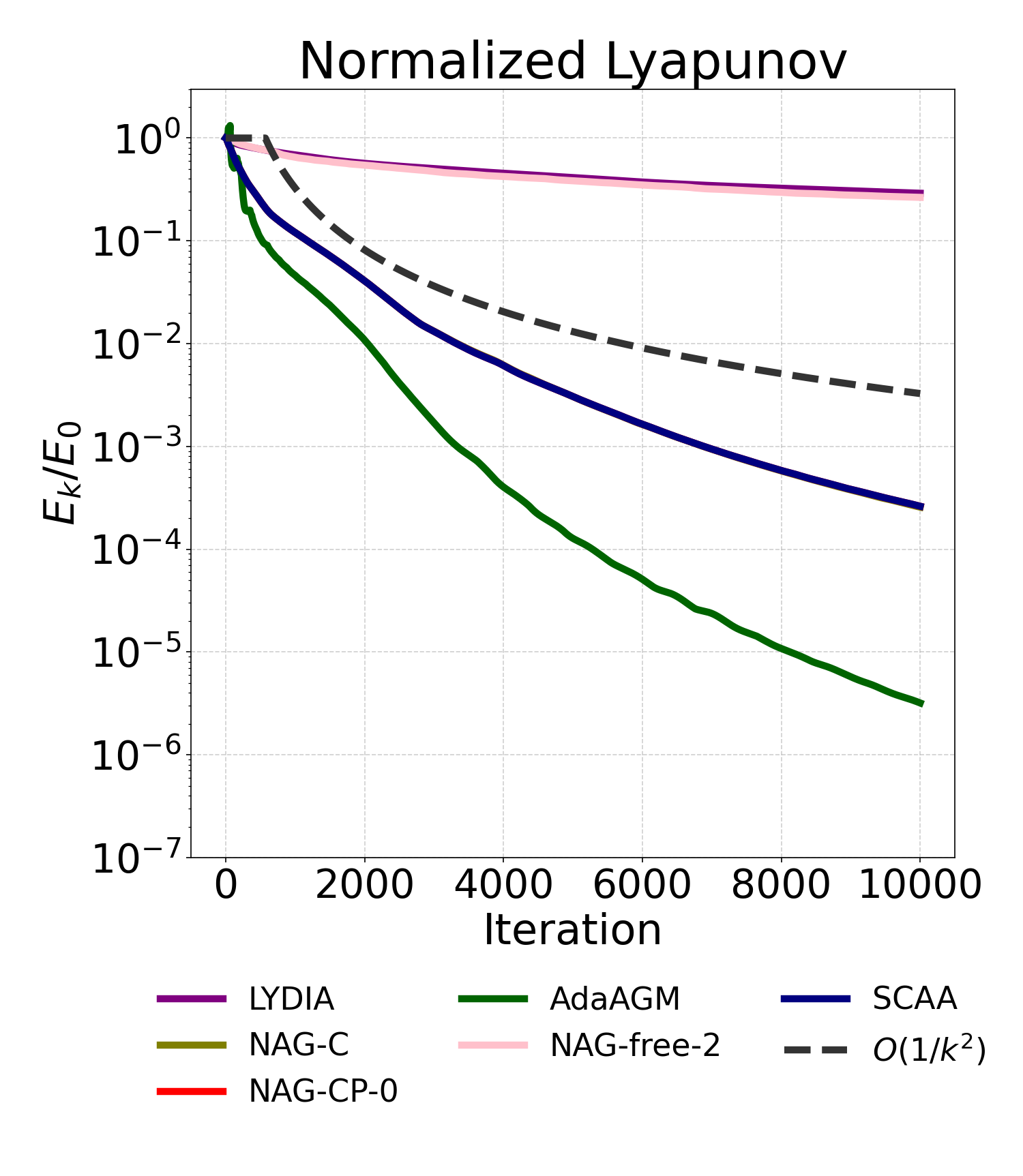}
		\caption{Normalized Lyapunov function of the single-loop methods versus iterations on Huber regression ($n = 200$). Left: strongly convex ($L = 1 + 10^{-4}$, $\mu = 10^{-4}$). Right: convex ($L = 1$, $\mu=0$). In the convex case the dashed line is $4L\|x_0 - x^\star\|^2/(E_0 (k+1)^2)$, since $E_0$ is much smaller than $L\|x_0 - x^\star\|^2$ on this problem. The curves of NAG-C, NAG-CP-0 and \algname{} exactly coincide (and thus overlap) on the convex problem and \algname{} overlaps NAG-CP and NAG-SC in the strongly convex figure.}
		\label{fig:worst_cases}
	\end{figure}

	The results are shown on Figure~\ref{fig:worst_cases}. First, in the convex case, the estimates of $\mu$ in NAG-free and in \algname{} are both equal to zero after the first step, the problem and initialization are designed specifically for that. 
	For \algname{} this is harmless: with $\mu_k = 0$ it coincides with NAG-CP-0 and converges at the rate $\mathcal{O}(1/k^2)$ while NAG-free instead runs with a momentum parameter equal to $1$, and, like LYDIA, its normalized Lyapunov function barely decreases, at least much more slowly than $1/k^2$. 
	Then, in the strongly convex case, the estimate of NAG-free cannot go below $\mu/\gamma$, so NAG-free achieves the fast rate like \algname{}, while LYDIA converges at a much slower rate and AdaAGM is also slower than the fast rate. Hence, on these examples, \algname{} is the only single-loop method without knowledge of $\mu$ that achieves the fast rate in both settings at the same time.
	
	\subsection{The case of unknown $f^\star$}
\begin{figure}[p]
		\centering
		\rowlabel{Strongly convex\\ single-loop methods}\panel{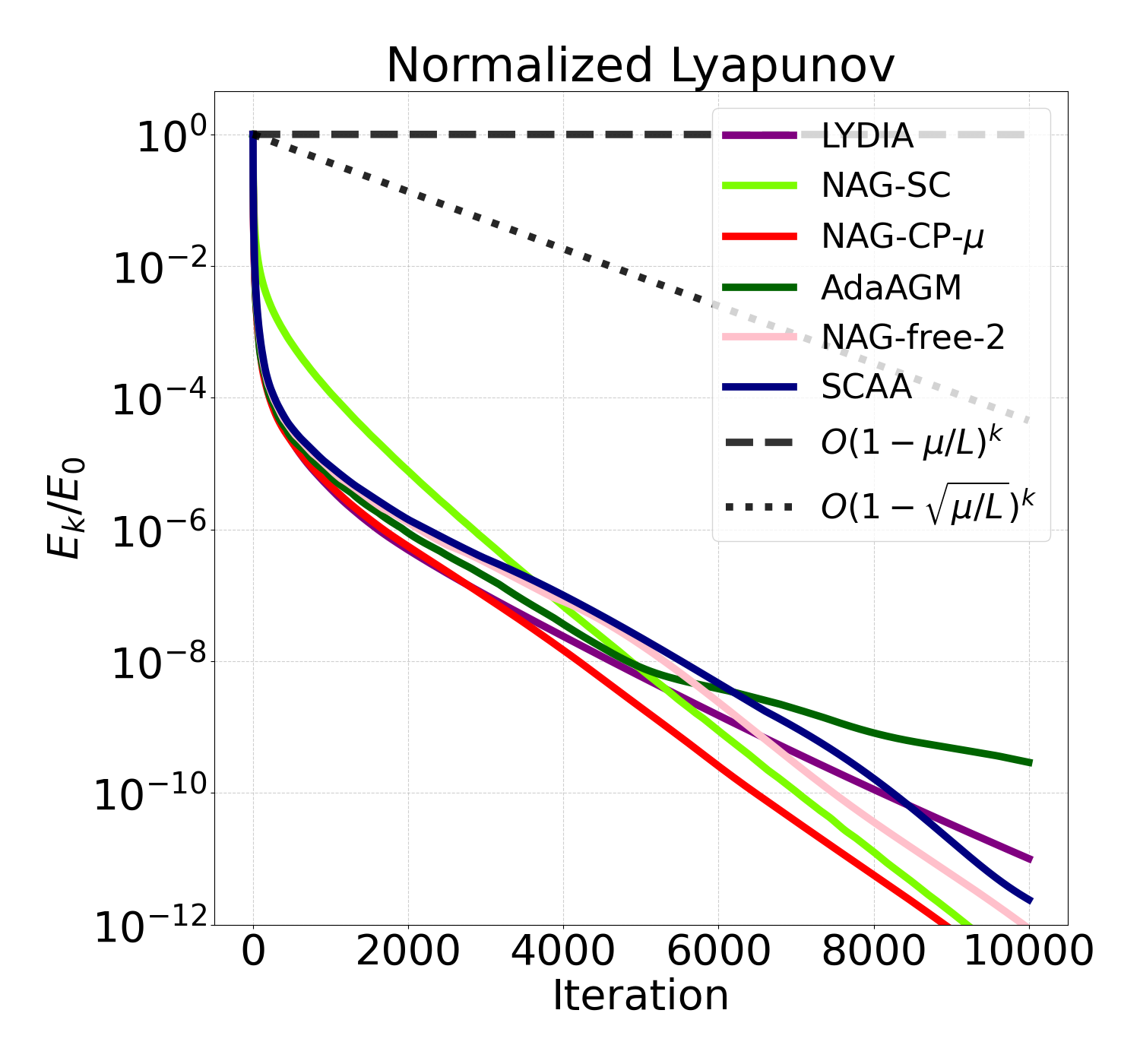}\hspace{0.4em}\panel{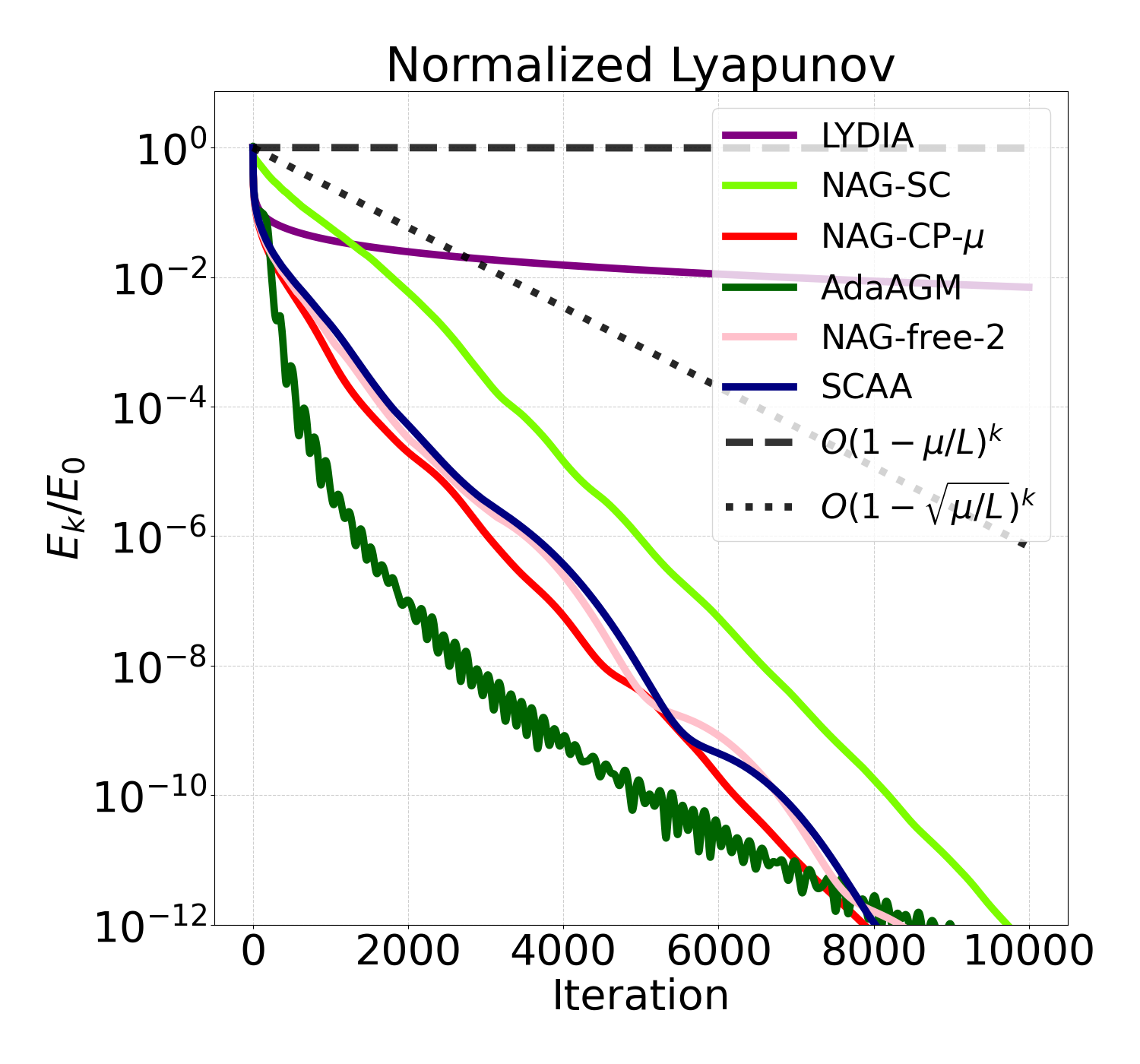}\hspace{0.4em}\panel{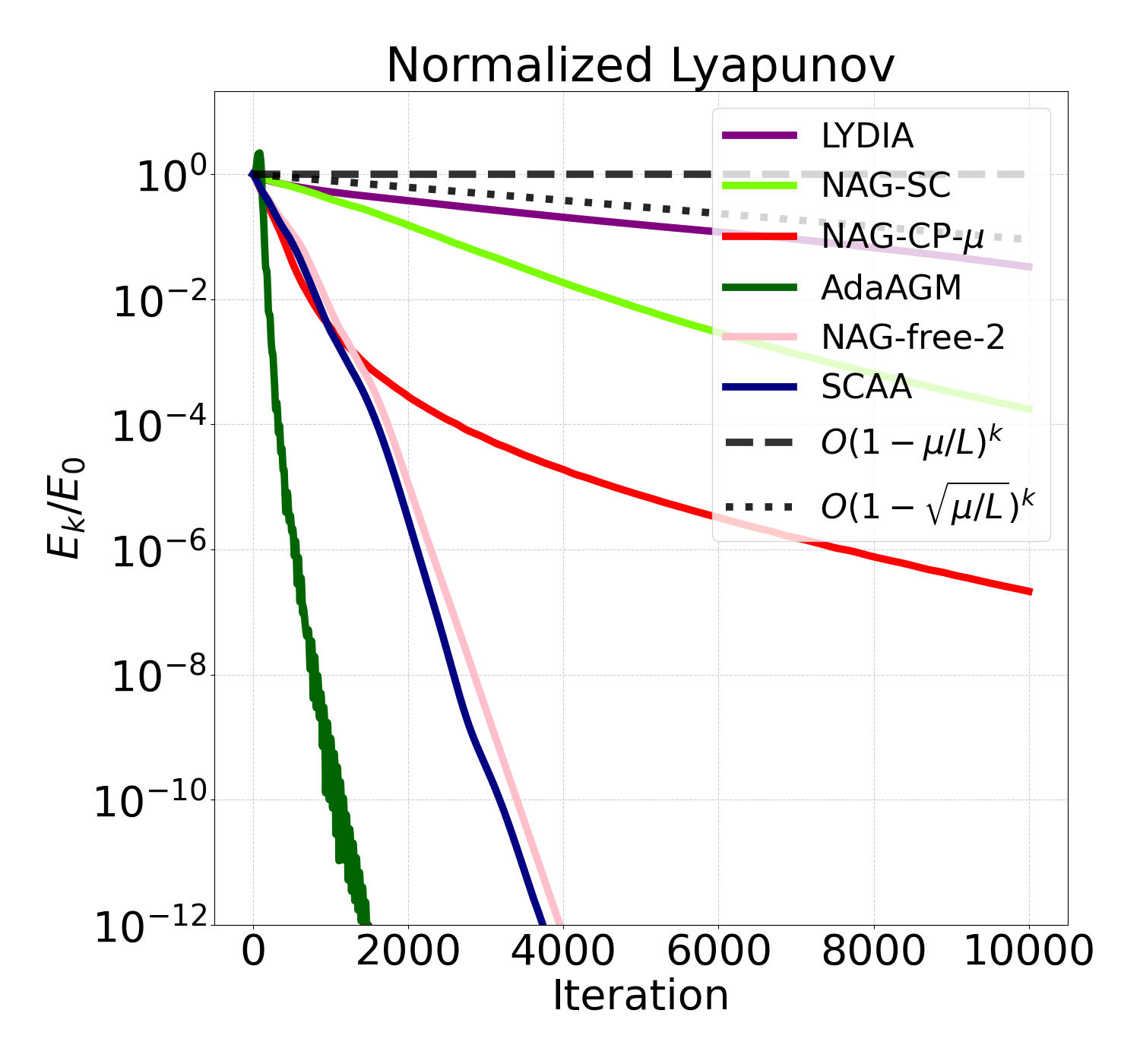}\\[1ex]
		\rowlabel{Strongly convex\\ restart methods}\panel{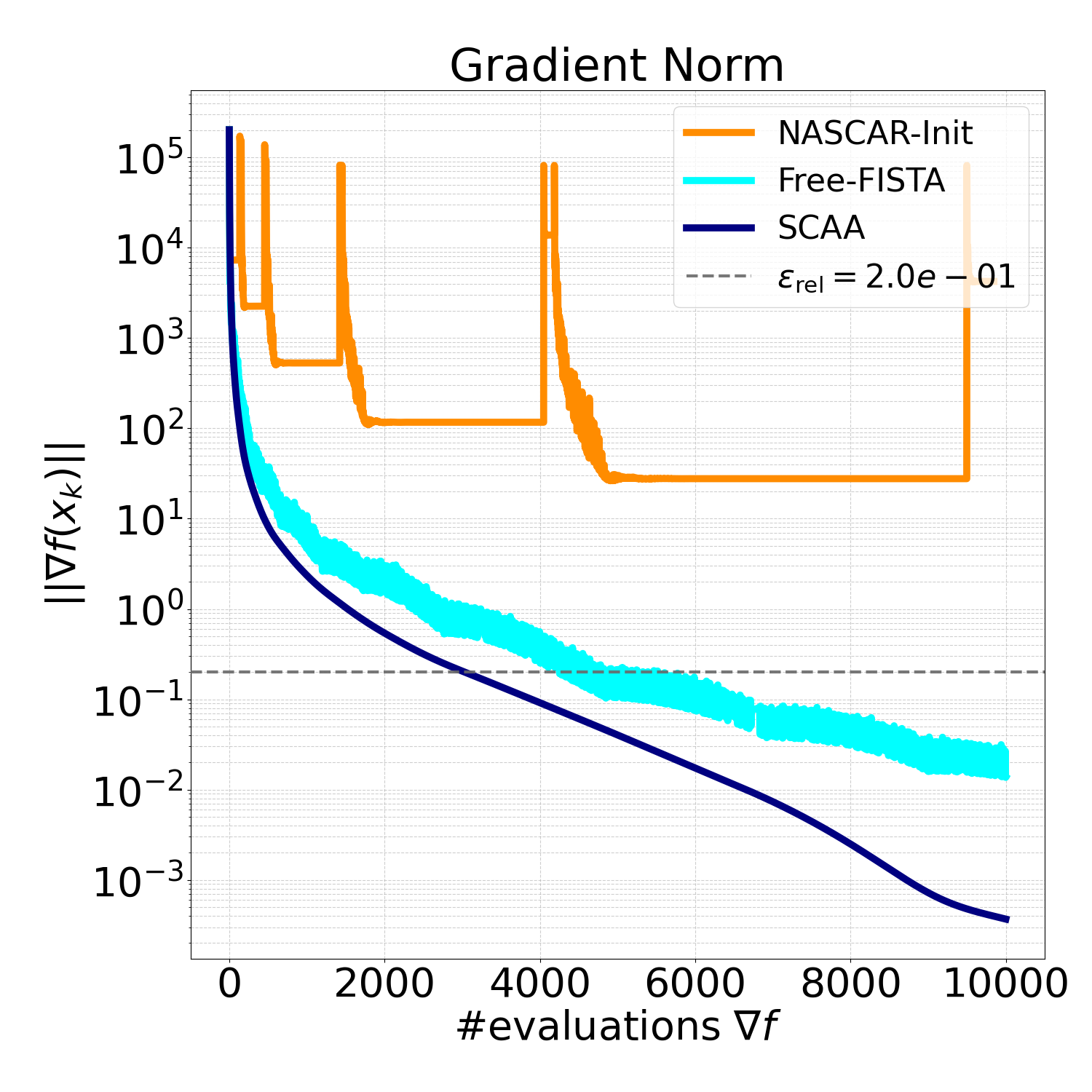}\hspace{0.4em}\panel{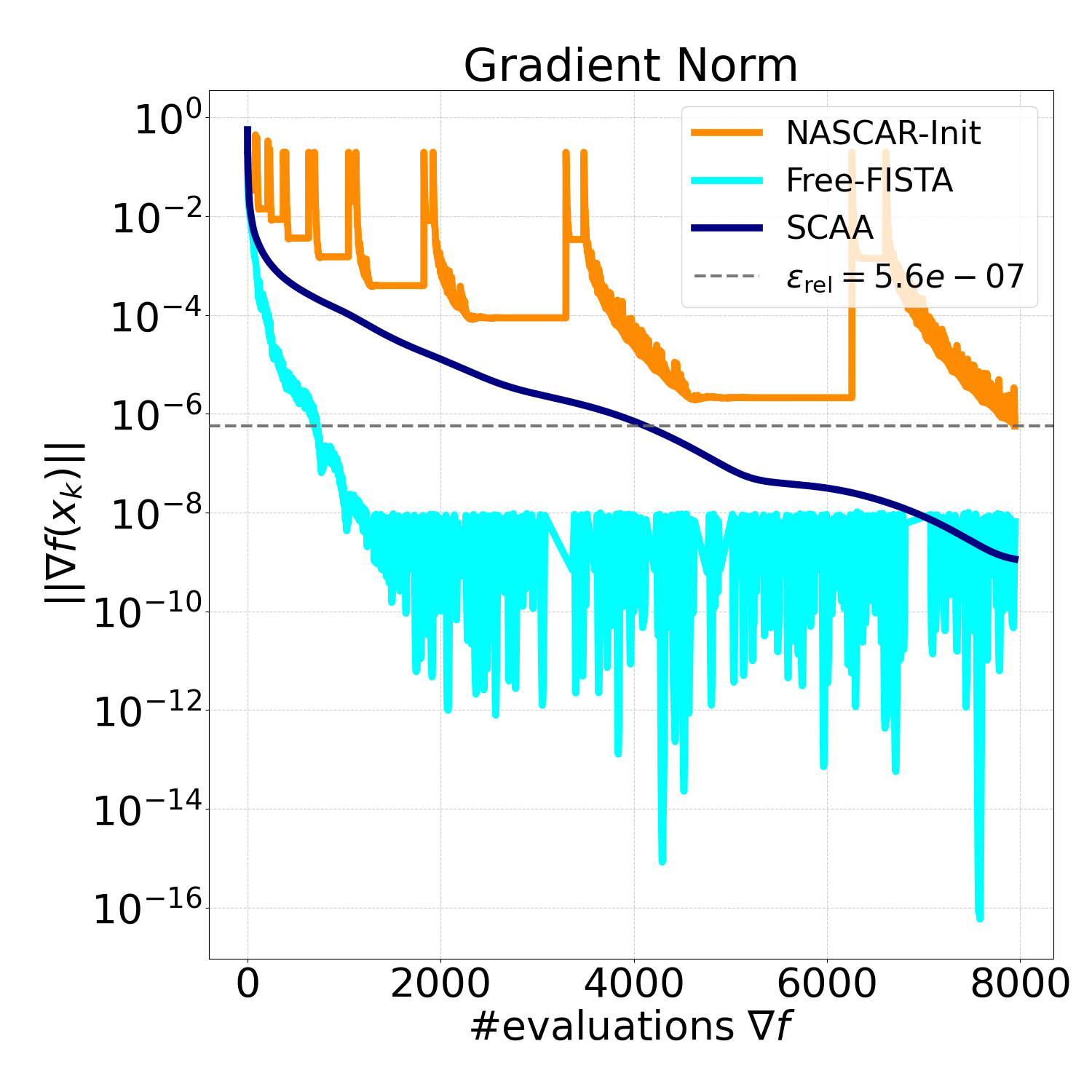}\hspace{0.4em}\panel{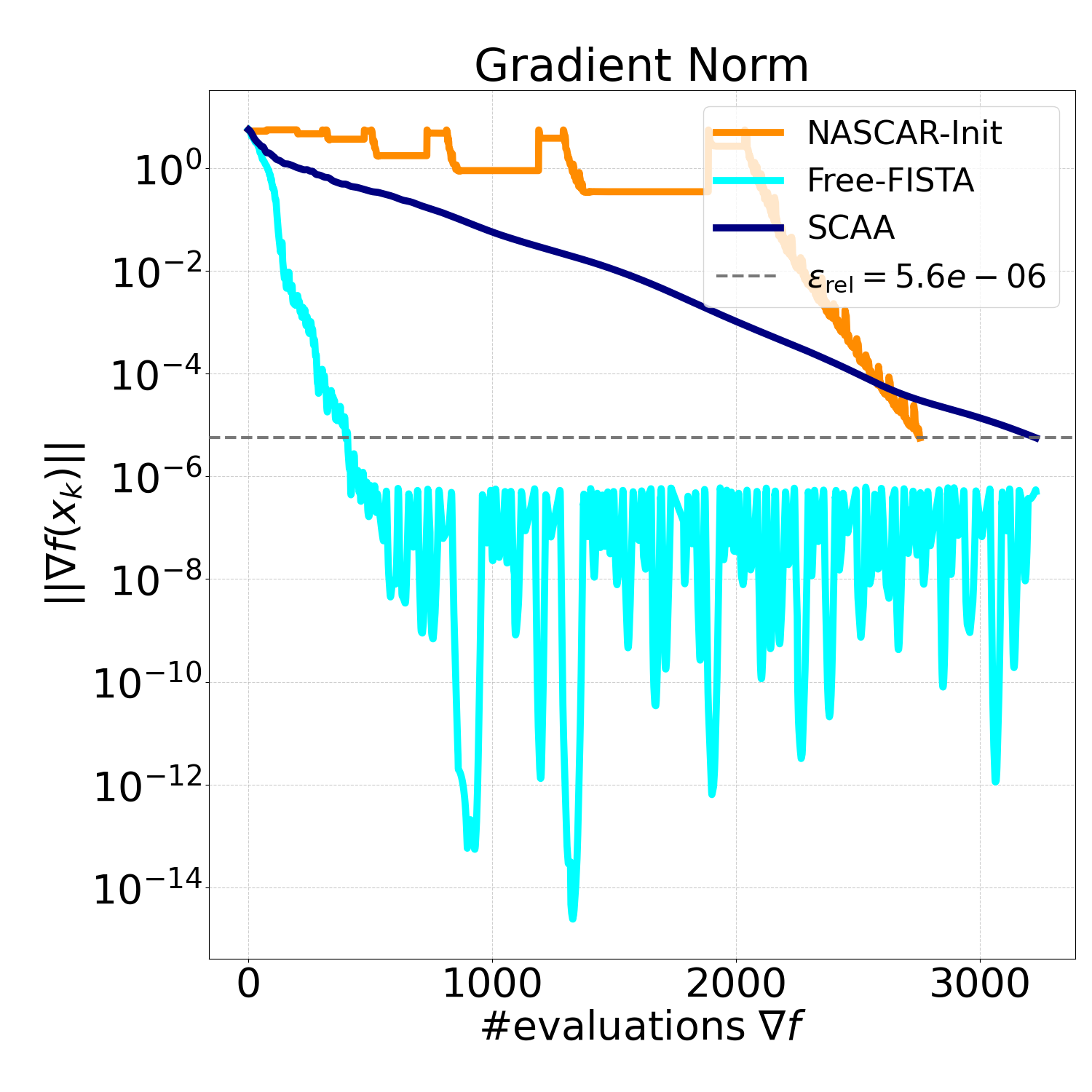}\\[1ex]
		\rowlabel{Convex\\ single-loop methods}\panel{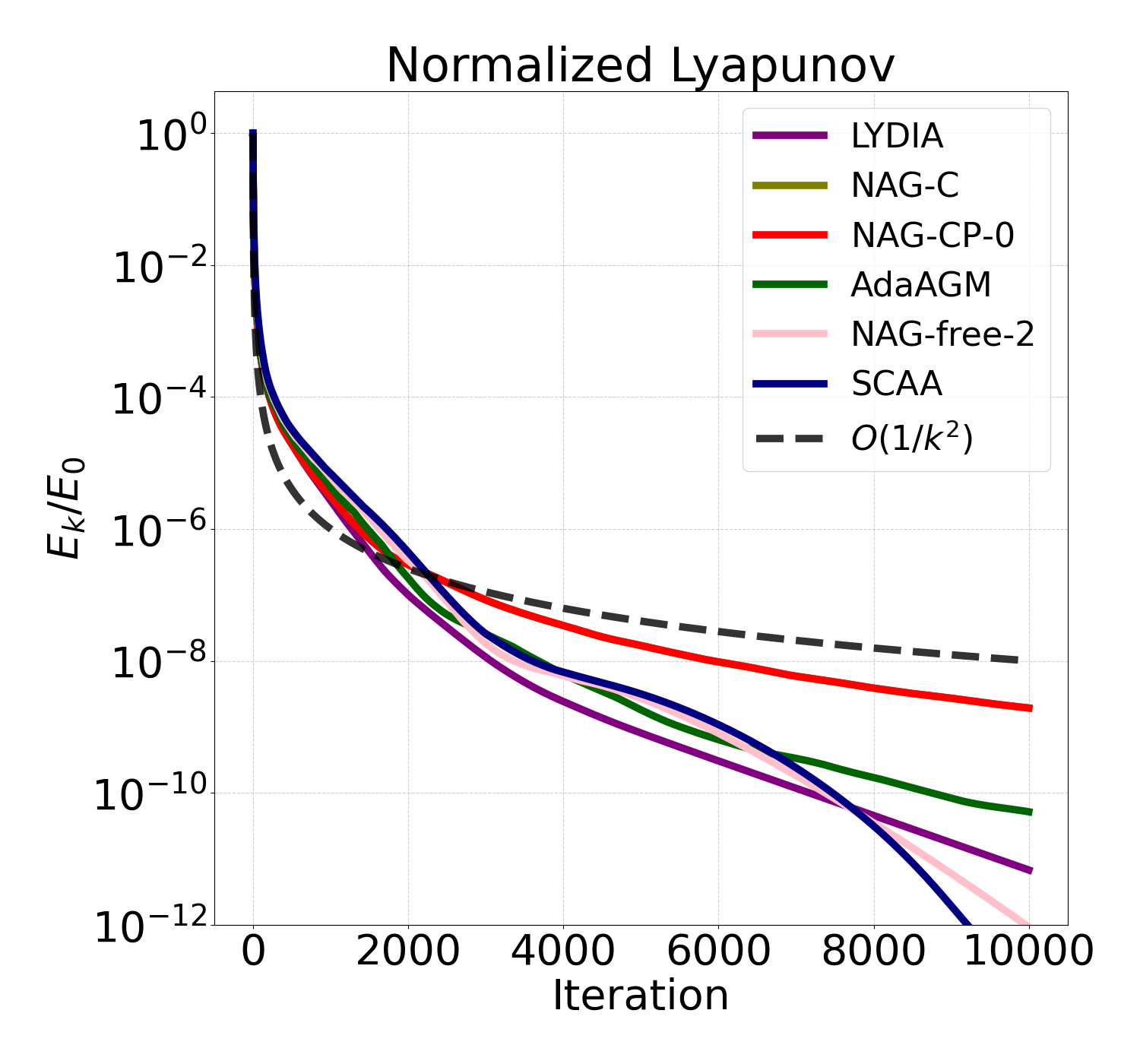}\hspace{0.4em}\panel{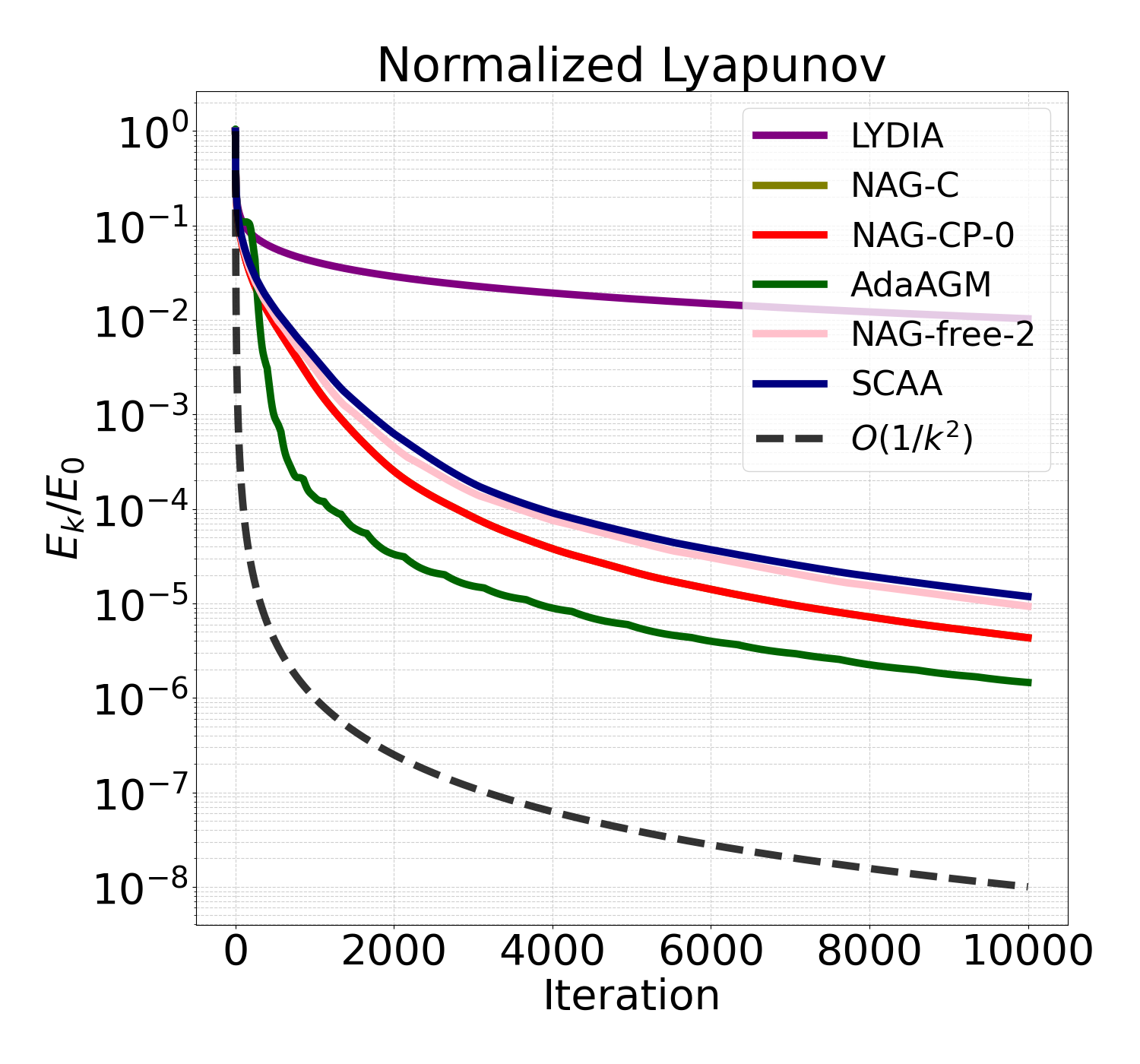}\hspace{0.4em}\panel{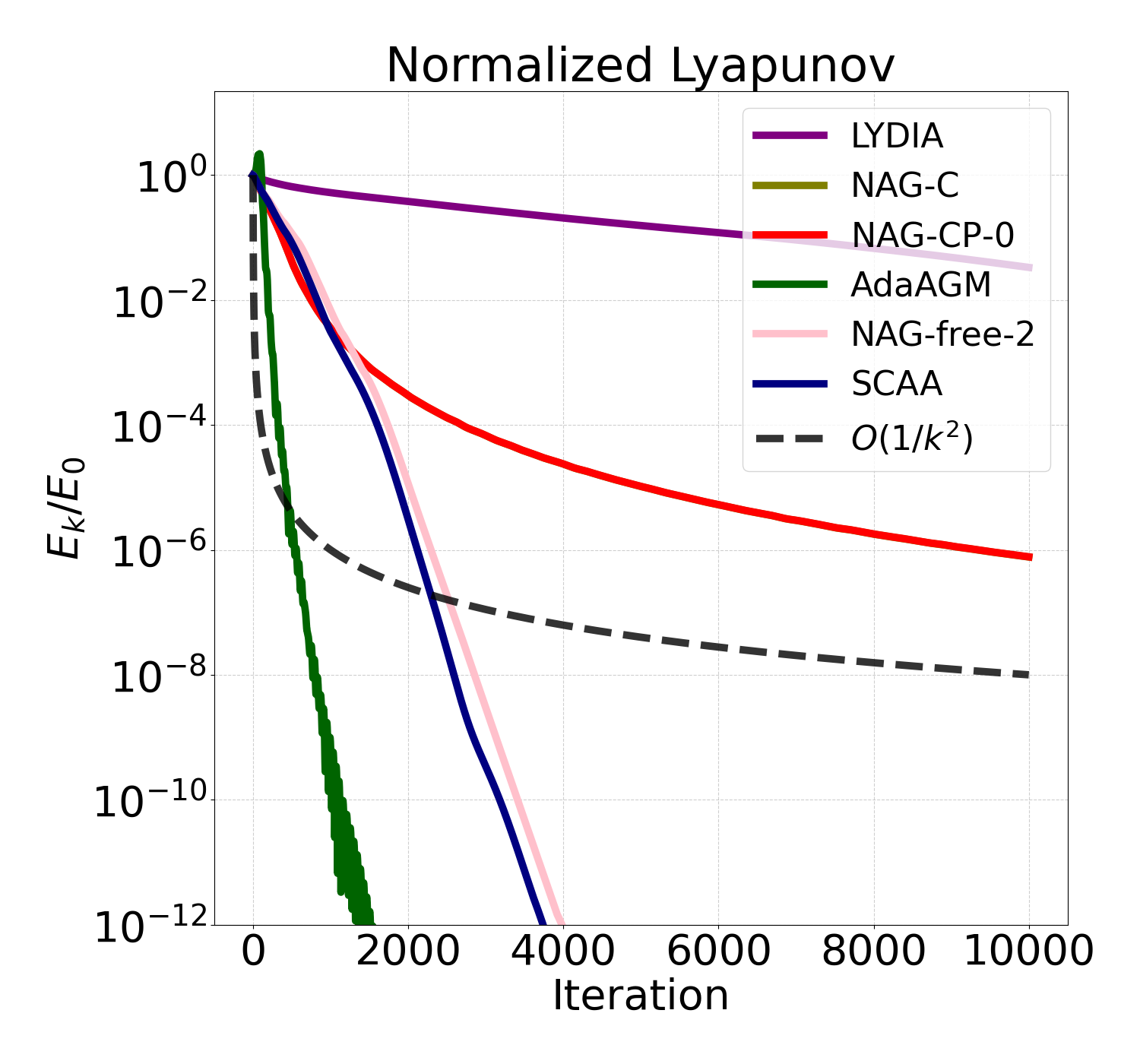}\\[1ex]
		\rowlabel{Convex\\ restart methods}\panel{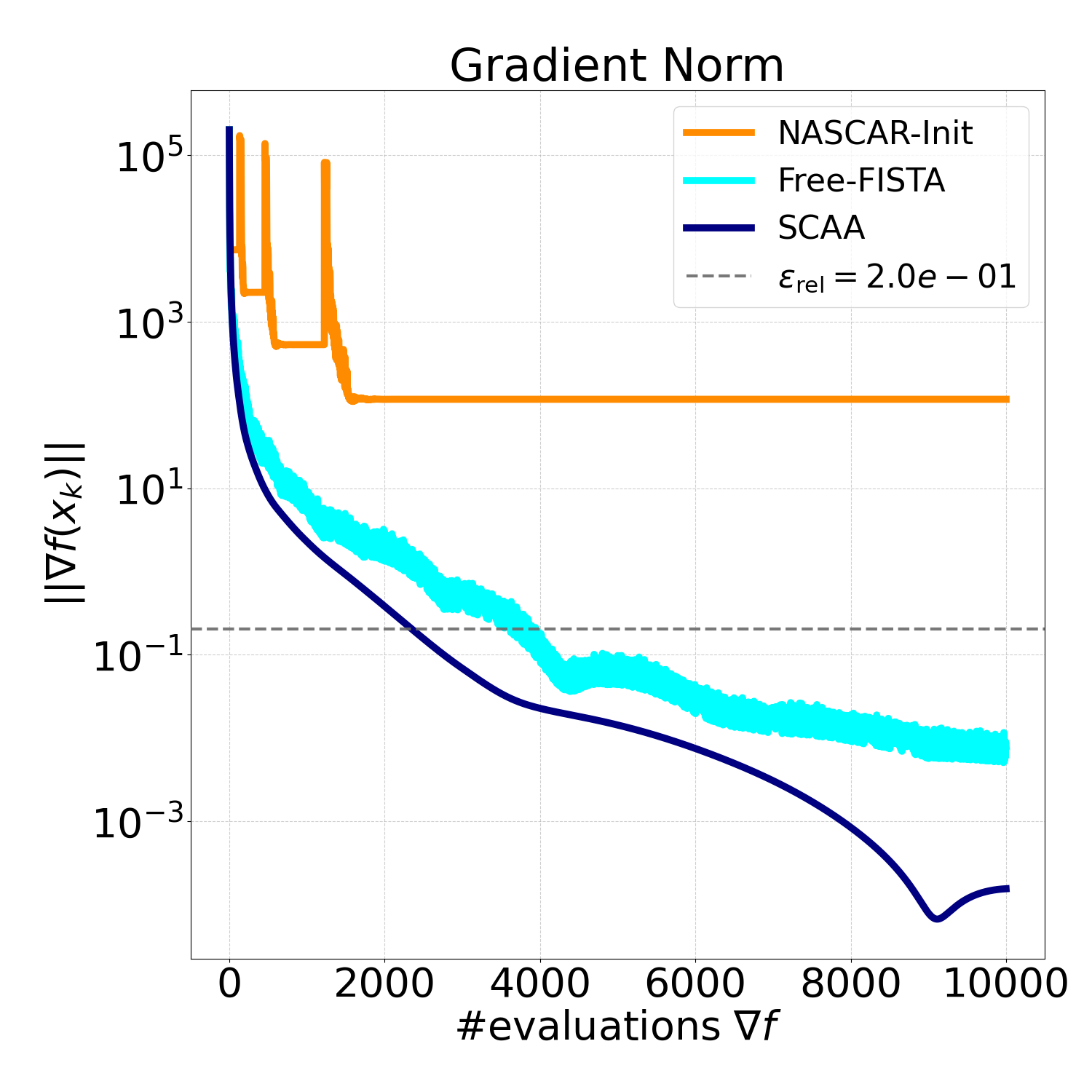}\hspace{0.4em}\panel{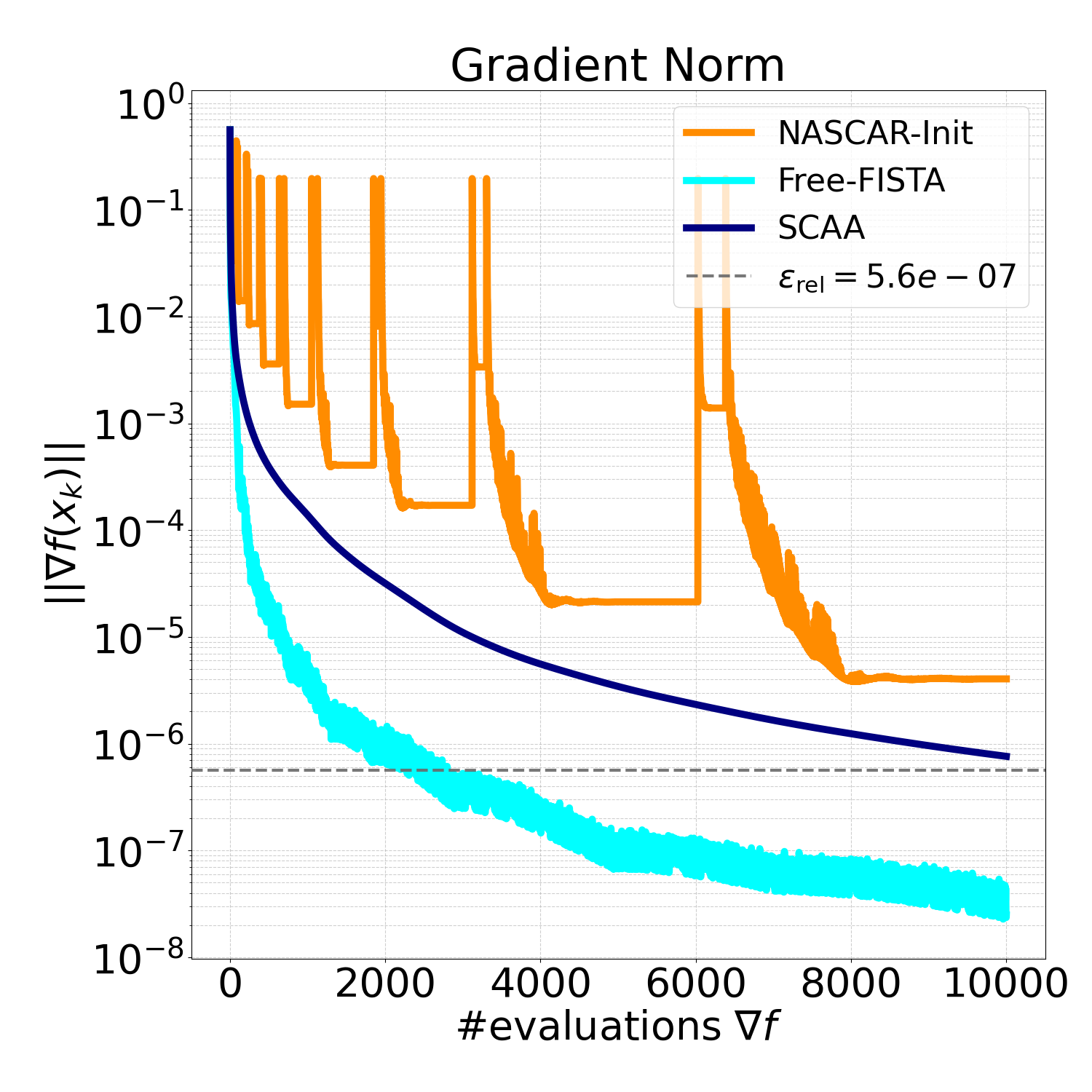}\hspace{0.4em}\panel{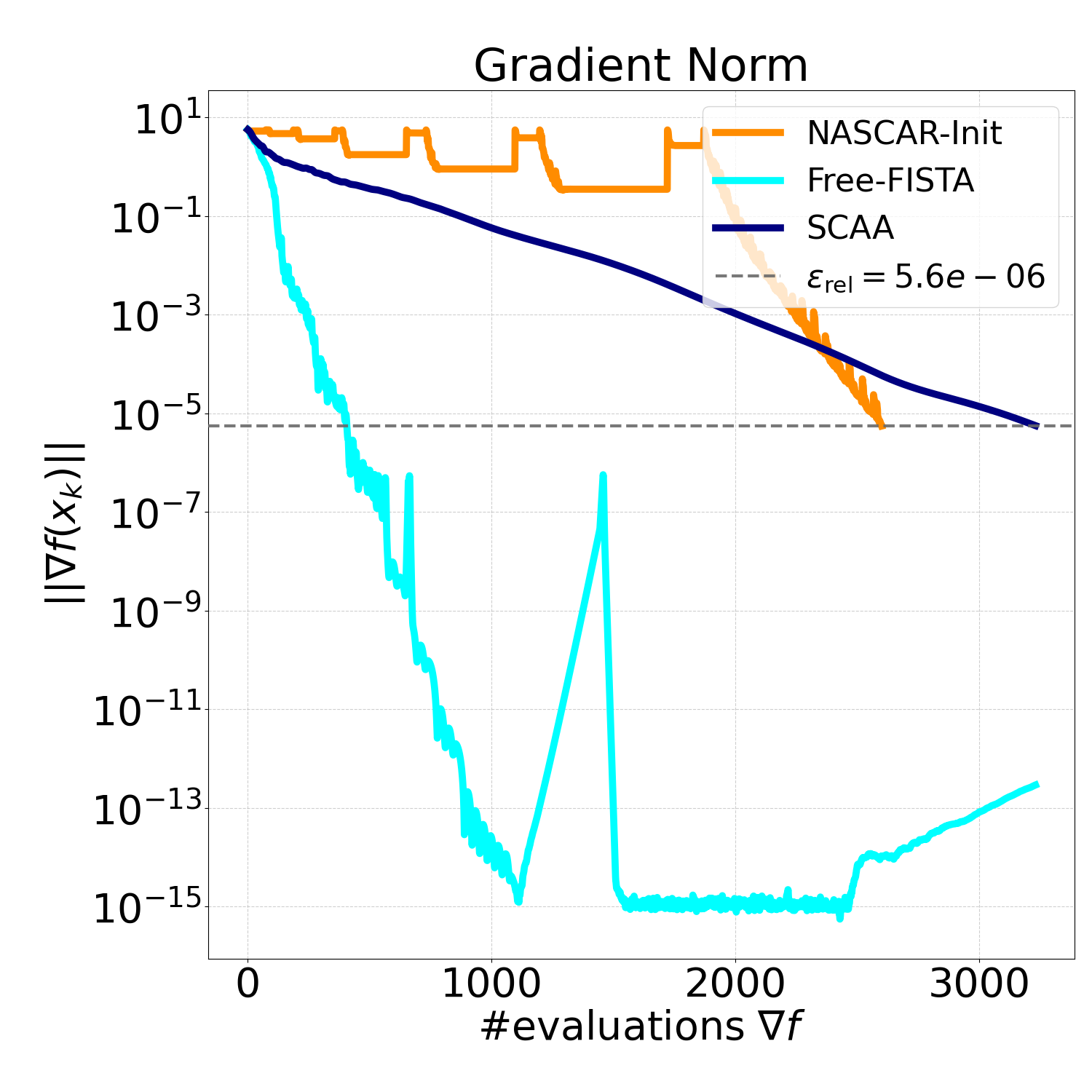}
		\caption{Comparison of single-loop algorithms (first and third rows) and restart algorithms (second and fourth rows) in the case of unknown $f^\star$ in \algname{}. Top two rows: strongly convex problems, bottom two rows: convex problems. Left: quadratic problem with log-spaced eigenvalues. Center: logistic regression on w8a. Right: log-sum-exp with $\rho=0.25$.}
		\label{fig:SC_6plot_fstar0}\label{fig:C_6plot_fstar0}
	\end{figure}

	In some optimization problems, $f^\star$ may not be known, which is a limitation of \algname{} (LYDIA also has this shortcoming). Yet, one often knows a lower-bound on $f^\star$.
	Indeed, for the least-squares and the logistic regression problems we consider, we know by design that $f^\star \geq 0$. Similarly, using the concavity of the logarithm and the centering of the rows of $A$,  one can show that, for LSE objectives, $f(x) \ge \rho \log(N) - \frac{1}{N}\sum_{i=1}^N b_i \ \forall x \in \R^n$.
	We finish by redoing some of the experiments but using the known lower-bound discussed above in place of $f^\star$ in \algname{} (and LYDIA).	
	On both strongly convex and merely convex examples (Figure~\ref{fig:SC_6plot_fstar0}), \algname{} remains competitive with the other methods. Its asymptotic behavior is again very similar to that of NAG-free, and it seems to outperform NAG-CP in most cases. So overall it does not seem to suffer from underestimating $f^\star$.

	\section{Conclusion}
	\algname{} is an adaptive version of Nesterov's method that achieves close-to-optimal rates in both convex and strongly convex settings without any knowledge of $\mu$. It is likely that the constants in the rates can be further optimized, but we believe that the core idea of the algorithm is of interest beyond this paper, as it handles the convex and strongly convex settings in a unified way. We stress again that these guarantees hold for the last iterate at every iteration, with constants uniform over the class of functions, and do not require a horizon or a precision fixed in advance (unlike some prior work).
	
	Some questions remain open, such as finding a version of \algname{} without requiring the optimal value $f^\star$, although our experiments show that replacing $f^\star$ with a lower bound on its value does not significantly affect the behavior of \algname{} in practice. Combining \algname{} with backtracking strategies on $L$ is left for future work. Finally, as for the constants, one may ask whether the $\log(k)^2$ factor can be removed in the convex case.
	
	\subsection*{Acknowledgment and AI disclosure statement}
	The idea for the algorithm came by taking inspiration from existing work, in particular~\cite{cavalcanti2025adaptive, freeFISTA} for the strongly convex case, but also~\cite{LYDIA_2026} which had a similar argument of ``either $\mu_k$ is right or $E_k$ is forced to decrease'', however theirs works only in the convex setting. 
	This led to a preliminary, human-found version of \algname{} that was not yet optimal.
	The authors then acknowledge the use of Anthropic's Claude Opus 5.5 model in the following ways. First, it was used to implement counter-examples to the not-yet-optimal aforementioned version of \algname{} using the PEPit package~\cite{pepit2024} and progressively refine the algorithm (notably adaptively enlarging the window $W_k$ in the speed test) until no counter-example was found by PEPit.
	The proof was then iteratively built by trial and error in a human-LLM interaction, both checking and refining the proofs, with some constants actually improved by LLMs. All the authors checked the proofs.
	We also report that Google's Gemini 4 Neon assisted in organizing and refactoring the code for the numerical experiments.
	
	\appendix
	\section{Proofs of technical lemmas}\label{app:proofs}
	This appendix contains the missing proofs of Lemmas~\ref{lemma1}, \ref{lemma2} and~\ref{lem:6}, which were deferred for the sake of readability.
	
	\subsection{Proof of Lemma~\ref{lemma1}}
	\begin{proof}[Proof of Lemma~\ref{lemma1}]
		\begin{enumerate}[label=\roman*)]
			\item Define $\phi_{\rho}(t)=\frac{1}{2} \big(1-\rho t^2 + \sqrt{(1-\rho t^2)^2 +4t^2}\big)$, so that $\tkp = \phi_{\qk}(t_k)$. $\phi_{\rho}(t)$ is the positive root of 
			\begin{equation}\label{pol}
				s^2 - (1-\rho t^2)s-t^2
			\end{equation}
			and $s^2 - (1-\rho t^2)s-t^2=0$ if and only if $s^2-s = t^2(1-\rho s)$
			
			\item First, $\pr(1/\sqrt{\rho}) = \frac{1}{2} \big(0+\sqrt{0+4/\rho}\,\big) = 1/\sqrt{\rho}$ so it is a fixed point of $\pr$ (if $\rho = 0$, then $1/\sqrt\rho = +\infty$ and the upper bound is trivial, so we assume $\rho > 0$).
			Moreover, $\pr$ is increasing on $[0, +\infty)$: with $b = 1 - \rho t^2$ and $S = \sqrt{b^2 + 4t^2}$, $\pr = \frac12(b + S)$, $b' = -2\rho t$ and $S' = \frac{bb' + 4t}{S} = \frac{4t - 2\rho tb}{S}$, so
			\[\pr'(t) = \frac12\bigg(-2\rho t + \frac{4t - 2\rho tb}{S}\bigg) = \frac{t}{S}\big(2 - \rho b - \rho S\big) .\]
			So $\pr'(t) \geq 0$ if and only if $2 - \rho b \geq \rho S$. Both sides are $\geq 0$ ($\rho b \leq \rho < 1$), so this is equivalent to $(2 - \rho b)^2 \geq \rho^2S^2 = \rho^2b^2 + 4\rho^2t^2$, i.e., $4 - 4\rho b - 4\rho^2t^2 \geq 0$, i.e., $4(1 - \rho) \geq 0$ since $b + \rho t^2 = 1$: true as $\rho < 1$. Then $t_1=1\leq 1/\sqrt{q_1}$ and $t_k \leq 1/ \sqrt{q_k}$ $\Rightarrow$ $\tkp = \phi_{\qk} (\tk) \leq \phi_{\qk}(1/\sqrt{\qk}) = 1/\sqrt{\qk} \leq 1/\sqrt{\qkp}$.
			
			Now we show that $\tk \leq \tkp$: we evaluate the polynomial (\ref{pol}) at $s=t$ and get $-(1-\rho t^2)t$ which is non-positive if $\rho t^2\leq 1$ (true for $\rho = q_k$, $t = t_k$, since $t_k \le 1/\sqrt{q_{k-1}} \le 1/\sqrt{q_k}$ by the induction above). So the positive root is for $s\geq t$ since at $t$ the polynomial is $\leq 0$. So $\tk \leq \tkp = \phi_{q_k} (t_k)$.
			
			Now we show that $\beta_k \in [0,1)$: we know that $1 \le \tk \leq \tkp$, then $0 \leq \tk - 1 < \tkp$, so $0 \leq (\tk-1)/\tkp <1$.
			
			Then, we have shown $\tkp \leq 1/\sqrt{\qk}$, giving $\tkp \sqrt{q_k} \leq 1$. So, $\tkp \qk \leq \sqrt{\qk}$ and $1-\tkp \qk \geq 1- \sqrt{\qk} \geq 0$ and the rest follows.
			
			\item The root $\pr (t)$ is the largest when $\rho t^2 = 0$ (so $1-\rho t^2 =1$):
			\[\dfrac{\partial}{\partial\rho } \pr (t) = \dfrac{1}{2}\bigg( -t^2+\dfrac{1}{2\sqrt{(1-\rho t^2)^2 + 4t^2}} 2 (1-\rho t^2)(-t^2) \bigg)=-\dfrac{t^2}{2}\bigg( 1+\dfrac{1-\rho t^2}{\sqrt{(1-\rho t^2)^2 + 4t^2}} \bigg)\]
			Then, for every fixed $t\geq 0$ such that $1-\rho t^2\geq 0$, we have that $\pr (t)$ is non-increasing w.r.t. $\rho$.
			Since $0 \leq \qk \leq 1/\tk^2$ by Lemma~\ref{lemma1}-\ref{lemma1_2}, then $\pr(\tk)$ is non-increasing on $[0,\qk]$ and we have
			\[\tkp = \phi_{\qk}(\tk) \leq \phi_0(\tk) = \dfrac{1}{2} \bigg(1+\sqrt{1+4\tk^2} \bigg) \leq \dfrac{1}{2} (1+\sqrt{1} + \sqrt{4\tk ^2}) = 1+ \tk .\]
			
			Now we look for a lower bound. From Lemma~\ref{lemma1}-\ref{lemma1_1} we have $s^2-s = t^2 (1-\rho s)$ and we take $s=\tkp = \tkp -t+t$ getting $(\tkp-t+t)^2 - (\tkp-t+t) = t^2(1-\rho (\tkp -t+t))$. We define $d=\tkp-t$ the quantity to bound from below:
			\begin{align*}
				&d^2 +t^2 +2dt -d-t = t^2-\rho t^2 (d+t) \iff d \, (2t+d-1+\rho t^2) = t(1-\rho t^2)\\
				\iff{}&d^2 +(2t-1+\rho t^2)d-t(1-\rho t^2) = 0 .
			\end{align*}
			Taking $t=\tk$ and $\rho=\qk$, we have $\Delta = (2\tk-1+\qk \tk^2)^2+4 \tk (1-\qk \tk ^2)\geq 0$ since $1-\qk \tk^2\geq 0 $ thanks to Lemma~\ref{lemma1}-\ref{lemma1_2}. From Lemma~\ref{lemma1}-\ref{lemma1_2} we have $d = \tkp-\tk \geq 0$, then
			\begin{align*}
				d &= \frac{-2 \tk +1-\qk \tk^2 + \sqrt{(2\tk -1+\qk \tk^2)^2+4 \tk (1-\qk \tk ^2)}}{2}\\
				&= \frac{1}{2} (1-\qk \tk^2) - \tk + \frac{1}{2}\sqrt{(2\tk-1+\qk \tk^2)^2+4 \tk (1-\qk \tk^2)}\\
				&= \frac{1}{2} (1-\qk \tk^2) - \tk + \frac{1}{2}\sqrt{4\tk ^2+(1-\qk \tk^2)^2} \geq \frac{1}{2} (1-\qk \tk^2) - \tk + \tk = \frac{1}{2} (1-\qk \tk^2) .
			\end{align*}
			
			\item We show by induction that $\tk \leq \tk^0$ for all $k$. We have $t_1 = t_1^0 = 1$ by definition of Algorithm~\ref{algDEF} and FISTA. Assume that $\tk \leq \tk^0$, then
			\[\tkp =\phi_{\qk}(\tk) \leq \phi_0 (\tk) \leq \phi_0(t_k^0) = \tkp^0,\]
			where the first inequality comes from the fact that $\pr(t)$ is non-increasing with respect to $\rho$ (see the proof of iii)), and the second inequality follows from the inductive hypothesis and the fact that $\phi_0$ is increasing.
		\end{enumerate}
	\end{proof}
	
	\subsection{Proof of Lemma~\ref{lemma2}}
	\begin{proof}[Proof of Lemma~\ref{lemma2}]
		Let $z = \big(1-\frac{1}{t}\big) \xk + \frac{1}{t} x^\star$ ($t\geq 1$), where we will take $t=\tkp$.
		We evaluate (\ref{CP_ineq}) in $x=z$, $\bar x = y_k$, $\hat x = x_{k+1}=y_k-\tau \nabla f(y_k)$
		\[
		f(x_{k+1}) + \frac{1}{2 \tau} \| z - x_{k+1} \|^2 \leq f ( z ) + \frac{1 - q'}{2 \tau} \| z - y_k \|^2 .
		\]
		We multiply by $t^2$
		\[
		t^2f(x_{k+1}) + \frac{1}{2 \tau} \| t( z - x_{k+1}) \|^2 \leq t^2f ( z ) + \frac{1 - q'}{2 \tau} \| t (z - y_k) \|^2
		\]
		and applying the definition of $z$ in the left hand side we have
		\begin{align*}
			t^2f(x_{k+1}) + \frac{1}{2 \tau} \Big\| t \Big( \Big(1-\frac{1}{t}\Big) \xk + \frac{1}{t} x^\star - x_{k+1}\Big) \Big\|^2 &\leq t^2f ( z ) + \frac{1 - q'}{2 \tau} \| t (z - y_k) \|^2 ,\\
			t^2f(x_{k+1}) + \frac{1}{2 \tau} \big\| (t-1) \xk + x^\star - t x_{k+1} \pm \xkp\big\|^2 &\leq t^2f ( z ) + \frac{1 - q'}{2 \tau} \| t (z - y_k) \|^2 ,
		\end{align*}
		and rearranging the terms we have
		\[
		t^2f(x_{k+1}) + \frac{1}{2 \tau} \big\| x^\star-\xkp + (1-t) (\xkp-\xk) \big\|^2 \leq t^2f ( z ) + \frac{1 - q'}{2 \tau} \| t (z - y_k) \|^2 .
		\]
		Hence, evaluating in $t= \tkp$ we get
		\begin{equation}\label{ineq_L}
			\mathcal{L}_{k+1} + \tkp^2 f^\star \leq \tkp^2f ( z ) + \frac{1 - q'}{2 \tau} \| \tkp (z - y_k) \|^2 \quad \text{ where } z = \Big(1-\frac{1}{\tkp}\Big) \xk + \frac{1}{\tkp} x^\star .
		\end{equation}
		Now, looking at the right hand side, since $f - \frac{\mu'}2\|\cdot\|^2$ is convex, we have
		\[
		f(z) = f \Big( \frac{\tkp-1}{\tkp} x_k+ \frac{1}{\tkp}x^\star \Big) \leq \frac{\tkp-1}{\tkp} f(x_k) + \frac{1}{\tkp} f^\star - \frac{\mu'}2\frac1{\tkp}\Big(1 - \frac1{\tkp}\Big)\|x_k - x^\star\|^2,
		\]
		thus
		\[
		\tkp^2 f(z) \leq \tkp (\tkp-1) f(x_k) + \tkp f^\star - (\tkp - 1)q'\frac1{2\tau}\|x_k - x^\star\|^2
		\]
		and applying this in (\ref{ineq_L}) we have
		\[
		\mathcal{L}_{k+1} + \tkp^2 f^\star \leq \tkp (\tkp-1) f(x_k) + \tkp f^\star - (\tkp - 1)q'\frac1{2\tau}\|x_k - x^\star\|^2 + \frac{1 - q'}{2 \tau} \| \tkp (z - y_k) \|^2 .
		\]
		Subtracting $\tkp^2 f^\star$ on both sides we get
		\begin{equation}\label{eq::usualCPconvex}
			\mathcal{L}_{k+1} \leq \tkp (\tkp-1) (f(x_k)-f^\star) - (\tkp - 1)q'\frac1{2\tau}\|x_k - x^\star\|^2 + \frac{1 - q'}{2 \tau} \| \tkp (z - y_k) \|^2 .
		\end{equation}
		According to Lemma~\ref{lemma1}-\ref{lemma1_1}, $\tkp$ is chosen so that $\tkp(\tkp-1) = \tk^2(1-\qk \tkp)$ and $\tk^2 (1-\qk \tkp) \leq (1 - q')\sk \tk^2$ thanks to Lemma~\ref{lemma1}-\ref{lemma1_2} (since $\frac{1 - q'}{1 - \qk} \ge 1$ as $q' \le \qk$), so
		\begin{equation}\label{last_ineq}
			\mathcal{L}_{k+1} \leq (1 - q')\sk \tk^2 (f(x_k)-f^\star) - (\tkp - 1)q'\frac1{2\tau}\|x_k - x^\star\|^2 + \frac{1 - q'}{2 \tau} \| \tkp (z - y_k) \|^2 .
		\end{equation}
		Now we need to control the last term
		\[
		\tkp (z - y_k) = x^\star-\xk + \tkp (\xk-y_k) = x^\star - \xk - \tkp \beta_k (\xk-\xkm)
		\]
		and from the definition of $\beta_k$ we get $\tkp \beta_k = \sk (\tk -1 )$,
		so
		\begin{align*}
			\tkp (z-y_k) &= x^\star-\xk -\sk (\tk-1) (\xk-\xkm)\\
			& = \sk (x^\star - \xk - (\tk-1)(\xk-\xkm)) + (1-\sk) (x^\star - \xk)
		\end{align*}
		So $\| \tkp (z-y_k) \|^2 = \| \sk (x^\star - \xk - (\tk-1)(\xk-\xkm)) + (1-\sk) (x^\star - \xk)\|^2$ and by the convexity of $\|\cdot \|^2$ we get 
		\[
		\| \tkp (z-y_k) \|^2 \leq \sk \| x^\star - \xk - (\tk-1)(\xk-\xkm) \|^2 + (1-\sk)\| x^\star - \xk\|^2 .
		\]
		Thus, (\ref{last_ineq}) becomes
		\begin{align*}
			\mathcal{L}_{k+1} 
			&\leq (1 - q')\sk \tk^2
			(f(x_k)-f^\star) - (\tkp - 1)q'\frac1{2\tau}\|x_k - x^\star\|^2 \\
			&\quad + \frac{1 - q'}{2 \tau} \Big( \sk \| x^\star - \xk - (\tk-1)(\xk-\xkm) \|^2 + (1-\sk)\| x^\star - \xk\|^2 \Big) \\
			&=(1 - q')\sk \Big( \tk^2
			(f(x_k)-f^\star) 
			+ \frac{1}{2 \tau} \| x^\star - \xk - (\tk-1)(\xk-\xkm) \|^2 \Big) \\
			&\quad + \big((1 - q')(1-\sk) - (\tkp - 1)q'\big)\frac1{2\tau}\|x_k - x^\star\|^2 \\
			& = (1 - q')\sk \mathcal{L}_k + \frac{(\tkp - 1)(\qk - q')}{1 - \qk}\frac1{2\tau}\|x_k - x^\star\|^2,
		\end{align*}
		using $1 - \sk = \frac{(\tkp - 1)\qk}{1 - \qk}$, so that $(1 - q')(1 - \sk) - (\tkp - 1)q' = (\tkp - 1)\frac{(1 - q')\qk - (1 - \qk)q'}{1 - \qk} = \frac{(\tkp - 1)(\qk - q')}{1 - \qk}$. With $q' = 0$ this is the inequality stated above.
		
	\end{proof}
	
	Up to \eqref{eq::usualCPconvex} the computations are just the usual Chambolle--Pock analysis for the convex case (with modulus $\mu'$). What comes after is new: $q_k > 0$ enters $t_{k+1}$ and $\beta_k$ without strong convexity to compensate it. This is handled with $\sigma_k \in [0,1]$, which uses that $(\mu_k)_{k\in\N}$ is non-increasing (Lemma~\ref{lemma1}-\ref{lemma1_2}).
	
	\subsection{Proof of Lemma~\ref{lem:6}}
	\begin{proof}[Proof of Lemma~\ref{lem:6}]
		
		Let $F=F_k$ denote the number of decreases of $\mu_j$ before iteration $k$.
		By construction of the algorithm (\ref{prop2}), whenever $\mu_j$ decreases, its new value is at most its previous
		value divided by $\gamma$. Therefore, $q_k \leq q_1/\gamma^F$, which implies $\gamma^{F_k} \leq q_1/q_k$.
		We now establish the energy estimate.
		Let $1=k_c^{(0)}<k_c^{(1)}<\cdots<k_c^{(F)}\leq k$ be the starting indices of the successive intervals on which
		$\mu_j$ remains constant.
		Thus, for each $i\in\{0,\ldots,F-1\}$, $\mu_j$ is constant on the interval $[k_c^{(i)},k_c^{(i+1)}-1]$, and it is constant on the last interval $[k_c^{(F)}, k]$.
		Denote by ${W_{k_c^{(i)}}}$ the corresponding window length (the value $\lceil a/\sqrt{q_j}\,\rceil$ used at every iteration $j$ of that interval, not the length of the interval).
		
		Since $(q_j)$ is non-increasing, the window lengths are
		non-decreasing. In particular, ${W_{k_c^{(i)}}}\leq W_k$ for $i=0,\ldots,F$.
		Applying Lemma~\ref{lem:5} to each interval (at $k_c^{(i+1)} - 1$, whose last change is $k_c^{(i)}$, and at $k$ for the last interval) gives
		\[
		E_{k_c^{(i+1)}-1} \leq 2^{-\big((k_c^{(i+1)}-1-k_c^{(i)})/W_{k_c^{(i)}}-2\big)} E_{k_c^{(i)}} \quad \text{for all } i \in \{0, \dots, F-1\}
		\]
		while
		\[
		E_k\le 2^{-\big((k-k_c^{(F)})/W_{k_c^{(F)}}-2\big)} E_{k_c^{(F)}},
		\]
		where the exponents may be negative on short intervals (the inequalities still hold).
		Moreover, by Lemma~\ref{lem:4}, the sequence $(E_j)$ is
		non-increasing. Hence, for every $i \in \{0, \dots, F-1\}$, $E_{k_c^{(i+1)}} \leq E_{k_c^{(i+1)}-1}$.
		Combining these inequalities over all the intervals (all $E_j \ge 0$), we obtain
		\[
		E_k \le 2^{-\big((k-k_c^{(F)})/W_{k_c^{(F)}}-2\big)} E_{k_c^{(F)}}
		\leq 2^{-\big((k-k_c^{(F)})/W_{k_c^{(F)}}-2\big) - \sum_{i=0}^{F-1} \big((k_c^{(i+1)}-1-k_c^{(i)})/W_{k_c^{(i)}}-2\big)} E_1.
		\]
		Since $W_{k_c^{(i)}}\leq W_{k_c^{(F)}}$, we have
		\[
		\sum_{i=0}^{F-1} \Big( \frac{k_c^{(i+1)}-1-k_c^{(i)}}{W_{k_c^{(i)}}}-2 \Big)
		\geq \frac{1}{W_{k_c^{(F)}}} \sum_{i=0}^{F-1}(k_c^{(i+1)}-1-k_c^{(i)}) -2F
		= \frac{k_c^{(F)}-k_c^{(0)}-F}{W_{k_c^{(F)}}}-2F
		\]
		and, since $k_c^{(0)}=1$, we have
		\begin{align*}
			&\Big(\frac{k-k_c^{(F)}}{W_{k_c^{(F)}}}-2\Big) + \sum_{i=0}^{F-1} \Big( \frac{k_c^{(i+1)}-1-k_c^{(i)}}{W_{k_c^{(i)}}}-2 \Big)
			\geq \Big(\frac{k-k_c^{(F)}}{W_{k_c^{(F)}}}-2\Big) + \frac{k_c^{(F)}-k_c^{(0)}-F}{W_{k_c^{(F)}}}-2F \\
			&\qquad = \frac{k-k_c^{(0)}-F}{W_{k_c^{(F)}}}-2F -2 = \frac{k-1-F}{W_{k_c^{(F)}}}-2F -2
			\geq \frac{k-1}{W_{k_c^{(F)}}}-3F-2,
		\end{align*}
		where the last inequality follows from $W_k\geq 1$ for all $k$, and $W_{k_c^{(F)}} = W_k$ since the window is constant on the last interval.
		Consequently,
		\[
		E_k \leq 2^{-((k-1)/W_k-3F_k-2)}E_1.
		\]
		\emph{Proof of \eqref{eq:lem6_sharp}.} We start again from the bounds on each interval obtained above, but we now compare every window for an arbitrary $W'\geq W_k$ instead of $W_k$. 
		Let $i \in \{0, \dots, F-1\}$. Since $(E_j)$ is non-increasing (Lemma~\ref{lem:4}), we also have $E_{k_c^{(i+1)}-1} \le E_{k_c^{(i)}}$, so the bound from Lemma~\ref{lem:5} on the $i$-th interval can be written
		\[
		E_{k_c^{(i+1)}-1} \leq 2^{-\max\big(0,\ (k_c^{(i+1)}-1-k_c^{(i)})/W_{k_c^{(i)}}-2\big)} E_{k_c^{(i)}} .
		\]
		We now show that
		\[
		\max\Big(0,\ \frac{k_c^{(i+1)}-1-k_c^{(i)}}{W_{k_c^{(i)}}}-2\Big) \geq \frac{k_c^{(i+1)}-1-k_c^{(i)}-2W_{k_c^{(i)}}}{W'} .
		\]
		If $k_c^{(i+1)}-1-k_c^{(i)} \geq 2W_{k_c^{(i)}}$, the numerator on the right is non-negative, and the denominator $W'$ is larger than $W_{k_c^{(i)}}$, since $W_{k_c^{(i)}} \le W_k \le W'$. Otherwise the right-hand side is negative, so it is smaller than $0$. The same holds on the last interval, with $k$ in place of $k_c^{(i+1)}-1$. Combining the intervals as above, and since their lengths add up to $k-1-F$, we obtain
		\[
		E_k \leq 2^{-\big(k-1-F-2\sum_{i=0}^{F}W_{k_c^{(i)}}\big)/W'} E_1 .
		\]
		It remains to bound the sum of the windows. By (\ref{prop2}), $\mu_j$ is divided by at least $\gamma$ at each change, so going back from the last interval, $q_{k_c^{(F-j)}} \geq \gamma^j q_k$ for $j = 0, \dots, F$. Since $W_{k_c^{(F-j)}} = \lceil a/\sqrt{q_{k_c^{(F-j)}}}\,\rceil \leq a\gamma^{-j/2}/\sqrt{q_k} + 1$, summing over the $F+1$ intervals gives
		\[
		\sum_{i=0}^{F} W_{k_c^{(i)}} \leq \frac{a}{\sqrt{q_k}}\sum_{j\geq0}\gamma^{-j/2} + F + 1 = \theta\,\frac{a}{\sqrt{q_k}} + F + 1 \leq \theta W' + F + 1,
		\]
		where the last inequality uses $a/\sqrt{q_k} \leq W_k \leq W'$. Therefore
		\[
		\frac{k-1-F-2\sum_{i=0}^{F}W_{k_c^{(i)}}}{W'} \geq \frac{k-1-F-2\theta W'-2F-2}{W'} = \frac{k-3-3F}{W'} - 2\theta,
		\]
		which gives \eqref{eq:lem6_sharp}.
		This completes the proof.
		
	\end{proof}

	\section{Details on the Numerical Experiments}\label{app:numerical_results}
	We first fully specify the distributions of eigenvalues considered in the experiments of Section~\ref{sec:numerics}, and then present additional results.
	\subsection{Eigenvalue distributions for quadratic problems}\label{app:numerical_results_eigs}
	\begin{enumerate}
		\item Uniform random distribution:
		the interior eigenvalues are independent and identically distributed (i.i.d.) uniformly over the interval $[\mu, L]$:
		
		\[\lambda_i \sim \mathcal{U}(\mu, L) \quad \forall i \in \{2, \dots, n-1\}\]
		
		\item Chebyshev nodes: the eigenvalues are mapped to the extrema of the Chebyshev polynomials of the first kind adapted to the interval $[\mu, L]$
		
		\[\lambda_i = \frac{L + \mu}{2} + \frac{L - \mu}{2} \cos\left(\frac{(i-1)\pi}{n-1}\right) \quad \forall i \in \{1, \dots, n\}\]
		
		\item Marchenko--Pastur distribution:
		the interior eigenvalues are sampled from a discretized Marchenko--Pastur law with parameter $c_{\mathrm{mp}} = 0.5$. Let $a_{\mathrm{mp}} = (1 - \sqrt{c_{\mathrm{mp}}})^2$ and $b_{\mathrm{mp}} = (1 + \sqrt{c_{\mathrm{mp}}})^2$. The probability density function on $[a_{\mathrm{mp}}, b_{\mathrm{mp}}]$ is
		\[p(s) = \frac{\sqrt{(b_{\mathrm{mp}} - s)(s - a_{\mathrm{mp}})}}{2\pi c_{\mathrm{mp}} s} \, ,\]
		discretized over $100n$ equispaced grid points and normalized. Samples
		$s_i$ ($i = 2, \dots, n-1$) 
		are drawn with replacement from the discretized distribution  and affinely mapped to $[\mu, L]$ via
		\[
		\lambda_i = \mu + \frac{L - \mu}{b_{\mathrm{mp}} - a_{\mathrm{mp}}}(s_i - a_{\mathrm{mp}}) \quad \forall i \in \{2, \dots, n-1\}.
		\]
		
		\item Log-spaced eigenvalues:
		the eigenvalues follow a decreasing geometric progression (logarithmic spacing), clustering near $\mu$
		
		\[
		\lambda_i = \mu \left(\frac{L}{\mu}\right)^{\frac{n-i}{n-1}} \quad \forall i \in \{1, \dots, n\}.
		\]

		\item Bimodal distribution:
		the eigenvalues are separated into two distinct clusters with a central spectral gap
		
		\begin{equation*}
			\lambda_i \sim \begin{cases}
				\mathcal{U}(L - 0.2(L-\mu), L) \quad \forall i \in \{2, \dots, \lfloor n/2 \rfloor\}\\
				\mathcal{U}(\mu, \mu + 0.2(L-\mu)) \quad \forall i \in \{\lfloor n/2 \rfloor+1, \dots, n-1\}
			\end{cases}
		\end{equation*}
		
		\item Isolated minimum  eigenvalue:
		the spectrum consists of a single isolated minimum eigenvalue $\lambda_n = \mu$, while $\lambda_1=L$ and the remaining $n-2$ eigenvalues are uniformly distributed within the top $5\%$ of the spectrum bound
		
		\[\lambda_i \sim \mathcal{U}(0.95L, L) \quad \forall i \in \{2, \dots, n-1\}\]
		
		\item Extreme bimodal distribution:
		half of the interior eigenvalues are close to $L$ and half are close to $\mu$, subject to an i.i.d. additive perturbation $\epsilon_i \sim \mathcal{N}(0, (\mu \cdot 10^{-5})^2)$
		
		\begin{equation*}
			\lambda_i = \begin{cases}
				L - |\epsilon_i| \quad \forall i \in \{2, \dots, \lfloor n/2 \rfloor\}\\
				\mu + |\epsilon_i| \quad \forall i \in \{\lfloor n/2 \rfloor + 1, \dots, n-1\}
			\end{cases}
		\end{equation*}
		
	\end{enumerate}

	\begin{figure}[t]
		\centering
		\includegraphics[width=0.49\linewidth]{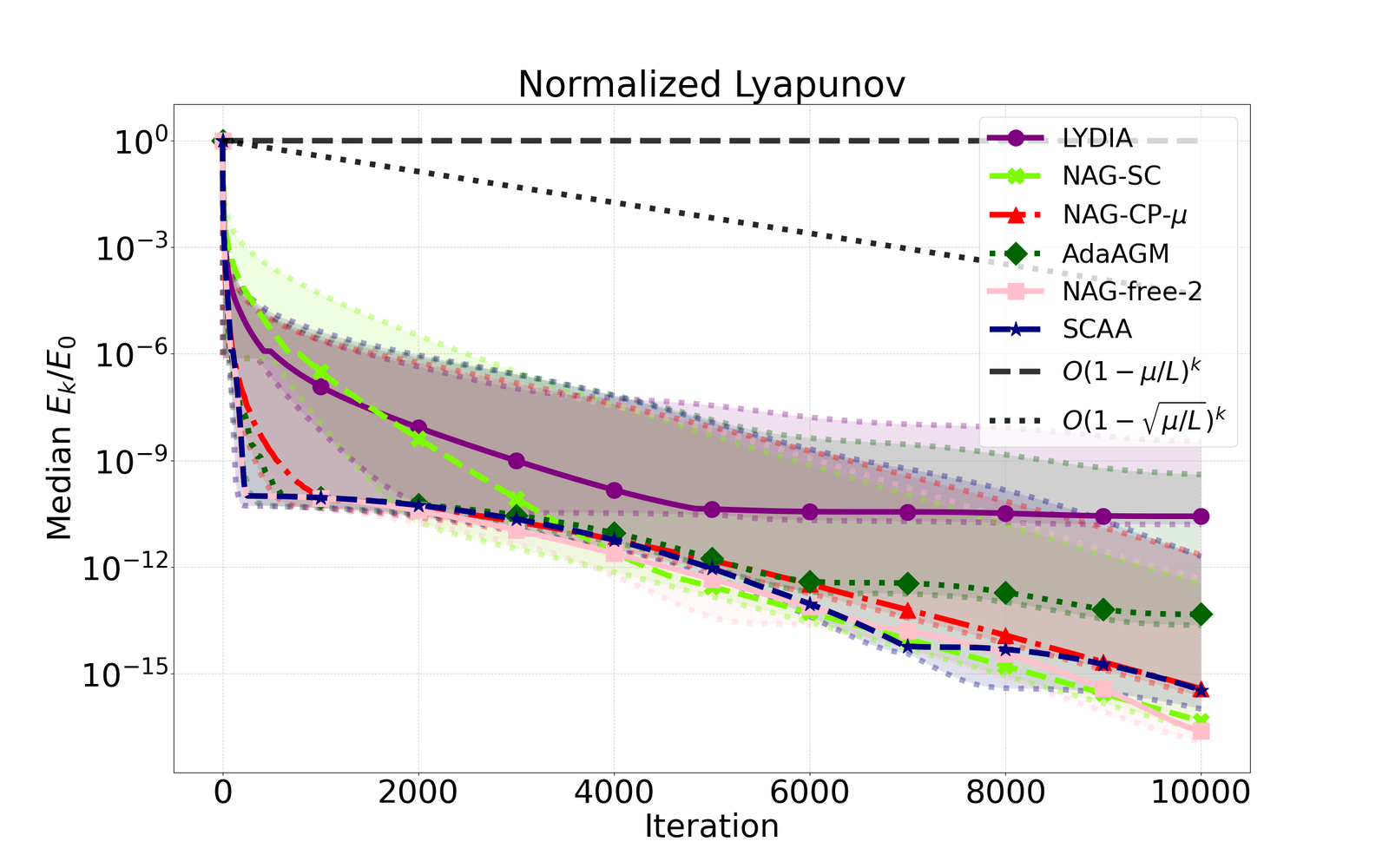}\hfill
		\includegraphics[width=0.49\linewidth]{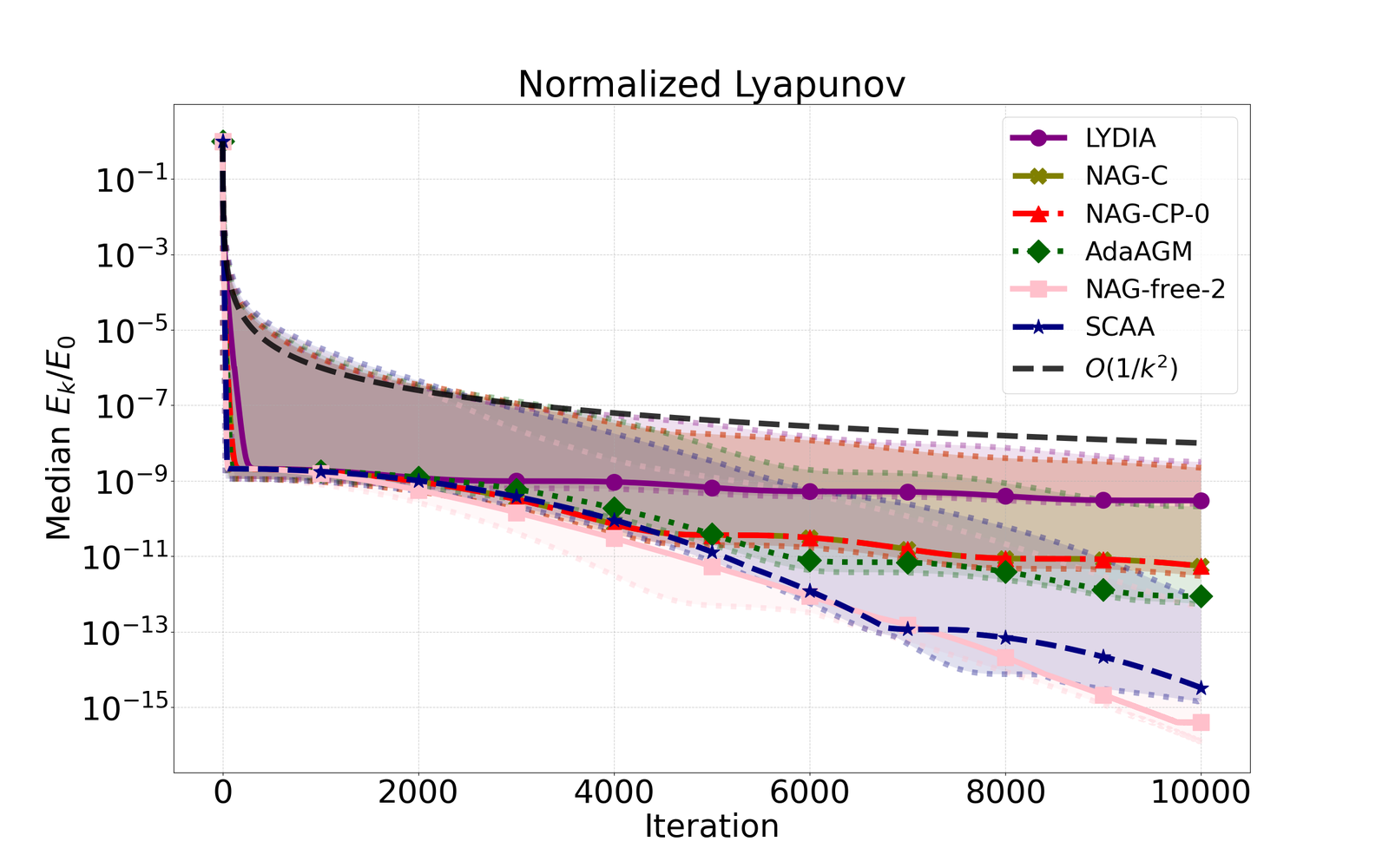}
		\caption{Evolution of the normalized Lyapunov function over iterations. Comparison between the single-loop methods on strongly convex (left) and convex (right) quadratic problems. Solid curves: median value across seven quadratic problems (one per eigenvalue distribution considered). Shaded areas: gap between 10\% and 90\% quantiles.}
		\label{fig:Median_SC}\label{fig:Median_C}
	\end{figure}
	
	\subsection{Additional experimental results}\label{app:numerical_results_plots}
\begin{figure}[p]
		\centering
		\rowlabel{Quadratic\\ Chebyshev nodes}\panel{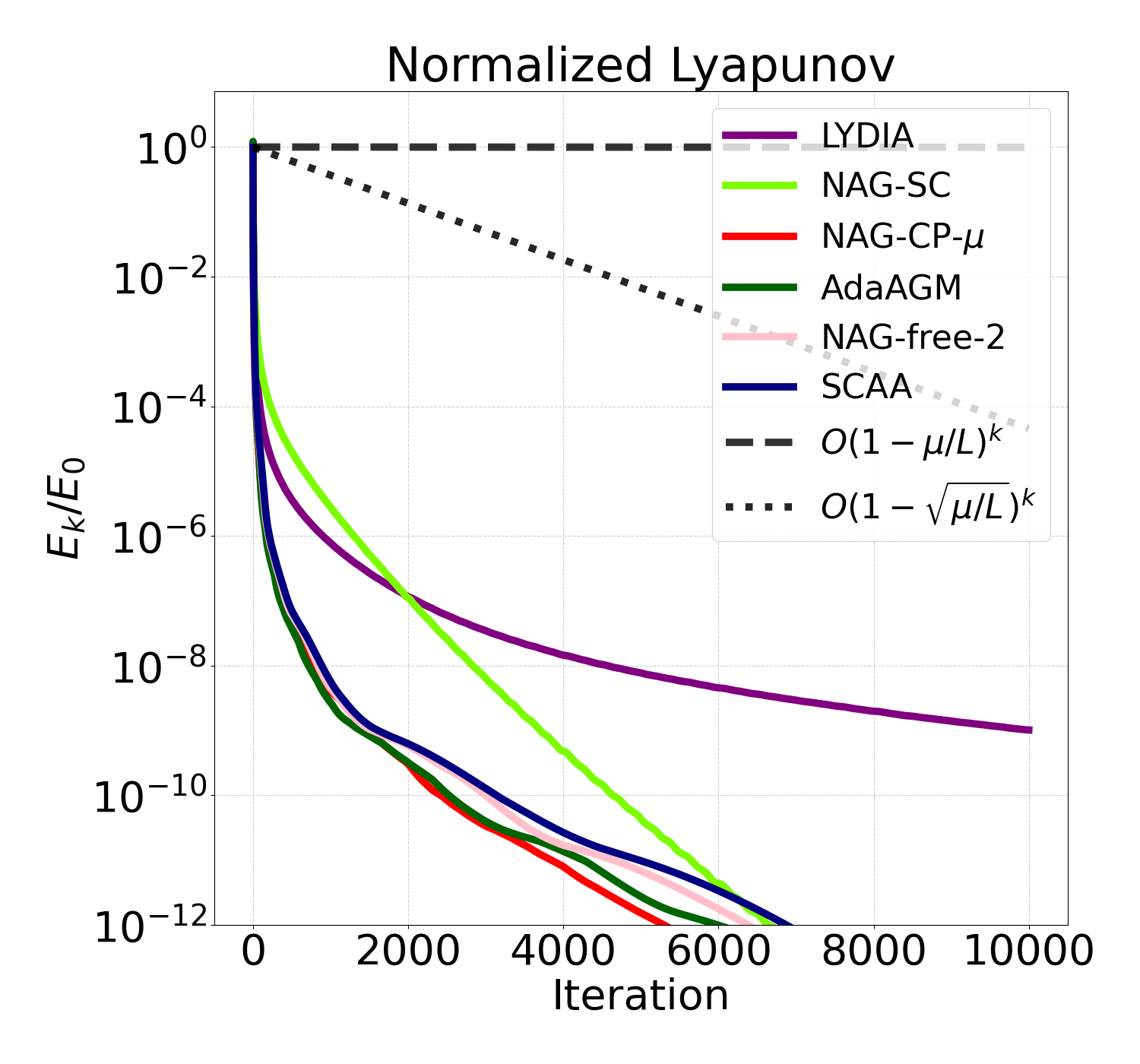}\hspace{0.4em}\panel{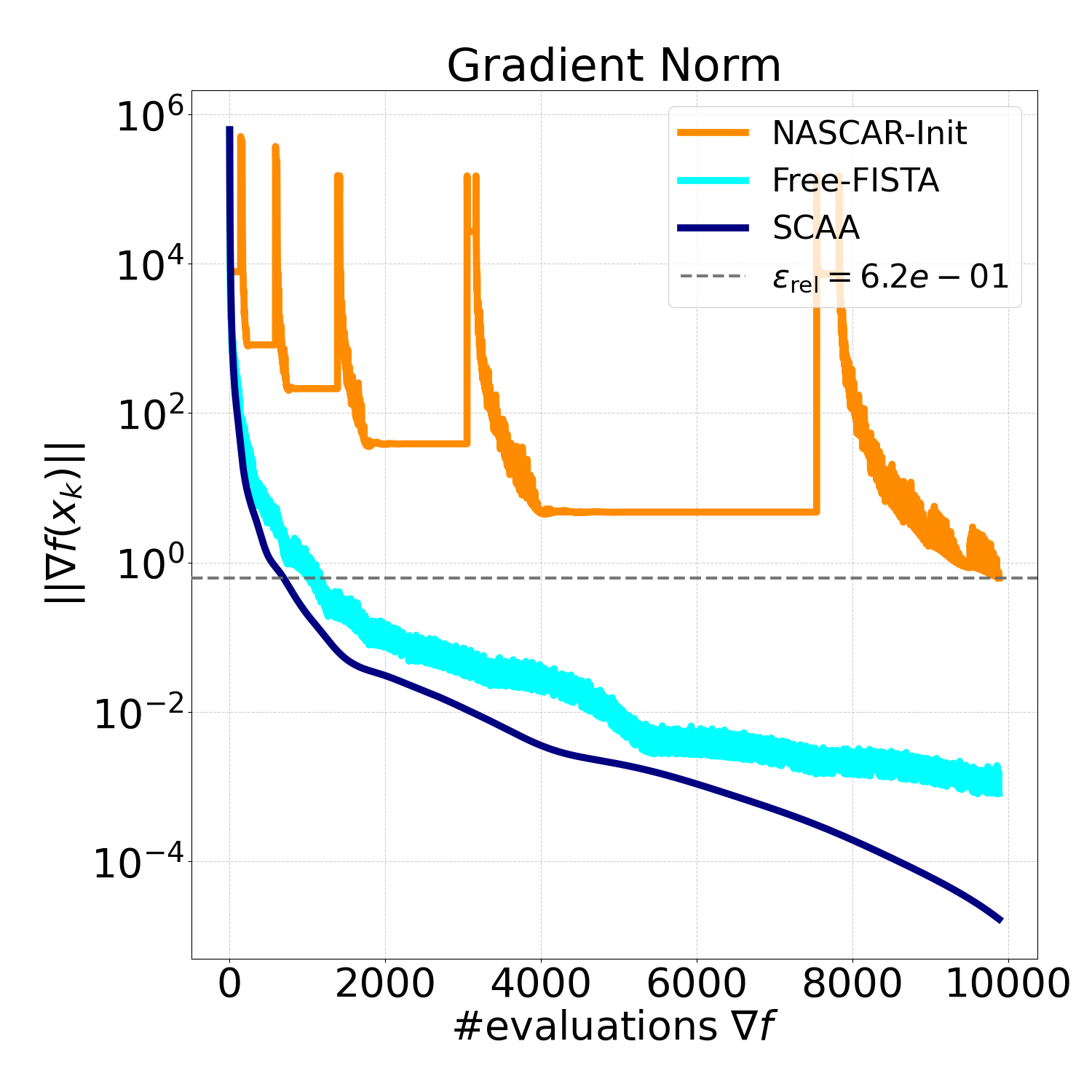}\hspace{0.4em}\panel{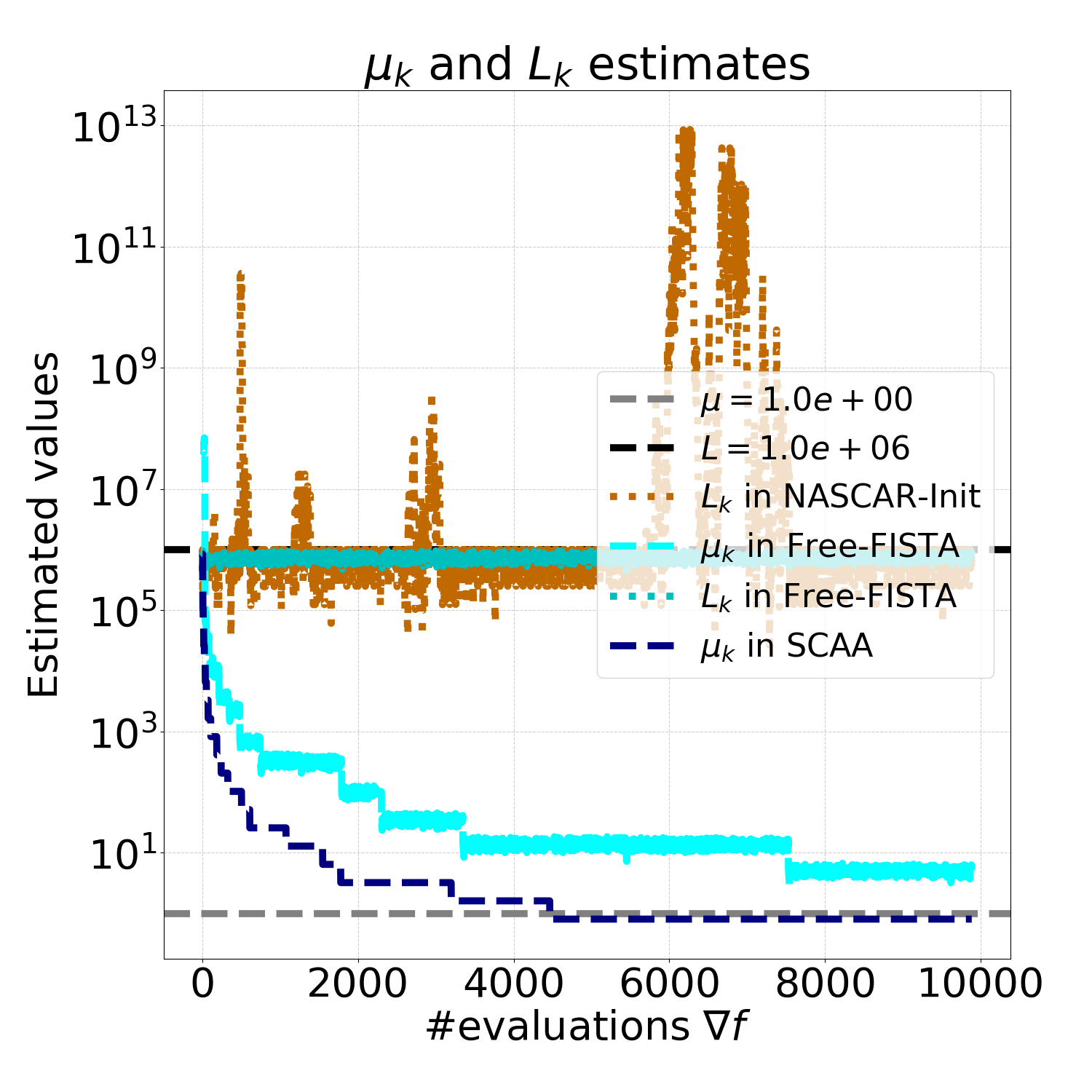}\\[1ex]
		\rowlabel{Quadratic\\ Marchenko--Pastur}\panel{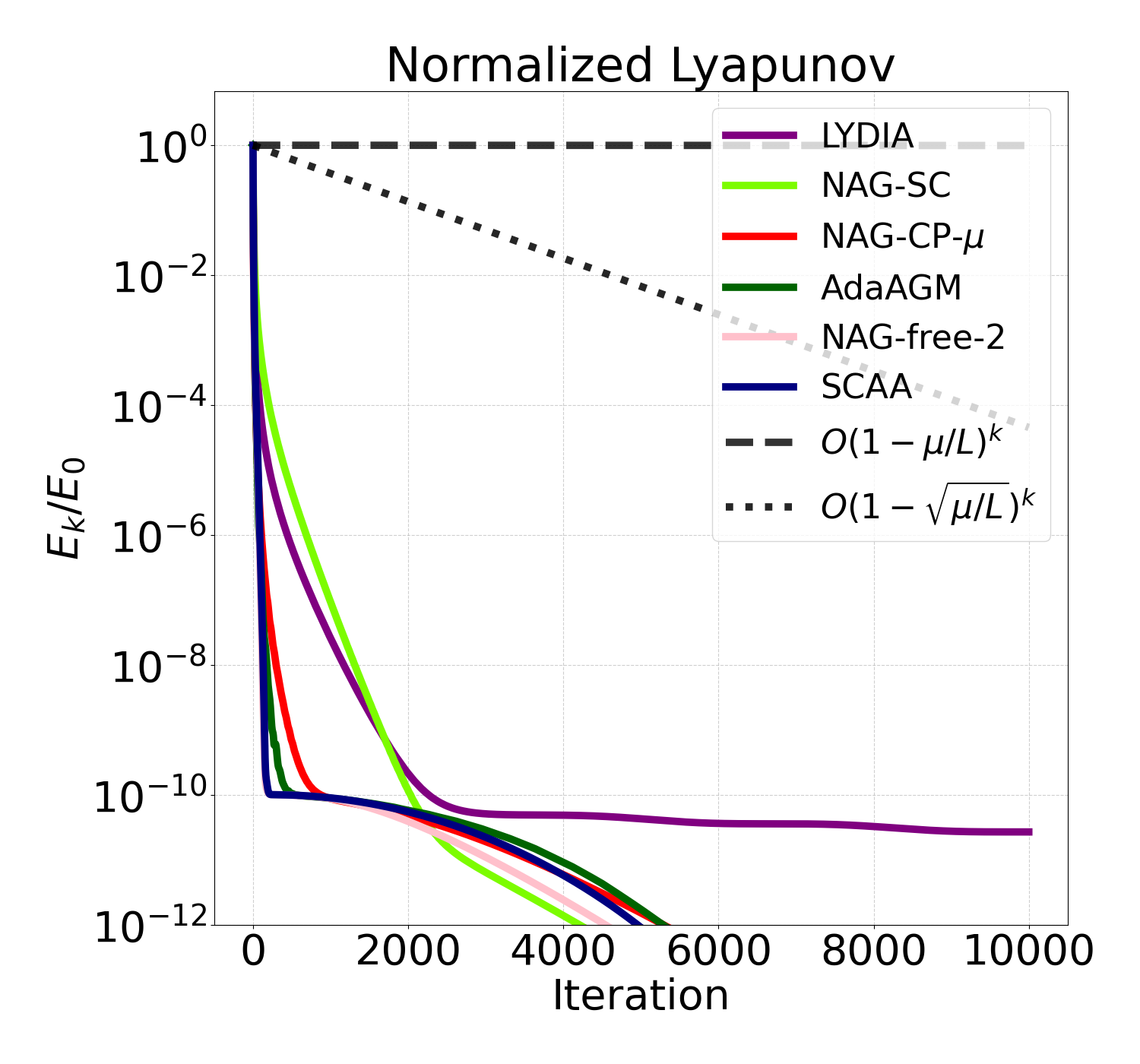}\hspace{0.4em}\panel{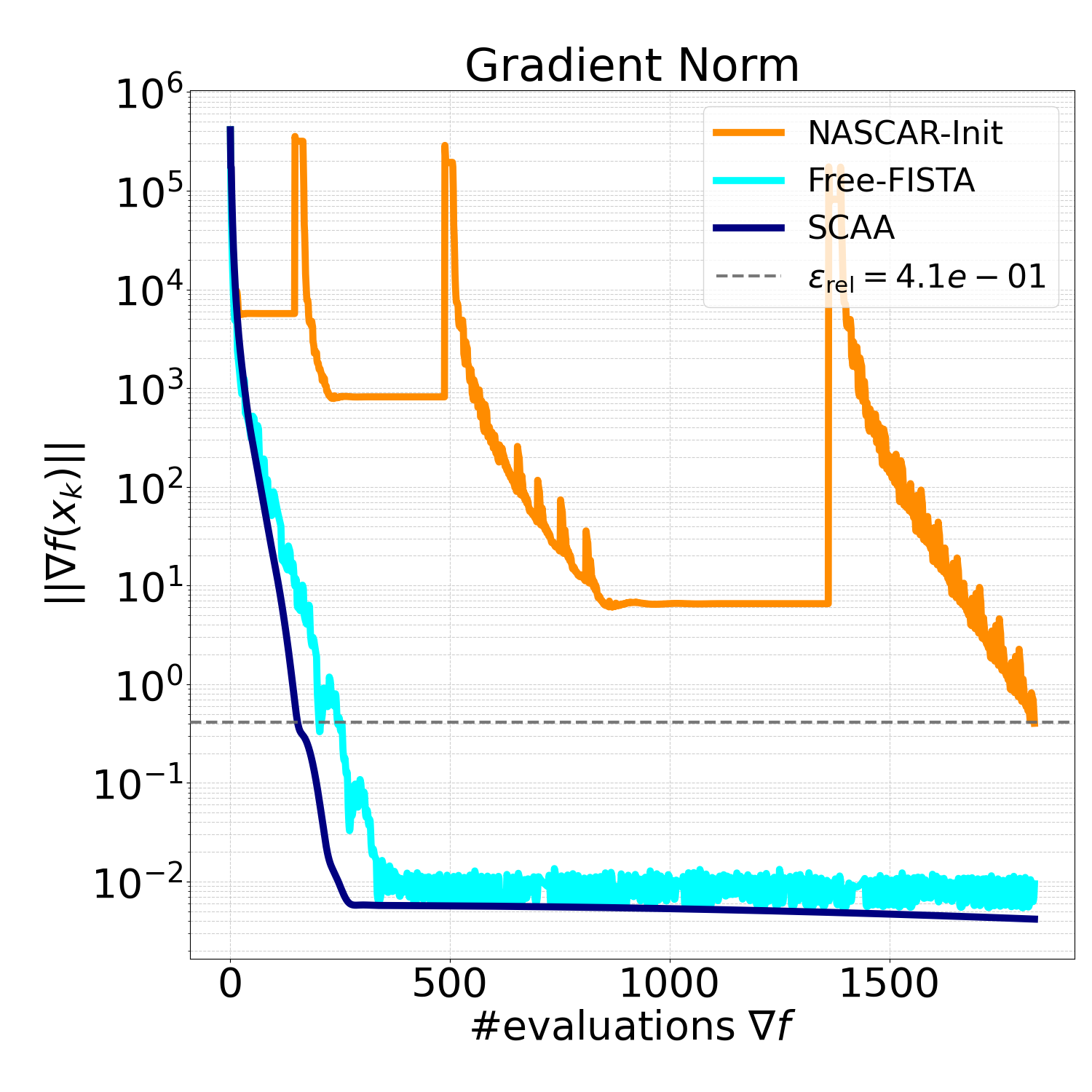}\hspace{0.4em}\panel{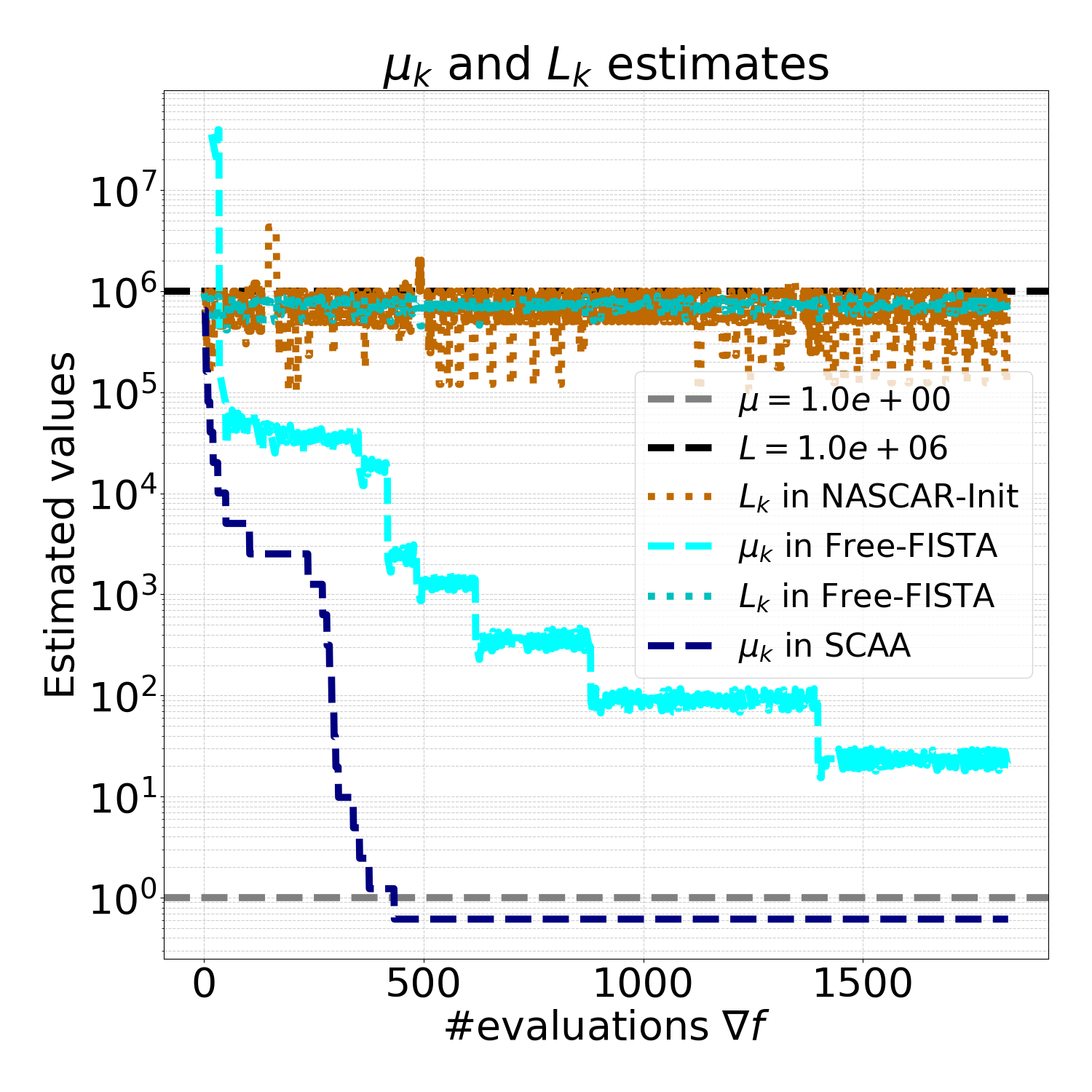}\\[1ex]
		\rowlabel{Quadratic\\ Bimodal}\panel{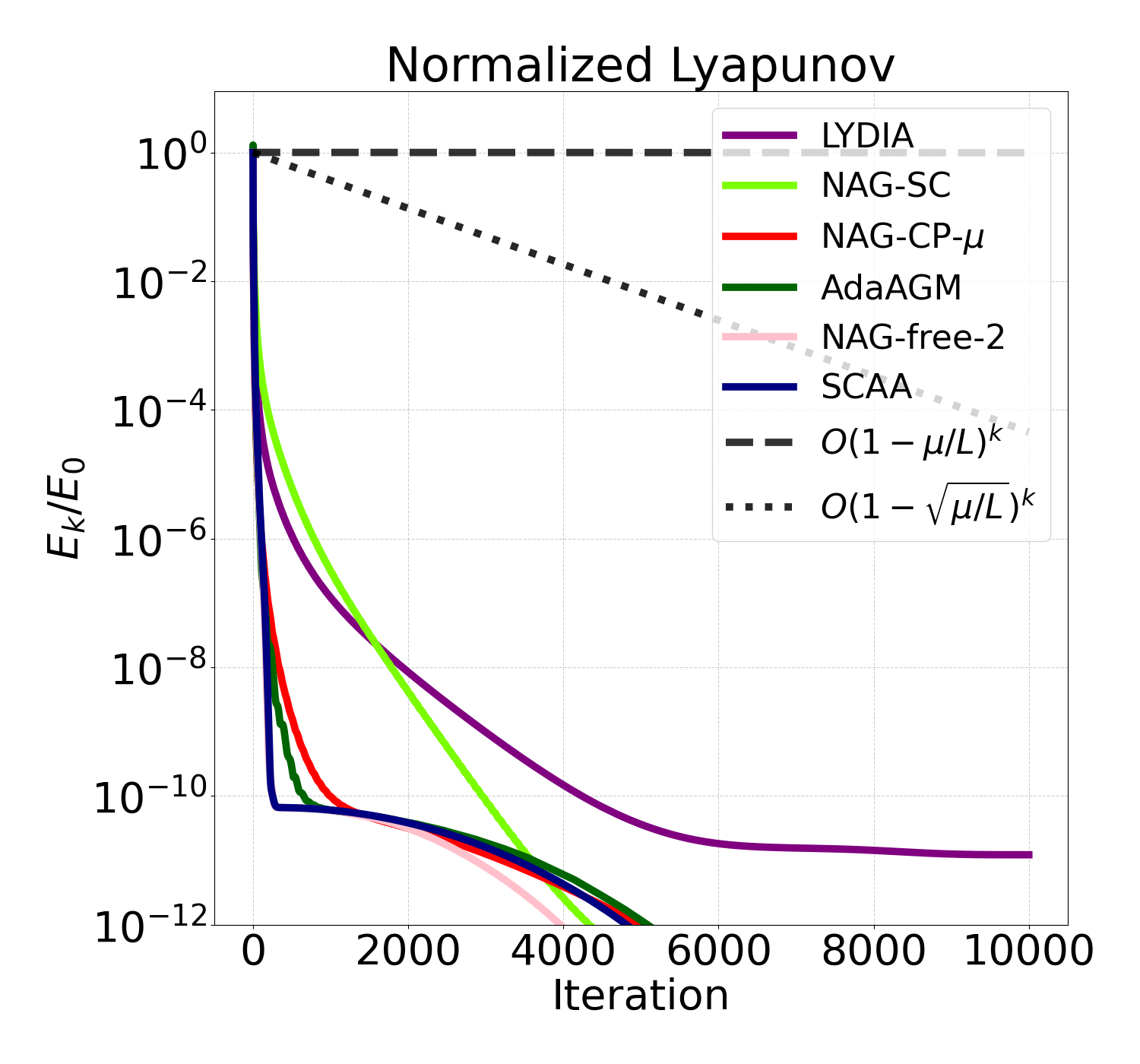}\hspace{0.4em}\panel{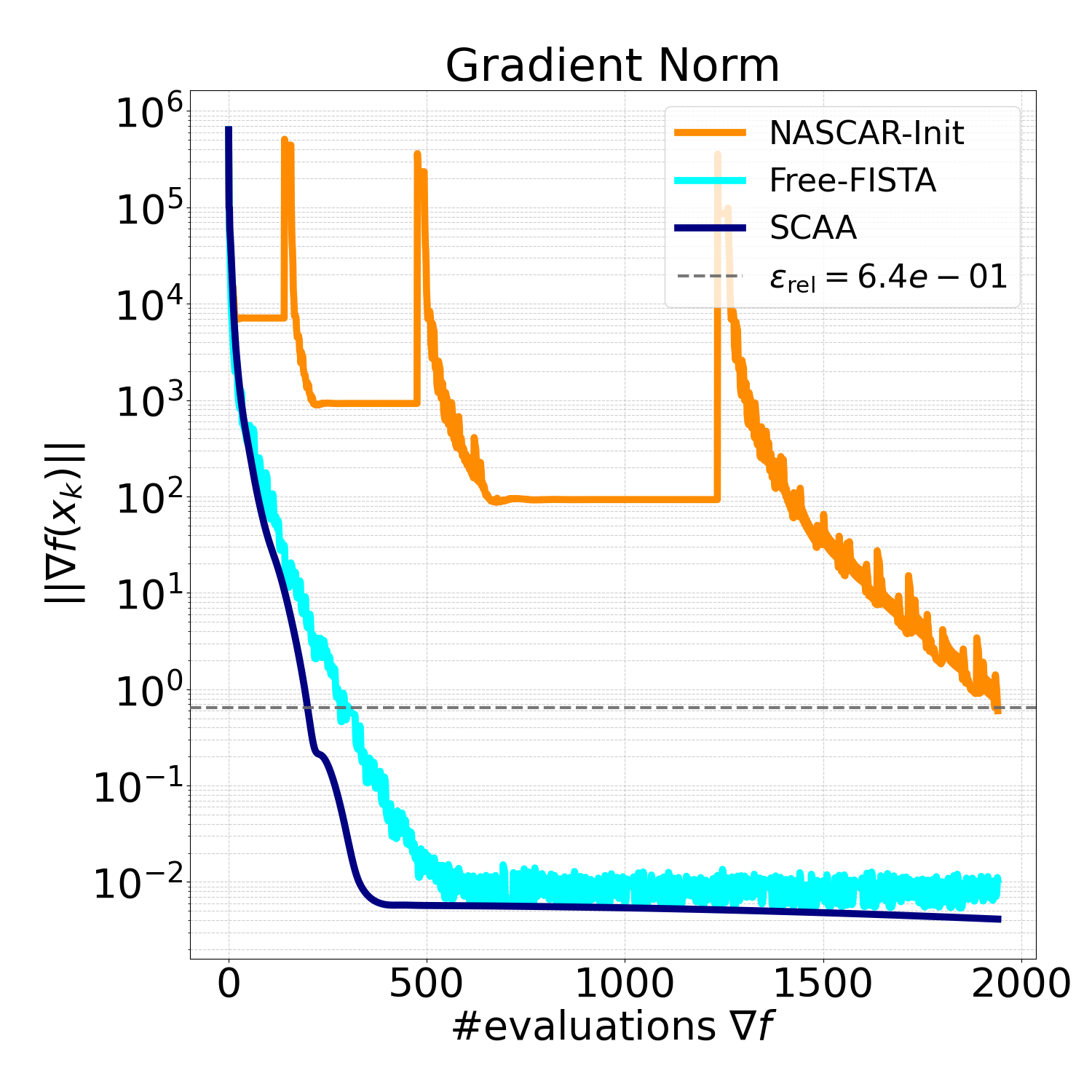}\hspace{0.4em}\panel{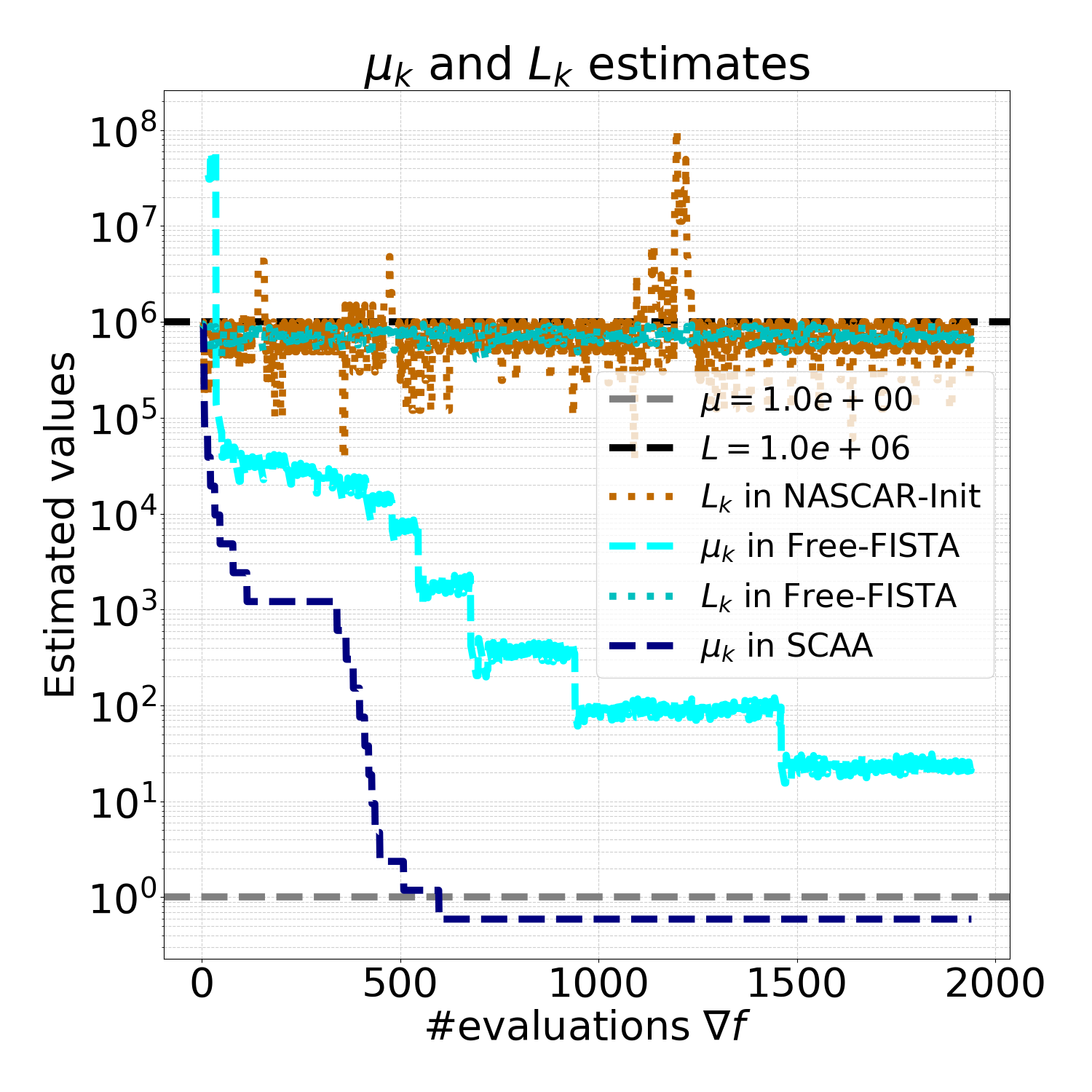}\\[1ex]
		\rowlabel{Quadratic\\ Isolated minimum\\ eigenvalue}\panel{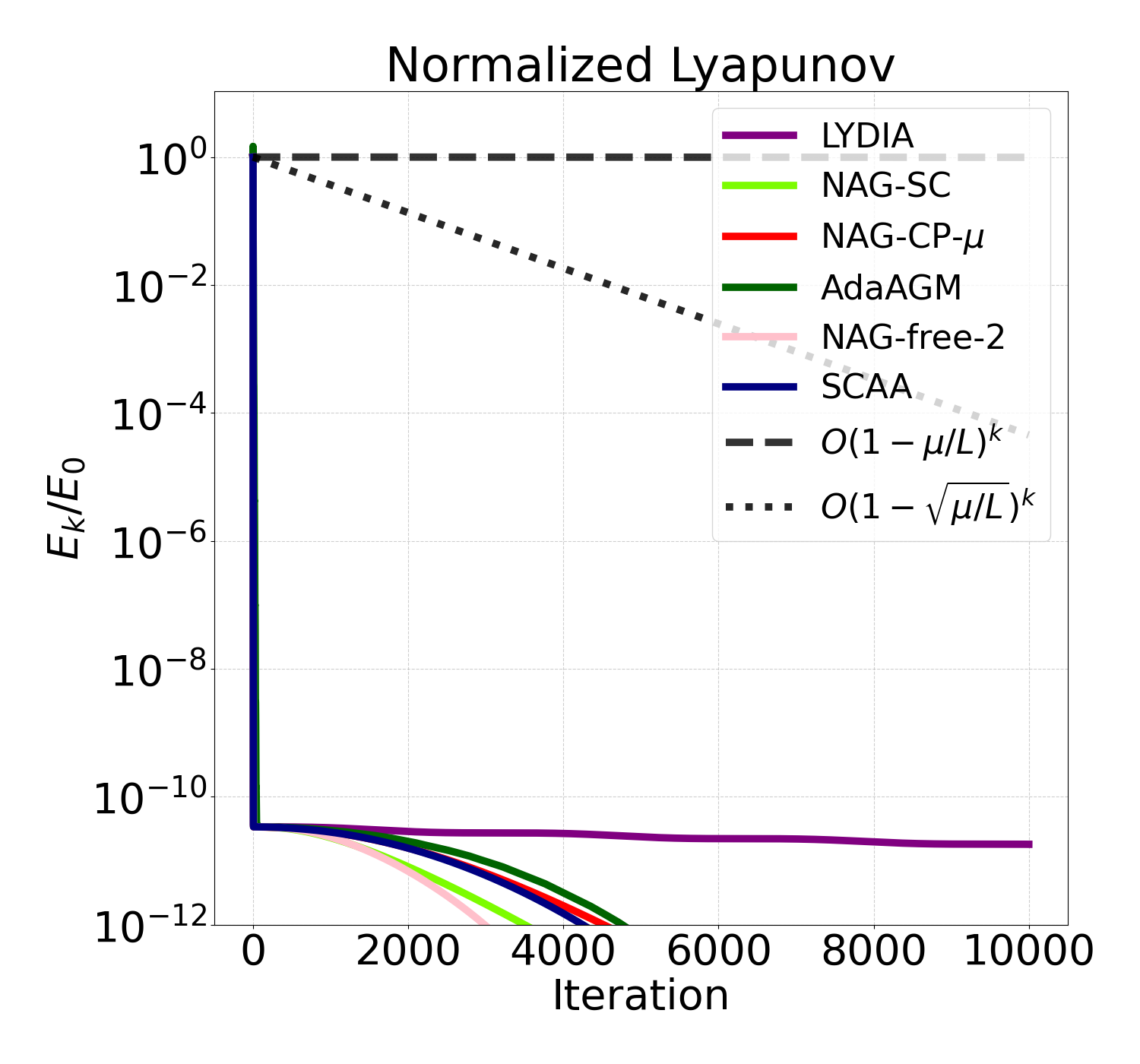}\hspace{0.4em}\panel{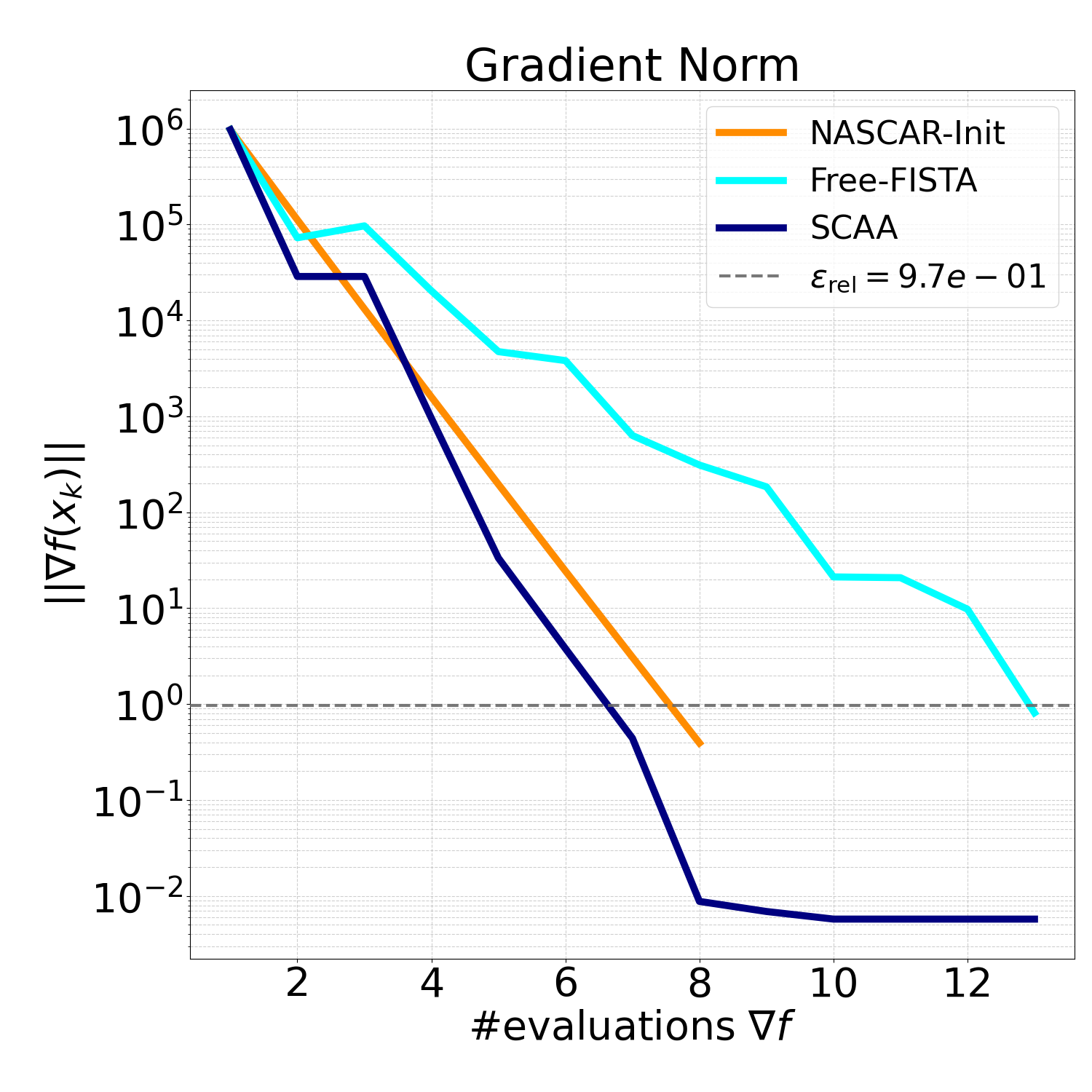}\hspace{0.4em}\panel{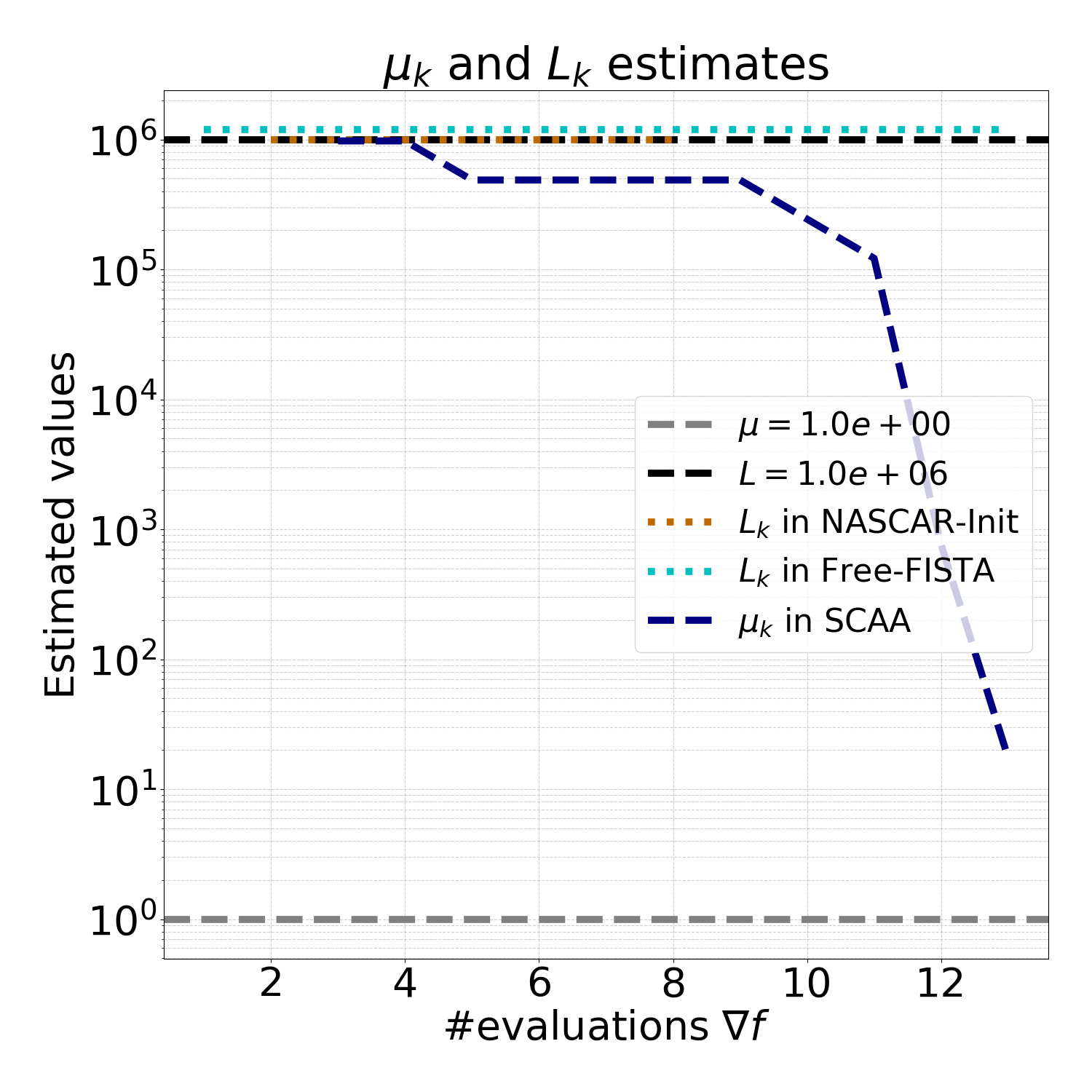}\\[1ex]
		\rowlabel{Quadratic\\ Extreme bimodal}\panel{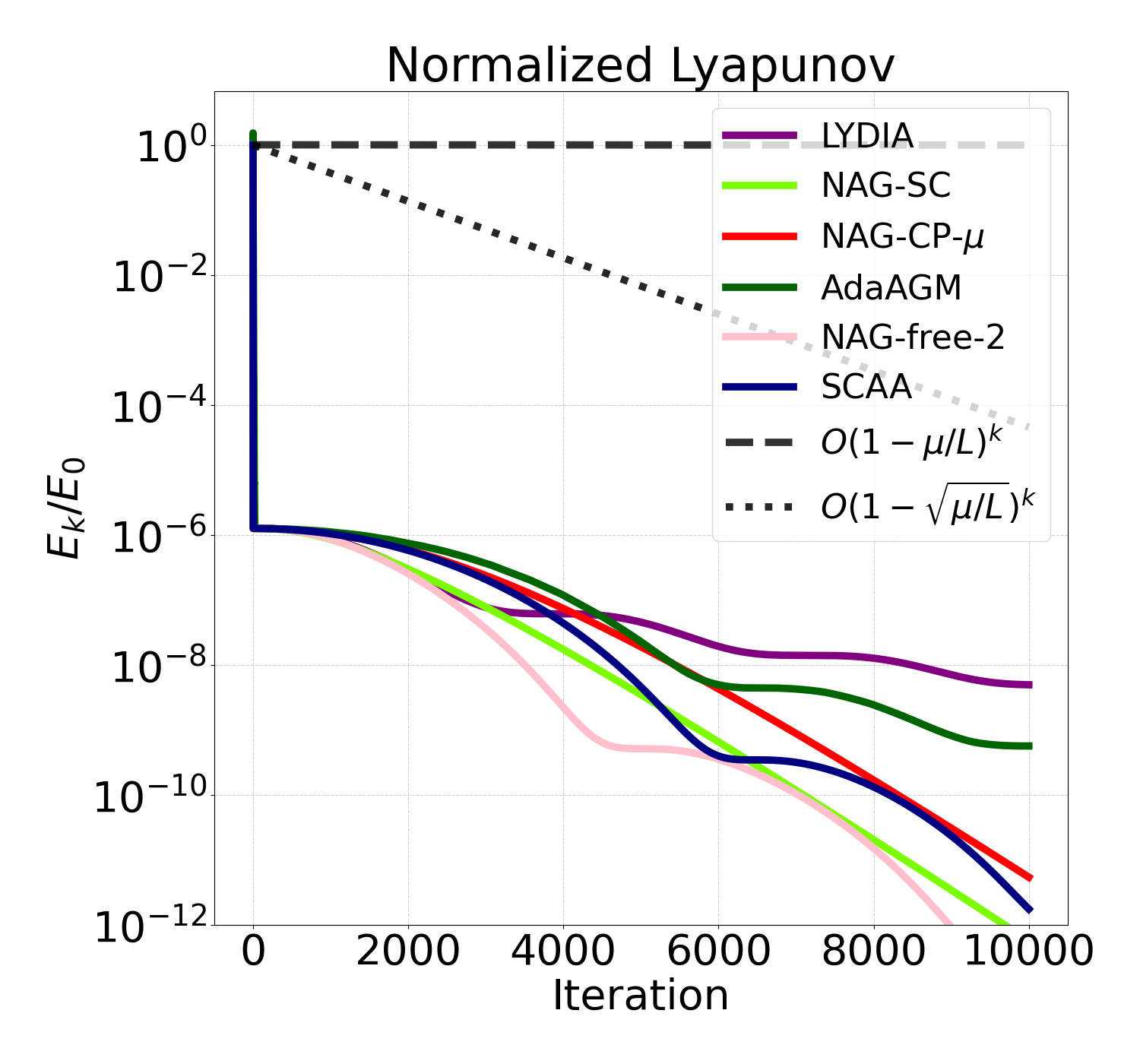}\hspace{0.4em}\panel{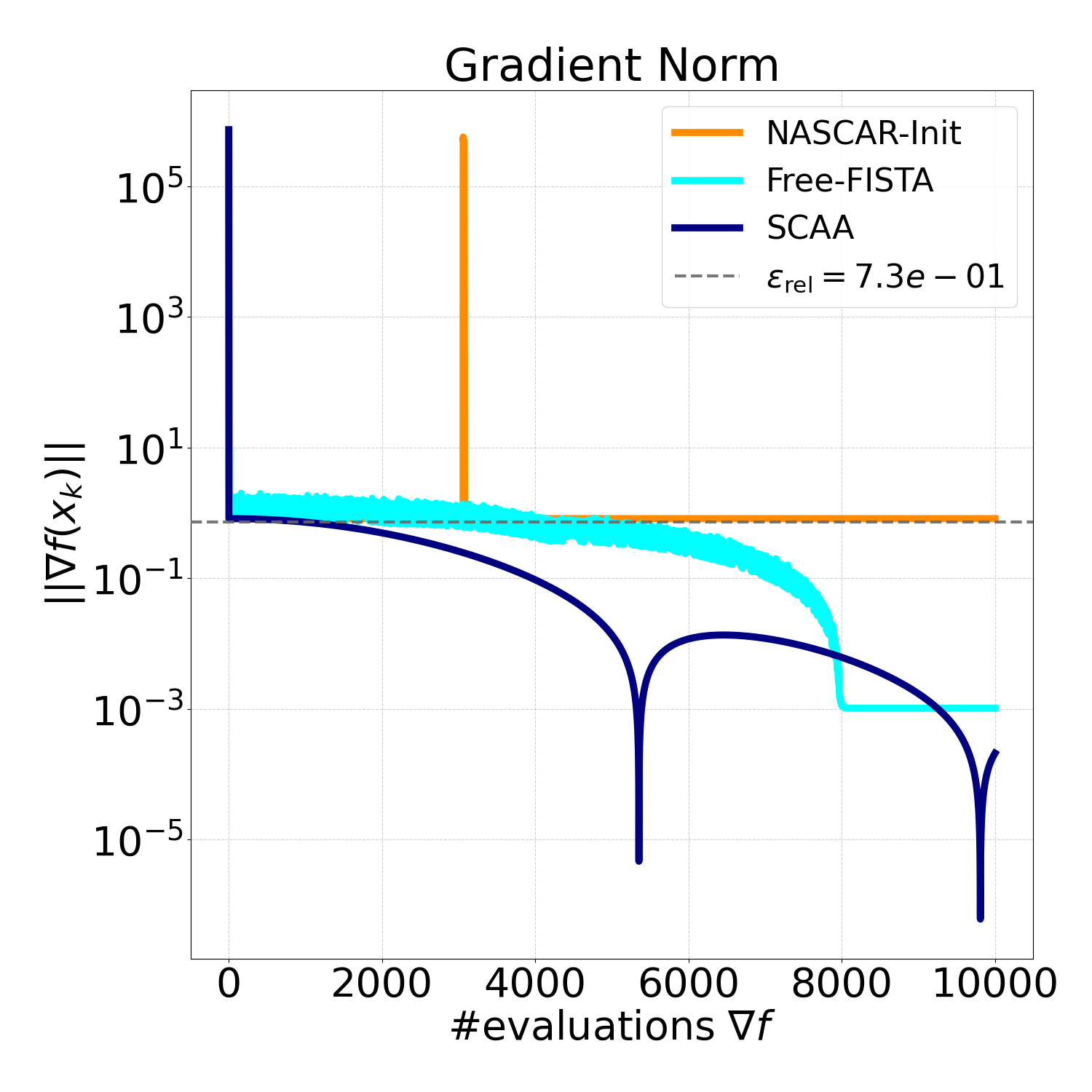}\hspace{0.4em}\panel{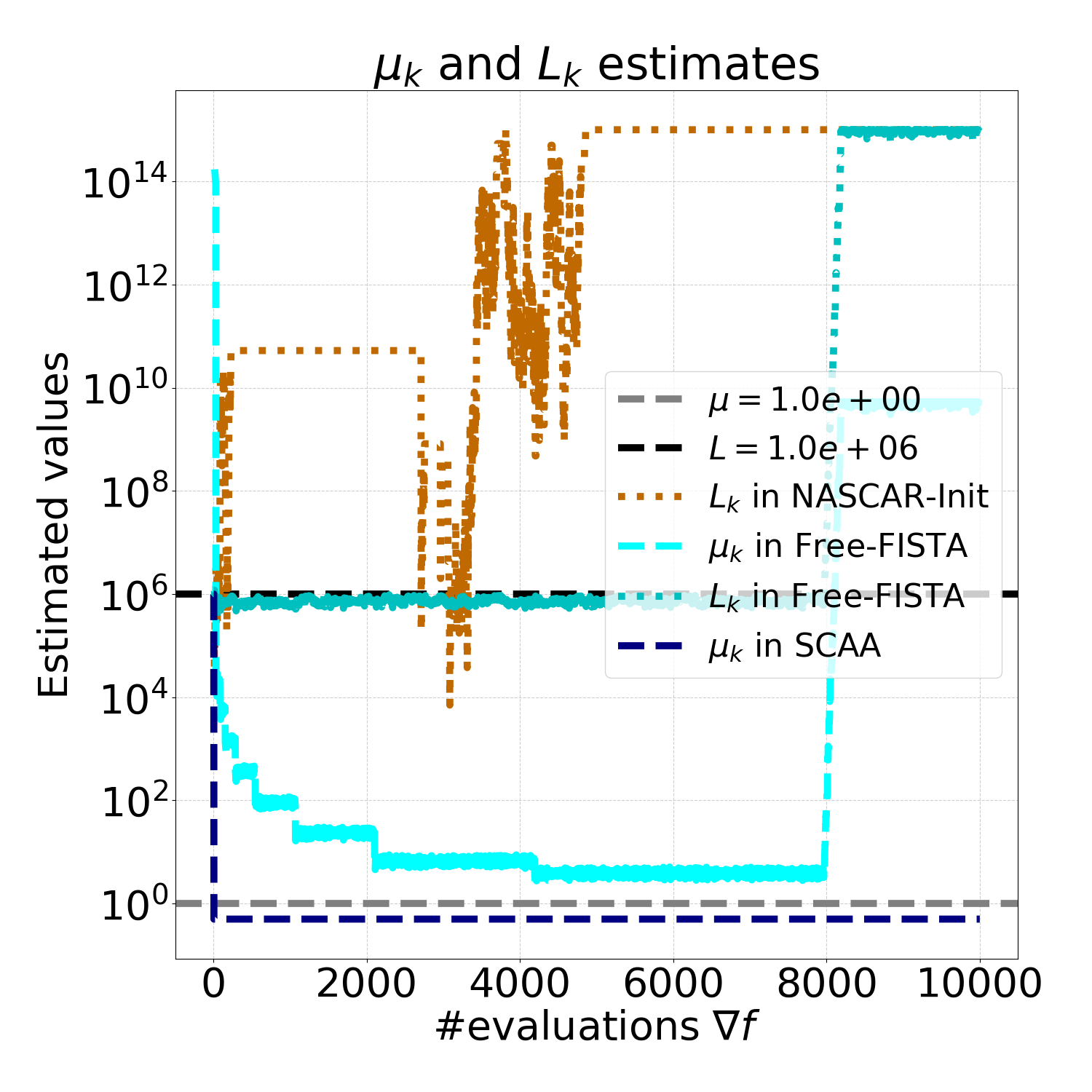}
		\caption{Strongly convex quadratic problems with the other eigenvalue distributions ($L=10^6$, $\mu=1$) (the uniform and log-spaced distributions are in Figure~\ref{fig:SC_all}). Left: normalized Lyapunov function of the single-loop methods against iterations. Center: gradient norm of \algname{} and of the restart methods versus the number of gradient evaluations. Right: estimates of $\mu$ and $L$ along the iterations.}
		\label{fig:SC_other_quadratics}
	\end{figure}

\begin{figure}[p]
		\centering
		\rowlabel{Quadratic\\ Chebyshev nodes}\panel{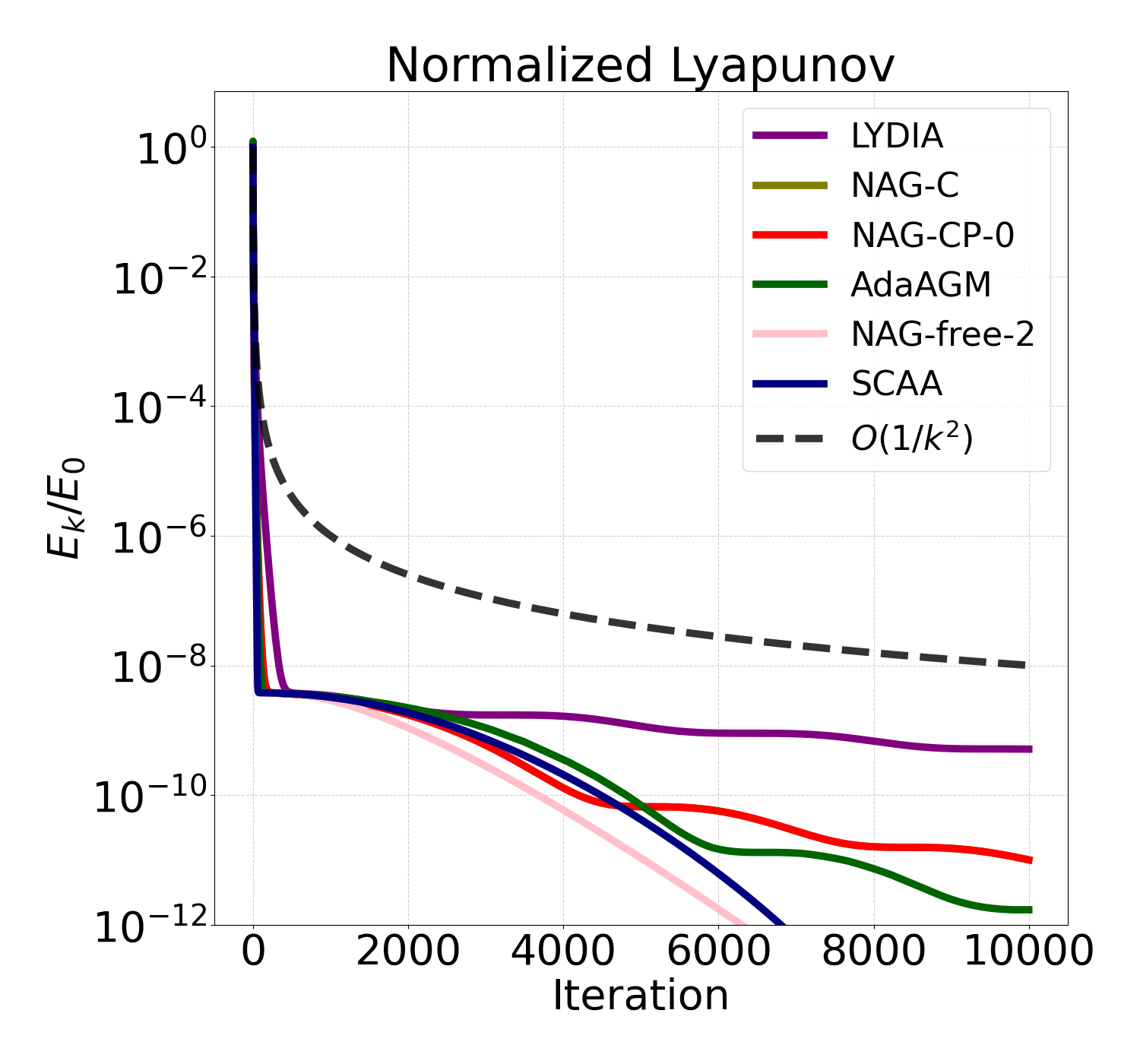}\hspace{0.4em}\panel{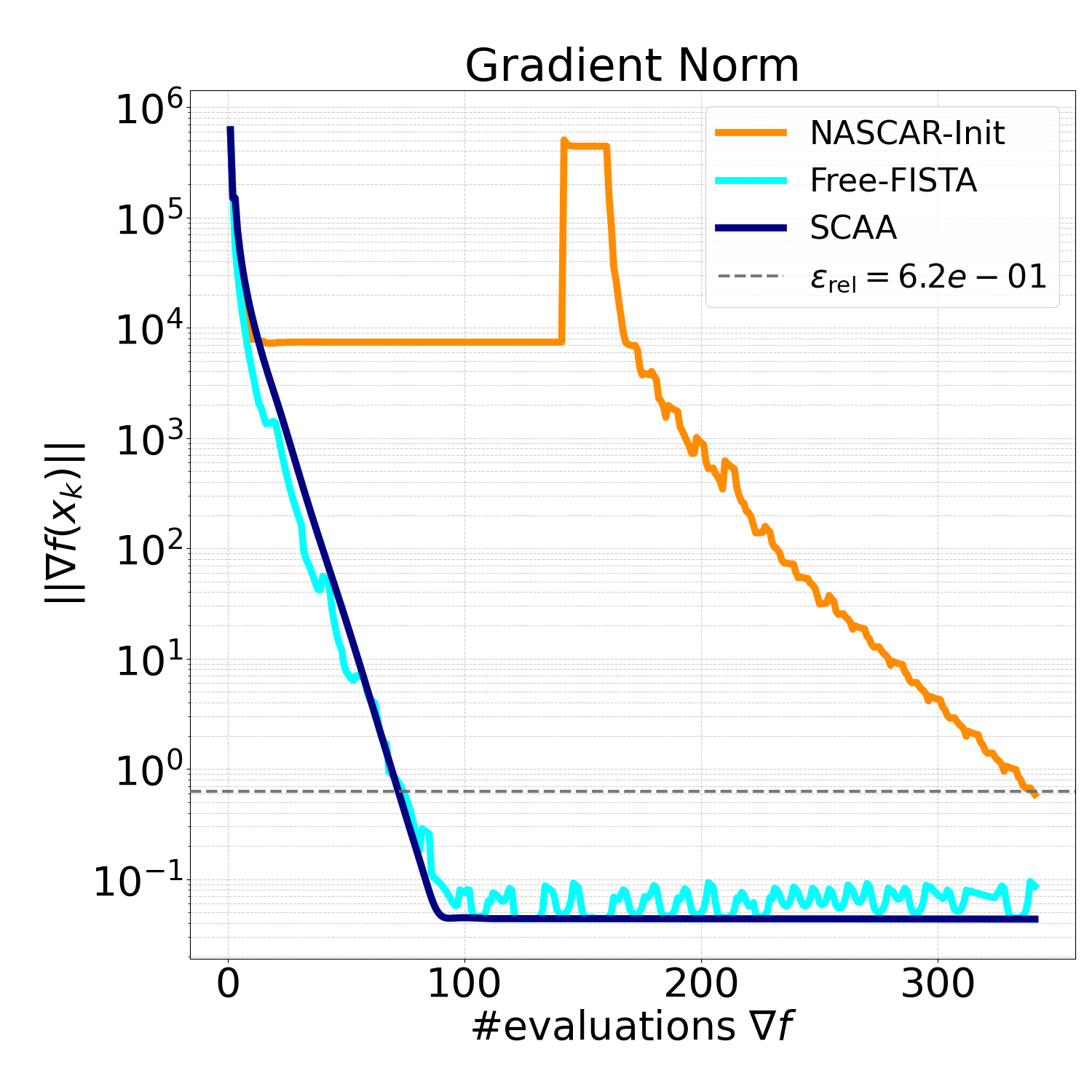}\hspace{0.4em}\panel{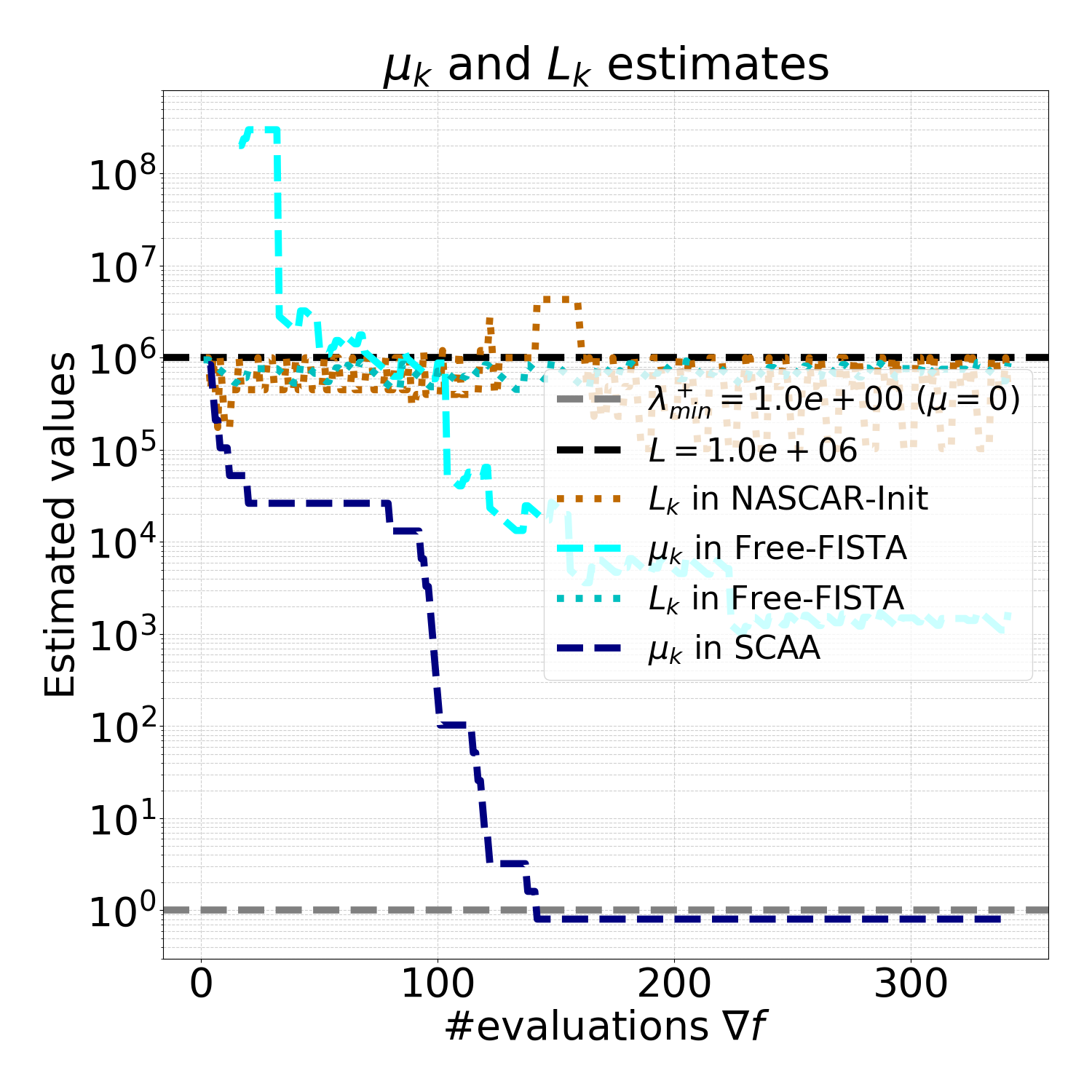}\\[1ex]
		\rowlabel{Quadratic\\ Marchenko--Pastur}\panel{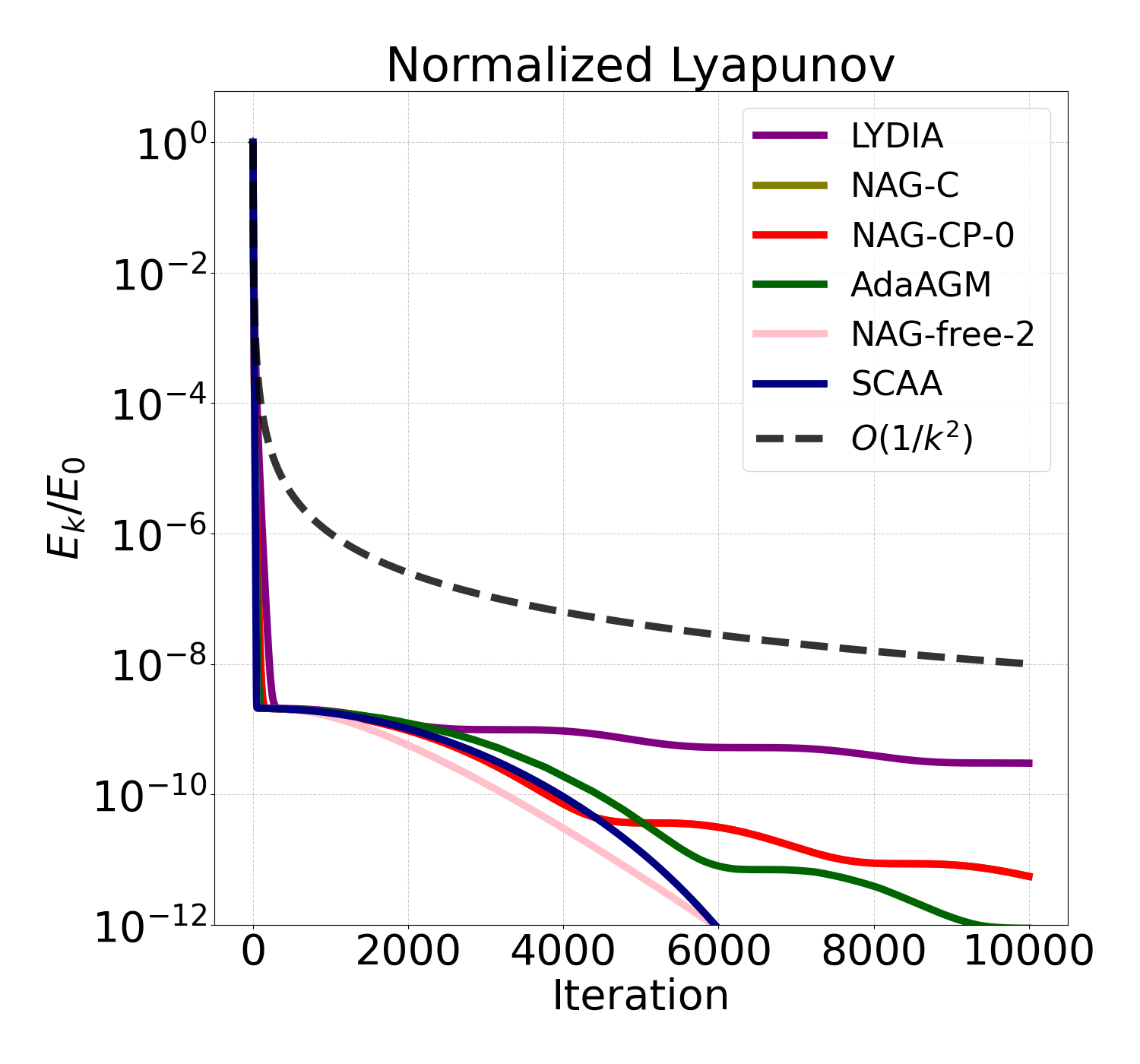}\hspace{0.4em}\panel{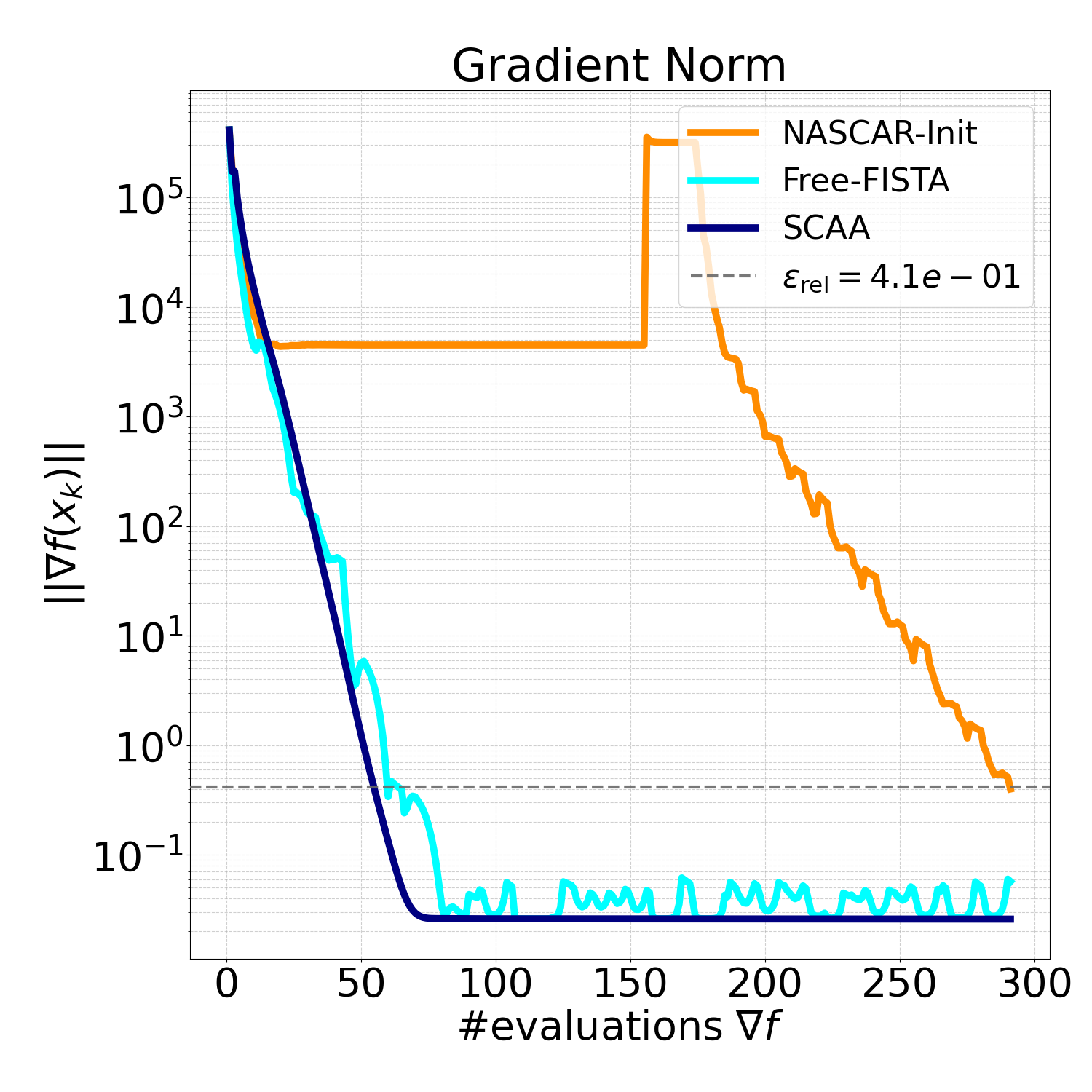}\hspace{0.4em}\panel{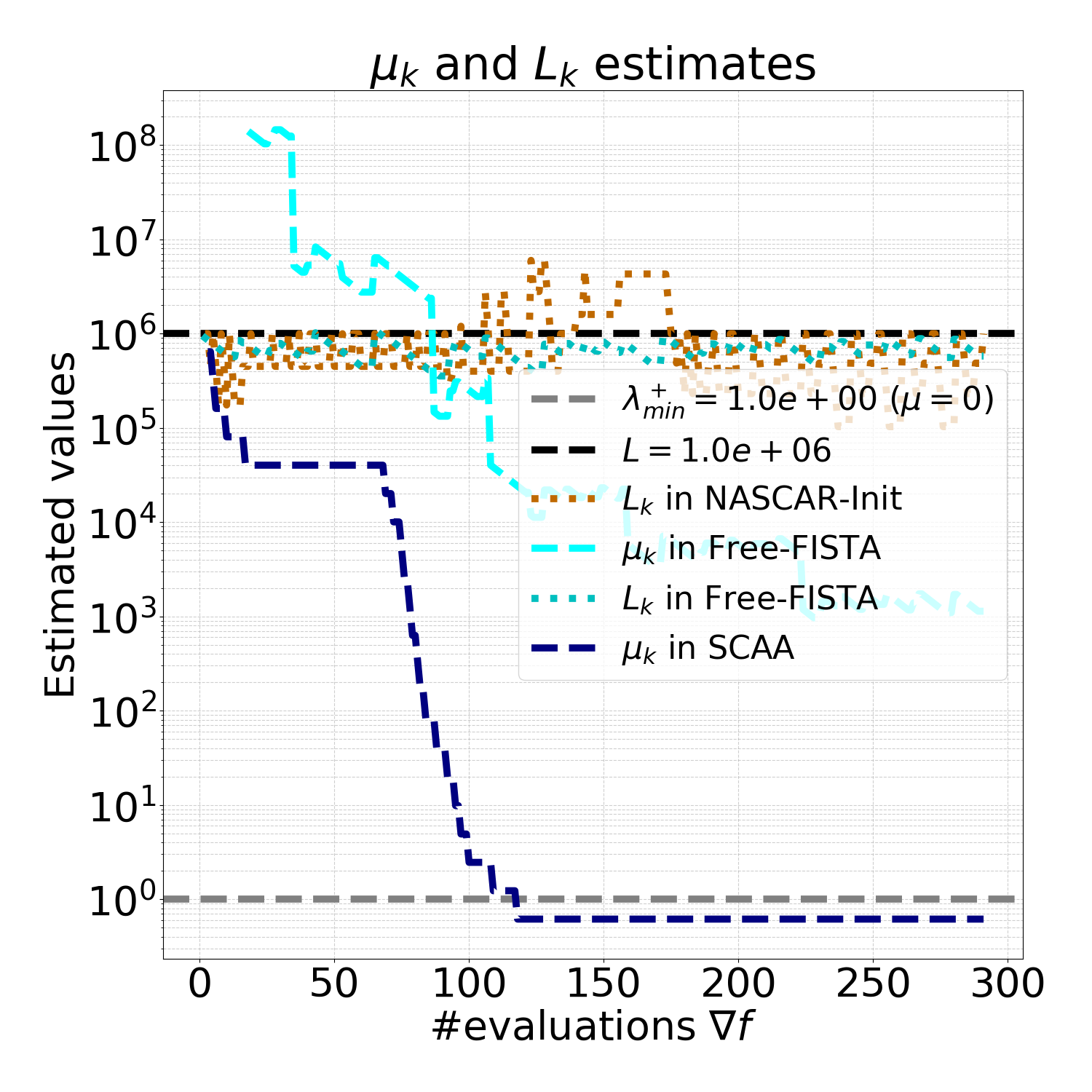}\\[1ex]
		\rowlabel{Quadratic\\ Bimodal}\panel{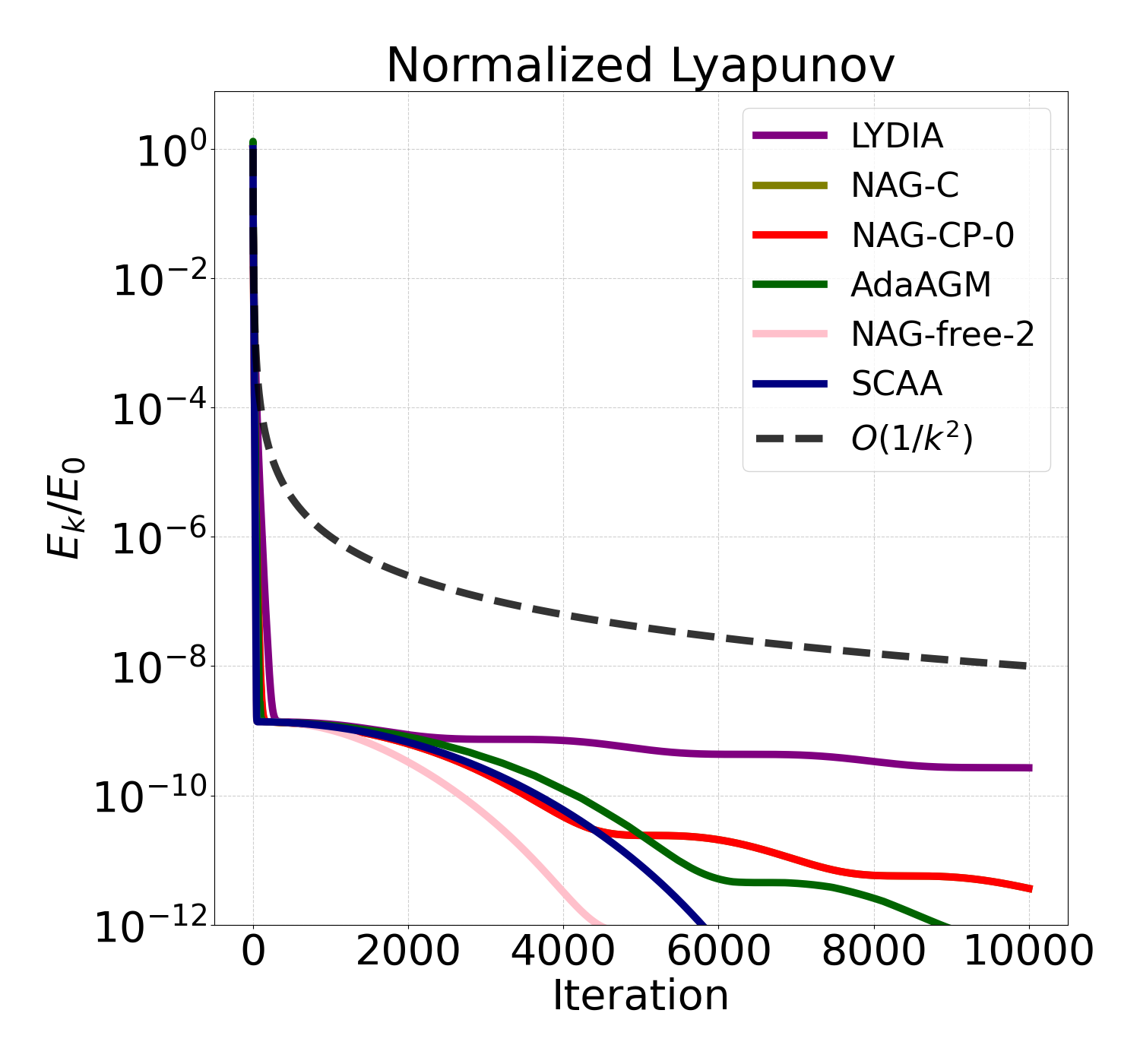}\hspace{0.4em}\panel{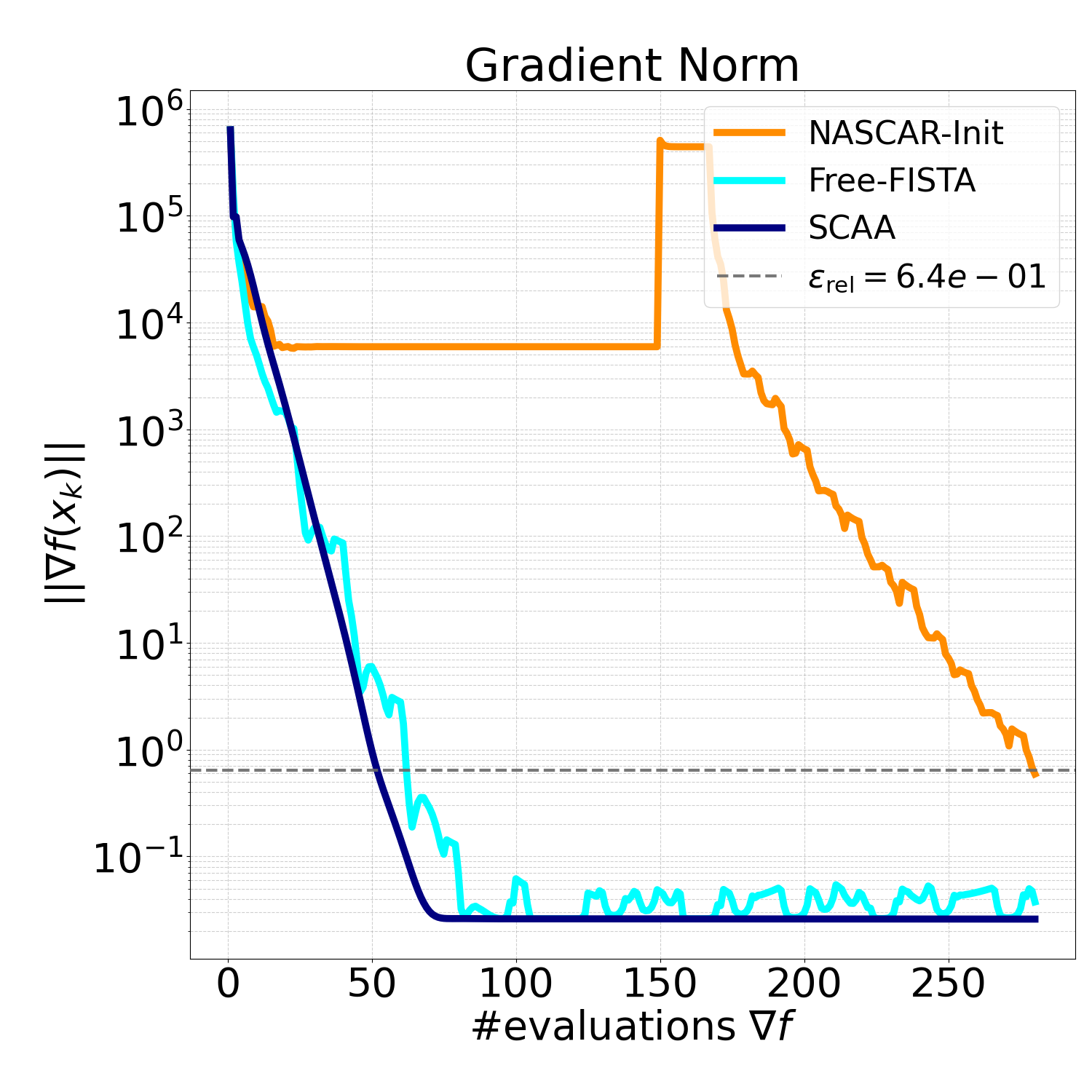}\hspace{0.4em}\panel{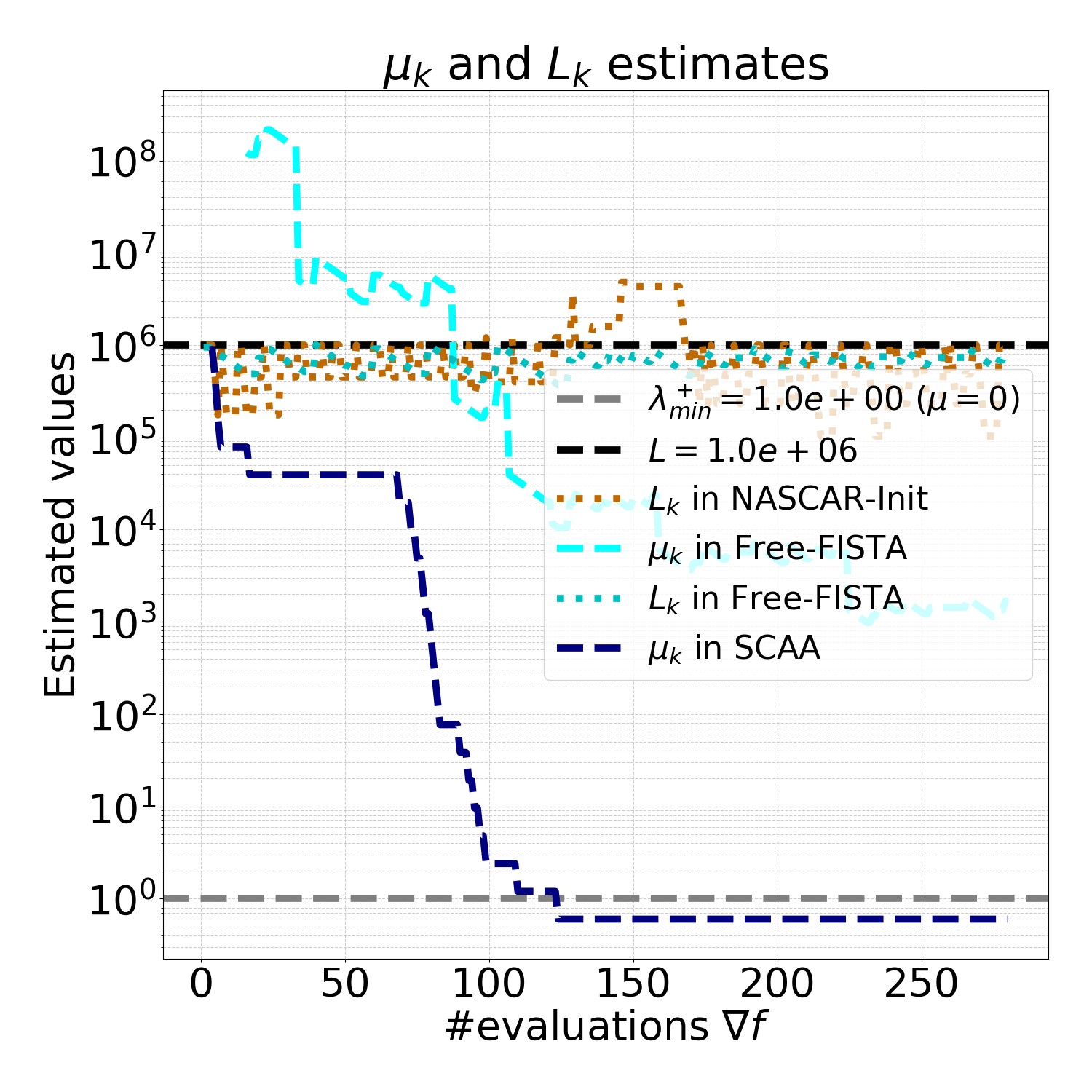}\\[1ex]
		\rowlabel{Quadratic\\ Isolated minimum\\ eigenvalue}\panel{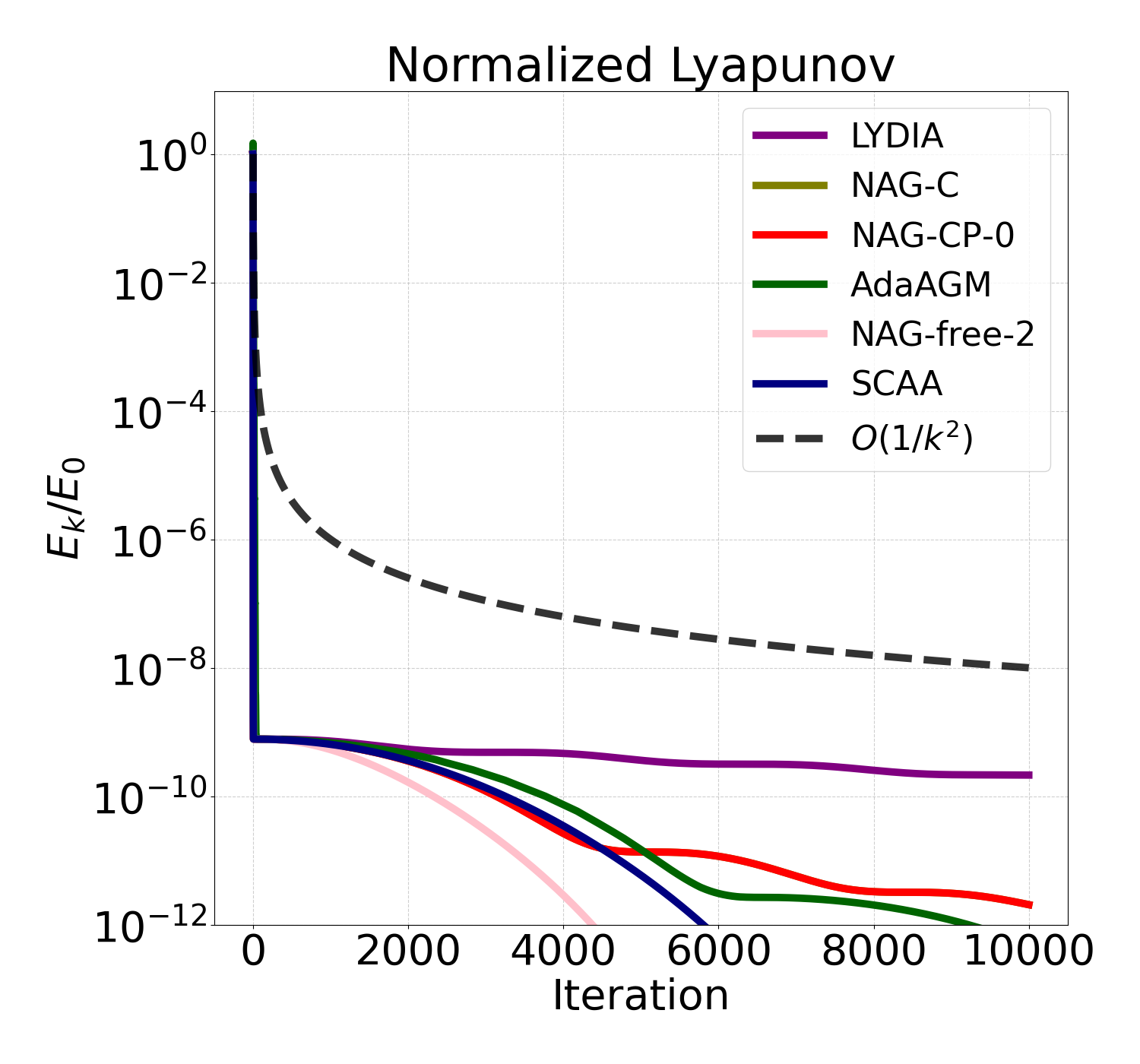}\hspace{0.4em}\panel{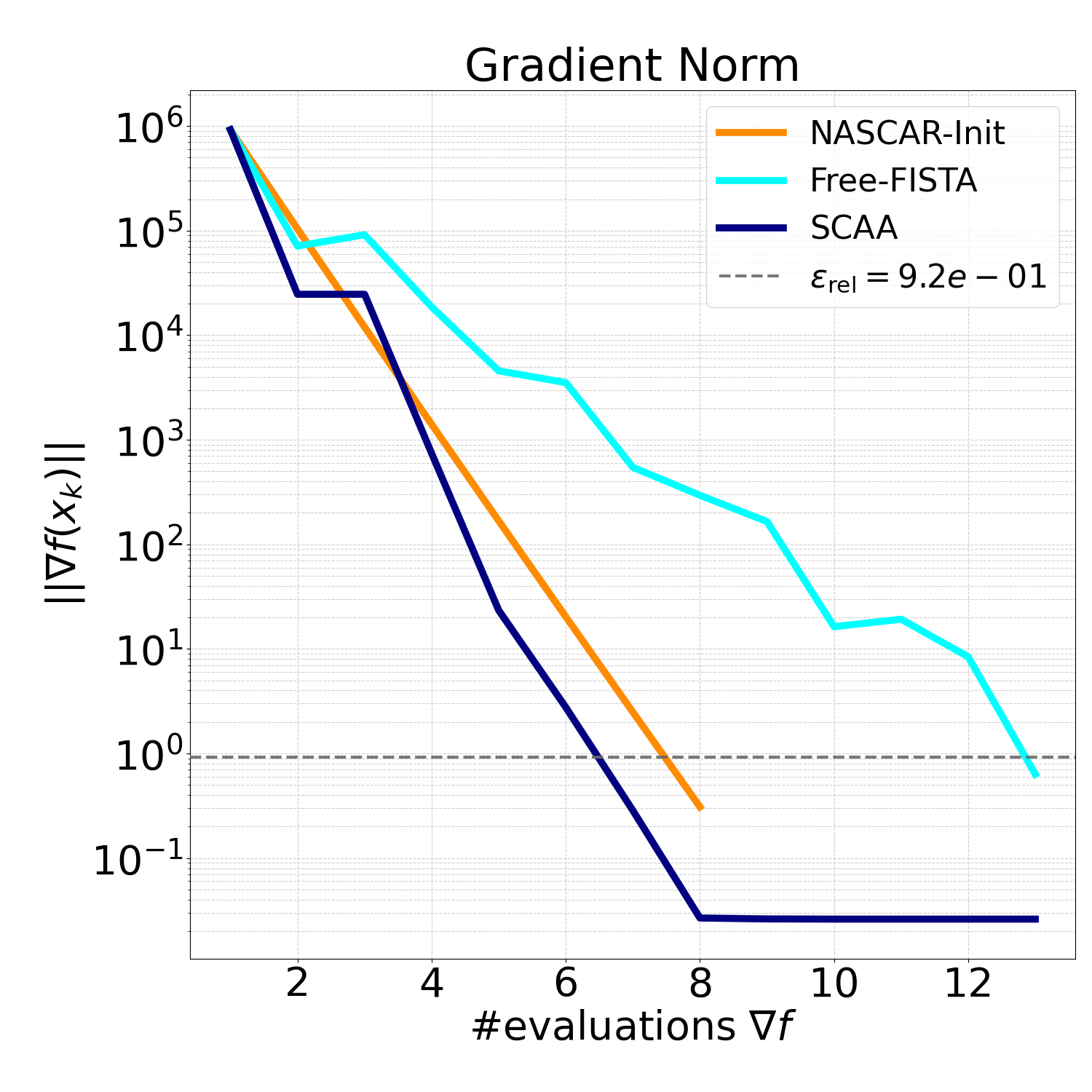}\hspace{0.4em}\panel{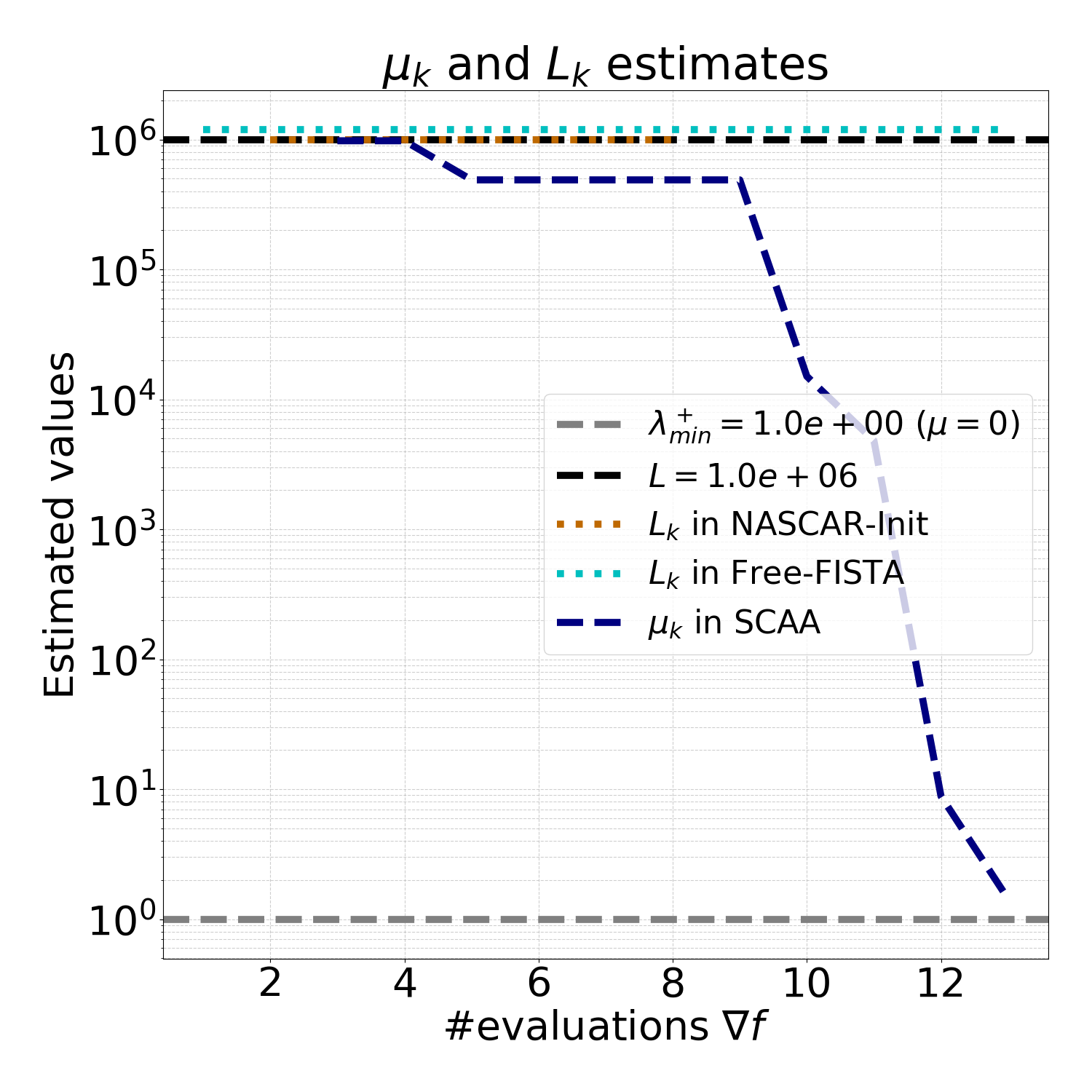}\\[1ex]
		\rowlabel{Quadratic\\ Extreme bimodal}\panel{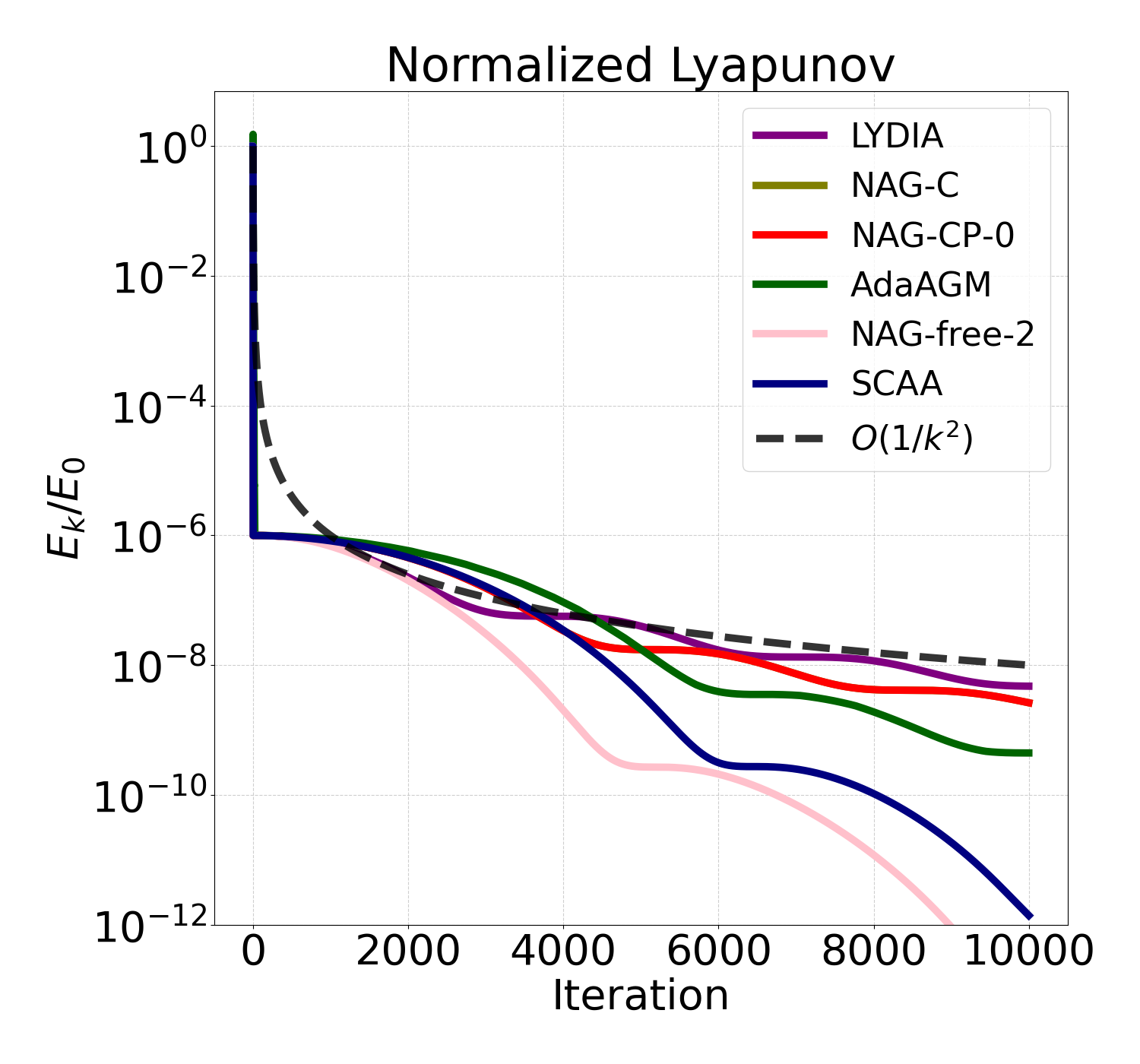}\hspace{0.4em}\panel{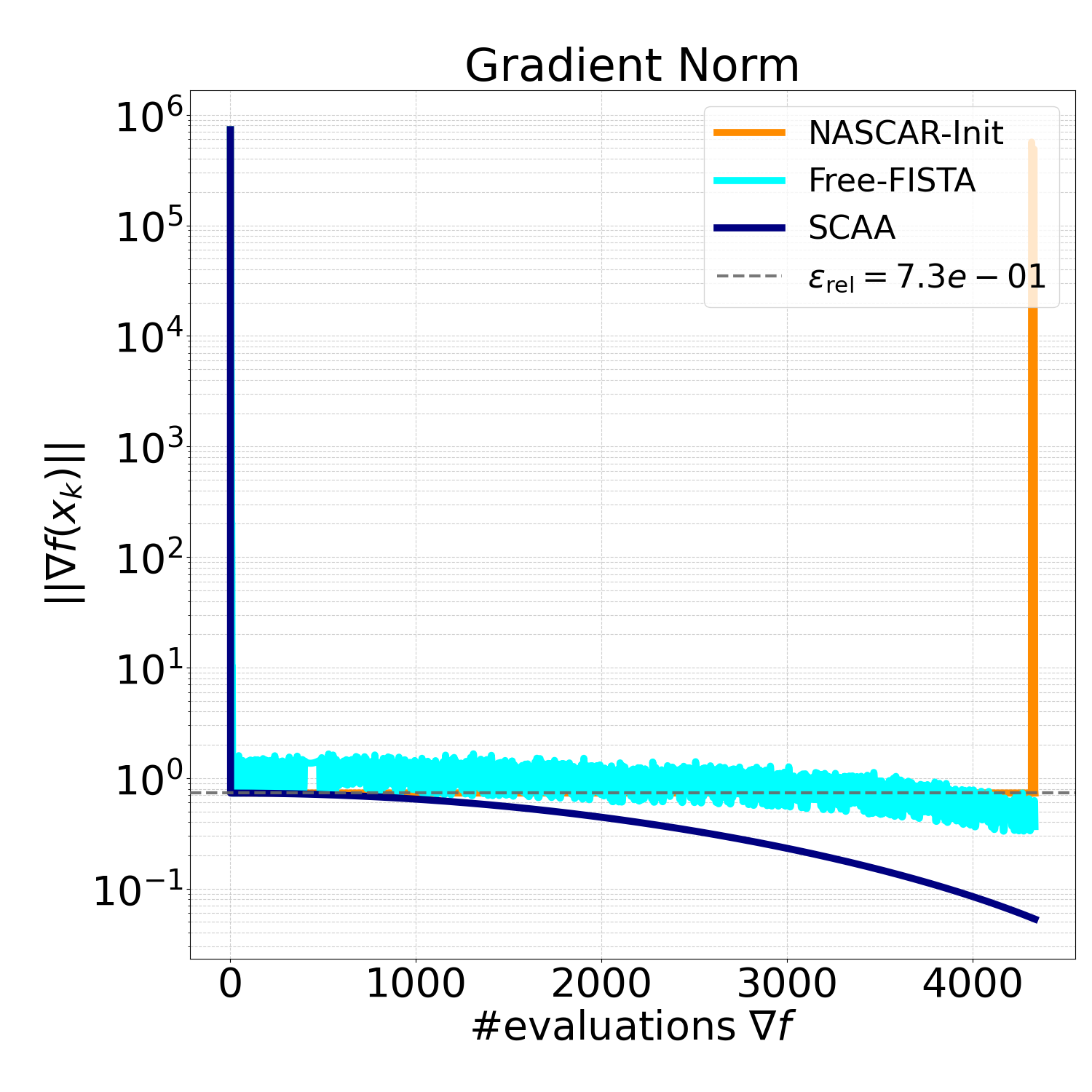}\hspace{0.4em}\panel{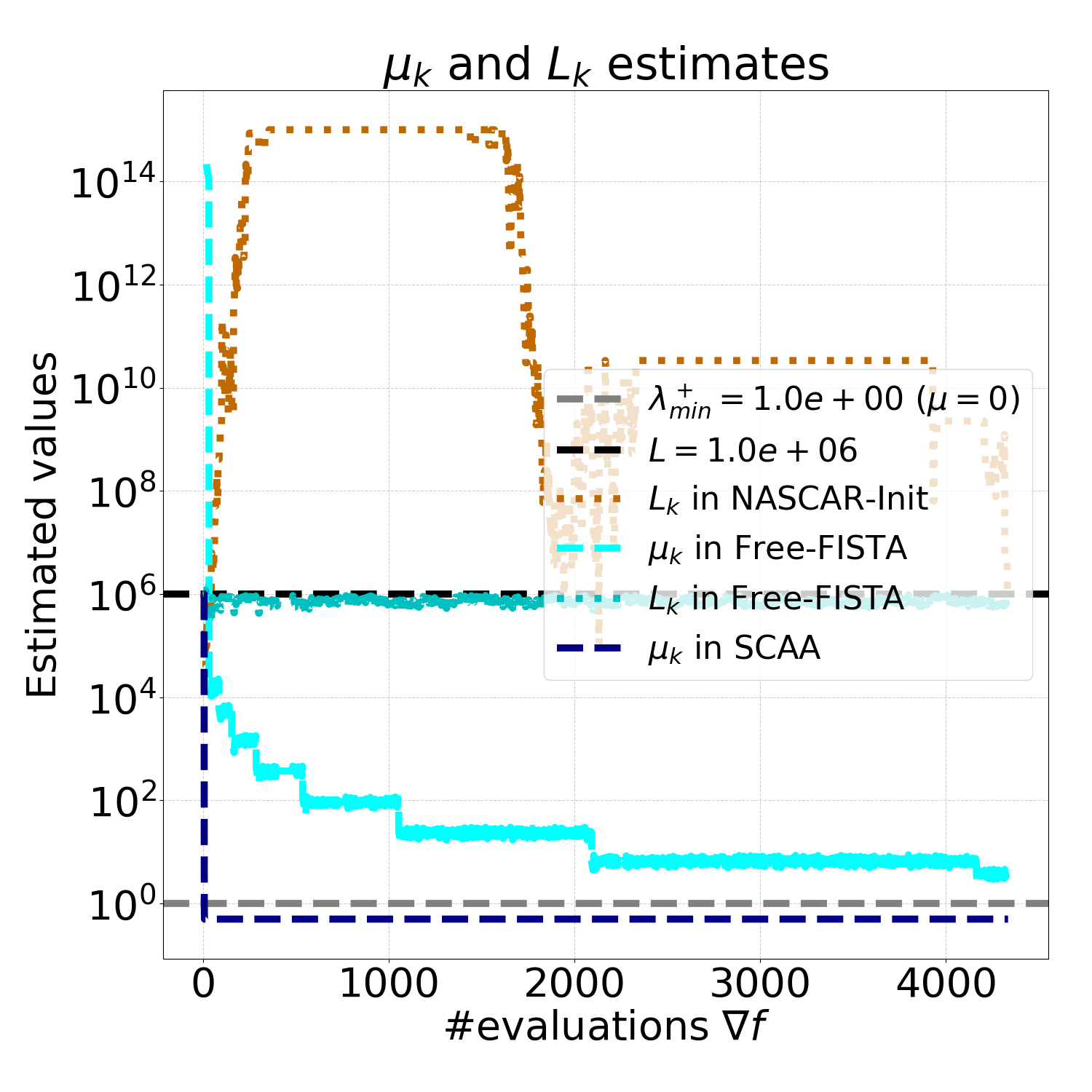}
		\caption{Convex quadratic problems with the other eigenvalue distributions ($L=10^6$, $\mu=0$) (the uniform and log-spaced distributions are in Figure~\ref{fig:C_all}). Left: normalized Lyapunov function of the single-loop methods versus iterations. Center: gradient norm of \algname{} and of the restart methods versus the number of gradient evaluations. Right: estimates of $\mu$ and $L$.}
		\label{fig:C_other_quadratics}
	\end{figure}

\begin{figure}[p]
		\centering
		\rowlabel{Log-sum-exp\\ $\rho = 0.5$}\panel{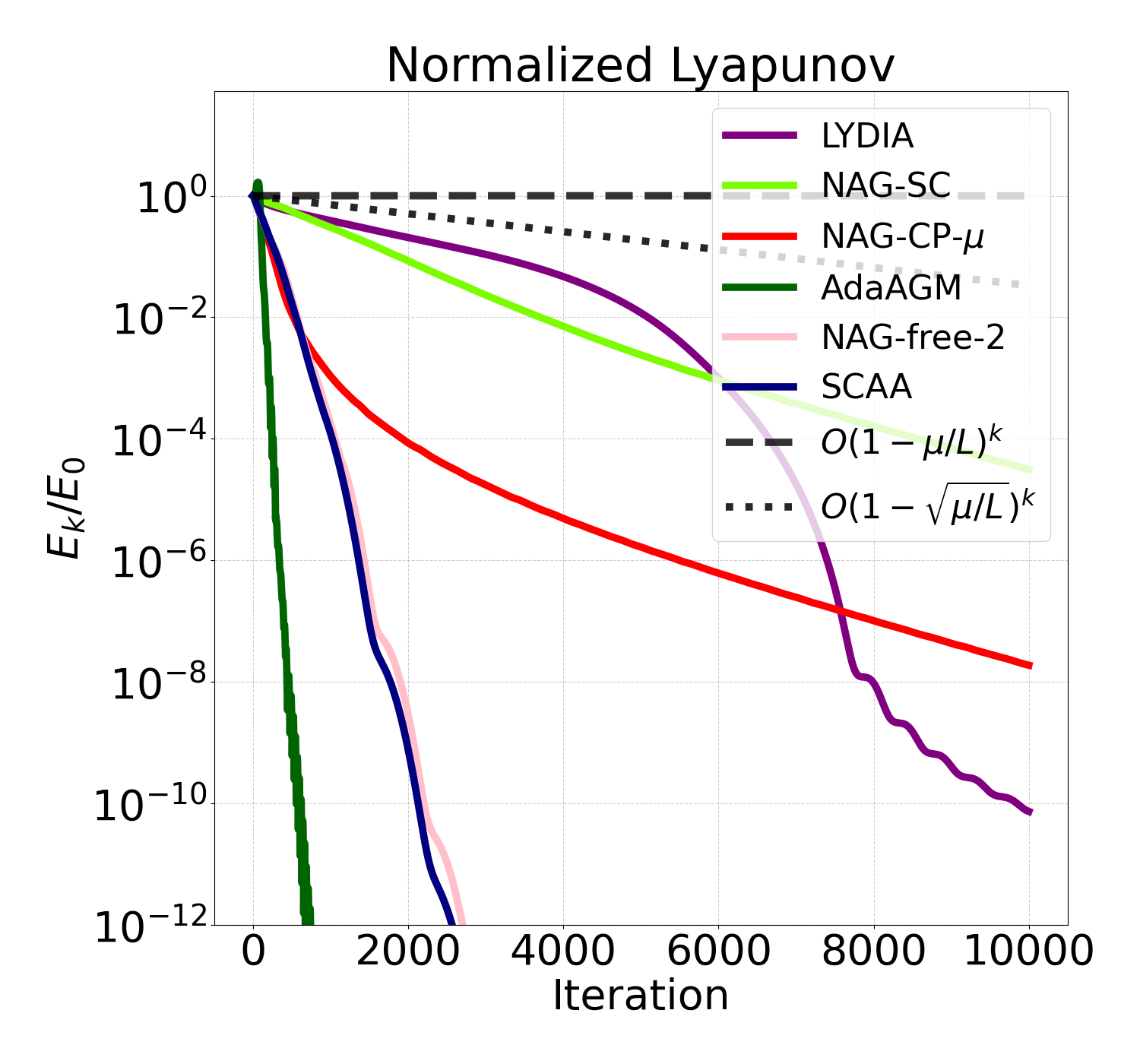}\hspace{0.4em}\panel{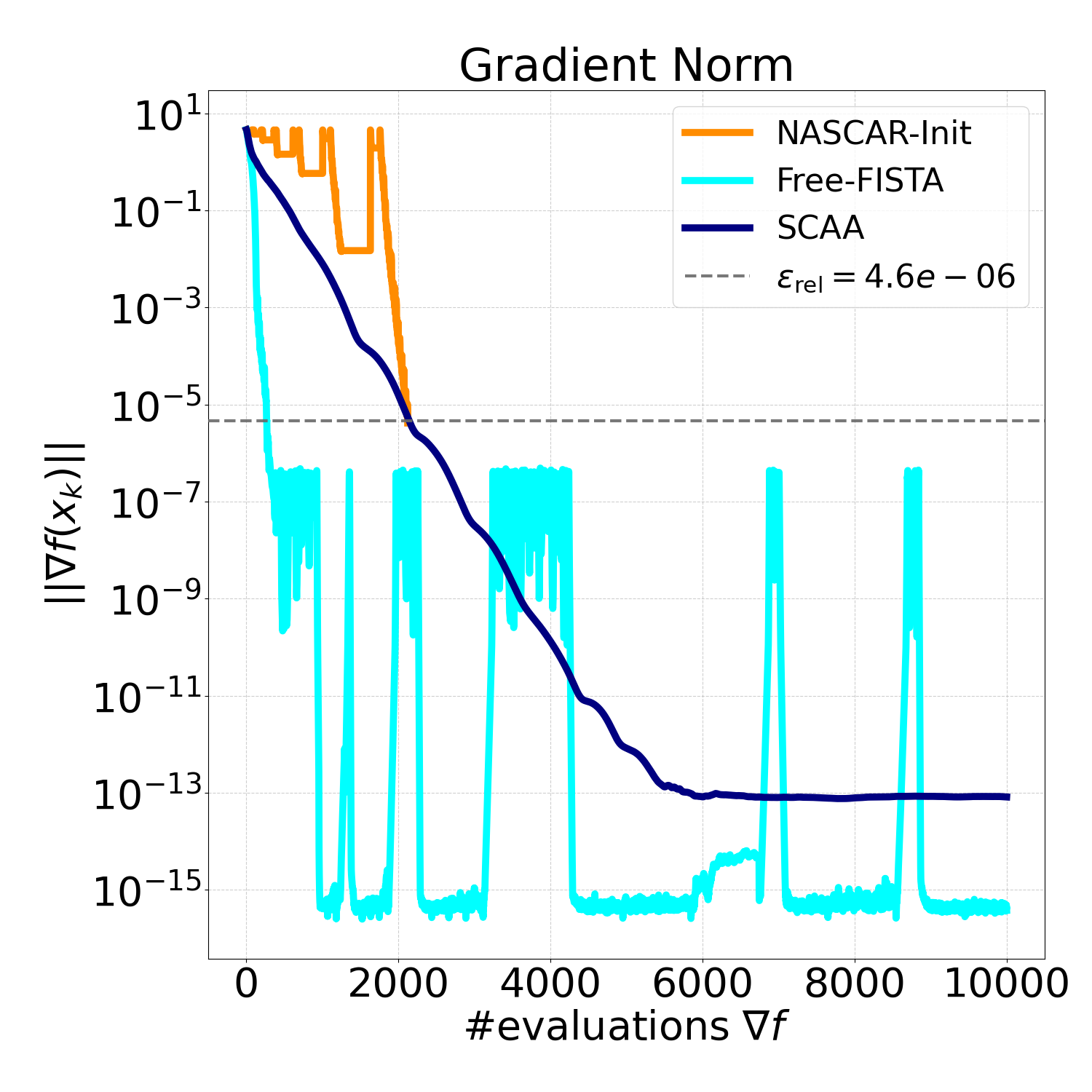}\hspace{0.4em}\panel{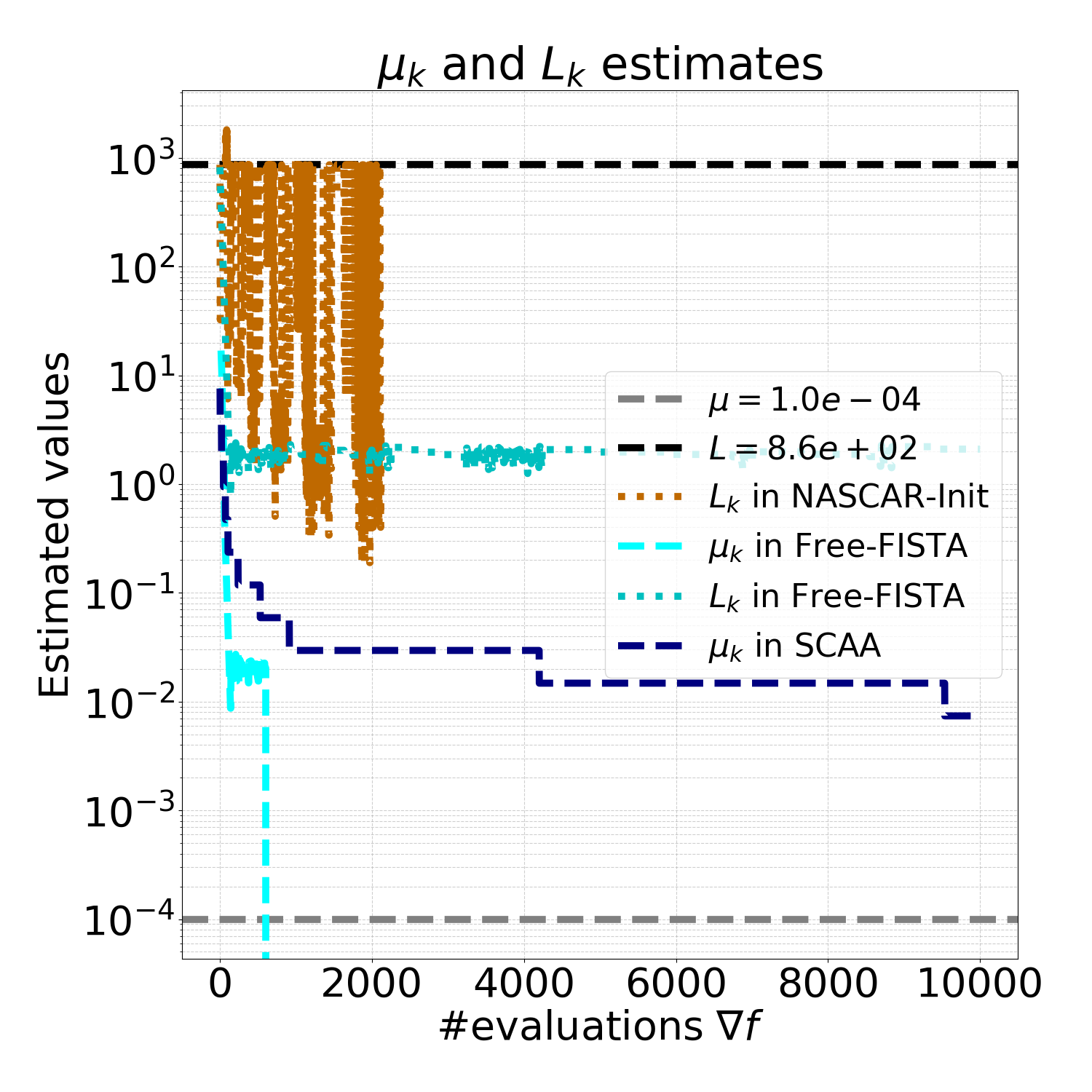}\\[1ex]
		\rowlabel{Log-sum-exp\\ $\rho = 0.05$}\panel{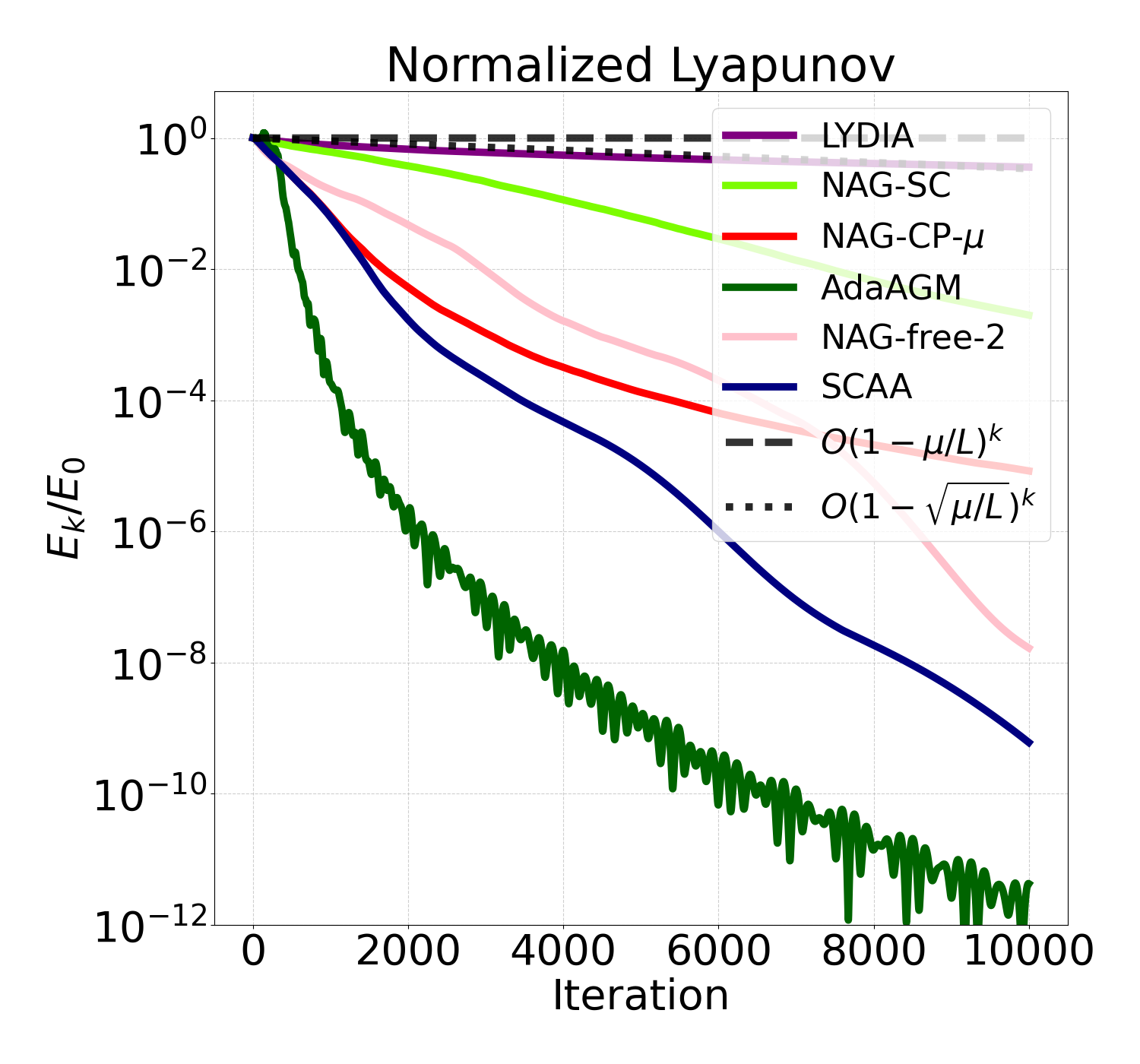}\hspace{0.4em}\panel{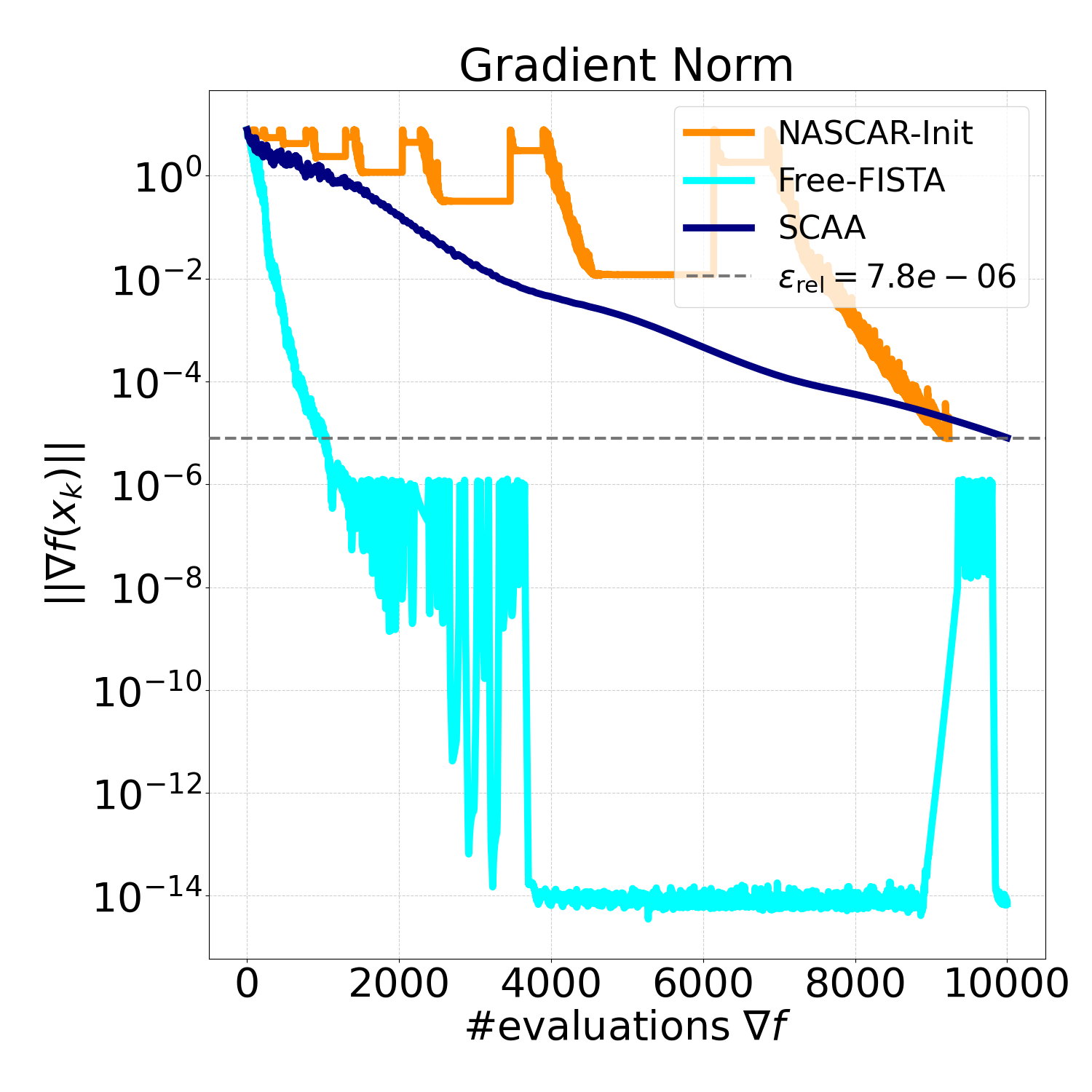}\hspace{0.4em}\panel{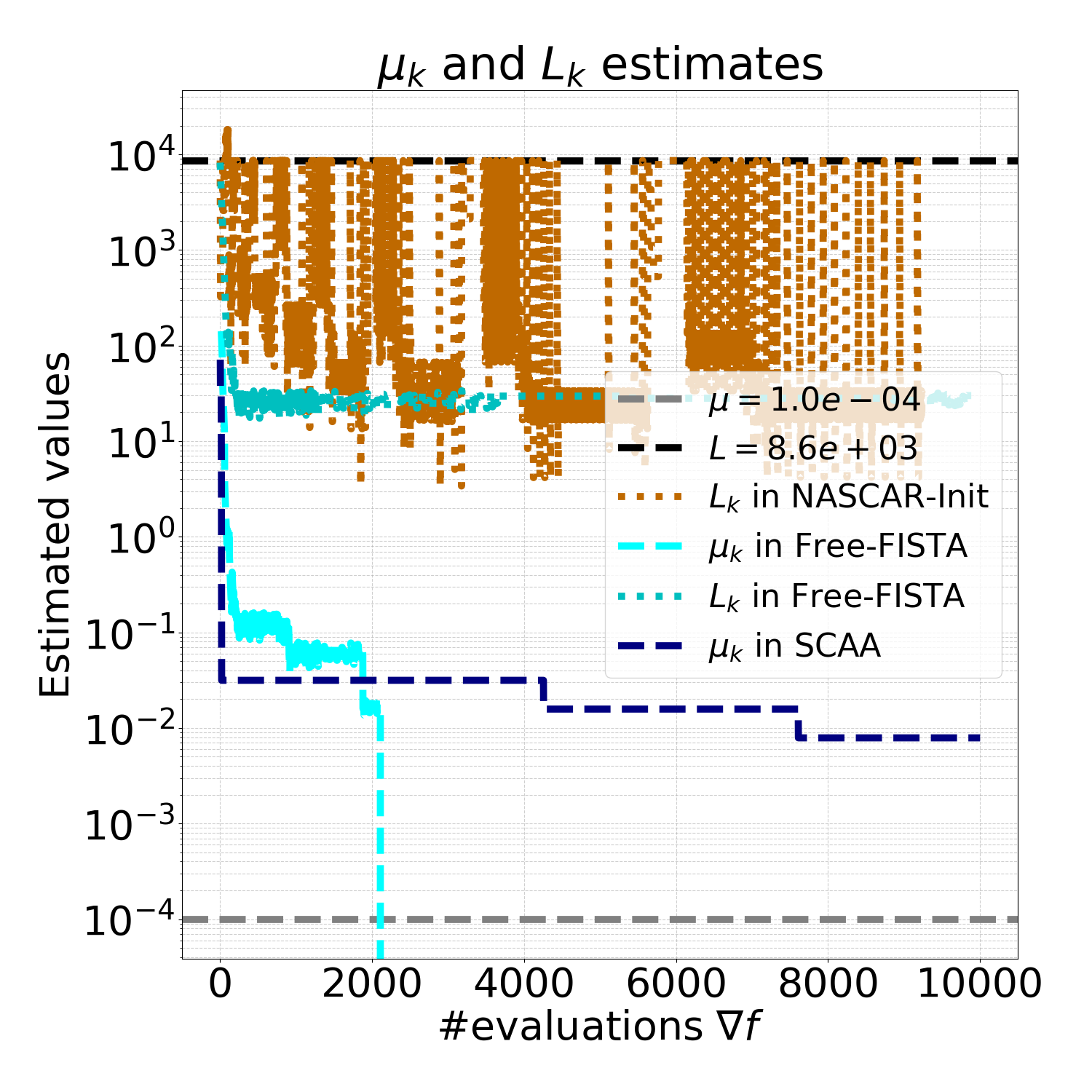}
		\caption{Strongly convex log-sum-exp with $\rho = 0.5$ (top, $L=8.6272\cdot 10^{2}$, $\mu=10^{-4}$) and $\rho = 0.05$ (bottom, $L=8.6272\cdot 10^{3}$, $\mu=10^{-4}$). The case $\rho = 0.25$ is in Figure~\ref{fig:SC_all}. Left: normalized Lyapunov function of the single-loop methods against iterations. Center: gradient norm of \algname{} and of the restart methods versus the number of gradient evaluations. Right: estimates of $\mu$ and $L$ along the iterations.}
		\label{fig:SC_lse_rho}
		
		\vspace{2em}
		\rowlabel{Log-sum-exp\\ $\rho = 0.5$}\panel{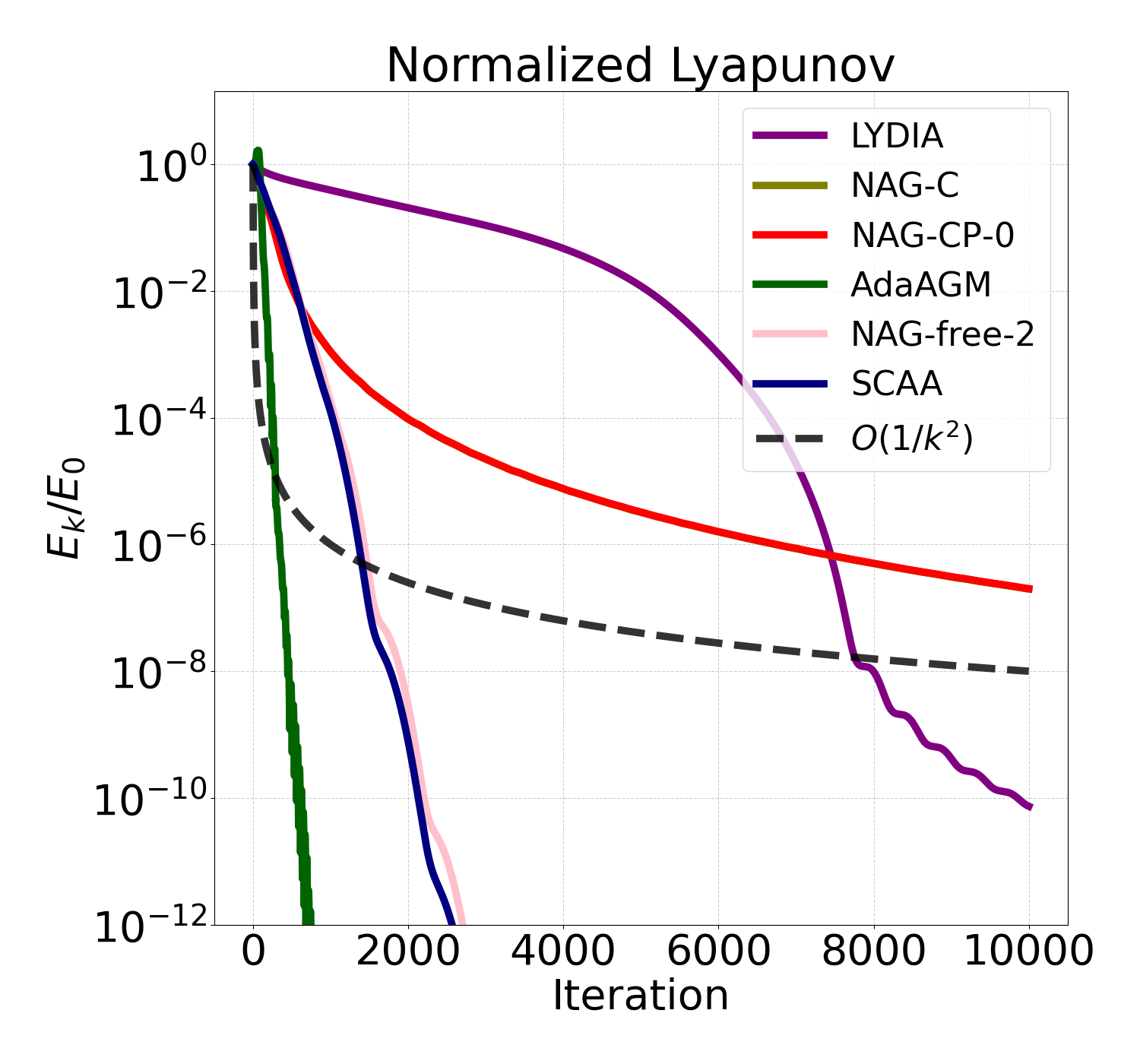}\hspace{0.4em}\panel{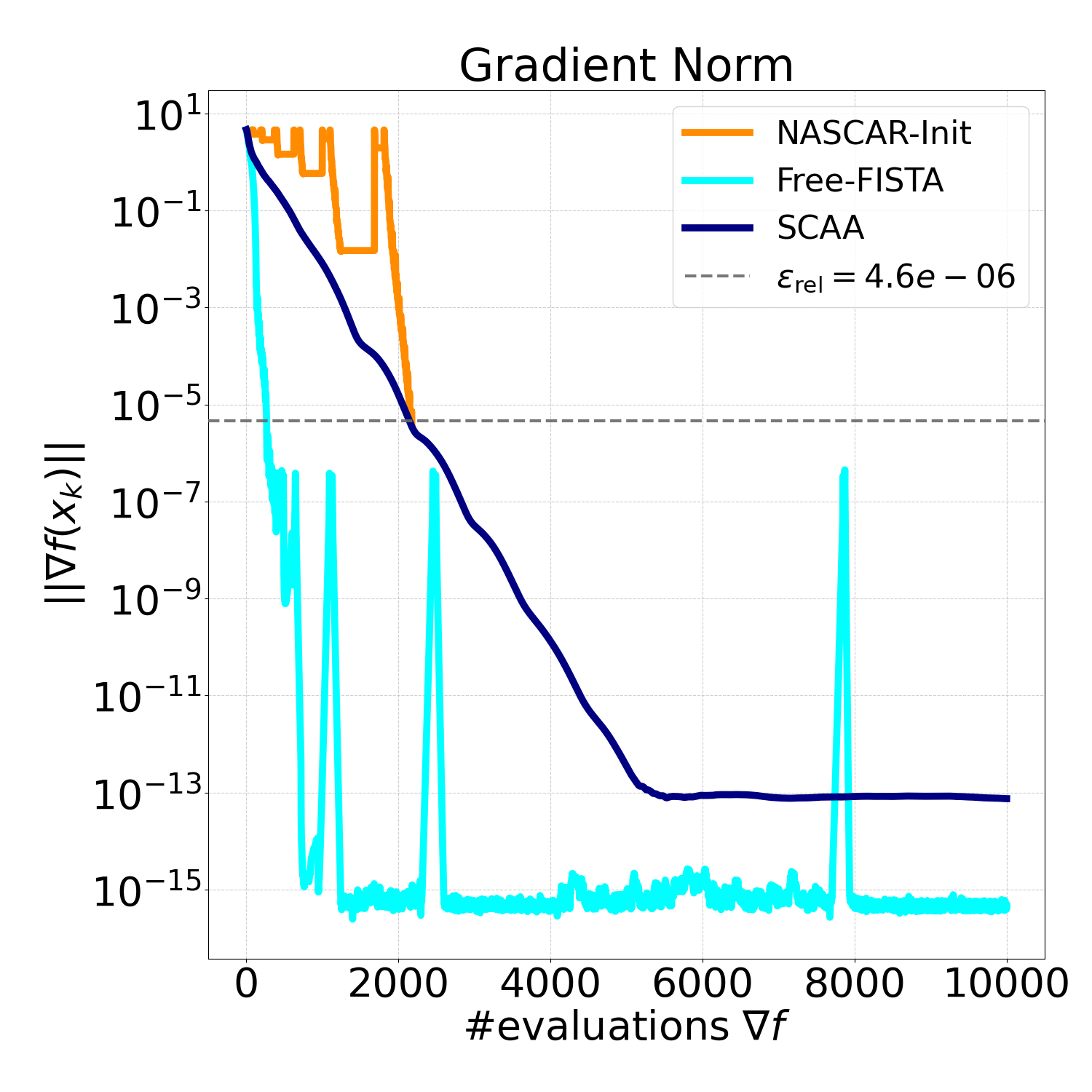}\hspace{0.4em}\panel{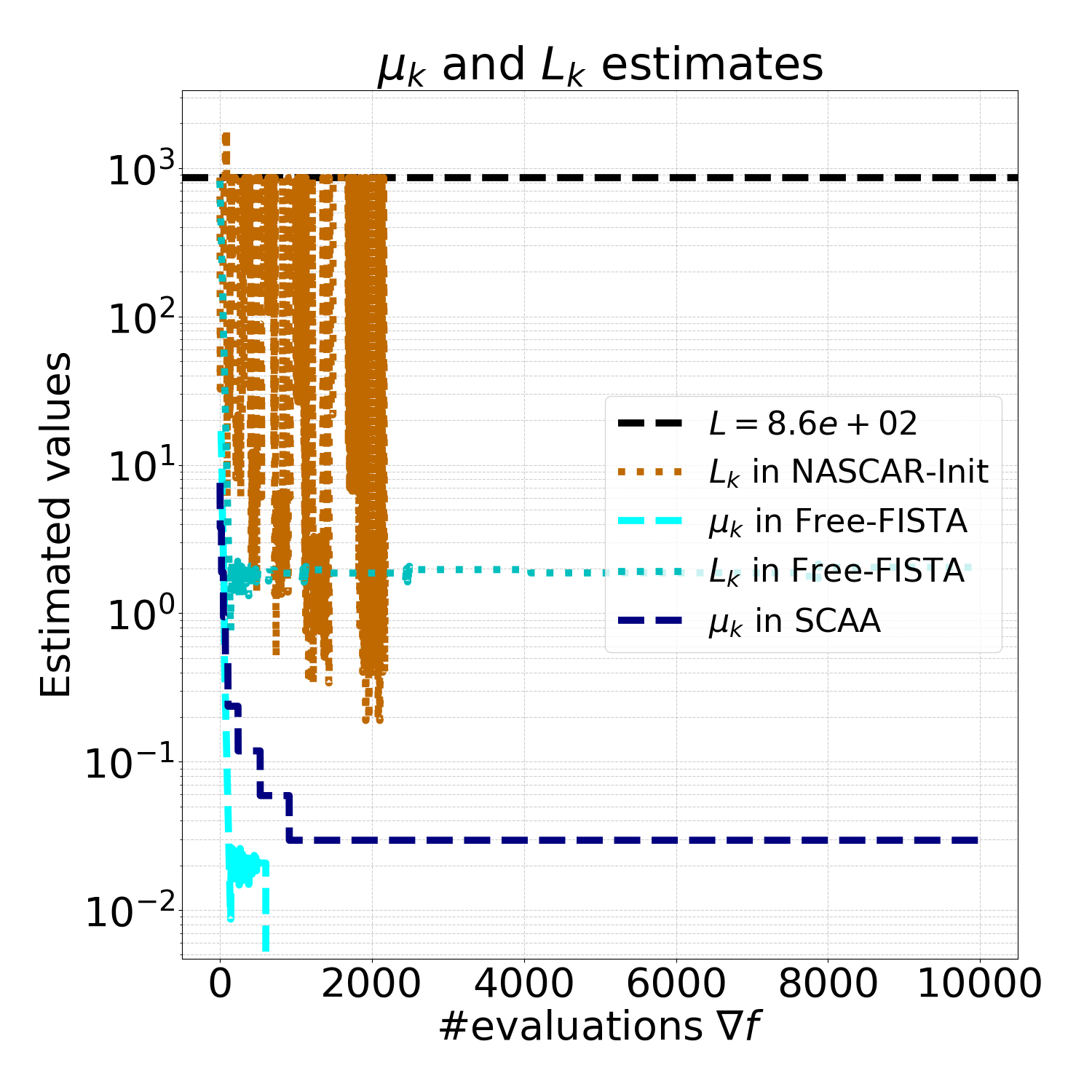}\\[1ex]
		\rowlabel{Log-sum-exp\\ $\rho = 0.05$}\panel{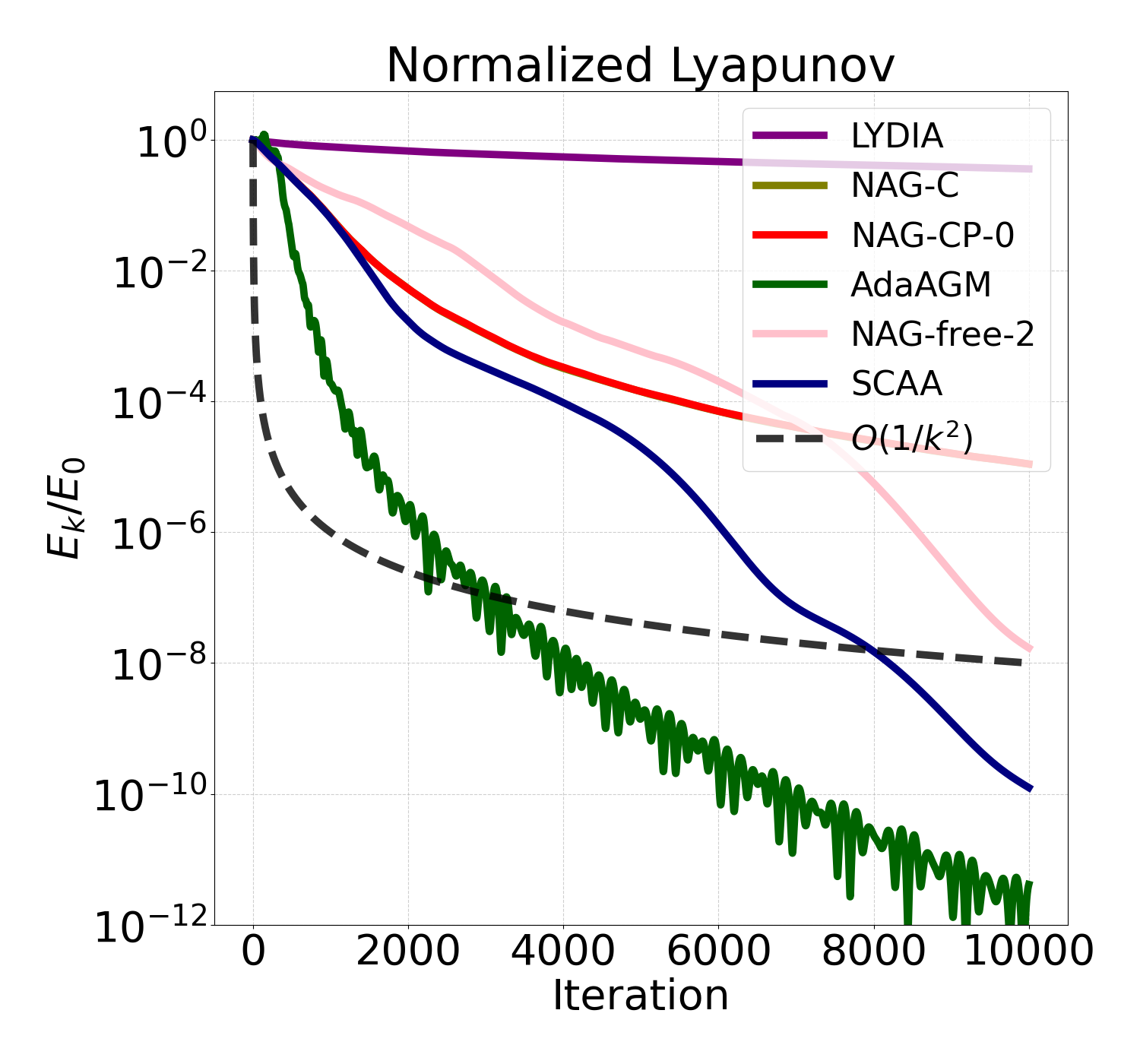}\hspace{0.4em}\panel{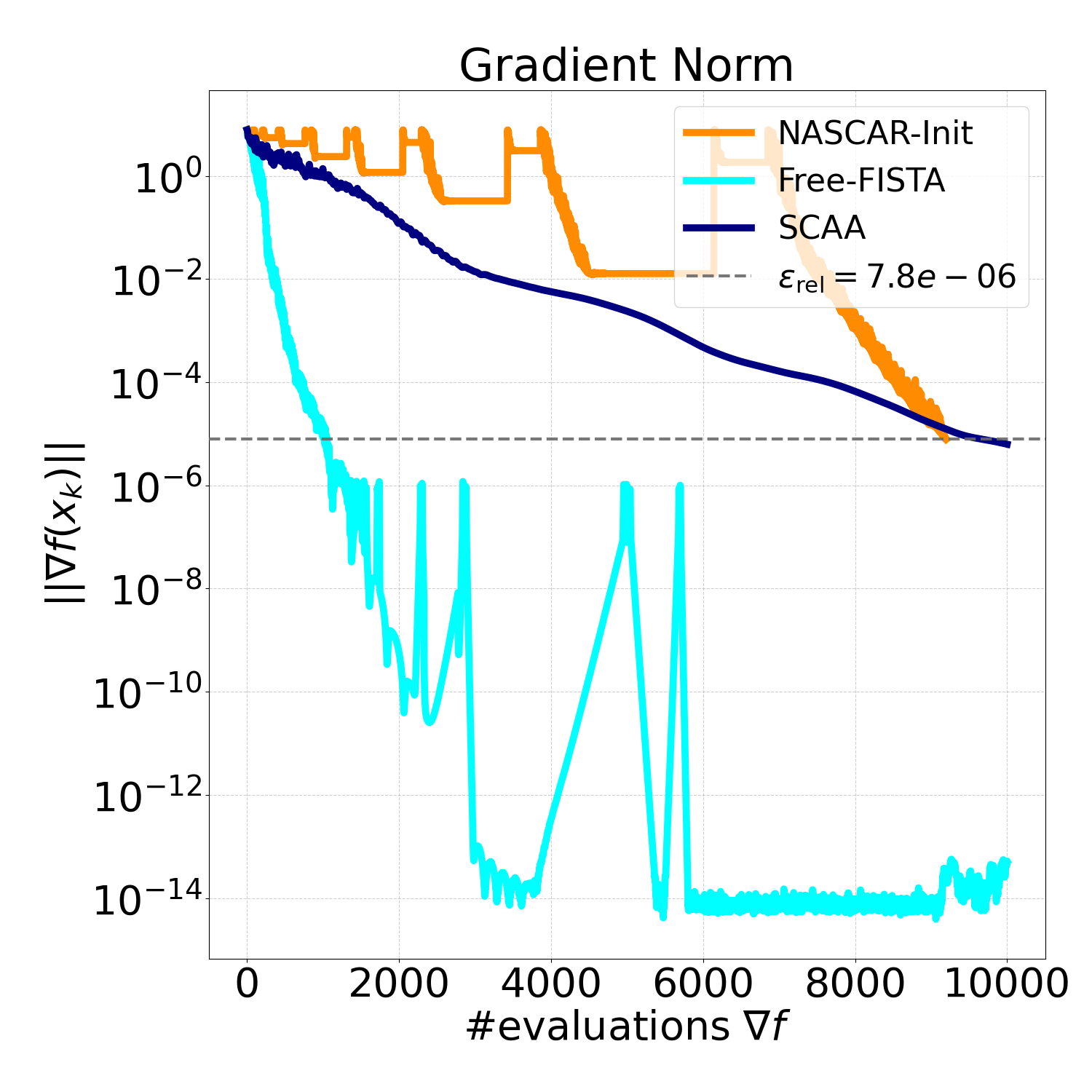}\hspace{0.4em}\panel{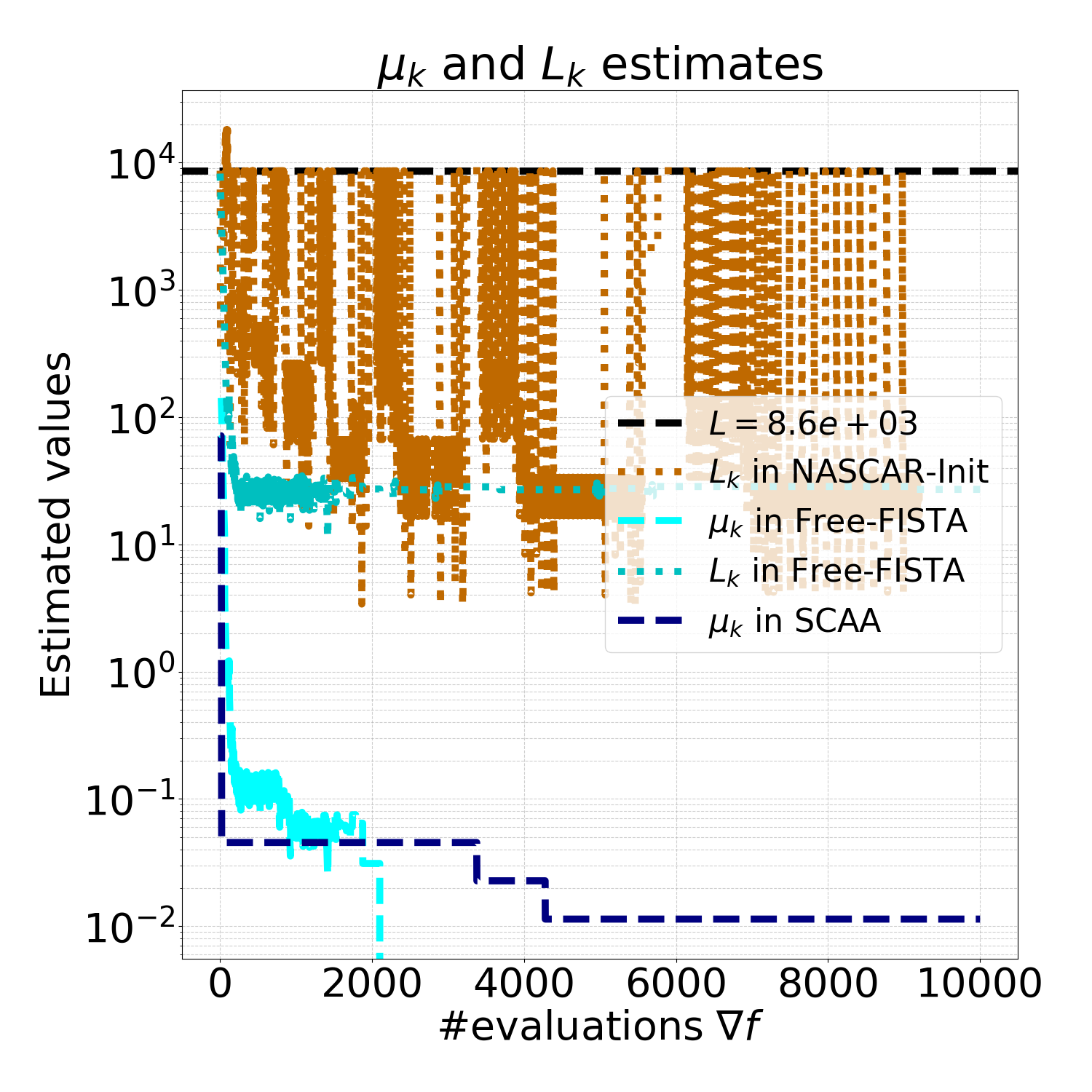}
		\caption{Convex log-sum-exp with $\rho = 0.5$ (top, $L=8.6272\cdot 10^{2}$) and $\rho = 0.05$ (bottom, $L=8.6272\cdot 10^{3}$). The case $\rho = 0.25$ is in Figure~\ref{fig:C_all}. Left: normalized Lyapunov function of the single-loop methods versus iterations. Center: gradient norm of \algname{} and of the restart methods versus the number of gradient evaluations. Right: estimates of $\mu$ and $L$.}
		\label{fig:C_lse_rho}
	\end{figure}

\begin{figure}[p]
		\setlength{\panelh}{0.15\textheight}
		\begin{minipage}[t]{0.48\textwidth}
			\centering
			\rowlabel{Quadratic\\ uniform eigenvalues}\rpanel{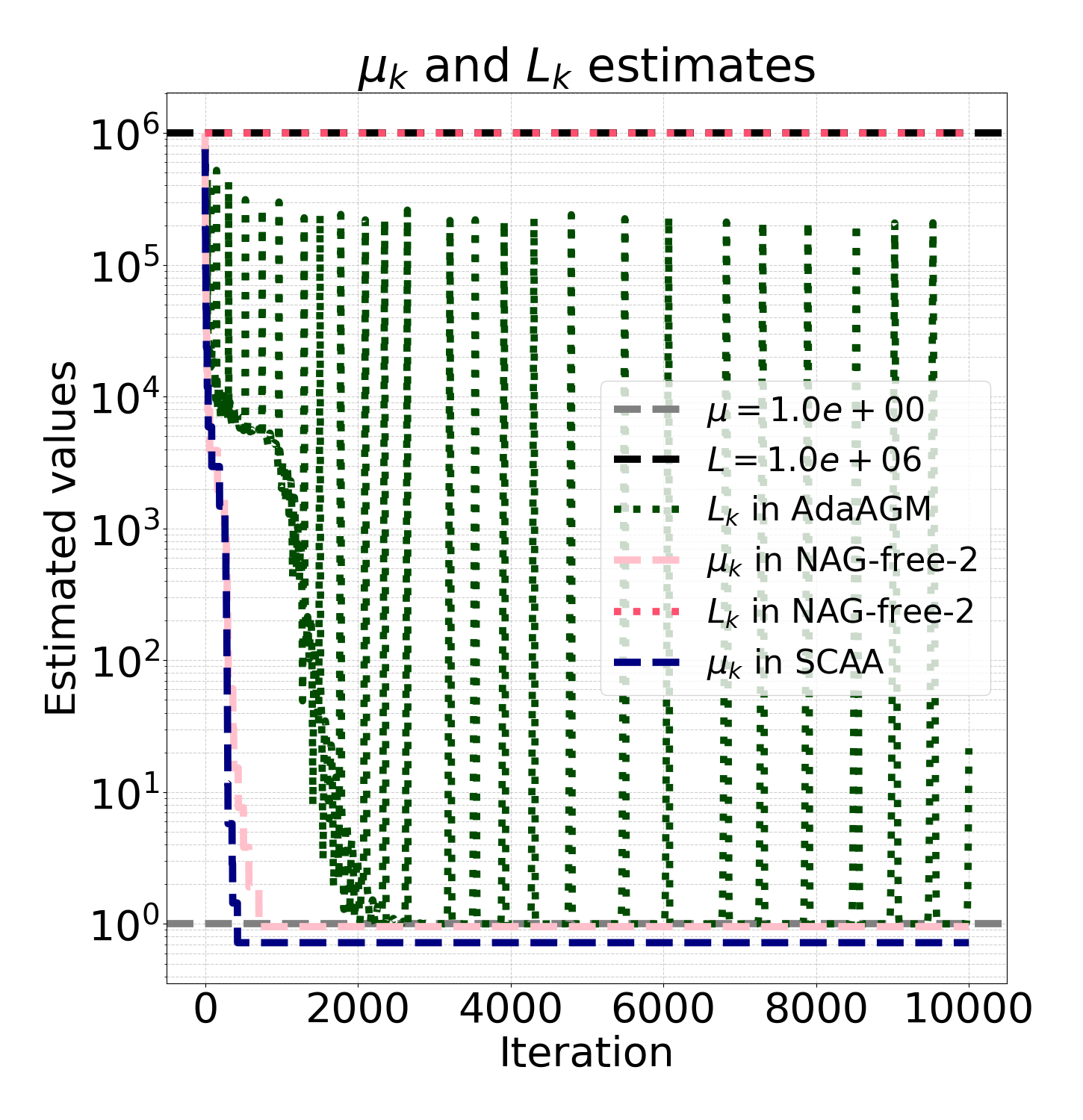}\hspace{0.4em}\rpanel{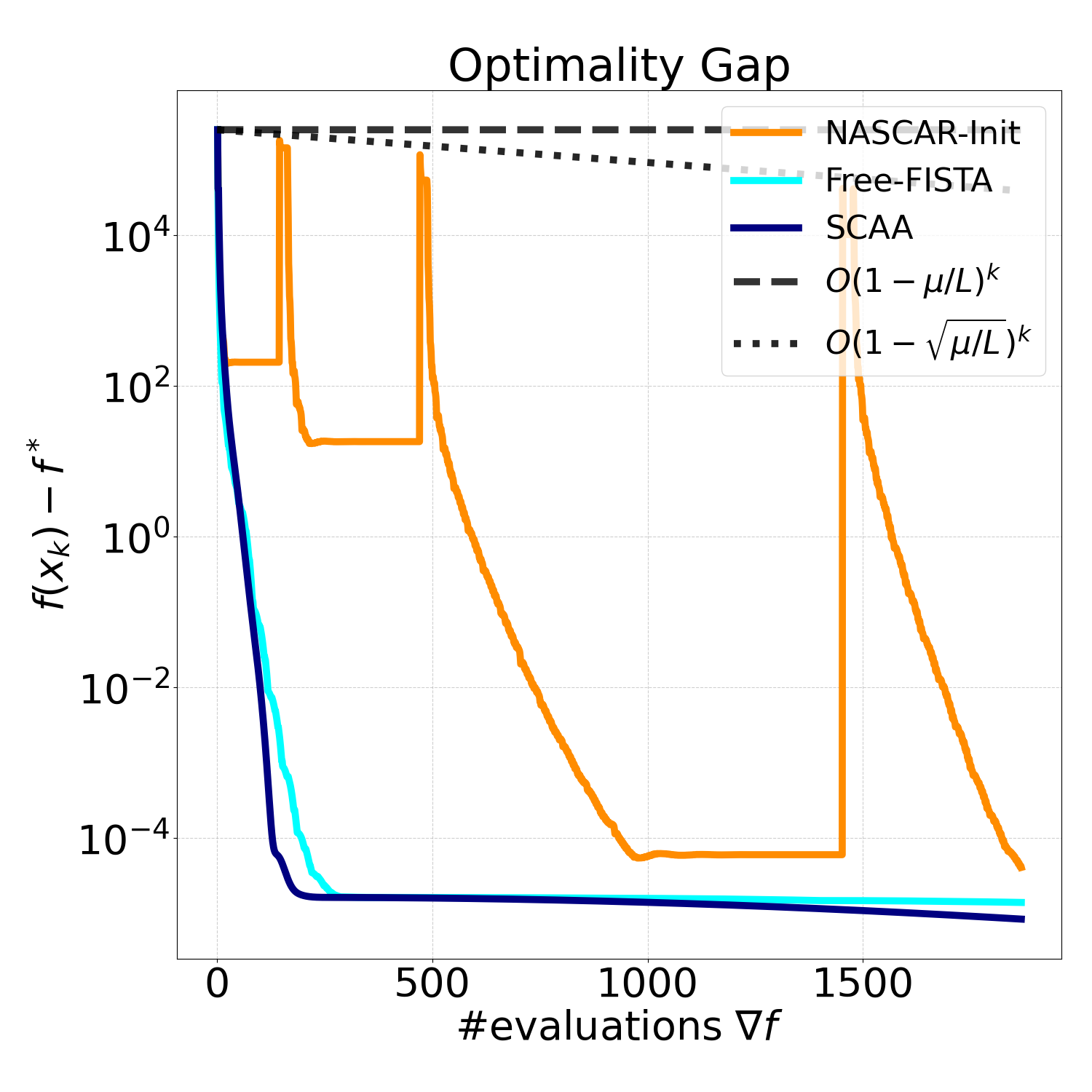}\\[1ex]
			\rowlabel{Quadratic\\ log-spaced eigenvalues}\rpanel{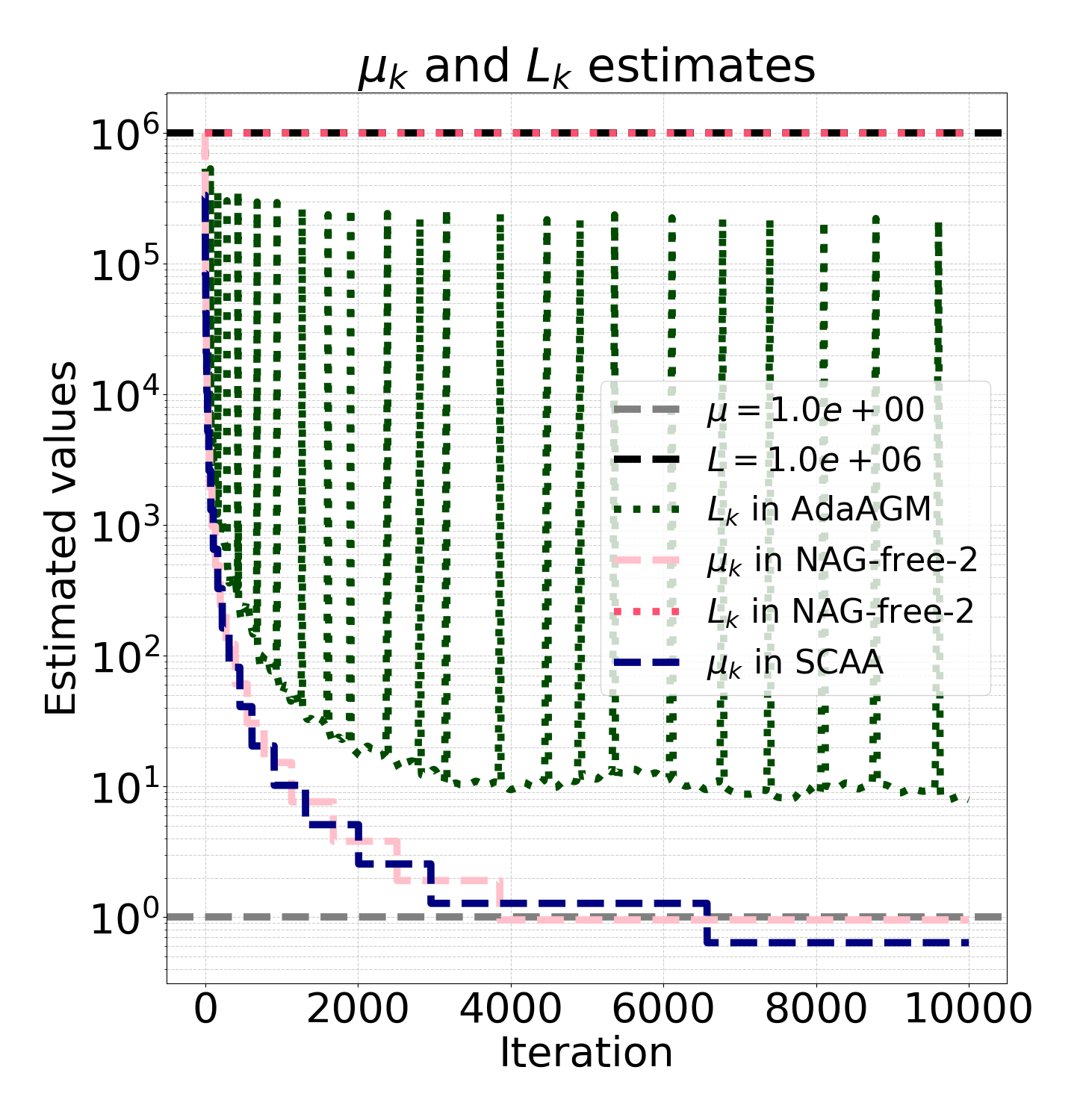}\hspace{0.4em}\rpanel{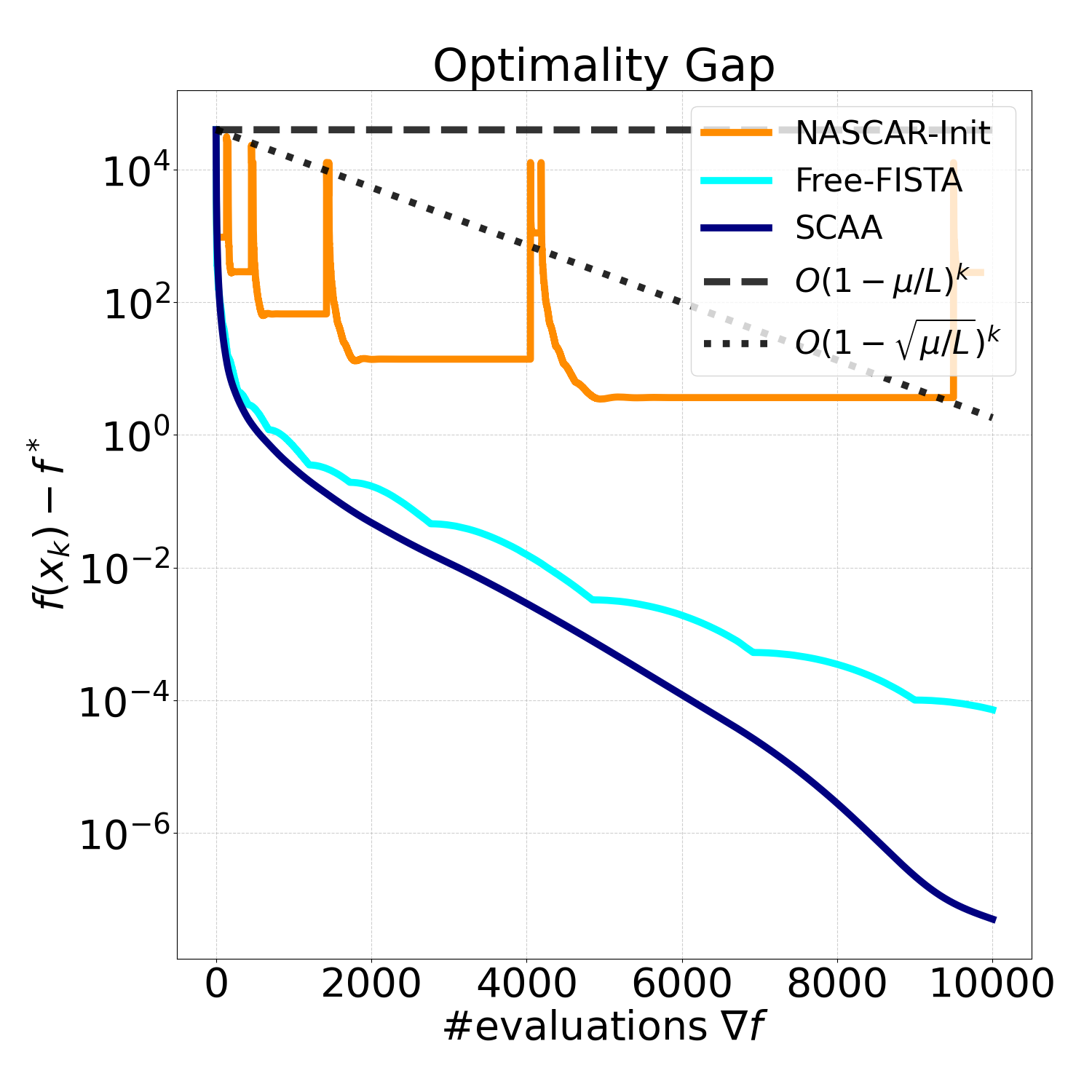}\\[1ex]
			\rowlabel{Logistic regression\\ a9a}\rpanel{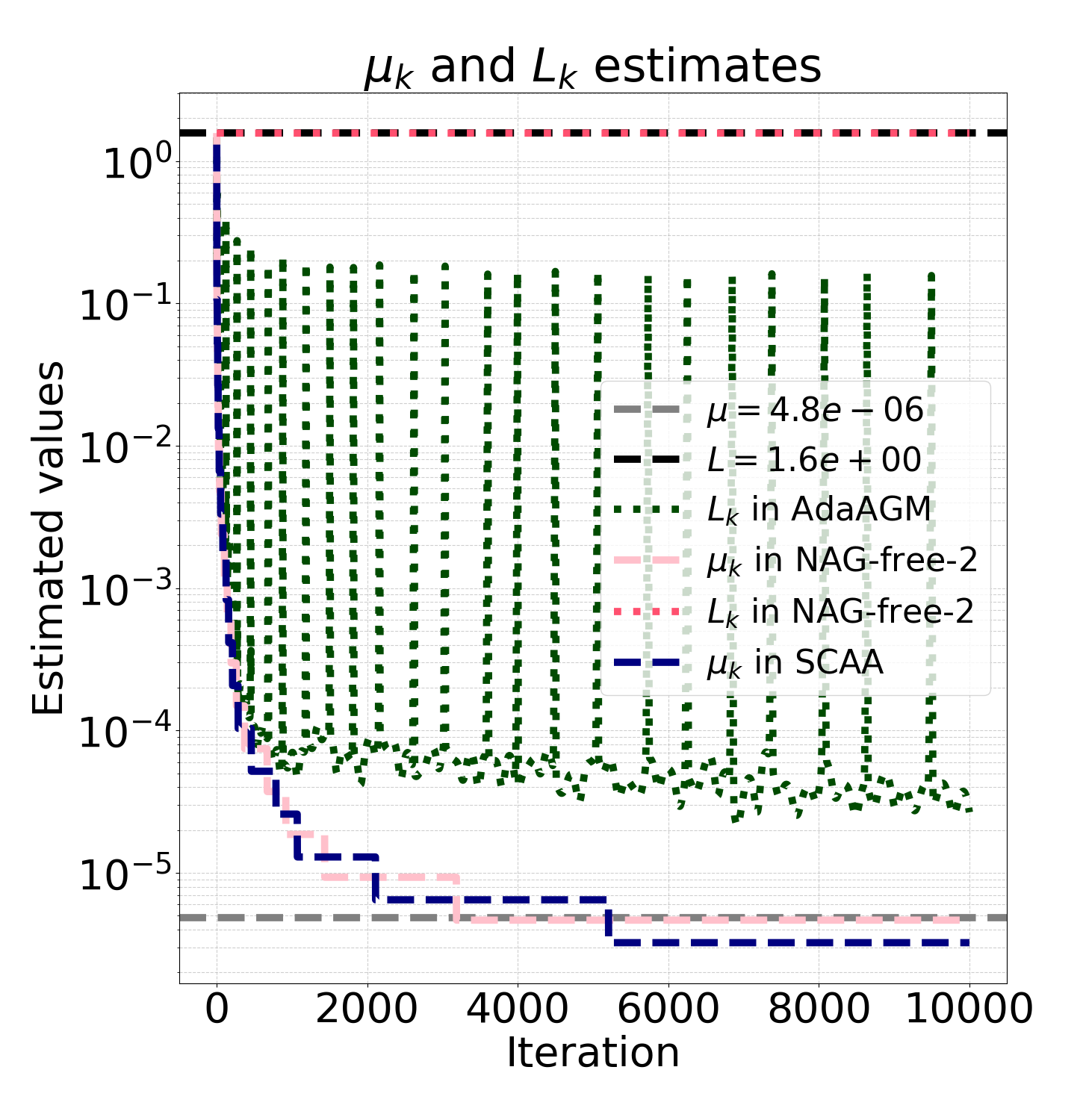}\hspace{0.4em}\rpanel{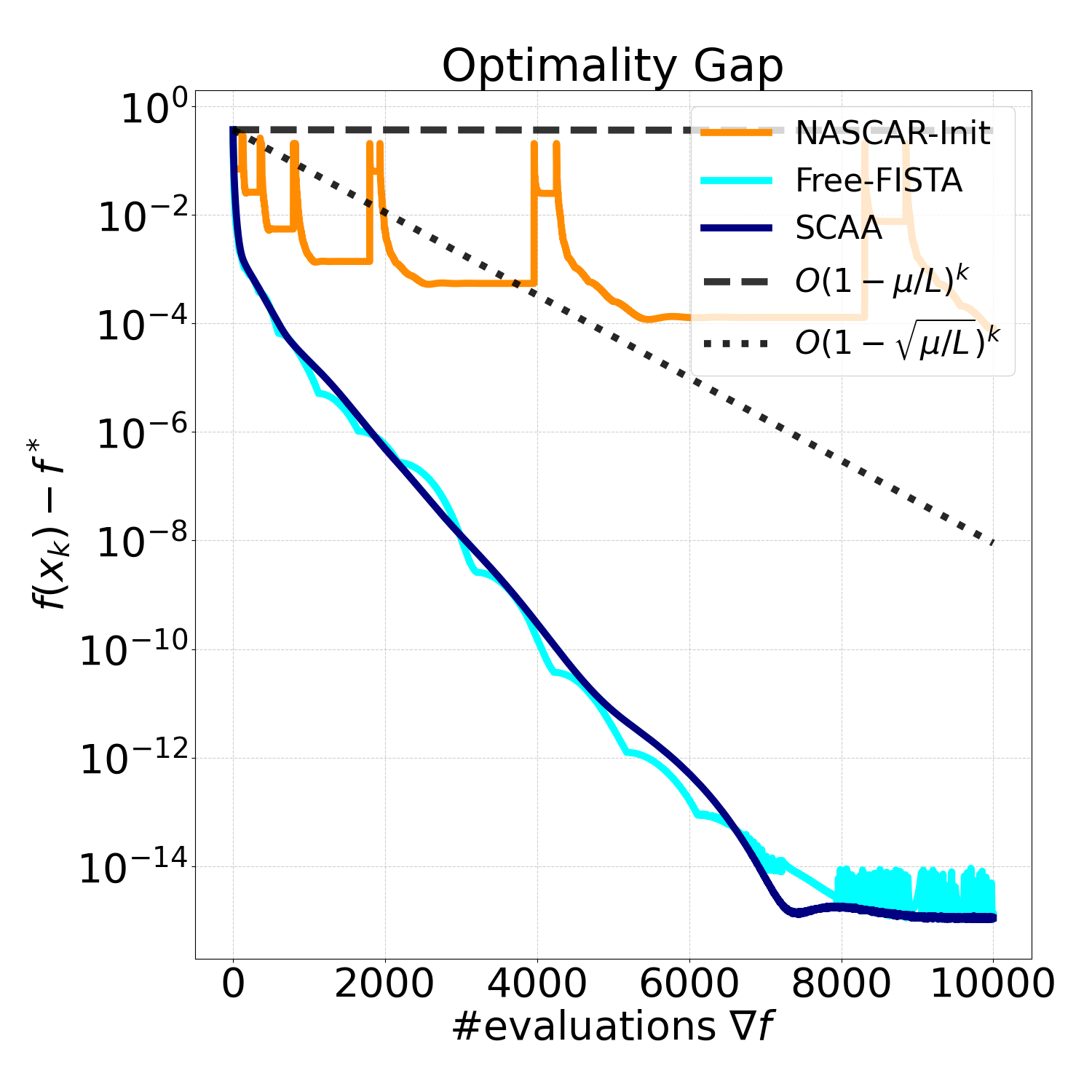}\\[1ex]
			\rowlabel{Logistic regression\\ w8a}\rpanel{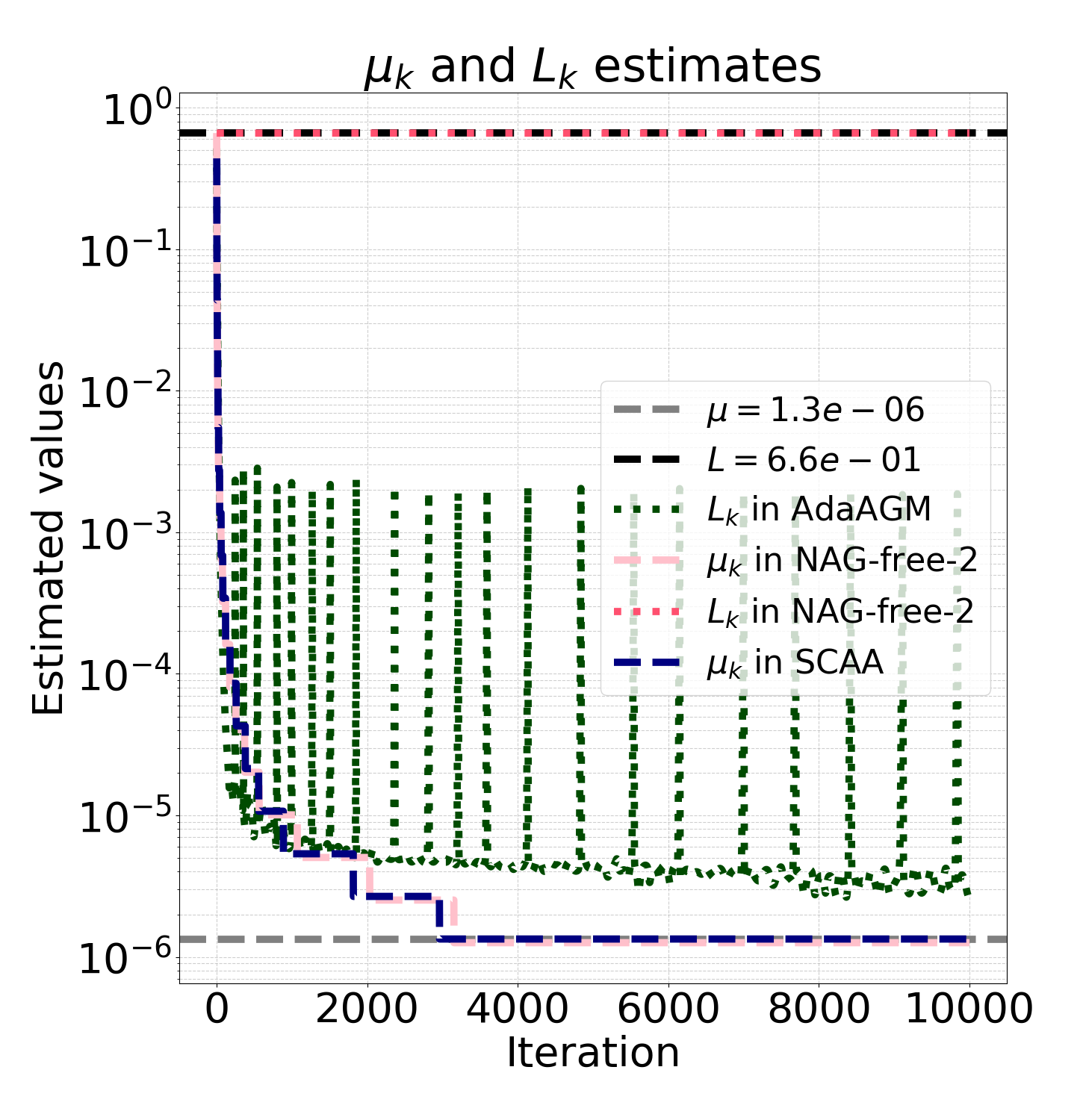}\hspace{0.4em}\rpanel{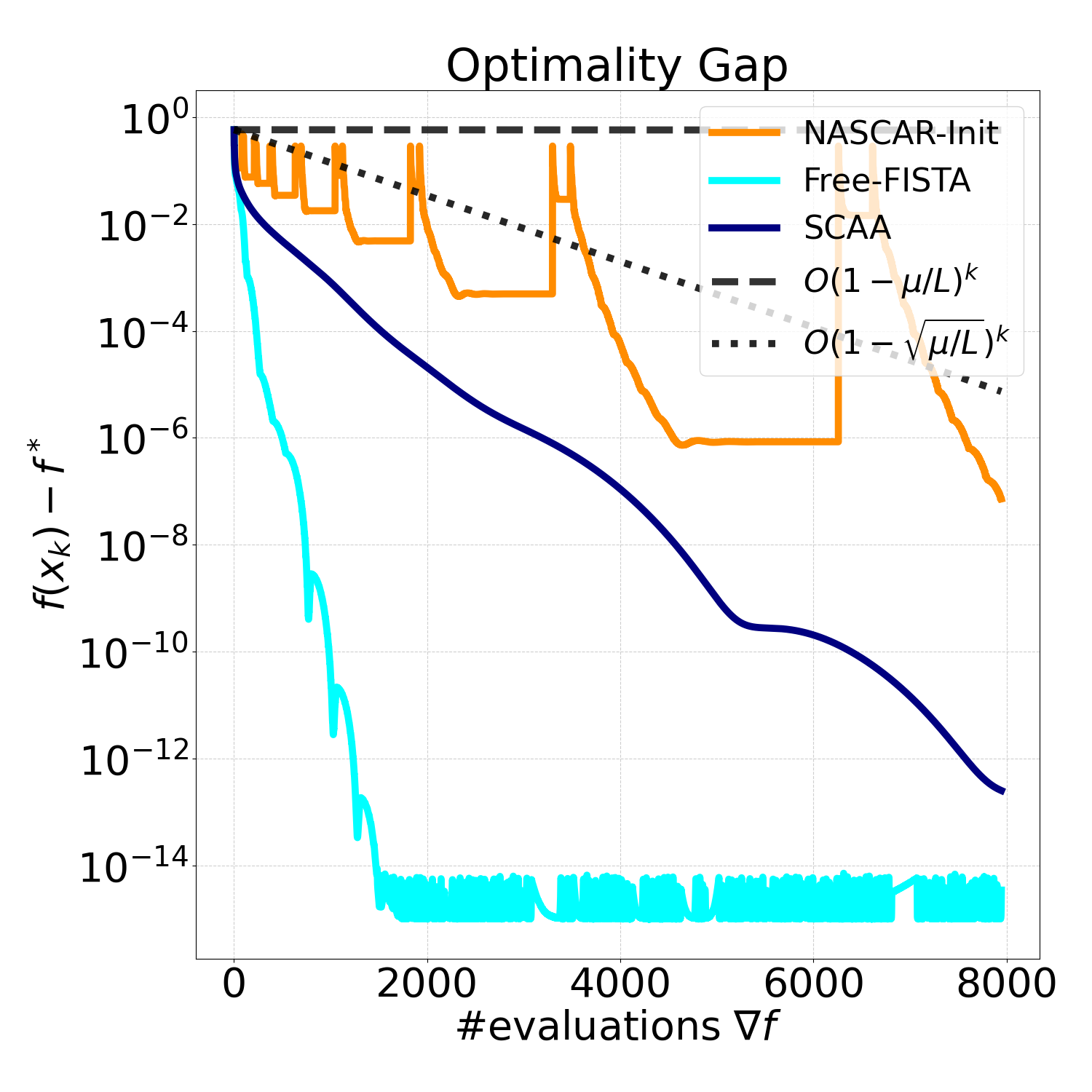}\\[1ex]
			\rowlabel{Log-sum-exp\\ $\rho = 0.25$}\rpanel{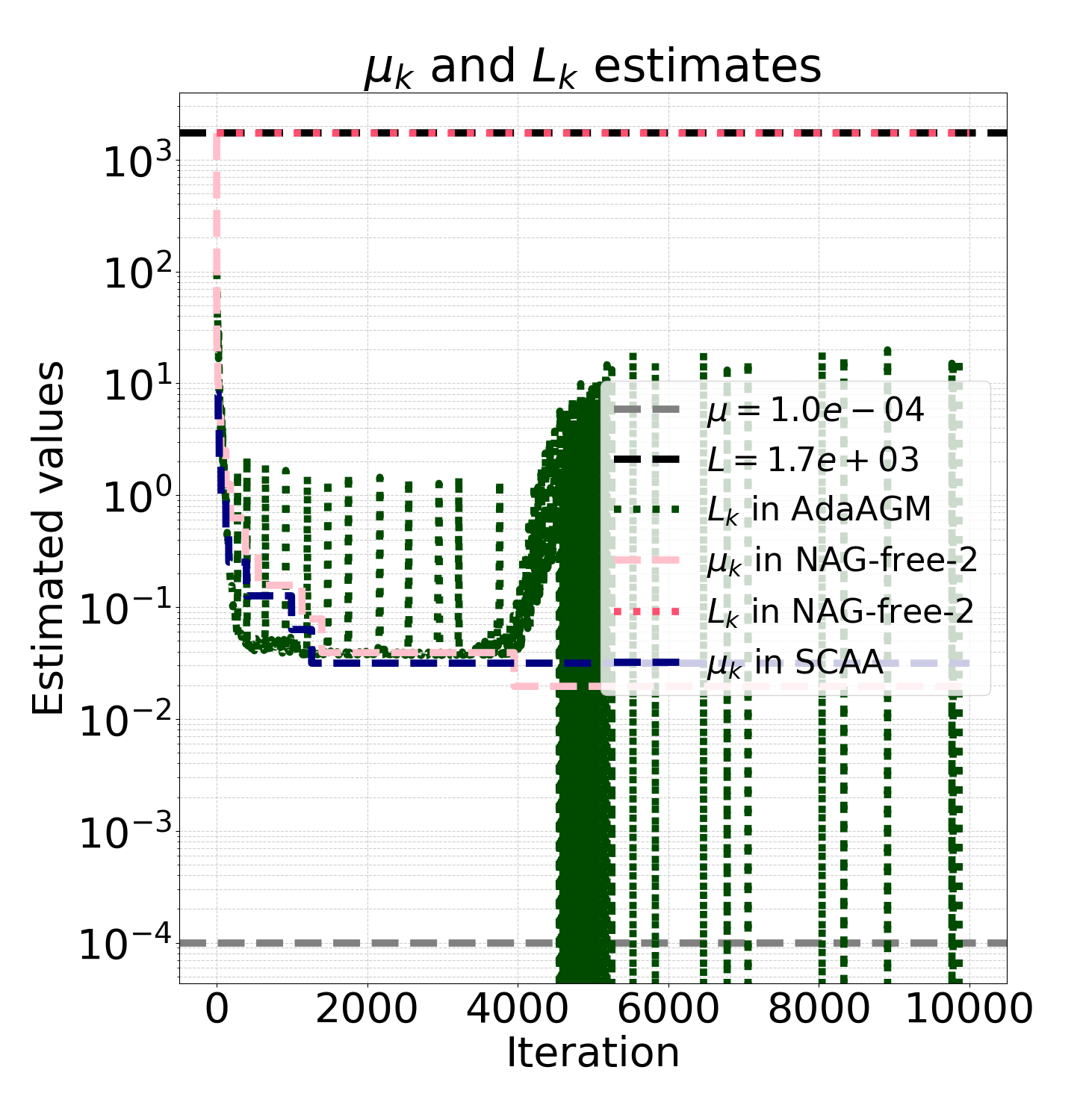}\hspace{0.4em}\rpanel{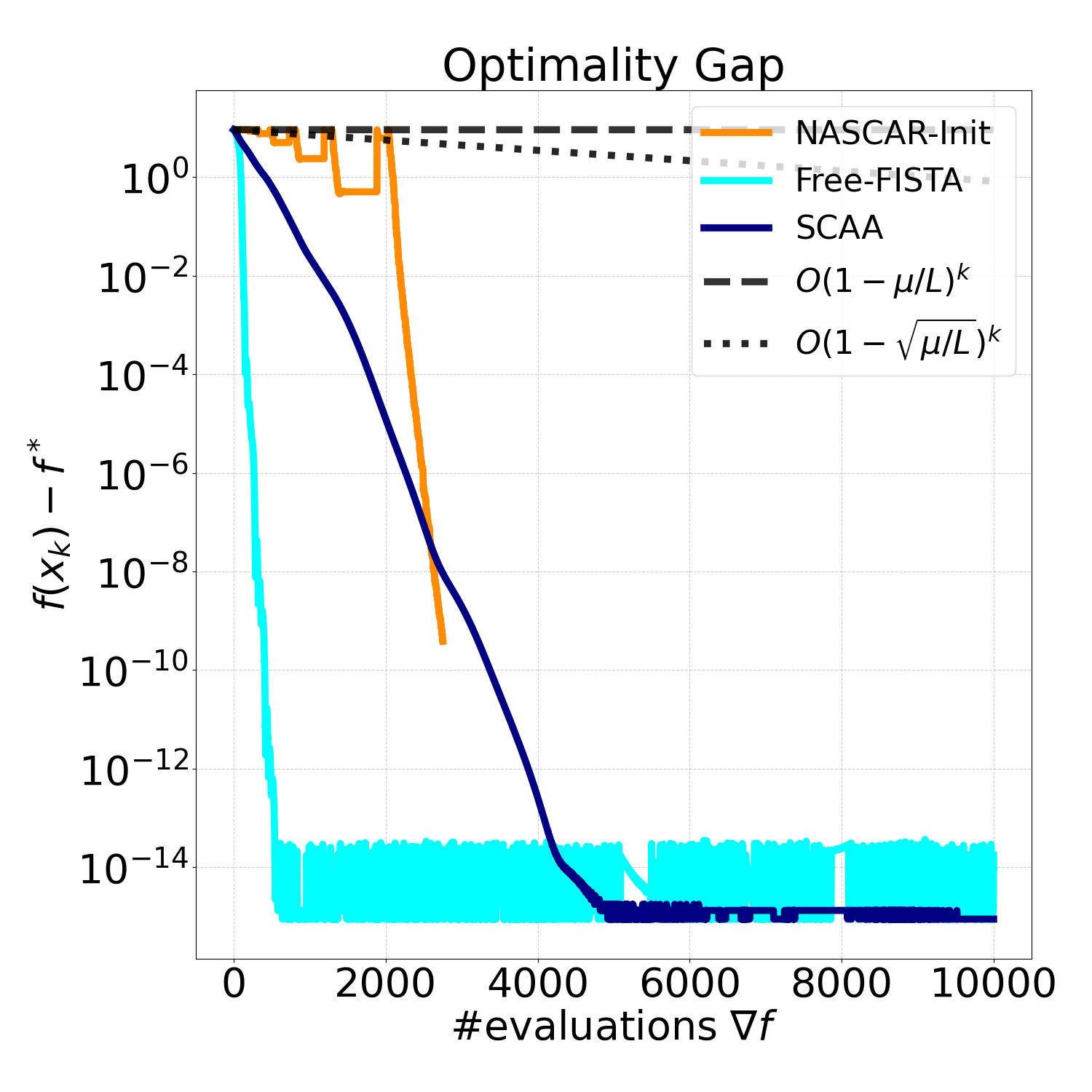}
			\caption{Strongly convex problems of Figure~\ref{fig:SC_all}. Left: estimates of $\mu$ and $L$ in the single-loop methods versus iterations. Right: optimality gap $f(x_k)-f^\star$ of \algname{} and of the restart methods versus the number of gradient evaluations.}
			\label{fig:SC_estimates_gap}
		\end{minipage}\hfill
		\begin{minipage}[t]{0.48\textwidth}
			\centering
			\rpanel{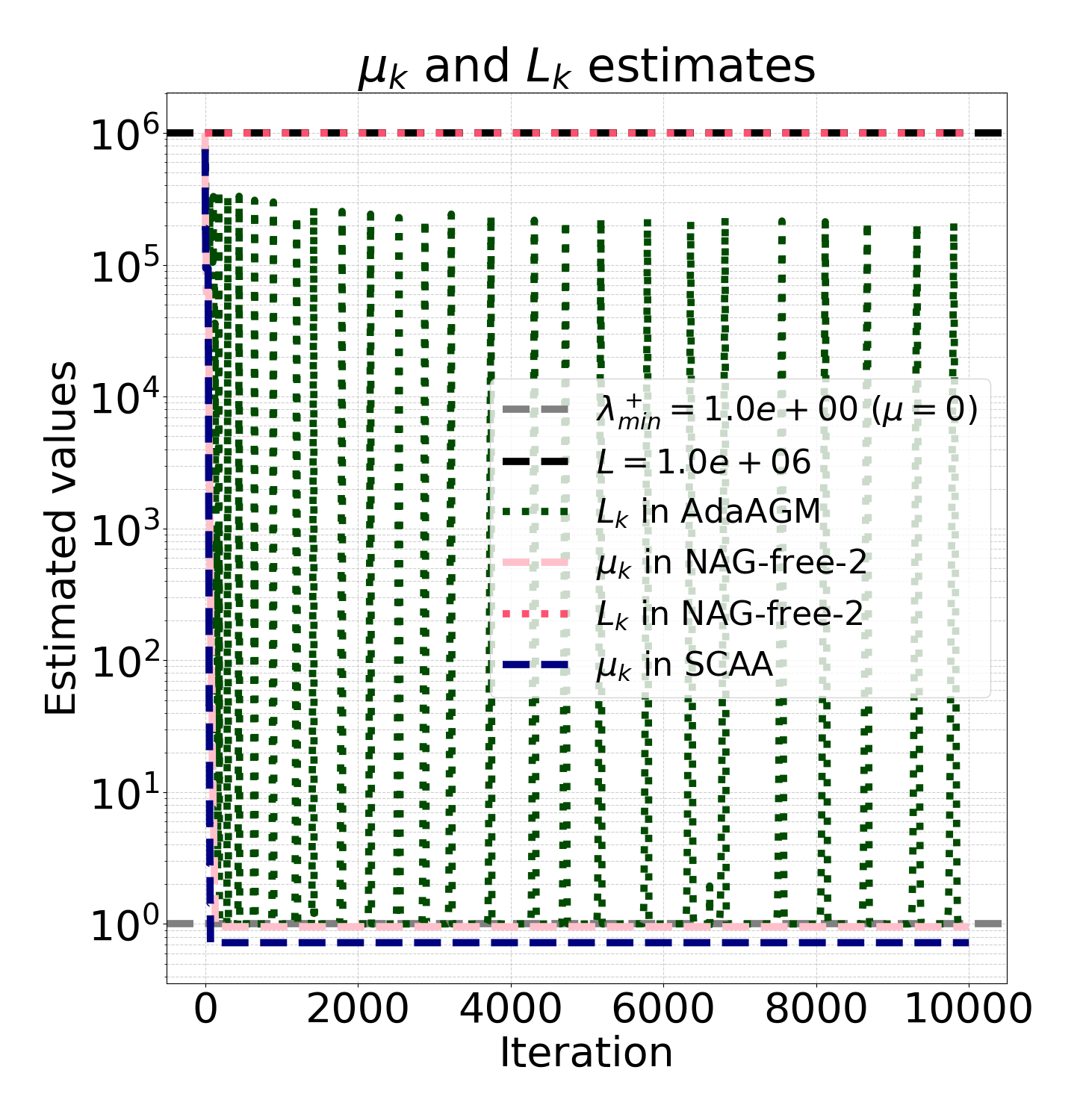}\hspace{0.4em}\rpanel{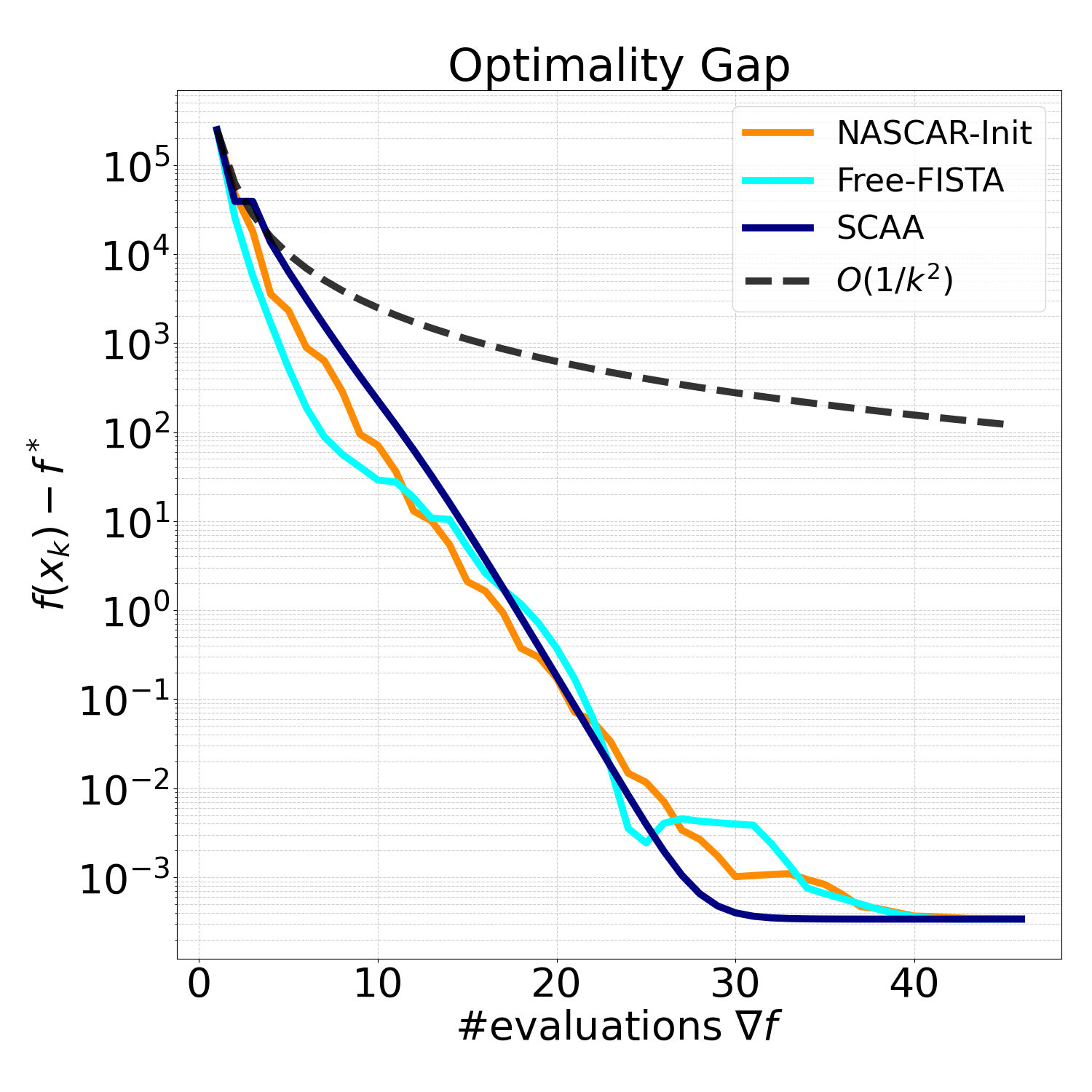}\\[1ex]
			\rpanel{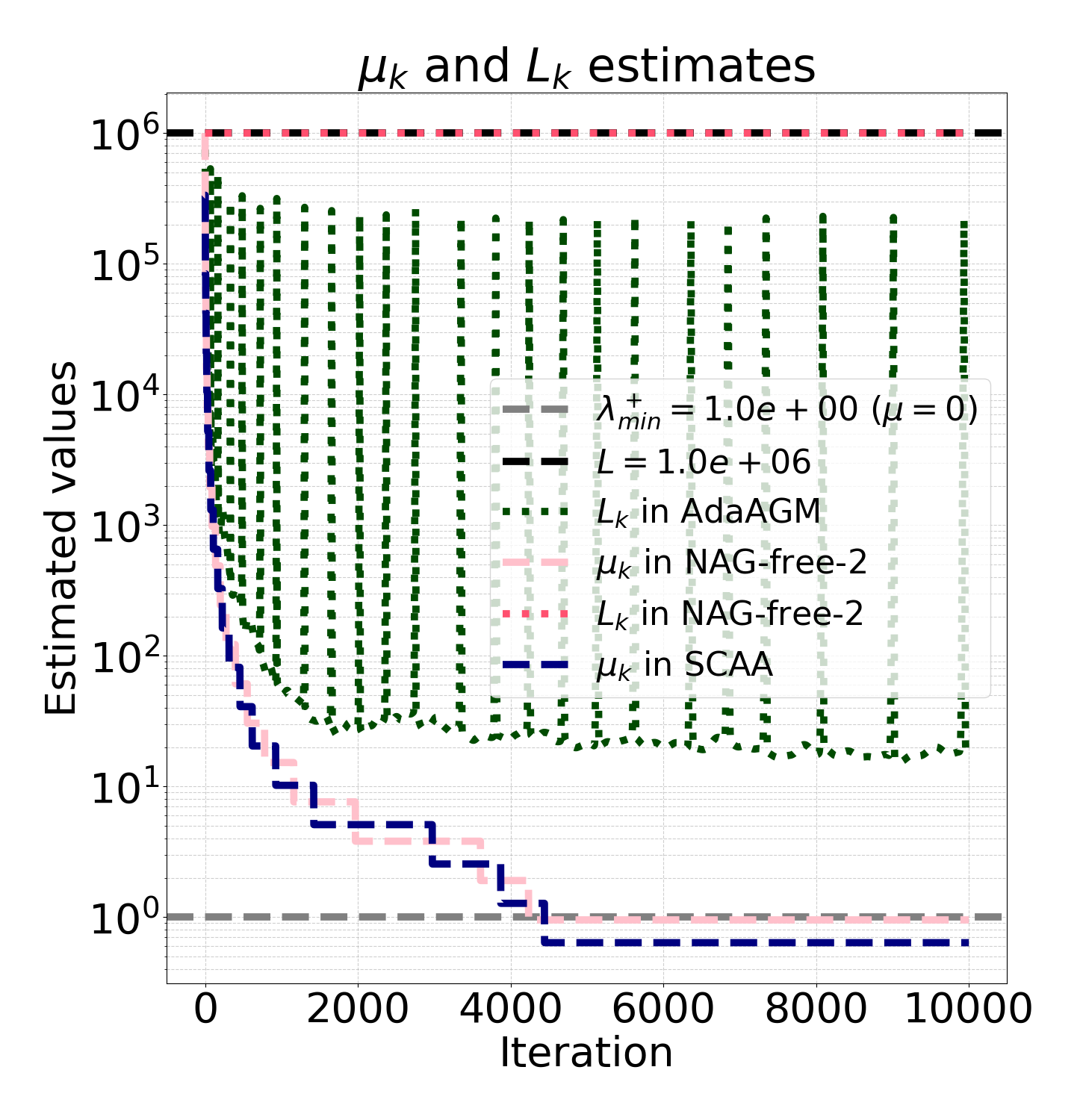}\hspace{0.4em}\rpanel{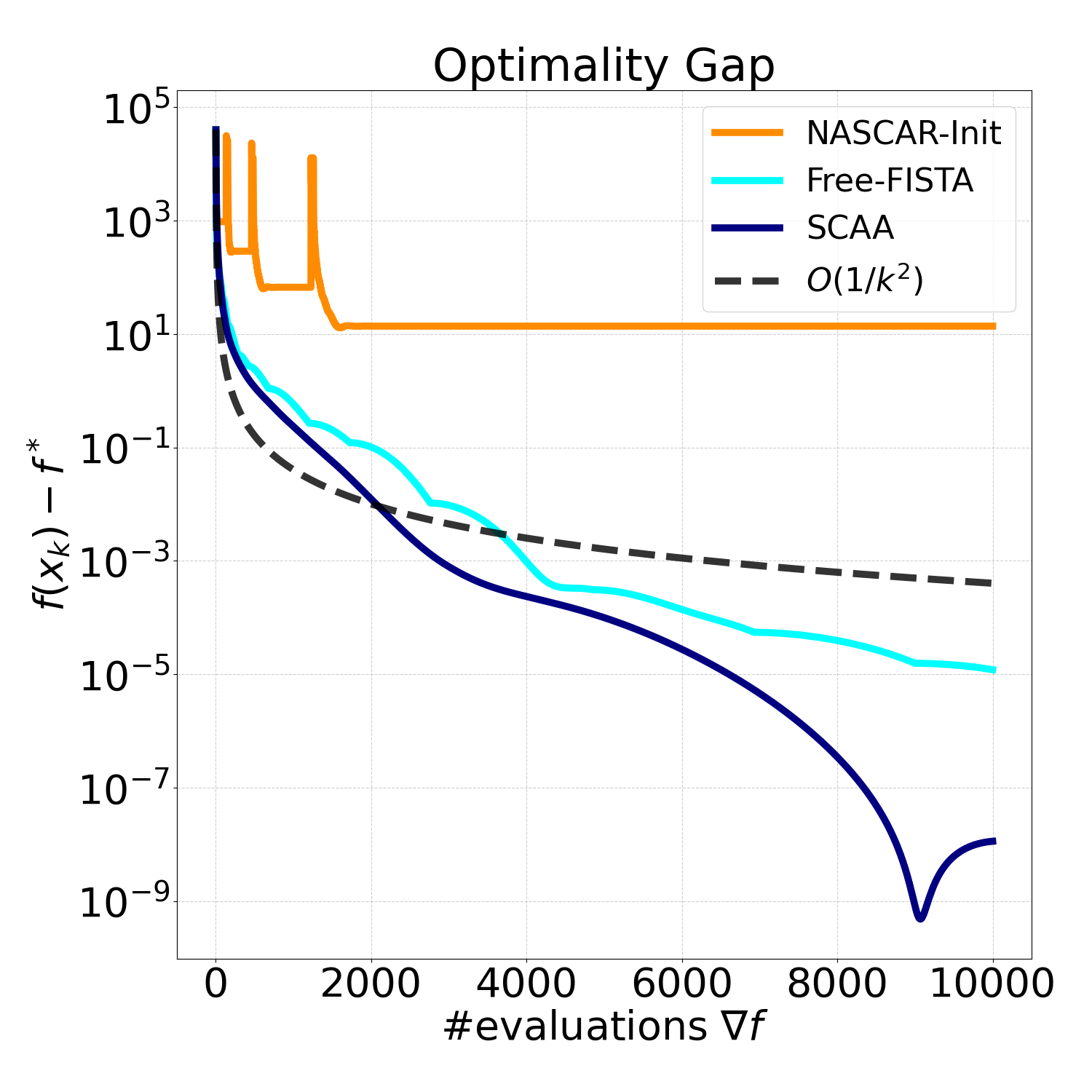}\\[1ex]
			\rpanel{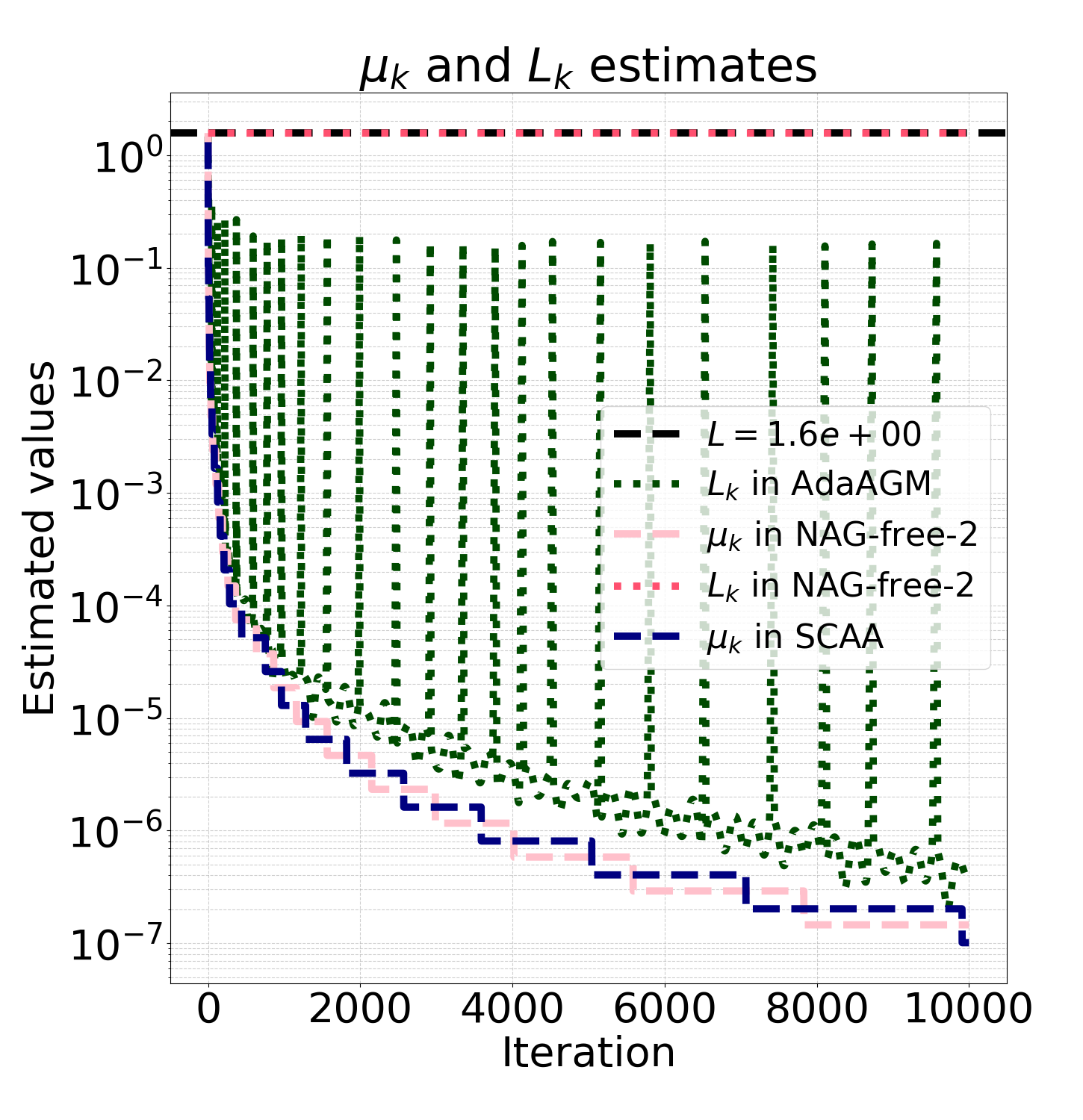}\hspace{0.4em}\rpanel{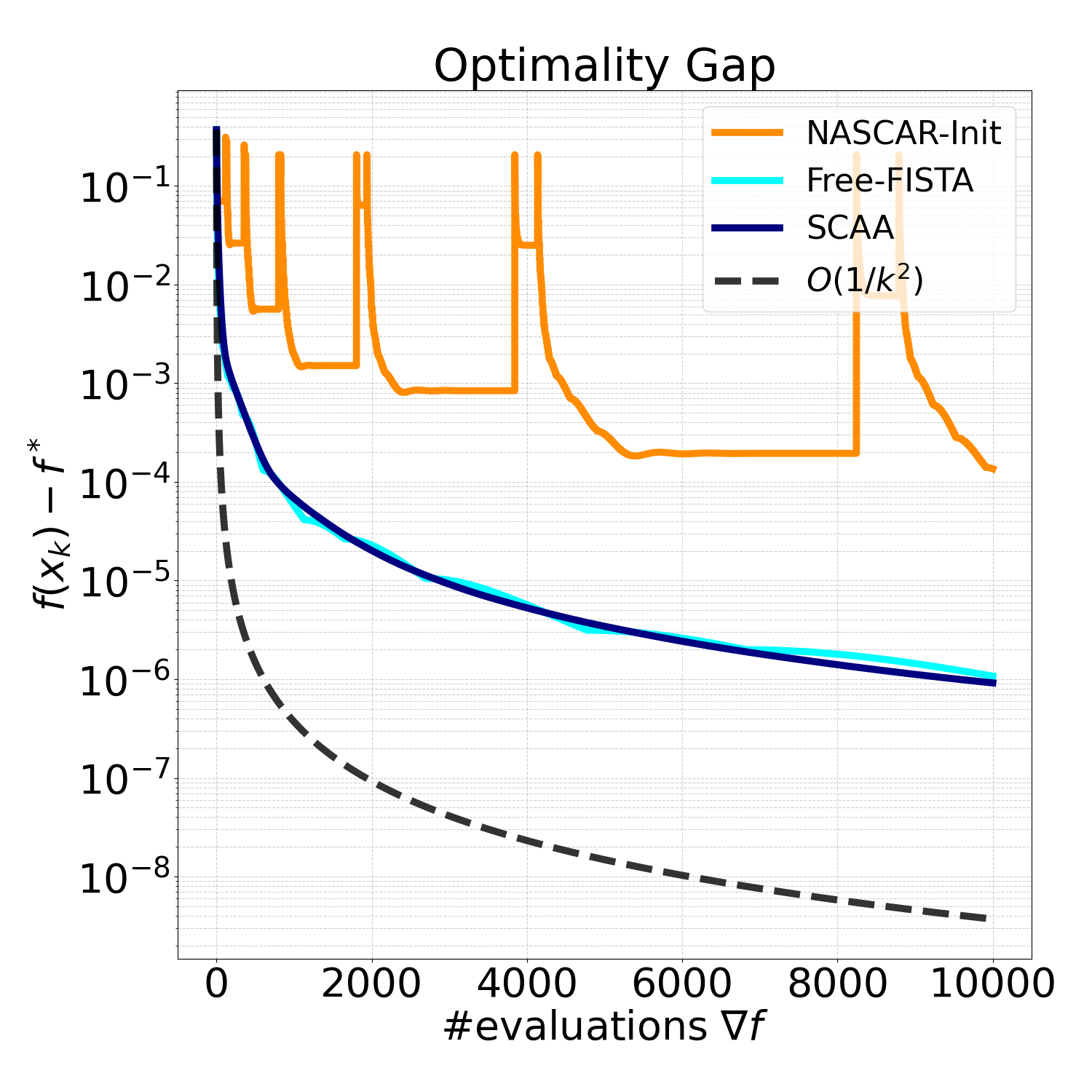}\\[1ex]
			\rpanel{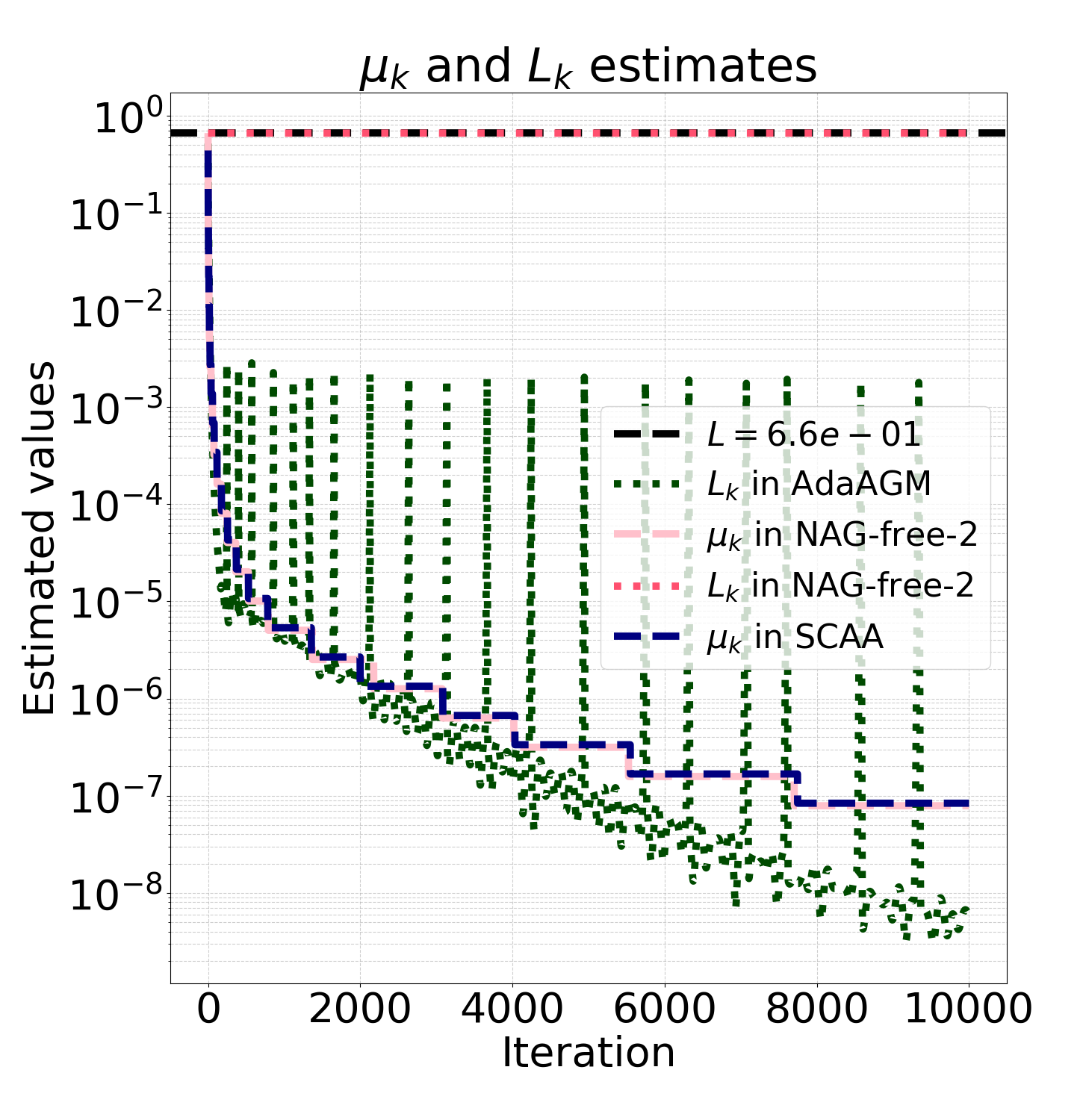}\hspace{0.4em}\rpanel{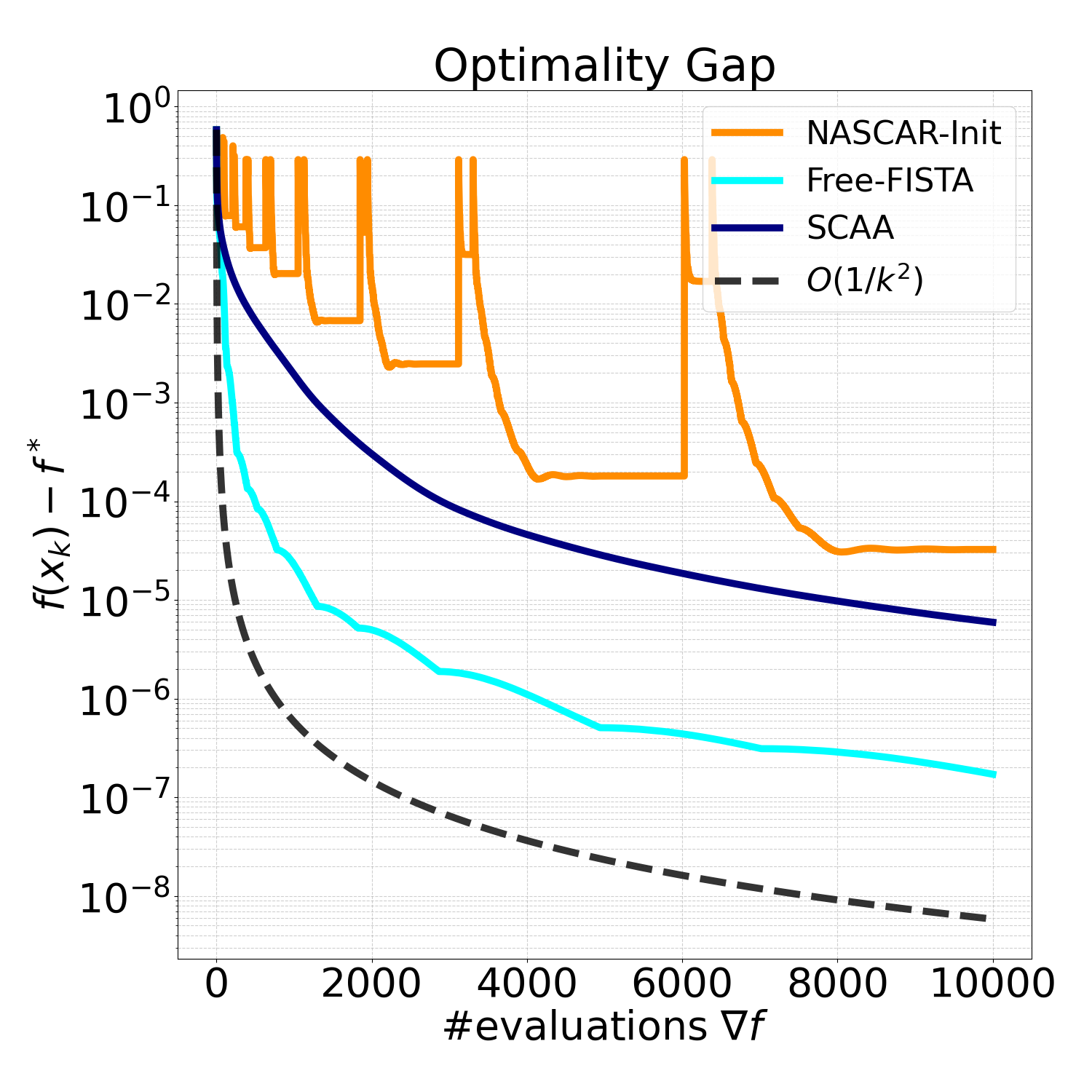}\\[1ex]
			\rpanel{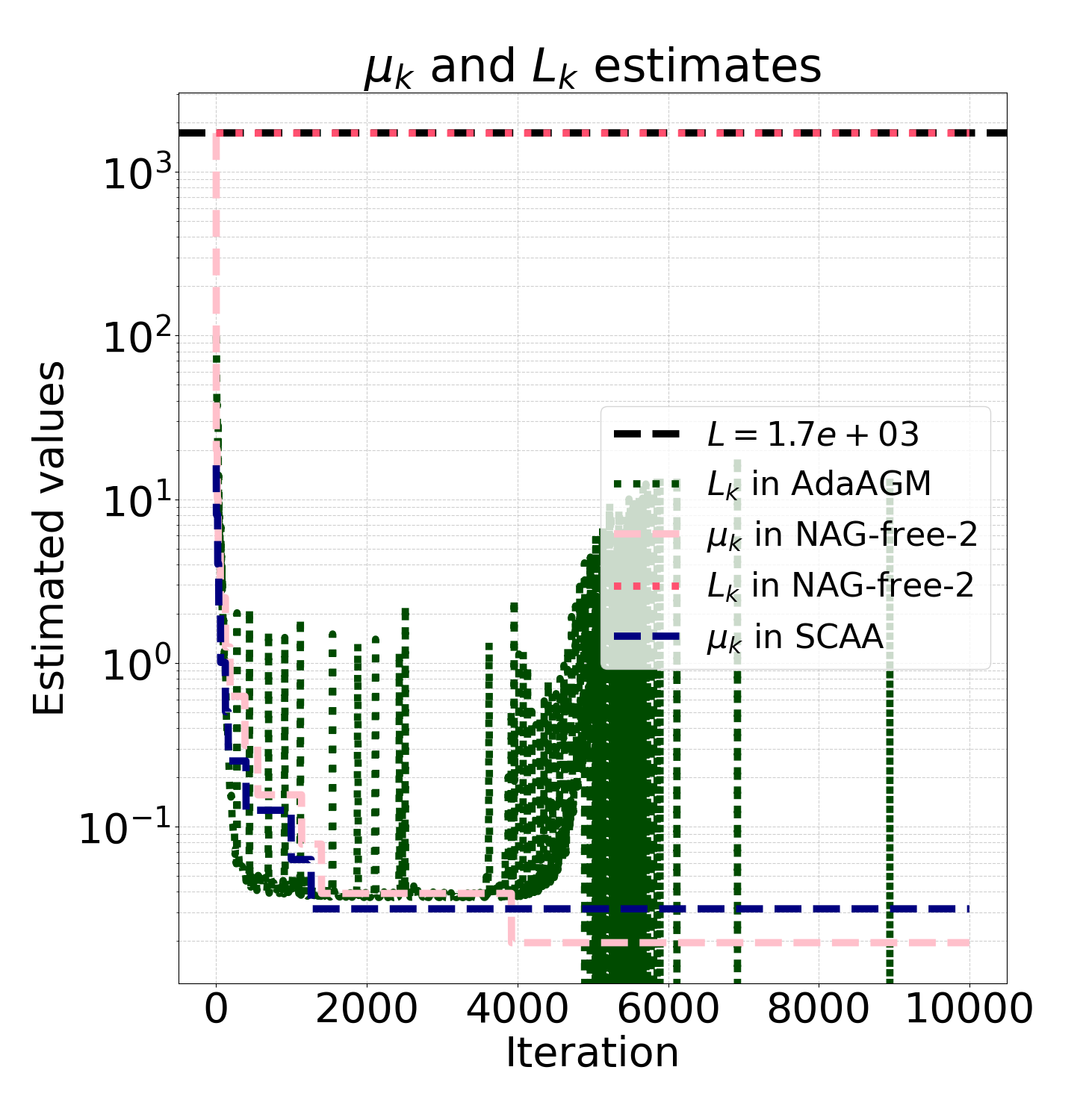}\hspace{0.4em}\rpanel{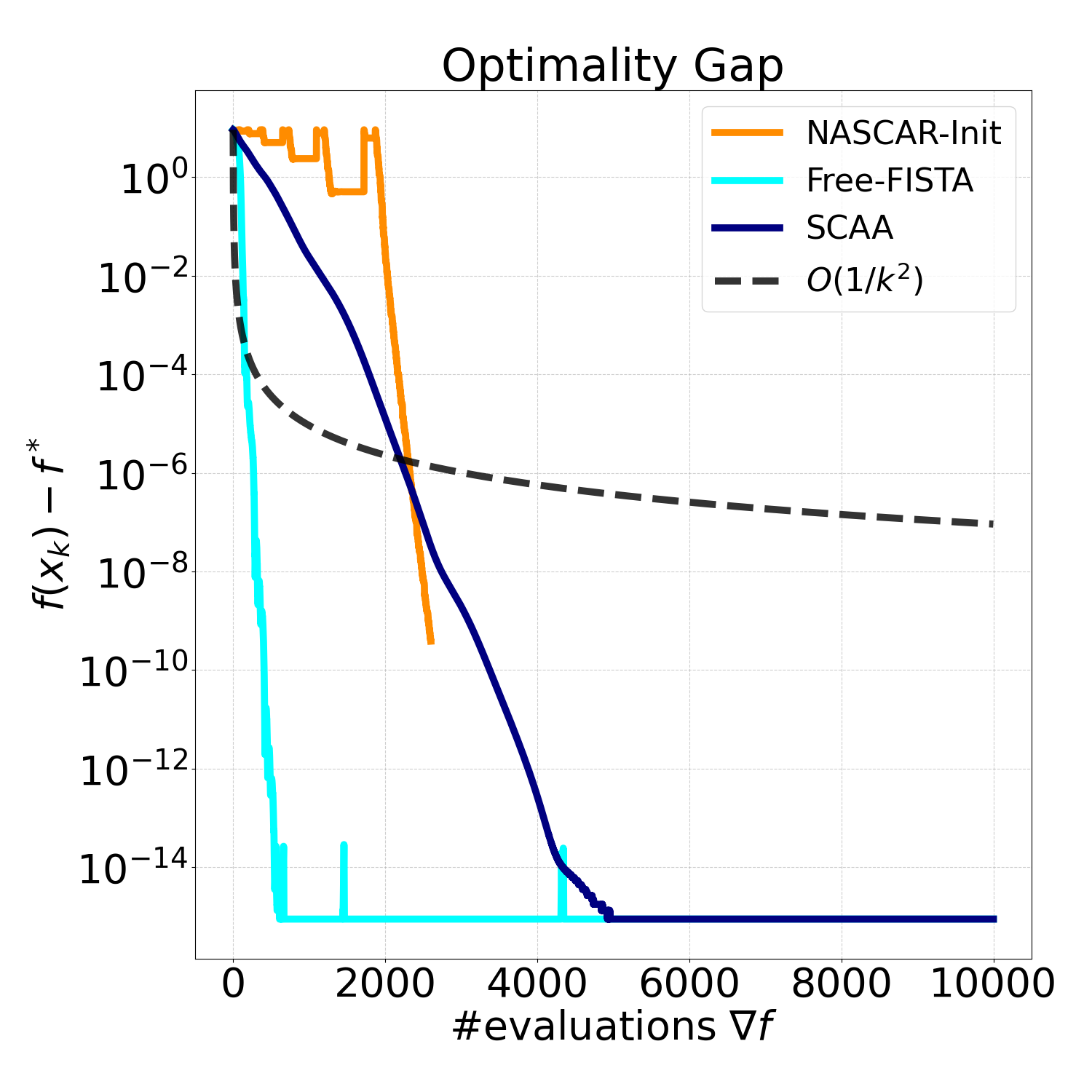}
			\caption{Convex problems of Figure~\ref{fig:C_all}. Left: estimates of $\mu$ and $L$ in the single-loop methods versus iterations. Right: optimality gap $f(x_k)-f^\star$ of \algname{} and of the restart methods versus the number of gradient evaluations.}
			\label{fig:C_estimates_gap}
		\end{minipage}
	\end{figure}

	In this section we present additional plots for the experiments of Section~\ref{sec:numerics}. They follow the same methodology, with same methods, parameters and organization as in Section~\ref{sec:numerics}. First, Figure~\ref{fig:Median_SC} shows the median performance of the single-loop methods over the seven quadratic functions with different eigenvalue distributions of Appendix~\ref{app:numerical_results_eigs}. The behavior observed in Section~\ref{sec:numerics} holds for all of them, in both the strongly convex and the convex cases. 
	Figures~\ref{fig:SC_other_quadratics} and~\ref{fig:C_other_quadratics} show the quadratic problems with the five other eigenvalue distributions considered which did not fit in the main text. Similarly Figures~\ref{fig:SC_lse_rho} and~\ref{fig:C_lse_rho} show LSE with the two other values of $\rho$, in the same format as Figures~\ref{fig:SC_all} and~\ref{fig:C_all}. 
	Finally, for the problems of Figures~\ref{fig:SC_all} and~\ref{fig:C_all}, Figures~\ref{fig:SC_estimates_gap} and~\ref{fig:C_estimates_gap} show how the estimates of $\mu$ (and $L$ for backtracking methods) evolve along the iterations for single-loop methods. They also show the optimality gap of \algname{} and of the restart methods (only gradient norms were shown in the main text).

	\clearpage
	\bibliographystyle{plainnat}
	\bibliography{bibliography}
	
\end{document}